\documentclass[11pt,a4paper]{article}
\usepackage[left=26mm,right=26mm,top=23mm,bottom=25mm]{geometry}
\usepackage{amsmath,amssymb,amsthm,mathtools,booktabs,needspace}
\usepackage{microtype}
\usepackage{xcolor}
\definecolor{linkblue}{HTML}{145AC4}
\usepackage[colorlinks=true,allcolors=linkblue,linktoc=all,
  bookmarksnumbered=true,pdfusetitle]{hyperref}
\usepackage{bookmark}
\bookmarksetup{depth=2}
\allowdisplaybreaks[1]
\numberwithin{equation}{section}
\newtheorem{theorem}{Theorem}[section]
\newtheorem{proposition}[theorem]{Proposition}
\newtheorem{corollary}[theorem]{Corollary}
\newtheorem{lemma}[theorem]{Lemma}
\newcommand{\E}{\mathbb E}
\newcommand{\Prob}{\mathbb P}
\newcommand{\R}{\mathbb R}
\newcommand{\Z}{\mathbb Z}
\newcommand{\F}{\mathcal F}
\newcommand{\1}{\mathbf 1}
\newcommand{\Th}{\widehat\Theta}
\DeclareMathOperator{\Cov}{Cov}
\DeclareMathOperator{\Var}{Var}
\DeclareMathOperator{\TV}{TV}
\DeclareMathOperator{\tr}{tr}
\title{Uniform and nonuniform Berry--Esseen bounds\\
       for Studentized sums and \texorpdfstring{$U$}{U}-statistics\\
       under weak dependence}
\author{Moritz Jirak \and Wei Biao Wu}
\date{}
\hypersetup{pdftitle={Uniform and nonuniform Berry-Esseen bounds for Studentized sums and U-statistics under weak dependence},
  pdfauthor={Moritz Jirak and Wei Biao Wu},
  pdfsubject={Uniform and nonuniform normal approximation, covariance bias and estimated projections under weak dependence}}
\begin{document}
\maketitle
\vspace{-2.4em}

\begin{abstract}
We study sums and order-two $U$-statistics Studentized by a rectangular
lag window or by a difference of two Bartlett estimates. Write $F_n$
for the distribution function of the Studentized sum, $\sigma^2$ for the
long-run variance and $v_b$ for the population value of the variance
estimate. For $p\ge3$ moments and every diverging bandwidth $b=O(\sqrt n)$,
we prove
\[
 \big|F_n(x)-\Phi(x\sqrt{v_b}/\sigma)\big|
 \le \frac{C}{\sqrt n\,(1+|x|)^p},\qquad x\in\R .
\]
One sufficient dependence condition sums the individual $L^p$ replacement
coefficients with weight $j$. Another sums their decreasing envelope
with weight $j^{1/2}$ and the individual coefficients with weight
$j^{1/4+3/(2\min(p,4))}$. At $p=3$ we use a fixed positive floor below
$\sigma$ for the estimated standard deviation. For $p>3$ a logarithmically
decreasing floor is also allowed, and on $|x|\le K\sqrt{\log(en)}$ the
weight may have any fixed power $s>0$.

The standard normal law gives the same whole-line rate if and only if
$|\sigma^2-v_b|=O(n^{-1/2})$. Even when this condition fails, its
contribution to the error at $x$ is at most
$C|\sigma^2-v_b|\,|x|e^{-c x^2}$. On one fixed Gaussian process satisfying the
stated mixed dependence condition, two scales attain $O(n^{-1/2})$ and
the best diverging single Bartlett bandwidth $b=o(n)$ gives $n^{-4/9}$. On classes with lag-envelope
weight $j^a$, $1/2\le a<1$, the minimax Kolmogorov rate over data-based
denominators and bounded means is $n^{-a/(1+a)}$ for
$p\ge6(1+2a)/(3+2a)$.

For symmetric separately Lipschitz kernels with nondegenerate first
projection, the weighted bounds extend to the statistic with estimated
scores. Under the half-power envelope condition on the observations,
only the first projection needs the additional lag weight. A nonlinear
kernel shows that the whole-line weight $p$ requires moment order $p$
among power-moment assumptions.
\end{abstract}

\section{Introduction}\label{intro}
Let $S_n=X_1+\cdots+X_n$, where the $X_i$ are independent with a common
distribution, mean zero and variance $\tau^2>0$. Write $H_n$ for the
distribution function of $S_n/(\tau\sqrt n)$ and $\Phi$ for the standard
normal distribution function. If $\rho_3=\E|X_1|^3/\tau^3<\infty$,
the Berry--Esseen theorem~\cite{berry,esseen} gives
\[
 \sup_{x\in\R}\big|H_n(x)-\Phi(x)\big|\le \frac{C\rho_3}{\sqrt n}.
\]
For Rademacher variables the error at the origin already has order $n^{-1/2}$
along even $n$. At a large critical value, however, the absolute error can
be much smaller. Under the same moment assumption, Nagaev~\cite{nagaev}
proved the nonuniform bound
\[
 \big|H_n(x)-\Phi(x)\big|\le
 \frac{C\rho_3}{\sqrt n\,(1+|x|^3)},\qquad x\in\R .
\]

\Needspace{6\baselineskip}
Now suppose that we observe $Y_t=\mu+X_t$, where $X$ is centered and
strictly stationary with absolutely summable covariances $\gamma_h=\E(X_0X_h)$.
The variance that enters a confidence interval for $\mu$ is
\[
 \sigma^2=\lim_{n\to\infty}\frac{\Var S_n}{n}
         =\sum_{h\in\Z}\gamma_h .
\]

Assume $\sigma^2>0$. Estimating $\sigma$ from the same observations raises
two questions. How does the error depend on the critical value $x$? And how
accurately must the variance be estimated to use standard normal critical
values? For each of the two lag-window estimates below, write $v_b$ for
its population value at bandwidth $b$. With a fixed positive floor below
$\sigma$ for the estimated standard deviation, write $F_n$ for the cdf
of the Studentized sum. For $p\ge3$ and every diverging $b=O(\sqrt n)$,
Theorem~\ref{mainweighted} and Corollary~\ref{m:weightedpivot} give, under
their dependence conditions,
\[
 |F_n(x)-\Phi(x)|\le
 \frac{C}{\sqrt n\,(1+|x|)^p}
       +C|\sigma^2-v_b|\,|x|e^{-c_0x^2},\qquad x\in\R .
\]
The first term bounds the error of the normal approximation at the scale
$\sigma/\sqrt{v_b}$. The second bounds the cost of using a standard normal
critical value. At $x=1$ the two normal laws differ by order $|\sigma^2-v_b|$.
Farther out this difference decreases exponentially. For example, at
$b\asymp\sqrt n$ and $\Th_{a,p}<\infty$ with $3/4\le a<1$, the weighted
standard normal error is $O(n^{-1/2})$ on $|x|\ge c\sqrt{\log n}$ whenever
$c>\sqrt{1-a}$. Corollary~\ref{m:outerpivot} gives the boundary with its
$\log\log n$ correction.

\subsection{Estimating the long-run variance}\label{intro:bartlett}

Write \(I=\{1,\ldots,n\}\), \(S_J=\sum_{i\in J}X_i\), \(S_n=S_I\), and
\(\bar X=S_n/n\). Let \(Z_i=X_i-\bar X=Y_i-\bar Y\). We consider two
estimates of \(\sigma^2\),
\begin{align}
 \widehat V_{\rm R}
   &=\frac1n\sum_{\substack{s,t\in I\\|s-t|\le b}}Z_s Z_t ,
      \label{defR}\\
 \widehat V_{\rm T}
   &=2\widehat B_{2b}-\widehat B_b,\qquad
 \widehat B_L=\frac1{nL}\sum_{i=L}^n
       \biggl(\sum_{t=i-L+1}^{i} Z_t\biggr)^2,\quad 2b\le n .
      \label{defT}
\end{align}
We use the same estimators on other score vectors. For $w=(w_1,\ldots,w_n)^\mathsf T$
let $C_n=I_n-\mathbf1\mathbf1^\mathsf T/n$ be the centering matrix and write
\begin{equation}
 \widehat V_A(w)=n^{-1}(C_n w)^\mathsf T A(C_n w).                         \label{w:matrix}
\end{equation}
In \eqref{defR} the entries of $A$ are $\mathbf1_{\{|s-t|\le b\}}$.
In \eqref{defT}, $A=2A_{2b}-A_b$, where $A_L(s,t)$ is the number of
complete length-$L$ windows containing both $s$ and $t$, divided by $L$.
The second estimate uses every complete overlapping window. Its population
lag weights are obtained from two Bartlett windows~\cite{bartlett}.
Politis and Romano~\cite{politis} introduced the trapezoidal flat-top
window for spectral bias correction. Liu and Flegal~\cite{liu} describe
the corresponding difference of Bartlett estimates. This choice also
belongs to the lag-window family of Vats and Flegal~\cite{vats}.

To see what the subtraction in \eqref{defT} does at the population level,
take a window of $L$ observations centered at the true mean. Counting pairs
in $L^{-1}\E\big[(X_1+\cdots+X_L)^2\big]$ gives $\gamma_h$ the coefficient
$k_L(h)=(1-|h|/L)_+$. Consequently
\begin{equation}
 2k_{2b}(h)-k_b(h)=\frac1b\sum_{r=b}^{2b-1}\mathbf1_{\{|h|\le r\}} .
 \label{flat}
\end{equation}
Thus every lag through \(b\) has coefficient one. With
\(q_r=\sum_{|h|\le r}\gamma_h\) and \(B_r=\sigma^2-q_r\), the population variance \(v_b\) and its bias
\(\Delta_b=\sigma^2-v_b\) are
\begin{equation}
 \begin{array}{c|cc}
     & v_b & \Delta_b \\ \hline
  \text{rectangular} & q_b & B_b\\[2pt]
  \text{two-scale} & \displaystyle b^{-1}\sum_{r=b}^{2b-1} q_r
                    & \displaystyle b^{-1}\sum_{r=b}^{2b-1} B_r .
 \end{array}                                                     \label{m:bias}
\end{equation}

If $|B_r|$ decreases, the two-scale bias is therefore at most $|B_b|$ in
absolute value. A single Bartlett window, familiar in econometrics~\cite{newey},
averages the earlier tails $B_0,\ldots,B_{b-1}$. Even for $B_r\sim K/r$
with $K>0$, two scales can attain $O(n^{-1/2})$ when the best single
Bartlett bandwidth gives a slower rate (Proposition~\ref{m:bdgap}).
Proposition~\ref{m:powergap} gives a polynomial gap on another fixed
Gaussian process.

For the observed windows, \eqref{flat} has a correction from the two
sample ends of order $b/n$ in $L^{p/2}$ under the moment and dependence
conditions below. Lemma~\ref{w:ends} gives the exact identity.

\subsection{Covariance bias and normal approximation}\label{intro:bias}

When $\sigma$ is known, the ordinary Berry--Esseen bounds depend on
the moment and the strength of the dependence.

For causal processes Jirak~\cite{jirak2016,bernoulli}
proved uniform bounds by controlling the effect of replacing a distant
innovation. The coefficient $\Th_{a,p}$ in~\eqref{normdef} weights the
largest such $L^p$ change at distances at least $j$ by $j^a$. For two-sided
functions of independent innovations, Jirak~\cite[Theorems 2.2 and 2.3]{jirak}
showed that $\Th_{1/2,3}<\infty$ suffices for the uniform rate. At order
$p>3$, his nonuniform theorem gives the weight $1+|x|^p$ on the whole line under
$\Th_{1/2,p}<\infty$.

On a logarithmic range the exponent of the weight can be chosen
independently of the moment. For ordinary sums, if $p>3$ and
$\Theta_{1/2,p}<\infty$, Theorem~\ref{r:centrallemma} gives, for
every fixed $s,K>0$,
\[
 \big|\Prob(S_n\le \sigma\sqrt n\,x)-\Phi(x)\big|
 \le \frac{C_{p,s,K}}{\sqrt n\,(1+|x|^s)},\qquad
 |x|\le K\sqrt{\log(en)} .
\]
Here the dependence sum uses each lag separately and retains the
supremum over time. At $p=3$ it still gives the cubic weight on the
whole line. A single i.i.d.\ law shows why the extra moment matters for
larger powers, even inside the logarithmic range
(Proposition~\ref{ordinary:third-window}). This example uses a deterministic
normalization. For Studentized sums Theorem~\ref{mainweighted} gives the
cubic weight at $p=3$ and every fixed central power at $p>3$ under its
conditions on the denominator.

For independent observations with a common distribution, Bentkus and
G\"otze~\cite{bentkus} proved that using the sample standard deviation
preserves the uniform rate at three moments. For a time series the
standard error also involves the covariances at nonzero lags. A common
practice is to weight the sample covariances using a bandwidth $b$. Write
$\widehat s_b$ for the resulting estimate of $\sigma$. Newey and
West~\cite{newey} used Bartlett weights to ensure positive semidefiniteness.
Andrews~\cite{andrews} derived bandwidths for variance estimation.
Sun, Phillips and Jin~\cite{sun} chose bandwidths by balancing the two
types of testing error.
In econometrics such standard errors enter, for instance, tests of equal
predictive accuracy~\cite{diebold}.

For the rectangular window, Jirak~\cite[Theorem 2.3 and Corollaries 2.4--2.5]{jems}
showed that with six moments and under his dependence and bandwidth conditions,
$T_n=\sqrt n(\bar Y-\mu)/\widehat s_b$ satisfies
\[
 \sup_{x\in\R}\biggl|\Prob(T_n\le x)-
           \Phi\biggl(\frac{x\sqrt{q_b}}{\sigma}\biggr)\biggr|
 \le Cn^{-1/2}.
\]
At $x=1$ the difference $|\Phi(\sqrt{q_b}/\sigma)-\Phi(1)|$ has order
$|B_b|$, since the standard normal density is positive at one.
For example, if $|B_b|\asymp b^{-\nu}$, $\nu>0$, and the variance
of the estimate has order $b/n$, the mean squared error criterion
balances $b^{-2\nu}$ against $b/n$. It gives
\[
 b_{\rm MSE}\asymp n^{1/(2\nu+1)},\qquad
 |B_{b_{\rm MSE}}|\asymp n^{-\nu/(2\nu+1)} .
\]
When $b_{\rm MSE}$ lies in the range of the Gaussian comparison, the
error at $x=1$ has order $n^{-\nu/(2\nu+1)}$. Thus a bandwidth that is
minimax for variance estimation can give a slower rate for the Studentized
mean. To attain $n^{-1/2}$ we need $|B_b|=O(n^{-1/2})$, which here
requires $b\gtrsim n^{1/(2\nu)}$ within the admissible range.

Peligrad and Shao~\cite{peligrad} studied consistency and convergence rates
for variance estimators used to normalize weakly dependent sums.
Velasco and Robinson~\cite{velasco} derived Edgeworth expansions for the
Studentized sample mean using a spectral estimate at frequency zero,
principally for stationary Gaussian series. Lahiri~\cite[Section 3]{lahiri}
obtained expansions under strong mixing in which the bias and the sampling
fluctuations of the variance estimate appear separately.

Cai, Lu and Zhang~\cite[Theorem 2.2 and Corollary 2.3]{clz} prove the
uniform standard normal rate $n^{-1/2}$ at $b=\lfloor\sqrt n\rfloor$ for
the Bartlett estimator summed over all observed pairs. Our $\widehat B_b$
uses only complete windows. The population weights agree, while the
end observations have different weights. They set the statistic equal to
zero if their estimated variance vanishes. Their processes may be
nonstationary, and their independent innovations may have different laws. In the notation of \eqref{normdef},
their assumptions on the individual lags and block variances are equivalent,
given uniformly bounded third moments, to
\[
 \sum_{r\ge1}r\delta_{r,3}<\infty,\qquad
 \Var\biggl(\sum_{t=k+1}^{k+m}X_t\biggr)\ge cm-C_0
 \quad(k\in\Z,\ m\ge1).
\]

For stationary sequences with summable covariances the second condition
amounts to $\sigma^2>0$. Theorem~\ref{m:main} gives the same uniform
rate for the rectangular and two-scale estimators on this stationary
class. With a fixed positive floor, Corollary~\ref{lag:third} gives
the whole-line cubic bound for the all-pairs Bartlett window.
The proof averages local products over consecutive sites. If the numerator
already satisfies the half-power envelope condition, the products need
only a $j^{3/4}$ weight on the individual lags at three moments. A smaller
power suffices above three (Section~\ref{ex:lagdependence}).

Cai, Lu and Zhang~\cite[Proposition 2.4]{clz} also show why the target
matters. With weight $(1+|h|)^a$ in place of $1+|h|$, $0\le a<1$, no
data-based denominator gives the standard normal rate $n^{-1/2}$ uniformly
over their processes and means. Section~\ref{gausslower} gives a polynomial
lower bound for our classes. For an individual process the criterion is the
signed bias in Corollary~\ref{m:pivotaliff}.

For a symmetric kernel $h$, the leading term of $U_n-\theta$ is twice the
sample mean of $g(X_i)=\E h(X_i,X')-\theta$, where $X'$ is an independent
draw from the marginal law. The same lag windows can therefore be used if
their inputs are the estimated scores in \eqref{u:feasible}. Two errors
then enter at once. The numerator contains a sum of canonical pairs, and
estimating each score changes the quadratic form \eqref{w:matrix}. For
the Gini mean difference the latter change can itself have order $n^{-1/2}$
(Appendix~\ref{u:rankcheck}). For independent observations Leung and
Shao~\cite{leungshao} gave a nonuniform third-moment bound for the usual
Studentized $U$-statistic with an exponentially small additive correction.
For stationary inputs Hsing and Wu~\cite{hsingwu} studied weighted
$U$-statistics, and Giraudo~\cite{giraudo} used finite-window approximations
for functions of i.i.d.\ innovations. For the estimated scores,
Corollary~\ref{u:lagthird} gives the cubic bound at three moments under the
individual-lag condition or its mixed alternative. If $g$ is bounded, the
half-power envelope alone suffices at $b\asymp\sqrt n$
(Corollary~\ref{u:logthree}).

Sections~\ref{res:main}--\ref{res:windows} give the main bounds for sums
and compare Bartlett windows on individual processes.
Sections~\ref{r:weightednew}--\ref{twohalf} treat half-power dependence,
bandwidth and the variance floor. The results for $U$-statistics come next,
followed by causal processes and the minimax lower bound in
Sections~\ref{causal}--\ref{gausslower}. The proofs begin on
page~\pageref{pr:main}. The table on page~\pageref{m:appordinary} leads
to the auxiliary estimates.

\clearpage

\begingroup
\fontsize{10}{11}\selectfont
\makeatletter
\renewcommand*\l@section[2]{\@dottedtocline{1}{0pt}{2em}{#1}{#2}}
\makeatother
\tableofcontents
\endgroup

\clearpage
\part*{Results}
\addcontentsline{toc}{part}{Results}

\section{Uniform and nonuniform normal approximation}\label{res:main}

\subsection{Dependence and the uniform bound}\label{res:uniform}

Examples of processes driven by independent innovations include linear
processes, functions of GARCH sequences and iterated random
functions~\cite[Section 3]{jems}.
Wu~\cite{wu} measured dependence in a causal process by replacing one
innovation and observing the change in the output. Here \(X_i\) may be a
function of a two-sided sequence of independent, identically distributed
innovations \((\varepsilon_k)_{k\in\Z}\), and the function may depend on
\(i\). For $r\ge0$, let
$X_k^{(r,\prime)}$ replace the innovations at $k-r$ and $k+r$ by
independent copies, with a single replacement when $r=0$. For a dependence
exponent $a\ge0$, following Jirak~\cite[(2.1)]{jirak} at positive radii, set
\begin{equation}
 \begin{aligned}
 \delta_{r,p}&=\sup_{k\in\Z}\big\|X_k-X_k^{(r,\prime)}\big\|_p,
     &\eta_{j,p}&=\sup_{r\ge j}\delta_{r,p},\\
 \Theta_{a,p}&=\|X_0\|_p+\sum_{r\ge1}r^a\delta_{r,p},
     &\Th_{a,p}&=\|X_0\|_p+\sum_{j\ge1}j^a\eta_{j,p}.
 \end{aligned}                                                      \label{normdef}
\end{equation}
For a nonstationary row, replace $\|X_0\|_p$ in both sums by
$\sup_k\|X_k\|_p$. The supremum over time $k$ enters both sums through $\delta_{r,p}$.
The envelope $\eta_{j,p}$ also takes a supremum over larger lags. Hence $\Theta_{a,p}\le\Th_{a,p}$,
with equality when the coefficients decrease.
The conditions below imply absolute summability of the covariances.
We write \(\F_D=\sigma(\varepsilon_i:i\in D)\) for any
set of innovation indices. Constants may depend on the indicated dependence
bound, moment order, bounds on \(\sigma\), bandwidth constants and the
specified floor. They are independent of \(x,n,b\) in the stated ranges.

Both estimates can be negative. For either choice in \eqref{defR}--\eqref{defT},
choose a deterministic floor \(d_n>0\) for the estimated standard
deviation and put
\[
 T_n=\frac{S_n}{\sqrt{n(\widehat V\vee d_n^2)}},\qquad
 F_n(x)=\Prob(T_n\le x),\qquad
 G_b(x)=\Phi\bigl(x\sqrt{v_b}/\sigma\bigr).
\]
Write \(Z\sim N(0,1)\) and \(\phi=\Phi'\). Since \(v_b\to\sigma^2>0\),
\(G_b\) is defined for all large \(b\). We also consider the rectangular statistic with denominator
\(\sqrt{\widehat V_{\rm R}}\) when \(\widehat V_{\rm R}>0\), and denominator
one otherwise. Under a null hypothesis $\mu=\mu_0$, the numerator is
$S_n=\sum_{i=1}^n(Y_i-\mu_0)$.

At moment order $v\ge3$, either of the following conditions will suffice.
\begin{equation}
 \Theta_{1,v}<\infty
 \qquad\text{or}\qquad
 \Th_{1/2,v}<\infty\quad\text{and}\quad \Theta_{\alpha,v_0}<\infty .  \label{m:conditions}
\end{equation}
At $v=3$ take $v_0=3$ and $\alpha=3/4$. For $v>3$ it suffices to have
\begin{equation}
 3<v_0\le\min(v,4),\qquad \alpha\ge\frac14+\frac{3}{2v_0}.              \label{lag:momentpower}
\end{equation}
The endpoint values of $\alpha$ at $v_0=3,10/3,18/5,4$ are
$3/4,7/10,2/3,5/8$, respectively. These are sufficient weights.
In particular $\Th_{3/4,v}<\infty$ suffices at every $v\ge3$.
The half-power envelope is used for the separated lag products and for grouping the linearized sum into cells. The ordinary numerator itself needs only $\Theta_{1/2,v}<\infty$ by Theorem~\ref{r:centrallemma}. In the local products
of the variance estimate a higher moment changes the balance between
the clipped part and the amount discarded. Section~\ref{lag:mixed}
calculates the resulting power of the lag.

\begin{theorem}[Gaussian approximation at three moments]\label{m:main}
Suppose \eqref{m:conditions} holds at $v=3$, $b\to\infty$ and $b\le C_0\sqrt n$.
For either estimate in \eqref{defR}--\eqref{defT}, if \(0<d_n\le c_1<\sigma\)
eventually, then
\begin{equation}
 \sup_{x\in\R}\biggl|\Prob(T_n\le x)
      -\Phi\biggl(\frac{x\sqrt{v_b}}{\sigma}\biggr)\biggr|\le Cn^{-1/2}.                    \label{m:uniform}
\end{equation}
The same assertion holds with the rectangular denominator just described.
\end{theorem}

The rate and the third moment can both be tested at $x=0$. Every positive
denominator gives the same event $\{S_n\le0\}$. For independent Rademacher
variables and even $n$ we therefore have
\begin{equation}
 F_n(0)-G_b(0)=\tfrac12\,2^{-n}\binom{n}{n/2}\sim (2\pi n)^{-1/2}.
                                                         \label{m:rademacher}
\end{equation}
If only a moment of order $p_0<3$ is assumed, take the independent
observations in Lemma~\ref{r:paretomedian} with tail index
$\max(2,p_0)<\nu<3$. The error at zero is then of order $n^{1-\nu/2}$.

The variance of the approximating normal law is $\sigma^2/v_b$.
When can it be replaced by one at the same accuracy? For the rectangular
window this is the question in Jirak~\cite[(2.8) and Corollary 2.4]{jems}.

\begin{corollary}[Standard normal approximation]\label{m:pivotaliff}
Under the assumptions of Theorem~\ref{m:main},
\begin{equation}
 \sup_{x\in\R}\big|\Prob(T_n\le x)-\Phi(x)\big|=O(n^{-1/2})
 \quad\Longleftrightarrow\quad
 |\sigma^2-v_b|=O(n^{-1/2}).                                      \label{m:pivotalequiv}
\end{equation}
By \eqref{m:bias}, the condition on the right reads
\[
 \begin{array}{ll}
  |B_b|=O(n^{-1/2}) & \text{for the rectangular window},\\[4pt]
  \displaystyle\biggl|\frac1b\sum_{r=b}^{2b-1}B_r\biggr|=O(n^{-1/2})
       & \text{for the two-scale window}.
 \end{array}
\]
Under either alternative in \eqref{m:conditions}, $\Theta_{1,2}<\infty$ and
$b\asymp\sqrt n$ suffice for either window.
\end{corollary}

Under the first alternative in \eqref{m:conditions} this second-moment
condition is automatic. Under the second alternative the covariance bias
can be larger, as the positive Gaussian filter in
Section~\ref{ex:lagdependence} shows.

\subsection{The standard normal law in the tails}\label{res:nonuniform}

\begin{theorem}[Nonuniform Gaussian approximation]\label{mainweighted}
Suppose \eqref{m:conditions} holds at some finite $v=p\ge3$, and let $b$ be
as in Theorem~\ref{m:main}. Take a fixed $d_n=d\in(0,\sigma)$.
For $p>3$ one may also take $d_n=(\log(en))^{-A}$ with fixed $A>0$.
For either window, if $p>3$, every fixed $s,K>0$ gives
\[
 |F_n(x)-G_b(x)|\le \frac{C_{p,s,K}}{\sqrt n\,(1+|x|^s)},
 \qquad |x|\le K\sqrt{\log(en)} .
\]
On the whole line, for every $p\ge3$ under the stated assumptions,
\begin{equation}
 |F_n(x)-G_b(x)|\le \frac{C}{\sqrt n\,(1+|x|)^p},
 \qquad x\in\R .                                                     \label{m:weightedG}
\end{equation}
\end{theorem}

The freedom to choose $s$ is useful when we group observations to
control the random denominator. At threshold $x$ we use
$k=\lceil(1+|x|)^4\rceil$ observations per group. The resulting
$M=\lfloor n/k\rfloor$ groups cost two powers of $1+|x|$ in the
Berry--Esseen rate. Applying the estimate for the group sums with
power $s+2$ recovers them,
\[
 M^{-1/2}(1+|x|)^{-s-2}\asymp n^{-1/2}(1+|x|)^{-s}.
\]
The estimates for the changes in the denominator keep this power under
both alternatives of \eqref{m:conditions}, as shown in
Appendix~\ref{lag:proof}.

Appendix~\ref{cubic3:appendix} proves the assertion at $p=3$. For large
$|x|$ a fixed floor forces a large ordinary numerator. We use this implication
also for intermediate $x$, before estimating the local quadratic terms.

At $b\asymp\sqrt n$, more moments allow us to use the half-power envelope
alone. Lemma~\ref{r:recttransfer} gives \eqref{m:weightedG} for the
rectangle at $p>18/5$, and Theorem~\ref{t:balanced} gives it for two
scales at $p\ge18/5$. For example, take
$X_i=\sum_{r\ge0}(1+r)^{-13/8}\varepsilon_{i-r}$ with independent standard
Gaussian innovations. The half-power sum converges as $\sum r^{-9/8}$.
Already the $5/8$ sum diverges as $\sum r^{-1}$, and every exponent in
\eqref{lag:momentpower} is at least $5/8$. Thus the envelope
alone covers examples outside both alternatives in \eqref{m:conditions}
at this bandwidth.

When we use standard normal critical values, the error also includes the
change of scale from $G_b$ to $\Phi$.

\begin{corollary}[Nonuniform standard normal approximation]\label{m:weightedpivot}
Assume \eqref{m:conditions} at $v=p$ with $3\le p<\infty$, $b\to\infty$ and
$b\le C_0\sqrt n$. For either window in \eqref{defR}--\eqref{defT},
use a fixed $d_n=d\in(0,\sigma)$. For $p>3$ one may also take
$d_n=(\log(en))^{-A}$ with $A>0$.
Write $\Delta_b=\sigma^2-v_b$ as in \eqref{m:bias}. Then
\begin{equation}
 |F_n(x)-\Phi(x)|\le \frac{C}{\sqrt n\,(1+|x|)^p}
               +C|\Delta_b|\,|x|e^{-c x^2},\qquad x\in\R .          \label{m:weighted}
\end{equation}
For $p>3$ and fixed $s,K>0$, one may replace the first term by
$C_{p,s,K}/\{\sqrt n(1+|x|^s)\}$ on $|x|\le K\sqrt{\log(en)}$.
In particular, the bound
\begin{equation}
 |F_n(x)-\Phi(x)|\le \frac{C'}{\sqrt n\,(1+|x|)^p},
 \qquad x\in\R ,                                                     \label{m:weightedstandard}
\end{equation}
holds for all sufficiently large $n$ if and only if
$|\Delta_b|=O(n^{-1/2})$. At $p>3$ this is also necessary and sufficient
for the bound $C_{p,s,K}/\{\sqrt n(1+|x|^s)\}$ against $\Phi$ on the
logarithmic range for any prescribed $s,K>0$.
The bias condition holds for both windows when
$\Theta_{1,2}<\infty$ and $b\asymp\sqrt n$.
\end{corollary}

The bias criterion gives a simple comparison at the same bandwidth.
Suppose that, for some $K<\infty$ and all large $b$,
\begin{equation}
 \max_{b\le r\le 2b}|B_r|\le K|B_b|.                               \label{m:dyadictails}
\end{equation}
This holds when $|B_r|$ decreases, or when its values are comparable
throughout each interval $[b,2b]$. By \eqref{m:bias} the two-scale
bias is then at most $K|B_b|$ in absolute value. Thus whenever the
rectangular window attains \eqref{m:weightedstandard}, so do two
scales. The same implication holds for the uniform bound at three
moments. Its converse can fail through cancellation, as the alternating
example in Section~\ref{m:twowindows} shows.

For a single Bartlett window the bias $\Delta_{{\rm B},b}$ is the average
of $B_0,\ldots,B_{b-1}$. If the tails eventually have one sign,
\eqref{m:dyadictails} also gives $|\Delta_{{\rm T},b}|\le C|\Delta_{{\rm B},b}|$
(Lemma~\ref{t:dyadiccomparison}). The gain can be strict even for
$B_r\sim K_0/r$ with $K_0>0$. Proposition~\ref{m:bdgap} gives best
rates $\sqrt{\log n/n}$ for a single Bartlett window and $n^{-1/2}$
for two scales.

The power $p$ in Theorem~\ref{mainweighted} is sharp over the moment class.
For each $s>p$, the examples in Sections~\ref{r:sharpweight} and~\ref{t:countersec}
give a process with a finite $p$th moment for which the floored statistic
has, at each sufficiently large fixed $n$, a right tail of order at
least $c_n x^{-\nu}$ for some $p<\nu<s$. Thus a weight $(1+|x|)^s$
cannot hold on the whole line. The convention for a small denominator
also matters. Proposition~\ref{t:floorcounter} gives a one-dependent
example with zero lag bias for which the variance floor $n^{-1}$ fails
to give the bound in~\eqref{m:weightedG}.

Farther into either tail, the change of Gaussian scale is smaller.
At $b\asymp\sqrt n$ this gives a standard normal
approximation even when the dependence exponent is less than one.

\begin{corollary}[Standard normal approximation in the tails]\label{m:outerpivot}
Let $b\asymp\sqrt n$, $1/2\le a<1$ and $\Th_{a,p}<\infty$ for some
$p\ge3$. Use a floor allowed at order $p$ in Theorem~\ref{mainweighted}.
At $p=3$ assume $a\ge3/4$. At $p>3$ with $a<1/4+3/(2\min(p,4))$,
assume also $p>18/5$ for the rectangle or $p\ge18/5$ for two scales. For every $c>\sqrt{1-a}$,
\[
 \sup_{|x|\ge c\sqrt{\log n}}(1+|x|)^p
       |F_n(x)-\Phi(x)|\le C_c n^{-1/2}.
\]
The bound also holds for $|x|\ge r_n$, where, for large $n$,
\[
 r_n^2=(1-a)\log n+(p+1)\log\log n .
\]
The coefficient $p+1$ cannot be reduced uniformly over the stated class.
\end{corollary}

The same upper bounds hold under \eqref{m:conditions} at order $p$ if
$\Theta_{a,2}<\infty$ for the stated $a$. Indeed the first assumption
gives \eqref{m:weightedG}, and the second gives $|\Delta_b|\le C b^{-a}$
by the weighted covariance bound \eqref{r:gammasum}.
With a fixed floor $d$, Lemma~\ref{m:fixedfloortail} gives another
tail bound. Under $\Theta_{1/2,p}<\infty$ alone, it applies at every
bandwidth for $|x|\ge c\sqrt{\log n}$ with $c>\sigma/d$.

\subsubsection*{Sharpness at a fixed threshold}

The comparison at $x=1$ also gives the leading constant in the
Kolmogorov distance when the covariance bias is larger than $n^{-1/2}$.
Under Theorem~\ref{m:main}, the Gaussian scale calculation
in Section~\ref{pr:scale} gives

\begin{equation}
 \biggl|\sup_x|F_n(x)-\Phi(x)|
      -\frac{\phi(1)}{2\sigma^2}|\Delta_b|\biggr|
        \le C\bigl(n^{-1/2}+\Delta_b^2\bigr).                 \label{check:distance}
\end{equation}
Thus if $\sqrt n\,|\Delta_b|\to\infty$, the ratio of the Kolmogorov distance
to $|\Delta_b|$ tends to $\phi(1)/(2\sigma^2)$.

For the Gaussian linear process in~\eqref{r:gauss}, take
$3/4<\nu<1$ as the exponent in the coefficients $(1+j)^{-1-\nu}$.
Its covariances satisfy $\gamma_h\asymp h^{-1-\nu}$, and both signed
biases have order $b^{-\nu}$. At $b\asymp\sqrt n$ the error at one
thus has order $n^{-\nu/2}$, even though all moments exist.

The upper restriction $b=O(\sqrt n)$ has a different origin. For independent
standard Gaussians $v_b=1$, yet at $x=1$ the rectangular and two-scale errors
have order $b/n$ when $b\to\infty$ and $b=o(n)$, by~\eqref{r:iidexp}
and Lemma~\ref{t:iidcheck}. The sharp dependence exponent at three
moments and $b\asymp\sqrt n$ is open. Theorem~\ref{m:main} gives $3/4$
as a sufficient exponent for the envelope, or for the individual coefficients
if the half-power envelope is summable. For every $0\le a<1/2$, Jirak's example in
Lemma~\ref{r:medianinput} has an error at zero of order $n^{-\nu}$
for some $a<\nu<1/2$, even with moments of every order.

\subsection{Confidence intervals}
For $0<\alpha<1$ put $z=\Phi^{-1}(1-\alpha/2)$ and
$\widehat d=(\widehat V\vee d_n^2)^{1/2}$. The usual interval for the mean is
\[
  \bigl[\bar Y-z\widehat d/\sqrt n,\ \bar Y+z\widehat d/\sqrt n\bigr].
\]
Its coverage error is at most twice the Kolmogorov distance to $\Phi$, since
$\Phi$ is continuous at both $-z$ and $z$. In the setting of
Corollary~\ref{m:pivotaliff} it is bounded by $C(n^{-1/2}+|\Delta_b|)$.
Under the moment and floor assumptions of Corollary~\ref{m:weightedpivot},
the coverage error is at most $C n^{-1/2}(1+z)^{-p}+C|\Delta_b|z e^{-c z^2}$.

Suppose also that $|\Delta_b|=O(n^{-1/2})$. Dividing the nonuniform
bound by $1-\Phi(x)\ge c(1+x)^{-1}e^{-x^2/2}$ gives
\[
 \biggl|\frac{\Prob(T_n>x)}{1-\Phi(x)}-1\biggr|
 \le C_s n^{-1/2}(1+x)^{1-s}e^{x^2/2}.
\]
We may take $s=p$ for $x\ge0$ and, at $p>3$, any fixed $s>0$ for
$0\le x\le K\sqrt{\log(en)}$. For example, put
$r_n^2=\log n+A\log\log n$ with $A$ fixed. Up to
$\sqrt{(\log n)/2}$ the bound is $O(n^{-1/4})$ for $s>1$.
From there to $r_n$ it is $O((\log n)^{(A+1-s)/2})$.
Thus the relative tail error tends uniformly to zero up to $r_n$
for $A<2$ at $p=3$, and for every fixed $A$ at $p>3$.
For relative errors of ordinary sums see Jirak~\cite[Section 3.7]{jirak}.

\subsection{Longer bandwidths}
Kiefer and Vogelsang~\cite{kiefer} study the fixed-$b$ regime, in which
the bandwidth is a positive fraction of the sample size. The limiting
critical values depend on the kernel and that fraction. In our setting
$b/n\to0$, and we ask how fast standard normal critical values become accurate.

If only \(|\Delta_b|\le C b^{-a}\)
is known and \(a<1\), a bandwidth of order \(\sqrt n\) may be too small.
Under \(\Th_{1/2,p}<\infty\), \(p\ge6\), Theorems~\ref{r:wide-pivotal}
and~\ref{t:high} give, for \(b=O(n^{1-\varepsilon})\) and \(b\to\infty\),
\[
 \sup_x(1+|x|)^p |F_n(x)-\Phi(x)|
    \le C\bigl(n^{-1/2}+b/n+|\Delta_b|\bigr)
\]
for the fixed or logarithmic floors above. Equating \(b/n\) and \(b^{-a}\)
gives
\[
 b\asymp n^{1/(1+a)},\qquad
 \frac bn\asymp b^{-a}\asymp n^{-a/(1+a)} .
\]
This choice works with fewer moments as well. For $1/2\le a\le1$, write
\begin{equation}
 \rho=\frac{a}{1+a},\qquad p_*(a)=\frac{6(1+2a)}{3+2a}.
                                                             \label{r:few-range}
\end{equation}
For the two-scale estimate \(p\ge p_*(a)\) suffices. For the rectangle
we prove the same bound for \(p>p_*(a)\), and also at \(a=1/2,p=3\).
These assertions use \(\Th_{1/2,p}<\infty\) and the separate condition
\(|\Delta_b|=O(b^{-a})\). Both follow from \(\Th_{a,p}<\infty\).
At $x=1$ two Gaussian examples explain this choice of bandwidth.
Independent observations give an error of order $b/n$. A moving average
with coefficients of order $b^{-1-a}$ on lags $1,\ldots,2b$ gives a lag
bias of order $b^{-a}$. Lemmas~\ref{r:midlower} and~\ref{c:lower} use
both examples to give a class lower bound of order $b/n+b^{-a}$ at one.
Proposition~\ref{g:minimax} goes further. Even if the denominator may be
any measurable function of the observations, the Kolmogorov error is
at least of order $n^{-a/(1+a)}$ for some Gaussian moving average and
some mean $|\mu|\le1$. This is a lower bound over a class at each $n$.
At the same longer bandwidth a fixed floor $d\in(0,\sigma)$ still gives
the weighted $n^{-1/2}$ bound for $|x|\ge c\sqrt{\log n}$ whenever
$c>\sigma/d$, by Lemma~\ref{m:fixedfloortail}.

For a necessary moment condition, the independent example in
Proposition~\ref{r:fewnecessary} excludes $p<2+2\rho$. For $a<1$ a
gap remains up to the sufficient order $p_*(a)$. At $a=1/2$, for example,
the counterexample excludes $p<8/3$ and three moments suffice for
$n^{-1/3}$ at $b\asymp n^{2/3}$, including a cubic weight. At the
shorter bandwidth $b\asymp\sqrt n$, Theorem~\ref{mainweighted} gives the
whole-line cubic weight under $\Th_{3/4,3}<\infty$ with a fixed positive floor.
The half-power envelope alone at this bandwidth remains open for general scores.

Sections~\ref{m:split}--\ref{returnratio} prove the Gaussian approximations
under $\Th_{3/4,v}<\infty$. Section~\ref{lag:proof} gives the changes
for the full conditions in \eqref{m:conditions}. Section~\ref{pr:scale}
derives the standard normal criteria and the tail threshold.

\section{Bartlett windows at one and two bandwidths}\label{res:windows}

Fix a floor $0<d<\sigma$ and write $F_{{\rm B},n}$ and $F_{{\rm T},n}$
for the cdfs of $S_n/\sqrt n$ divided respectively by
$\sqrt{\widehat B_b\vee d^2}$ and $\sqrt{\widehat V_{\rm T}\vee d^2}$.
For $0\le p<\infty$ we compare them to the standard normal cdf in the distance
\begin{equation}
 D_p(F,H)=\sup_{x\in\R}(1+|x|)^p|F(x)-H(x)|.                       \label{def:weightedmetric}
\end{equation}
At $p=0$ this is the Kolmogorov distance. A single
Bartlett window can mean the complete-window estimate $\widehat B_b$
in \eqref{defT} or the sum over all observed pairs,
\begin{equation}
 \widehat V_{\rm B}=\frac1n\sum_{s,t\in I}(1-|s-t|/b)_+ Z_s Z_t
       =\frac1b\sum_{r=0}^{b-1}\widehat V_{{\rm R},r} .
                                                               \label{m:allpairs}
\end{equation}
Here $\widehat V_{{\rm R},r}$ is \eqref{defR} at radius $r$. Both Bartlett
estimates have the same population lag weights. The single-Bartlett lower
bounds in Propositions~\ref{m:powergap}, \ref{m:zerogap} and~\ref{m:bdgap}
apply to both versions.

A single Bartlett window gives $B_0,\ldots,B_{b-1}$ equal weight. Its
population bias is
\[
 \Delta_{{\rm B},b}=\frac1b\sum_{r=0}^{b-1}B_r
       =B_b+\frac1b\sum_{|h|\le b}|h|\gamma_h .
\]
In particular, if $\sum_h|h|\,|\gamma_h|<\infty$, dominated convergence
gives $b\Delta_{{\rm B},b}\to\sum_h|h|\gamma_h$. The two-scale window
cancels this first-order term. More generally, subtracting the first $b$
terms of the sum at $2b$ gives the exact identity
\begin{equation}
 \Delta_{{\rm T},b}=2\Delta_{{\rm B},2b}-\Delta_{{\rm B},b}.          \label{m:bartlettdoubling}
\end{equation}
Consequently, if $\Delta_{{\rm B},b}=O(n^{-1/2})$ along $b=b_n$, then
$\Delta_{{\rm T},b}=O(n^{-1/2})$ precisely when
$\Delta_{{\rm B},2b}=O(n^{-1/2})$. A sufficient condition, independent
of $n$, is $|\Delta_{{\rm B},2b}|\le C|\Delta_{{\rm B},b}|$ for all large
$b$. Condition~\eqref{m:dyadictails} on the covariance tails implies this
Bartlett bound if the tails eventually have one sign
(Lemma~\ref{t:dyadiccomparison}). For nonnegative covariances the ordering
is particularly simple. The tails decrease from $B_0$ onwards, so
\[
 0\le\Delta_{{\rm T},b}\le B_b\le\Delta_{{\rm B},b}.
\]
These are comparisons of population biases. The sampling error of each
window also enters the comparison of the Studentized laws.

\subsection{A polynomial loss for a single Bartlett window}\label{m:powersection}

Set $A_0=0$ and $A_m=\sum_{r=0}^{m-1}B_r$. Counting pairs in $\Var S_n$
gives a third identity alongside the two population biases,
\begin{equation}
 \Delta_{{\rm B},b}=\frac{A_b}{b},\qquad
 \Delta_{{\rm T},b}=\frac{A_{2b}-A_b}{b},\qquad
 \tau_n^2:=\frac{\Var S_n}{n}=\sigma^2-\frac{A_n}{n}.             \label{m:twobiassums}
\end{equation}
If $A_b\asymp\sqrt b$ but $A_{2b}=A_b$ at powers of four, the single
Bartlett bias has order $b^{-1/2}$ at every bandwidth and the two-scale
bias vanishes at those powers. The next proposition realizes this case
and allows any growth $b^{1-\beta}$ with $0<\beta<1$.

\begin{proposition}[A polynomial loss for a single Bartlett window]\label{m:powergap}
For each $0<\beta<1$ there is a fixed centered stationary causal Gaussian
linear process with $\Th_{a,r}<\infty$ exactly for $0\le a<\beta$ in its
linear representation, at every $1\le r<\infty$. Fix $0<d<\sigma$ and
$0\le p<\infty$. For either single Bartlett estimate and every
deterministic $b\to\infty$, $b=o(n)$,
\begin{equation}
 \Phi(1)-F_{{\rm B},n}(1)\ \asymp\ D_p(F_{{\rm B},n},\Phi)\
       \asymp\ b^{-\beta}+b/n .                                    \label{m:polybartlett}
\end{equation}
Its best rate is $n^{-\beta/(1+\beta)}$, attained at
$b\asymp n^{1/(1+\beta)}$. For the two-scale estimate there is a
deterministic $b_n\asymp\sqrt n$ for which
\begin{equation}
 D_p(F_{{\rm T},n},\Phi)=O(n^{-1/2}).                              \label{m:polytwo}
\end{equation}
For $\beta\ge1/2$ one may take $b_n=4^{\lfloor\log_4\sqrt n\rfloor}$.
The uniform conclusions also hold without the floor as in
Lemma~\ref{t:singlebartlett}.
\end{proposition}

To see where the gap comes from, take a small fixed $\lambda>0$ and set

\begin{equation}
 A_m=\lambda H(m),\qquad
 H(t)=t^{1-\beta}\{1+\rho\cos(\pi\log_2 t)\},\qquad
 \rho=\frac{2^{1-\beta}-1}{2^{1-\beta}+1},\qquad t\ge1 ,
\label{ex:powerlaw}
\end{equation}

Set $H(0)=0$. Lemma~\ref{t:prescribebias} realizes these sums as
the covariance sums of a causal Gaussian linear process. Doubling the
argument changes the sign of the cosine. Substitution in
\eqref{m:twobiassums} gives

\begin{equation}
 \Delta_{{\rm T},b}
 =\lambda(2^{1-\beta}-1)b^{-\beta}
        \{1-\cos(\pi\log_2 b)\}.                                   \label{m:cosinebias}
\end{equation}

At powers of four the last factor vanishes. For $\beta\ge1/2$ the
numerator correction $A_n/n=O(n^{-\beta})$ is also small enough. For
$\beta<1/2$ it is larger than $n^{-1/2}$. The bandwidth in that case
uses the covariance law to match the two-scale variance to
$\tau_n^2=\Var S_n/n$. Section~\ref{pr:windowex} gives the choice of
integer bandwidth and proves the lower bound at one.

For $\beta=1/2$ every deterministic bandwidth $b\to\infty$ with
$b=o(n)$ gives single Bartlett error of order $b^{-1/2}+b/n\gtrsim n^{-1/3}$
at $x=1$. The two terms balance at $b\asymp n^{2/3}$. Two scales attain $O(n^{-1/2})$ on the same process.
For an example within the assumptions of Theorem~\ref{mainweighted},
take $\beta=4/5$. Then $\Th_{3/4,p}<\infty$ at every finite moment
order. The best single Bartlett rate is $n^{-4/9}$. Two scales attain
$O(n^{-1/2})$ at the largest power of four at most $\sqrt n$, and at every
integer bandwidth within $O(n^{9/20})$ of it, as shown in Section~\ref{pr:power}.
For $\beta=1/3$ the best Bartlett rate is $n^{-1/4}$, and the construction
works for arbitrarily small positive $\beta$. How large
can the loss be if a positive dependence exponent $a$ is prescribed?
For each Gaussian process in Lemma~\ref{t:singlebartlett} with
$\Th_{a,2}<\infty$, $0<a<1$, \eqref{r:gammasum} gives
$|\Delta_{{\rm B},b}|\le b^{-a}\sum_j|j|^a|\gamma_j|$.
The choice $b\asymp n^{1/(1+a)}$ in \eqref{t:windowgaussian} therefore
gives Bartlett error $O(n^{-a/(1+a)})$. Taking $\beta$ down to $a$ in
Proposition~\ref{m:powergap} shows that no larger exponent holds for
every such process, even among those for which two scales attain
\eqref{m:polytwo}.

At $a=0$ the power examples give a different process for each exponent.
One can also make a \emph{single} process defeat every polynomial rate.

\begin{proposition}[A single example at dependence exponent zero]\label{m:zerogap}
There is a fixed centered stationary causal Gaussian linear process with
$\Th_{0,r}<\infty$ for every finite $r\ge1$ and the following properties.
For each fixed $0<d<\sigma$ and $0\le p<\infty$ some deterministic
$b_n\asymp\sqrt n$ gives $D_p(F_{{\rm T},n},\Phi)=O(n^{-1/2})$.
For either single Bartlett estimate, every deterministic $b\to\infty$,
$b=o(n)$, satisfies, along $n_k=2\cdot4^k$,
\begin{equation}
 \Phi(1)-F_{{\rm B},n_k}(1)
      \ \gtrsim\ \frac{\log\log n_k}{(\log n_k)^3}.                \label{m:logonlyrate}
\end{equation}
Some Bartlett bandwidth achieves the corresponding upper bound in $D_p$
for all large $n$. The uniform statements also hold without the floor
as in Lemma~\ref{t:singlebartlett}.
\end{proposition}

Here the construction replaces the factor $t^{-\beta}$ in $H(t)/t$
by $(\log(et))^{-2}$. Its proof is also in Section~\ref{pr:windowex}.

\subsection{The effect of the second bandwidth}\label{m:twowindows}
Consider first a moving average of order one with $\gamma_1\ne0$. All its
covariances beyond lag one vanish. Nevertheless, a single Bartlett window
of length $b$ gives lag one weight $1-1/b$, so its population bias is
$2\gamma_1/b$. At length $2b$ the bias is $\gamma_1/b$. The combination
$2\widehat B_{2b}-\widehat B_b$ therefore removes this population bias exactly.
This is the finite-lag case of the cancellation in \eqref{m:bartlettdoubling}.

The rectangular window already gives every lag through $b$ full weight.
Here the difference comes from how the two estimators treat the remaining
covariances. By \eqref{m:bias}, the rectangle leaves the tail $B_b$, and
the two-scale estimator leaves the average of $B_b,\ldots,B_{2b-1}$.
If $B_r\sim c r^{-\beta}$ with $c\ne0$ and $\beta>0$, a Riemann sum gives
\[
 \frac{b^{-1}\sum_{r=b}^{2b-1}B_r}{B_b}
       \ \longrightarrow\ \int_1^2 u^{-\beta}\,du .
\]
Thus averaging improves the constant and both biases have order
$b^{-\beta}$. More generally, if $B_r$ has one sign on $[b,2b]$ and
$c|B_b|\le |B_r|\le C|B_b|$ throughout that interval, its average
has absolute value between $c|B_b|$ and $C|B_b|$. In this case the
rectangular and two-scale bias conditions are equivalent.

When successive tails have opposite signs, averaging can change the order.
Consider the family of Gaussian linear processes
\begin{equation}
 U_t^{(s)}=\sum_{j=0}^\infty\frac{(-1)^j}{(j+1)^s}\,\varepsilon_{t-j},
 \qquad s>1,\quad \varepsilon_j\ \text{i.i.d. }N(0,1).                 \label{m:altmodel}
\end{equation}
First take $X_t=U_t^{(3)}$. The filter has positive sum and
$\eta_{j,p}\le C_p(1+j)^{-3}$ for each
finite $p$, so Theorem~\ref{m:main} applies. Lemma~\ref{t:alternating}
gives, for even and odd $b$ alike,
\[
 |B_b|\asymp b^{-3},\qquad
 \biggl|\frac1b\sum_{r=b}^{2b-1}B_r\biggr|\asymp b^{-4}.
\]
At $b=\lfloor n^{1/8}\rfloor$, the two-scale statistic has standard
normal error $O(n^{-1/2})$ by Corollary~\ref{m:pivotaliff}. At this same
bandwidth the rectangular error is of order $n^{-3/8}$ already at $x=1$,
since $|G_b(1)-\Phi(1)|\asymp |B_b|$ and \eqref{m:uniform} bounds
$|F_n(1)-G_b(1)|$ by $Cn^{-1/2}$. The rectangle reaches the $n^{-1/2}$
rate at $b\asymp n^{1/6}$.

For the complete Bartlett window $\widehat B_b$, keep the same fixed
floor $0<d<\sigma$.
Lemmas~\ref{t:alternating} and~\ref{t:singlebartlett} give
$\Delta_{{\rm B},b}=-\kappa/b+O(b^{-4})$ with $\kappa=\kappa_3>0$ and an
$O(b/n)$ error about the normal law with this bias, since
$|\sigma^2-n^{-1}\Var S_n|=|\Delta_{{\rm B},n}|=O(n^{-1})$. Expanding that
normal cdf at $x=1$ gives
\[
 F_{{\rm B},n}(1)-\Phi(1)
 =\frac{\kappa\phi(1)}{2\sigma^2 b}+O(b^{-2}+b/n).
\]
In particular, $b=\lfloor n^{1/4}\rfloor$ leaves an error of order
$n^{-1/4}$. At $b\asymp\sqrt n$, both $b^{-1}$ and $b/n$ are of order
$n^{-1/2}$. The Gaussian scale estimate in the proof of
Corollary~\ref{m:weightedpivot} and Lemma~\ref{t:singlebartlett}
then give $|F_{{\rm B},n}(x)-\Phi(x)|\le C_{p,d}n^{-1/2}(1+|x|)^{-p}$
for each fixed $p>3$. With the same floor, Corollary~\ref{m:weightedpivot}
gives this bound for the other two windows whenever their signed bias is
$O(n^{-1/2})$. Thus, within $b\to\infty$, $b=O(\sqrt n)$, the smallest
bandwidths for the three estimates are
\[
 \begin{array}{lccc}
                            &\text{two-scale}&\text{rectangular}&\text{single Bartlett}\\ \hline
   \text{order of }|\Delta_b| & b^{-4} & b^{-3} & b^{-1}\\
   \text{smallest order of }b & n^{1/8} & n^{1/6} & n^{1/2}
 \end{array}
\]

\paragraph{Comparisons at a common bandwidth.}
For independent standard Gaussians all three population biases vanish.
At the same $b\to\infty$, $b=o(n)$ and fixed $0<d<1$, their sampling
errors at $x=1$ have different leading constants. With $F_{{\rm R},n}$
denoting the rectangular cdf, we have
\[
 \frac{\Phi(1)-F_{W,n}(1)}{\phi(1)b/n}\ \longrightarrow \begin{cases}
  4/3,& W={\rm B}\quad\text{(complete Bartlett window)},\\
  2,& W={\rm R},\\
  13/3,& W={\rm T}.
 \end{cases}
\]
Equation~\eqref{r:iidexp} and Lemma~\ref{t:iidcheck} give these constants.
For the all-pairs Bartlett estimator of Cai, Lu and Zhang~\cite[(2.2)]{clz},
the constant is $5/6$. The distinction is already visible in the mean
of the estimated variance (Lemma~\ref{t:iidcheck}).

Multiplying the bandwidth by a constant can even change the rate.
On the fixed Gaussian process in Section~\ref{pr:reversewindow},
the magnitudes $|B_r|$ decrease in steps for $r\ge1$ and satisfy
$|B_r|\asymp r^{-2}$. Take $b$ to be the largest
power of four at most $n^{1/8}$. At this common bandwidth,
\begin{equation}
 D_p(F_{{\rm B},n},\Phi)\asymp n^{-7/8},\qquad
 \Phi(1)-F_{{\rm T},n}(1)\asymp n^{-1/4}.                            \label{m:reversewindow}
\end{equation}
The first $b$ covariance tails sum to zero, while the next $b$ are
positive. Moving the two-scale bandwidth to $3b/2$ makes its bias
vanish as well, and its weighted error then has order $n^{-7/8}$.
More generally, on this process a single Bartlett window has error at least
$c\,b/n$ at one for every deterministic $b\to\infty$ with $b=o(n)$.
Some two-scale bandwidth $m\in[b,4b)$ has weighted error of order $b/n$.

There is a further difference in the proofs at the longer bandwidth
$b\asymp n^{1/(1+a)}$. Suppose $1/2<a<1$, $\Th_{1/2,p}<\infty$ and the
signed bias of the window in question is $O(b^{-a})$. For the two-scale
estimate only two window squares enter the truncation in \eqref{t:clip}.
Theorem~\ref{t:balanced} obtains the pivotal rate $n^{-a/(1+a)}$ at
$p=p_*(a)$ from \eqref{r:few-range}. The rectangular proof in
Theorem~\ref{r:fewmom} requires $p>p_*(a)$. The endpoint for the rectangle
under these assumptions remains open.

\subsection{What changes below dependence exponent one half?}\label{m:belowhalf}
Take $s=1+\beta$ in \eqref{m:altmodel}, with $0<\beta\le1/2$.
Replacing the innovation at lag $j$ changes $U_t^{(s)}$ by
$(-1)^j(j+1)^{-s}(\varepsilon_{t-j}-\varepsilon'_{t-j})$.
Consequently $\Th_{a,r}<\infty$ exactly when $a<\beta$, for each
finite moment order $r\ge1$. The Gaussian calculation in Appendix~\ref{appTwo}
applies even when $\Th_{1/2,r}=\infty$. Lemma~\ref{t:alternating} gives
the bias orders $b^{-(2+\beta)}$, $b^{-(1+\beta)}$ and $b^{-1}$
for the two-scale, rectangular and single Bartlett windows. Since
$\sum_r|B_r|<\infty$, we have $|\sigma^2-n^{-1}\Var S_n|=O(n^{-1})$.
With a fixed floor $0<d<\sigma$, Lemma~\ref{t:singlebartlett} bounds the
error about the corresponding normal law by $O(b/n)$ with any fixed
polynomial weight. For $b\to\infty$, $b=O(\sqrt n)$, the standard normal
rate $O(n^{-1/2})$ therefore holds if and only if
$|\Delta_b|=O(n^{-1/2})$, as in Corollary~\ref{m:weightedpivot}.
The smallest bandwidths have orders
\[
 b_{\rm T}\asymp n^{1/(4+2\beta)},\qquad
 b_{\rm R}\asymp n^{1/(2+2\beta)},\qquad b_{\rm B}\asymp\sqrt n .
\]
At $\beta=1/2$ these are $n^{1/5}$, $n^{1/3}$ and $\sqrt n$.
Taking $b=\lfloor n^{1/5}\rfloor$ leaves a single Bartlett error of
order $n^{-1/5}$ already at $x=1$. Taking $b\asymp\sqrt n$ restores its
$n^{-1/2}$ rate.

Can the second window also recover a rate which a single Bartlett window
misses even after its bandwidth is chosen optimally? Consider what
happens when $B_r\sim K/r$ for $K>0$. The average over
$0,\ldots,b-1$ then contains a harmonic sum, whereas the average over
$b,\ldots,2b-1$ only contains $\sum_{r=b}^{2b-1}1/r\to\log 2$.
To realize this case, let $(\xi_t)$ be i.i.d.\ standard Gaussians
independent of $(\varepsilon_t)$, and add a second linear process to
\eqref{m:altmodel}. Put
\begin{equation}
 X_t=U_t^{(1+\beta)}+\sum_{j=0}^\infty\frac{\xi_{t-j}}{(j+1)^2},
 \qquad 0<\beta\le1/2 .
                                                                    \label{m:bdmodel}
\end{equation}

\Needspace{12\baselineskip}
\begin{proposition}[A logarithmic loss for a single Bartlett window]\label{m:bdgap}
For the process \eqref{m:bdmodel} with innovations $(\varepsilon_t,\xi_t)$,
$\Th_{a,r}<\infty\ \Longleftrightarrow\ a<\beta$ for all $a\ge0$ and
$1\le r<\infty$. Fix $0<d<\sigma$ and $0\le p<\infty$. For every
deterministic $b\to\infty$, $b=o(n)$, the cdfs with floor $d$ satisfy
\begin{align}
 D_p(F_{{\rm T},n},\Phi)\ \asymp\ D_p(F_{{\rm R},n},\Phi)
      &\ \asymp\ \frac1b+\frac bn ,                                  \label{m:bdtworate}\\
 D_p(F_{{\rm B},n},\Phi)
      &\ \asymp\ \frac{\log b}{b}+\frac bn .                          \label{m:bdsinglerate}
\end{align}
The second line holds for $\widehat B_b$ and for the Bartlett sum over
all observed pairs. Each lower bound is attained in order at $x=1$.
The best rates are $n^{-1/2}$ at $b\asymp\sqrt n$ in the first line
and $\sqrt{\log n/n}$ at $b\asymp\sqrt{n\log n}$ in the second.
The uniform orders also hold with the denominator convention of
Lemma~\ref{t:singlebartlett} when the floor is removed.
\end{proposition}

In \eqref{m:bdmodel}, $b=\lfloor\sqrt n\rfloor$ leaves a single Bartlett
error of order $(\log n)/\sqrt n$ already at $x=1$. Thus its loss
relative to $n^{-1/2}$ is $\log n$ at this bandwidth and $\sqrt{\log n}$
after optimization. At zero the Gaussian
sum has $\Prob(S_n\le0)=1/2$ exactly. For a general process every positive
denominator gives $\{T_n\le0\}=\{S_n\le0\}$. For any $0\le a<\rho<1/2$,
Jirak's example in Lemma~\ref{r:medianinput} has $\Th_{a,r}<\infty$
at all finite moment orders and error of order $n^{-\rho}$ at zero.

How large can the difference be if the two-scale population bias is
small at every bandwidth? Recall \eqref{m:twobiassums}.

If $|\Delta_{{\rm T},b}|\le C/b$ at \emph{every} large bandwidth, then
$|A_{2b}-A_b|\le C$. Since $A_{2b+1}-A_{2b}=B_{2b}=O(1)$ as well,
successive division of the index by two gives $|A_b|=O(\log b)$.
Proposition~\ref{m:bdgap} attains this bound. If the covariances are
nonnegative, the tails decrease and $B_{2b}\le\Delta_{{\rm T},b}$.
Even a bound $C/b$ along an increasing sequence with bounded successive
ratios then gives $B_r=O(1/r)$ everywhere. The larger loss in Proposition~\ref{m:powergap} uses signed
covariances and cancellation at selected bandwidths.

\subsection{Dependence at individual lags}\label{ex:lagdependence}
Let $\varepsilon_i$ be i.i.d., centered, with variance one and a finite third moment. For $3/4<\beta<1$ and $0<\lambda<1/2$ set
\[
 X_i=\varepsilon_i+\lambda\sum_{m\ge1}(-1)^m m^{-1-\beta}\varepsilon_{i-m}.
\]
Then $\Th_{3/4,3}<\infty$ and $\Th_{1,3}=\infty$. For $h\ge1$ write $\gamma_h=(-1)^h c_h$, where
\[
 c_h=\lambda h^{-1-\beta}
        +\lambda^2\sum_{m\ge1}m^{-1-\beta}(m+h)^{-1-\beta}.
\]
The $c_h$ decrease and are $O(h^{-1-\beta})$. The alternating-series estimate gives $|B_b|\le 2c_{b+1}=O(b^{-1-\beta})$, although $\sum h|\gamma_h|$ diverges. The sum of the filter coefficients is positive, so $\sigma^2>0$. Both estimators therefore achieve the pivotal uniform bound for
$n^{1/(2+2\beta)}\lesssim b\lesssim\sqrt n$.

This example distinguishes the envelope condition $\Th_{3/4,3}<\infty$ from (2.3) of
Cai, Lu and Zhang~\cite{clz}. For a causal linear representation with
coefficients $\psi_j$, the two requirements reduce, respectively, to
\[
 \sum_{j\ge1}j^{3/4}\sup_{\ell\ge j}|\psi_\ell|<\infty,
 \qquad \sum_{j\ge1}j|\psi_j|<\infty.
\]
For the alternating coefficients above the first sum converges and the
second diverges. For $\psi_{2^k}=2^{-5k/4}/k^2$ and all other positive-lag
coefficients zero, the second sum converges and the first diverges, as
shown in Section~\ref{causal}. Thus neither condition implies the other
for these innovation representations.

The second alternative in \eqref{m:conditions} can go beyond both of
these tests. For example, take standard Gaussian innovations and the
positive causal filter
\begin{equation}
 \psi_0=1,\qquad
 \psi_r=r^{-15/8}+r^{-13/8}\mathbf1_{\{r=2^k,\ k\ge1\}},
 \qquad r\ge1.                                                    \label{lag:filter}
\end{equation}
At each finite moment order $v$, $\delta_{r,v}$ is a constant times
$\psi_r$. The $r^{3/4}$ sum of the individual coefficients is bounded by
a constant times $\sum_{r\ge1}r^{-9/8}+\sum_{k\ge1}2^{-7k/8}$.
For the half-power envelope, the contribution of the spikes on
$2^{k-1}<r\le2^k$ is $O(2^{-k/8})$, and the decreasing part contributes
$\sum_r r^{-11/8}$. Yet $\Theta_{1,v}=\infty$ because of the decreasing
part, and $\Th_{3/4,v}=\infty$ because the $k$th spike alone contributes
at least $c2^{k/8}$ on its block. Thus the calibrated bounds apply
although both earlier tests fail. The distinction from a pivotal bound
can be seen at $x=1$. Since $\gamma_r\ge\psi_r\ge r^{-15/8}$, for both windows
in \eqref{m:bias} we have $\sigma^2-v_b\ge c b^{-7/8}$. At
$b\asymp\sqrt n$, \eqref{check:distance} and the Gaussian expansion
at one give $|F_n(1)-\Phi(1)|\ge c' n^{-7/16}$ for all large $n$.

The moment order in \eqref{lag:momentpower} can matter even for a
monotone filter. Take $p=10/3$, $7/10<\nu<3/4$, and
\[
 X_i=\sum_{r\ge0}(1+r)^{-1-\nu}\varepsilon_{i-r},\qquad
 \Prob(|\varepsilon_0|>t)\asymp t^{-p}(\log t)^{-2}\quad(t\ge e),
\]
with centered symmetric i.i.d.\ innovations. The $p$th moment is finite
by integration of $1/[t(\log t)^2]$. Every larger moment is infinite,
also for $X_i$, since $\E(X_i\mid\varepsilon_i)=\varepsilon_i$.
The positive, summable filter has $\sigma^2>0$. At each moment order
up to $p$ its individual coefficients are proportional to
$(1+r)^{-1-\nu}$. Thus the $3/4$ sum diverges, while $\alpha=7/10$
gives the weighted bound of
Theorem~\ref{mainweighted} up to $b=O(\sqrt n)$. The half-power
criterion at $p>18/5$ is unavailable for this law. The least sufficient
lag power at $p=10/3$ remains open.

The same process gives a $U$-statistic with a nonzero canonical term.
Take the symmetric kernel
\[
 h(x,y)=x+y+\sin\bigl(\tanh x\,\tanh y\bigr).
\]
It is separately $2$-Lipschitz. By symmetry of the marginal law the
sine term has mean zero in either argument when the other is held fixed.
Thus the first projection is $g(x)=x$, and Theorem~\ref{u:main} gives
the same weighted bound with the empirical scores. To see the cost of
using standard normal critical values, write $\psi_j=(1+j)^{-1-\nu}$.
Since $\psi_r\le\sum_{j\ge0}\psi_j\psi_{j+r}\le\psi_r\sum_{j\ge0}\psi_j$,
we have $\gamma_r\asymp\psi_r$. Both biases in \eqref{m:bias} have order
$b^{-\nu}$. At $b\asymp\sqrt n$ the error against $\Phi$ at $x=1$
therefore has order $n^{-\nu/2}$.

\begin{corollary}[Bartlett estimation over all observed pairs]\label{lag:third}
Theorems~\ref{m:main} and~\ref{mainweighted} hold for $\widehat V_{\rm B}$ in
\eqref{m:allpairs}, with their respective moment, bandwidth and floor conditions and with
\[
 v_b=\sum_h(1-|h|/b)_+\gamma_h .
\]
For any of the three windows the uniform bound \eqref{m:uniform} also holds
if the statistic uses the raw square root on $\{\widehat V>0\}$ and is set
to zero otherwise. The standard normal criteria in
Corollaries~\ref{m:pivotaliff} and~\ref{m:weightedpivot} hold with the
corresponding $v_b$. In particular the cubic standard normal bound holds on
$|x|\ge K\sqrt{\log(en)}$ for sufficiently large $K$, even with a larger
bias. At $b\asymp\sqrt n$, $\Theta_{1,2}<\infty$ suffices for the
whole-line bias condition for all three windows.
\end{corollary}

For $\widehat V_{\rm B}$ at $b=\lfloor\sqrt n\rfloor$, the uniform conclusion
under $\Theta_{1,3}<\infty$ is that of Cai, Lu and Zhang~\cite[Corollary 2.3]{clz}
on our stationary model. Their Theorem~2.2 also allows nonstationarity.
With a fixed floor the cubic estimate holds for unbounded scores.
Appendix~\ref{lag:proof} uses the average in \eqref{m:allpairs} when
bounding the local products, before taking the square root. For the cubic bound the additional step
is to remove an interval of innovations from the numerator, as in
Appendix~\ref{cubic3:appendix}.

Whether $\Theta_{3/4,3}<\infty$ alone suffices at $b\asymp\sqrt n$ is
open here. So is the same question under $\Th_{1/2,3}<\infty$ alone,
even for a separately imposed root-$n$ signed bias. The pivotal
approximation can fail under a weight exponent below one, as in
\cite[Proposition 2.4]{clz}.

\section{Short bandwidths under half-power dependence}\label{r:weightednew}

What if we assume only $\Th_{1/2,p}<\infty$, without the additional
individual-lag bound in \eqref{m:conditions}? For the
rectangular window we can reduce the bandwidth or increase the moment
order. We begin with shorter bandwidths. Section~\ref{r:pivotal} treats
the longer ones.

Write $\widehat Q=\widehat V_{\rm R}$ in \eqref{defR}. In this section
$T_{n,b}$ uses the denominator $\widehat d=\sqrt{\widehat Q}$ on
$\{\widehat Q>0\}$ and $\widehat d=1$ elsewhere. Write $T_{n,b}^{[d]}$
for the statistic with floor $d_n$. In this case $v_b=q_b$ and
$G_b(x)=\Phi(x\sqrt{q_b}/\sigma)$. For the latter statistic we always have
\[
 |T_{n,b}^{[d]}|\ge z\quad\Longrightarrow\quad
            |S_n|\ge \sqrt n\,d_n z .
\]
This implication explains why the far tails depend on the convention for
small positive values of $\widehat Q$.

\begin{theorem}[Nonuniform bound]\label{r:wn}
Suppose $\sigma^2>0$ and $\Th_{1/2,p}(X)<\infty$ for some $p>3$. Let $b\to\infty$, $b=O(n^\kappa)$, where
\[
 u=\min(p,6),\qquad 0<\kappa<\kappa_p,\qquad
 \kappa_p=\frac{6(u-3)}{u(12-u)} .
\]
Write $\ell_n=\log(en)$ and $w_s(x)=(1+|x|)^s$.
For either a fixed $0<d_n=d<\sigma$ or $d_n=\ell_n^{-A}$ with fixed $A>0$,
\begin{equation}
 \Bigl|\Prob(T^{[d]}_{n,b}\le x)-G_b(x)\Bigr|
 \le\frac{C}{\sqrt n\,w_p(x)},\qquad x\in\R .                     \label{r:floorp}
\end{equation}
For the raw statistic and any $0<c<\min(1,\sigma)$, the corresponding estimates are
\begin{align}
 \Bigl|\Prob(T_{n,b}\le x)-G_b(x)\Bigr|
 &\le \frac{C_s}{\sqrt n\, w_s(x)}
     +\frac{C_s n^{1-p/2}}{w_p(x)}
     +\Prob\big(0<\widehat Q<c^2,\ |T_{n,b}|\ge |x|\big),          \label{r:rawsharp}\\
 \Prob(0<\widehat Q<c^2)&\le C(b/n)^{p/2-1}.                     \label{r:rare}
\end{align}
Here $s>0$ may be any fixed number. With a floor the more precise form is
\begin{equation}
 \Bigl|\Prob(T^{[d]}_{n,b}\le x)-G_b(x)\Bigr|
 \le \frac{C_s}{\sqrt n\,w_s(x)}
      +\frac{C_s n^{1-p/2}(1\vee d_n^{-1})^p}{w_p(x)} .           \label{r:floortwo}
\end{equation}
The constants are independent of $x$ and $n$. In~\eqref{r:floorp}, replacing $G_b$ by $\Phi$ gives the same bound exactly when $|q_b-\sigma^2|=O(n^{-1/2})$.
For the complete two-scale window the floored bound \eqref{r:floorp} also
holds, with $v_b$ from \eqref{m:bias} in both the Gaussian law and the bias
criterion. Lemma~\ref{w:short} proves this assertion.
\end{theorem}

\begin{corollary}[Uniform bound for the raw statistic]\label{r:main}
Under the hypotheses of Theorem~\ref{r:wn},
\begin{equation}
 \sup_{x\in\R}\big|\Prob(T_{n,b}\le x)-G_b(x)\big|\le Cn^{-1/2}.
                                                                    \label{r:cal}
\end{equation}
The same bound holds against $\Phi$ if and only if $|q_b-\sigma^2|=O(n^{-1/2})$.
\end{corollary}
\begin{proof}
Put $u=\min(p,6)$. The bandwidth restriction gives
\begin{equation}
 (1-\kappa_p)(u/2-1)-\tfrac12
    =\frac{(u-3)(-u^2+6u+12)}{2u(12-u)}>0 .                    \label{r:raremargin}
\end{equation}
Thus $(b/n)^{p/2-1}=O(n^{-1/2-\epsilon})$ for some $\epsilon>0$.
Taking the supremum in \eqref{r:rawsharp} and using \eqref{r:rare} gives
\eqref{r:cal}. The comparison of Gaussian scales in \eqref{r:piv-bias}
gives sufficiency and, at $x=1$, necessity.
\end{proof}

The Gaussian process~\eqref{r:gauss} shows why a larger bias can already
spoil this last assertion at $x=1$. The upper restriction $\kappa<\kappa_p$
is a sufficient one for the estimates used here. When $p<6$ the Gaussian
example giving an error of order $b/n$ only rules out $b\gg\sqrt n$.

For the floored statistics of either window there is a second bandwidth
range under the same half-power envelope. The bound \eqref{r:floorp}
and its signed-bias criterion also hold if $b\to\infty$, $b=O(n^\kappa)$ and
\begin{equation}
 u=\min(p,18/5),\qquad 0<\kappa\le\frac{4(u-3)}{7u-18}.               \label{r:halfshort}
\end{equation}
At $p=10/3$ this includes $b=O(n^{1/4})$. Under the original
bandwidth condition in Theorem~\ref{r:wn}, the additional estimates
\eqref{r:rawsharp}--\eqref{r:floortwo} remain available.
Section~\ref{lag:mixed} proves \eqref{r:floorp} in the range \eqref{r:halfshort}.

\paragraph{Example with six moments.}
Take $p=6$ and $b=\lfloor n^{1/4}\rfloor$. Then $\kappa_6=1/2$ and $(b/n)^{p/2-1}\le n^{-3/2}$. Equations~\eqref{r:rawsharp}--\eqref{r:rare} with $s=6$ give
\[
 |\Prob(T_{n,b}\le x)-G_b(x)|
 \lesssim \frac{n^{-1/2}}{(1+|x|)^6}+n^{-3/2}.
\]
The two terms are equal in order when $(1+|x|)^6\asymp n$. This gives the sixth-power weight for $|x|\lesssim n^{1/6}$ with the raw denominator, and~\eqref{r:floorp} gives it for every $x$ with a floor. In general the same calculation gives the guaranteed raw range
\begin{equation}
 |x|\ \le\ \Bigl\{n^{-1/2}(n/b)^{p/2-1}\Bigr\}^{1/p}.             \label{r:rawwindow}
\end{equation}

Theorem~\ref{r:wn} also gives an alternative for $3<p\le18/5$ at small
dependence exponents. Take $1/2\le a<1$, $\Th_{a,p}<\infty$ and
$b\asymp n^\kappa$ with $0<\kappa<\kappa_p$. Then $|B_b|\le Cn^{-a\kappa}$.
Applying Lemma~\ref{m:tailscale} to~\eqref{r:floorp} gives, for either floor,
\[
 \sup_{|x|\ge c\sqrt{\log n}}(1+|x|)^p
       |\Prob(T^{[d]}_{n,b}\le x)-\Phi(x)|
       \le C_c n^{-1/2},\qquad c>\sqrt{1-2a\kappa}.
\]
The same calculation applies for any $p>3$ and bandwidth in this range.

For $b=\lfloor n^\kappa\rfloor$, Lemma~\ref{r:variances} gives, under $\Th_{a,2}<\infty$,
\begin{equation}
 |q_b-\sigma^2|\le b^{-a}\sum_{|h|>b}|h|^a|\gamma_h|=o(b^{-a}).
                                                                    \label{r:bias}
\end{equation}
Hence $\kappa a\ge1/2$ suffices in the allowed bandwidth range. Section~\ref{r:lower} gives the converse for a class-wide standard normal bound. For example, $p=5$ and $\kappa=1/4$ give the threshold $a=2$, inclusive. At the other extreme, if $\gamma_h=0$ for every $h\ne0$, one has $q_b=\sigma^2$ identically and $a=1/2$ suffices.

Jirak's Theorem 2.3 and Corollary 2.4 give this Gaussian target and bias criterion with a causal representation, $p\ge6$, a single-replacement sum with weight exponent $a>13/6$, and $b\le(n/\log^3 n)^{1/4}$~\cite{jems}. Here $\Th_{a,p}$ uses the decreasing envelope of a paired replacement.

\subsection{How far can one go at the third moment?}\label{r:thirdsec}

For a fixed floor the far tail already has the desired cubic rate at $p=3$. In fact~\eqref{r:numtail} gives, for $|x|\ge K\sqrt{\ell_n}$,
\[
 \Prob(|T^{[d]}_{n,b}|\ge |x|)
 \le C n^{-1/2}d^{-3}|x|^{-3}+C e^{-c d^2 x^2}
 \lesssim_d n^{-1/2}|x|^{-3}.
\]

\begin{corollary}[Third moments and the bandwidth]\label{r:cubic}
Suppose $\Th_{1/2,3}(X)<\infty$ and $\sigma^2>0$. Use either window
with a fixed floor $0<d<\sigma$. Write $\ell=\log(en)$ and let
$0\le s\le3$. Suppose that, for some $\lambda>(3+s)/2$,
\begin{equation}
 \Prob(|X_0|>t)\le C t^{-3}(\log t)^{-\lambda},\qquad t\ge e .
                                                                    \label{r:cubictail}
\end{equation}
If $b\to\infty$ and $b=O(\ell^\delta)$, where
\begin{equation}
 0<\delta\le\min\bigg\{\frac{\lambda}{3}-\frac{3+s}{6},\
                         \frac{8\lambda}{27}-\frac{3+s}{9}\bigg\},
                                                                    \label{w:logband}
\end{equation}
then
\begin{equation}
 \sup_{x\in\R}(1+|x|)^s\big|\Prob(T^{[d]}_{n,b}\le x)-G_b(x)\big|
 \le Cn^{-1/2}.                                                     \label{r:thirdweights}
\end{equation}
At the boundary it suffices that
\begin{equation}
 \sup_{t\ge e}t^3(\log t)^{(3+s)/2}\Prob(|X_0|>t)<\infty .         \label{r:criticaltail}
\end{equation}
Then \eqref{r:thirdweights} holds for some deterministic $b_n\to\infty$,
which may depend on the dependence coefficients. An explicit choice
is given in \eqref{r:adaptiveband}.

A marginal moment above three permits a polynomial bandwidth with the
same dependence condition. If $\|X_0\|_q<\infty$ for $3<q<\infty$,
then \eqref{r:thirdweights} holds with $s=3$ whenever $b\to\infty$ and
\begin{equation}
 b=O\big(n^{3(q-3)/(8q)}\ell^{-3(q+3)/(8q)}\big).                 \label{r:thirdpoly}
\end{equation}
Here one may also take $d_n=\ell^{-A}$ for fixed $A>0$.

For a bounded $X_0$ one may take every diverging $b\le C_0\sqrt n$.
The same is true for an unbounded score $Z_i=X_i$ if
\begin{equation}
 \sup_{J,m}|J|^{-1/2}
 \bigg\|\sum_{i\in J}\E\big(Z_i\mid\F_{[i-m+1,i+m-1]}\big)\bigg\|_6
 <\infty .                                                         \label{r:sixsums}
\end{equation}
Here $J$ runs over finite nonempty intervals and $m=1,2,\ldots,\infty$,
with the original score at $m=\infty$. In this assertion either
$\Th_{1/2,3}(Z)<\infty$ or $\Theta_{1,3}(Z)<\infty$ suffices for
dependence. For the fixed floor, \eqref{r:thirdweights} then holds
even with $s=5$. For $d_n=\ell^{-A}$ it holds for every $0\le s<5$.
In each case $\Phi$ may replace $G_b$ at the stated rate if and only if
$|v_b-\sigma^2|=O(n^{-1/2})$.
\end{corollary}

The sixth moment in \eqref{r:sixsums} concerns sums over intervals.
Lemma~\ref{r:sixlemma} proves the condition for bounded scores using
only $\Theta_{1/2,3}(Z)<\infty$. Section~\ref{r:boundedexample} gives a bounded process for which every
larger lag exponent at order three and every larger moment order in
the half-power norm fail. Its covariance tail is $O(b^{-5/2})$, so
$b=\lceil n^{1/5}\rceil$ already gives a standard normal approximation
at the cubic rate. For an unbounded score,
$\Theta_{0,6}(Z)<\infty$ suffices for this step. Thus the dependence
coefficients of order six, when used, need no power of the lag.

For the cubic weight, $\lambda=4$ allows $b=O(\ell^{1/3})$ and
$\lambda=6$ allows $b=O(\ell)$. A tail of order $t^{-3}(\log t)^{-3}$
already permits a diverging bandwidth. The rate at which it may grow
at this boundary depends on how the effects of distant innovations
decrease. We do not know whether the logarithmic power three is necessary.

\begin{corollary}[Uniform bound at moment order three]\label{r:logmoment}
With $s=0$, the preceding logarithmic bandwidths also give \eqref{r:cal}
and its standard normal bias criterion for the rectangular statistic
with its original denominator convention. This includes some diverging
bandwidth at $\lambda=3/2$.
\end{corollary}

Whether the half-power envelope alone gives the uniform root-$n$ bound
at a diverging logarithmic bandwidth remains open here. Theorem~\ref{r:thirdpiv} treats $b\asymp n^{2/3}$, where the pivotal rate is $n^{-1/3}$. The example in Section~\ref{r:lower} explains why a moment assumption of order strictly below three cannot give a root-$n$ bound throughout the class.

\subsection{Examples and lower bounds}\label{r:lower}

\subsubsection{A small denominator and the tail of the raw statistic}
Even a bounded i.i.d.\ sequence can give a raw statistic with no
polynomial tail bound. For the law constructed in Section~\ref{pr:rectexamples},
at every sufficiently large $n$ and $b=o(n)$,
\[
 \Prob(T_{n,b}>x)\ge\frac{2^{-(n+1)}}{\log(x/n)},\qquad x>en .
\]
For independent standard Gaussians the same section gives
$\Prob(T_{n,b}>x)\gtrsim_{n,b}x^{-2}$ for sufficiently large $x$.
This accounts for the small-denominator term in \eqref{r:rawsharp}.

\subsubsection{Sharpness of the weight and of the rate with a floor}\label{r:sharpweight}

A floor controls this exceptional event. The power in the weight is
then limited by the moments of the observations. For $s>p>3$ choose
$p<\nu<s$. A causal process with a finite $p$th moment and geometrically
decreasing dependence coefficients has, at every sufficiently large fixed
$n$, a floored statistic with $\Prob(T^{[d]}_{n,b}>x)\ge c_{n,b,d}x^{-\nu}$
for all large $x$. The construction and the calculation are in
Section~\ref{pr:rectexamples}. At the origin, the atom for Rademacher
observations already gives an error of order $n^{-1/2}$.

\subsubsection{The dependence exponent for a standard normal target}
Jirak's fixed-scale lower bound for an ordinary partial sum uses a linear process~\cite[Theorem~2.4 and Section~3]{bernoulli}. For the lag bias here, take
\begin{equation}
 X_k=\sum_{j\ge0}(1+j)^{-1-\beta}\varepsilon_{k-j},
 \qquad \varepsilon_j\ \text{i.i.d. }N(0,1).                           \label{r:gauss}
\end{equation}
Its replacement coefficient is a constant multiple of $(1+r)^{-1-\beta}$ for every finite moment order. Positivity of the coefficients and comparison to the $j=0$ term give $\gamma_h\asymp(1+h)^{-1-\beta}$ for $h\ge0$. Consequently $\sigma^2-q_b\asymp b^{-\beta}$. For any $a<1/(2\kappa)$ in the range of Corollary~\ref{r:main}, choose
$\max(a,1/2)<\beta<1/(2\kappa)$. Then $\Th_{a,p}(X)<\infty$ for every finite $p$, the calibrated bound applies, and the standard normal error for $b=\lfloor n^\kappa\rfloor$ is of order $n^{-\kappa\beta}\gg n^{-1/2}$. This proves the claimed sharpness, including for $a=1/2$.

For the calibrated target, choose $0\le a<\beta<1/2$ in Lemma~\ref{r:medianinput}. Its process has $\Th_{a,r}<\infty$ for every finite $r$ and an error of order $n^{-\beta}$ at zero. Since $\widehat d>0$ and $G_b(0)=1/2$,
\[
 \Prob(T_{n,b}\le0)-G_b(0)=\Prob(S_n\le0)-\tfrac12\asymp n^{-\beta}.
\]
The same identity holds for any positive floor. This rules out a class-wide root-$n$ bound when $a<1/2$, whatever the bandwidth.

\begin{proposition}[Failure of a common bandwidth below exponent one]\label{r:free}
For any $0\le a<1$, no common deterministic bandwidth $b\to\infty$, $b=o(n)$ guarantees a standard normal $O(n^{-1/2})$ bound for~\eqref{defR} on the whole class $\Th_{a,p}(X)<\infty$. Gaussian processes with every finite moment already suffice.
\end{proposition}

\subsection{A lower bound at zero with fewer than three moments}
For $p<3$ take $\max(p,2)<\rho<3$, a Pareto variable $Y$ with density $\rho y^{-1-\rho}$ on $y\ge1$, and a standard normal $G$ independent of it. Take i.i.d. summands $X=G+Y-\E Y$. Then $\E|X|^p<\infty$, but
\begin{equation}
 \Prob(S_n\le0)-\tfrac12\sim c_\rho n^{1-\rho/2},\qquad c_\rho>0.  \label{r:median}
\end{equation}
Lemma~\ref{r:paretomedian} proves~\eqref{r:median}. The Pareto tail produces a term of order $t^\rho$ in the characteristic function, and inversion at zero gives its positive coefficient. This single value of the cdf suffices here. Every positive denominator $D_n$ gives
\[
 \Prob\!\Bigl(\frac{S_n}{\sqrt n\,D_n}\le0\Bigr)-G_b(0)
 =\Prob(S_n\le0)-\tfrac12\asymp n^{1-\rho/2}\gg n^{-1/2}.
\]

Section~\ref{pr:rect} proves the two normal approximations and the
third-moment corollaries. Section~\ref{pr:rectexamples} gives the counterexamples.

\section{Bandwidths for a pivotal approximation}\label{r:pivotal}

Write $B_b=\sigma^2-q_b=\sum_{|h|>b}\gamma_h$. The quantity that matters is this \emph{signed} covariance tail. Positive and negative covariances can cancel. To see the required accuracy, first consider convergence without a rate. Under $\Th_{1/2,3}(X)<\infty$ and $\sigma^2>0$, any $b\to\infty$, $b=o(n)$ gives
\[
 q_b\longrightarrow\sigma^2,\qquad
 \widehat Q-q_b\xrightarrow{\Prob}0,\qquad
 S_n/(\sigma\sqrt n)\ \Rightarrow\ N(0,1).
\]
The three assertions follow from Lemmas~\ref{r:variances}, \ref{r:denominatorlemma} and~\ref{r:uniforminput}, respectively. Both denominators in Section~\ref{r:weightednew} therefore converge in probability to $\sigma$ for the floors considered there. Slutsky's theorem gives the pivotal CLT. Even an arbitrarily slowly diverging bandwidth suffices here.

For a root-$n$ error, mere convergence of the signed tail no longer
suffices. By \eqref{r:piv-bias}, the required condition is
$|B_b|=O(n^{-1/2})$ whenever the comparison with $G_b$ has this
accuracy. This is the scale comparison behind Jirak's Corollary~2.4
\cite{jems}. We now solve the condition for the bandwidth.

\begin{corollary}[Bandwidth for a standard normal target]\label{r:pivcor}
Suppose $\Th_{1/2,p}(X)<\infty$, $p>3$, and $\sigma^2>0$. Put
\[
 u=p\wedge6,\qquad \kappa_p=\frac{6(u-3)}{u(12-u)},\qquad
 a_*(p)=\frac{1}{2\kappa_p}=\frac{u(12-u)}{12(u-3)}.
\]
If $\sum_h(1+|h|)^a|\gamma_h|<\infty$, take $b\asymp n^\kappa$ with
\begin{equation}
                   \frac1{2a}\le\kappa<\kappa_p.                   \label{r:piv-window}
\end{equation}
Then the raw statistic has a uniform $O(n^{-1/2})$ error against $\Phi$. For the floors in Theorem~\ref{r:wn} one has
\[
 \sup_{x\in\R}(1+|x|)^p\big|\Prob(T^{[d]}_{n,b}\le x)-\Phi(x)\big|
 \le C n^{-1/2}.
\]
At $a=a_*(p)$ the choice $b\asymp n^{\kappa_p}$ gives, for every fixed $M_0<\infty$,
\begin{equation}
 \sup_{|x|\le M_0}\big|\Prob(T_{n,b}\le x)-\Phi(x)\big|
 \le C_{M_0} n^{-1/2}.                                            \label{r:pivcompact}
\end{equation}
The same compact-interval bound holds with either floor.
\end{corollary}

The window~\eqref{r:piv-window} is nonempty precisely when $a>a_*(p)$. Its values at three moment orders are
\[
 \begin{array}{c|ccc}
 p&4&5&6\ \text{or more}\\ \hline
 \kappa_p&3/16&12/35&1/2\\
 a_*(p)&8/3&35/24&1
 \end{array}
\]
For example, at $p=5$ and $a=3/2$ one can take $b=\lfloor n^{1/3}\rfloor$. For $3<p<6$, $a_*(p)$ reflects the clipping bound in Section~\ref{r:lin}. Theorem~\ref{r:fewmom} also gives a root-$n$ bound at $b\asymp\sqrt n$ in this example. Proposition~\ref{r:free} gives the general lower barrier $a\ge1$ when the bandwidth is free.

For a given process with $|B_b|\asymp b^{-\beta}$, the exact bias criterion reads $b\gtrsim n^{1/(2\beta)}$. If $|B_b|\le C e^{-cb}$, $b=\lceil(\log n)/(2c)\rceil$ suffices. At moment order three this logarithmic choice is also allowed in Corollary~\ref{r:cubic} when $\lambda\ge6$. For a finite covariance range the bias vanishes once the bandwidth contains that range.

There is a whole-line uniform result at the critical power if the covariance tail has a logarithmic gain. Write $\lambda_u=3/(12-u)$ and $\nu_u=a_*(p)\lambda_u=u/[4(u-3)]$. Take
\[
 b_n=\lfloor n^{\kappa_p}\ell_n^{-\lambda_u}\rfloor,\qquad
 |B_b|=O\big(b^{-a_*(p)}\{\log(eb)\}^{-\nu_u}\big).
\]
Then $\sqrt n\,|B_{b_n}|=O(1)$. The second part of Lemma~\ref{r:pivendpoint} and~\eqref{r:piv-bias} give the uniform pivotal root-$n$ bound. At six moments the full polynomial weight is available as well.

\subsection{The pivotal rate between exponents one half and one}\label{r:midsec}

Suppose $1/2\le a<1$ and $\sum_h |h|^a|\gamma_h|<\infty$.
At $b\asymp\sqrt n$ the covariance assumption gives the bound $|B_b|\lesssim n^{-a/2}$. To improve this class bound, we must allow $b$ to grow faster than $\sqrt n$. Jirak's Corollary~2.4 identifies the bias condition in a range where the calibrated error is $O(n^{-1/2})$. His Assumption~2.1(A3) takes $b\le(n/\log^3 n)^{1/4}$~\cite{jems}. For the larger bandwidths here we need an estimate of the calibrated error as a function of $b$. We keep the actual signed tail $B_b$ in the result to allow for cancellation.

\begin{theorem}[Pivotal error at a growing bandwidth]\label{r:wide-pivotal}
Suppose $\Th_{1/2,p}(X)<\infty$ for some $p\ge6$ and $\sigma^2>0$. Let $b\to\infty$, $b=O(n^{1-\epsilon})$ for some fixed $\epsilon>0$. Put $h_n=n^{-1/2}+b/n$. Then
\begin{align}
 \sup_x|\Prob(T_{n,b}\le x)-\Phi(x)|
 &\le C\big(h_n+|B_b|\big),\nonumber\\
 \sup_x(1+|x|)^p|\Prob(T^{[d]}_{n,b}\le x)-\Phi(x)|
 &\le C\big(h_n+|B_b|\big) .                                      \label{r:wide-piv}
\end{align}
The floor may be fixed in $(0,\sigma)$ or equal to $\log(en)^{-A}$ for fixed $A>0$. For the calibrated target $G_b$ the right side is $Ch_n$. The raw statistic also satisfies~\eqref{r:rawsharp} with $n^{-1/2}$ in its first term replaced by $h_n$. More precisely, for either floor and any fixed $s>0$ the dependence on $x$ for the pivotal target is
\begin{equation}
 \big|\Prob(T^{[d]}_{n,b}\le x)-\Phi(x)\big|
 \le \frac{C_s h_n}{(1+|x|)^s}
   + \frac{C_s n^{1-p/2}(1\vee d_n^{-1})^p}{(1+|x|)^p}
   + C_\sigma |B_b|\,|x|e^{-c x^2}.                               \label{r:wide-pointwise}
\end{equation}
The constants are uniform in $x,n$ for a fixed bound on $\Th_{1/2,p}$, a positive lower bound on $\sigma$, and fixed $p,\epsilon$ and bandwidth envelope. For a fixed floor they may depend on $d$ and its separation from $\sigma$. For the logarithmic floor they may depend on $A$.
\end{theorem}

\begin{corollary}[The optimal power for a deterministic bandwidth]\label{r:middle-power}
Suppose $1/2\le a<1$, $p\ge6$, $\Th_{1/2,p}(X)<\infty$ and $\sum_h(1+|h|)^a|\gamma_h|<\infty$. In particular these assumptions hold if $\Th_{a,p}(X)<\infty$. Assume $\sigma^2>0$. Choose
\begin{equation}
 b_n\asymp n^{1/(1+a)},\qquad \rho(a)=\frac{a}{1+a}.                \label{r:middle-balance}
\end{equation}
Then $\sup_x|\Prob(T_{n,b_n}\le x)-\Phi(x)|\le Cn^{-\rho(a)}$, and either floor satisfies
\[
 \big|\Prob(T^{[d]}_{n,b_n}\le x)-\Phi(x)\big|
 \le \frac{C\,n^{-\rho(a)}}{(1+|x|)^p},\qquad x\in\R .
\]
No common deterministic bandwidth tending to infinity with $b_n=o(n)$ guarantees a larger exponent on this class, even at $x=1$.
\end{corollary}

For example, $a=3/4$ gives $b_n\asymp n^{4/7}$ and a pivotal error $O(n^{-3/7})$. At $b_n\asymp\sqrt n$ the covariance condition alone gives $O(n^{-3/8})$. At the endpoint $a=1/2$, Lemma~\ref{r:variances} already gives $\sum_h|h|^{1/2}|\gamma_h|<\infty$ from $\Th_{1/2,p}<\infty$. Thus $b_n\asymp n^{2/3}$ gives the sharp class rate $n^{-1/3}$.

Under the assumptions of Corollary~\ref{r:middle-power} the raw denominator also has a range with the full $p$th-power weight. At the bandwidth~\eqref{r:middle-balance} its small-denominator event has probability at most $C n^{-\rho(a)(p/2-1)}$. This is bounded by $C n^{-\rho(a)}(1+|x|)^{-p}$ as long as
\[
 |x|\le n^{\,\rho(a)(1/2-2/p)} .
\]
Equation~\eqref{r:rawsharp} with the factor $h_n$, together with~\eqref{r:piv-bias}, therefore gives the same nonuniform bound as in Corollary~\ref{r:middle-power} throughout this range. For example, it includes $|x|\le n^{1/14}$ when $p=6$ and $a=3/4$. Outside this range~\eqref{r:rawsharp} retains the joint event that the denominator is small and the ratio actually exceeds $|x|$ in magnitude.

For an individual process the signed tail can be much smaller. If $\gamma_h=0$ for $h\ne0$, then $B_b=0$ and any $b\to\infty$, $b=O(\sqrt n)$ gives the root-$n$ rate. There is also one threshold where the denominator drops out for every process. At $x=0$ the raw and floored statistics both have cdf $\Prob(S_n\le0)$,
and $\Phi(0)=1/2$. Thus Lemma~\ref{r:uniforminput} gives error $O(n^{-1/2})$ for every $b$.

\subsection{How many moments does the pivotal rate require?}\label{r:fourthsec}

The exponent $a$ serves two purposes if one assumes $\Th_{a,p}<\infty$. It controls how much one innovation can change a distant observation, and it bounds $|B_b|$ by $Cb^{-a}$. For the normal approximation itself the first exponent can be fixed at $1/2$. Only the signed covariance tail needs the power $a$.

\begin{theorem}[Pivotal rate below the fourth moment]\label{r:fewmom}
Let $1/2\le a\le1$, with $\rho$ and $p_*(a)$ as in \eqref{r:few-range}.
Suppose $p>p_*(a)$, $\Th_{1/2,p}(X)<\infty$ and $\sigma^2>0$. Choose $b\asymp n^{1/(1+a)}$. If $|B_b|\le C b^{-a}$ along this sequence, then
\begin{align}
 \sup_{x\in\R}|\Prob(T_{n,b}\le x)-\Phi(x)|&\le Cn^{-\rho},\nonumber\\
 \big|\Prob(T^{[d]}_{n,b}\le x)-\Phi(x)\big|
 &\le C n^{-\rho}(1+|x|)^{-p},\qquad x\in\R .                     \label{r:few-cdf}
\end{align}
One may take $d_n=d$ with $0<d<\sigma$, or $d_n=(\log(en))^{-A}$ with any fixed $A>0$. The bias condition is necessary even for the $O(n^{-\rho})$ bound at $x=1$. The single condition $\Th_{a,p}<\infty$ implies both dependence and covariance hypotheses. The exponent $\rho$ is sharp over that class for a common deterministic bandwidth tending to infinity with $b=o(n)$.
\end{theorem}

For the raw statistic the full weight also holds on a growing range. Write $u=\min(p,4)$ and $a_u=3(u-2)/(2(6-u))$. If $0\le\gamma<\min\{a/2,\,a_u-a\}/[p(1+a)]$, then
\begin{equation}
 \sup_{|x|\le n^\gamma}(1+|x|)^p\,|\Prob(T_{n,b}\le x)-\Phi(x)|
 \le C_\gamma n^{-\rho}.                                            \label{r:few-raw-range}
\end{equation}
The restriction on $\gamma$ comes from the probability of a small positive denominator. Lemma~\ref{r:recttransfer} gives the estimate.

The moment restriction cannot be arbitrarily weak, even for independent observations. This can be seen at the single threshold zero.

\begin{proposition}[A necessary moment for the pivotal rate]\label{r:fewnecessary}
For $1/2\le a\le1$, a moment condition $\Th_{a,p}<\infty$ with $1\le p<2+2\rho$, $\rho=a/(1+a)$, cannot guarantee an $O(n^{-\rho})$ pivotal bound, for any positive denominator.
\end{proposition}

At $a=1/2$ the lower bound excludes $p<8/3$. The next theorem reaches
the pivotal rate at three moments.

\begin{theorem}[Three moments at the dependence exponent one half]\label{r:thirdpiv}
Suppose $\Th_{1/2,3}(X)<\infty$ and $\sigma^2>0$. Take $b\asymp n^{2/3}$. Then
\begin{align}
 \sup_{x\in\R}|\Prob(T_{n,b}\le x)-\Phi(x)|&\le Cn^{-1/3},
                                                        \label{r:third-raw}\\
 \sup_{|x|\le n^{1/18}}(1+|x|)^3
       |\Prob(T_{n,b}\le x)-\Phi(x)|&\le Cn^{-1/3}.      \label{r:third-range}
\end{align}
For every deterministic floor satisfying, eventually,
\begin{equation}
 c_0 n^{-1/18}\sqrt{\log(en)}\le d_n\le c_1<\sigma
 \quad\text{for fixed }c_0,c_1>0,                         \label{r:third-floor}
\end{equation}
we have
\begin{equation}
 \sup_{x\in\R}(1+|x|)^3
       |\Prob(T^{[d]}_{n,b}\le x)-\Phi(x)|\le Cn^{-1/3}.  \label{r:third-weight}
\end{equation}
In particular a fixed $0<d<\sigma$ works, as do the floors
$(\log(en))^{-A}$ for $A>0$ and $n^{-\lambda}$ for $0<\lambda<1/18$.
The exponent $1/3$ is sharp over the class for a common deterministic bandwidth tending to infinity with $b=o(n)$. Among conditions of the form $\Th_{1/2,p}<\infty$, the smallest moment order sufficient for the whole-line cubic estimate~\eqref{r:third-weight} is three.
\end{theorem}

For the uniform pivotal bound at $a=1/2$, and for a nonuniform bound with the weight reduced to $(1+|x|)^p$, the range $8/3\le p<3$ remains open here. For $1/2<a\le1$ the interval left by Proposition~\ref{r:fewnecessary} and Theorem~\ref{r:fewmom} is $2+2a/(1+a)\le p\le p_*(a)$ under half-power dependence and the separate bias bound.

For the full dependence class at $a=1$, Corollary~\ref{m:pivotaliff} gives the uniform bound already at $p=3$. The following table concerns the rectangular proof under $\Th_{1/2,p}<\infty$ with a separate signed-bias hypothesis. The last column also gives the full polynomial weight for the stated floors. In particular any $p>18/5$ suffices throughout $1/2\le a\le1$. At $a=1/2$ the signed-tail condition already follows from $\Th_{1/2,p}<\infty$.
\begin{center}
\begingroup\renewcommand{\arraystretch}{1.2}
\begin{tabular*}{.98\linewidth}{@{}c@{\extracolsep{\fill}}cccc@{}}
\toprule
$a$ & Bandwidth order & Pivotal rate & Impossible if & Proved when\\
\midrule
$1/2$ & $n^{2/3}$ & $n^{-1/3}$ & $p<8/3$ & $p\ge3$\\
$3/4$ & $n^{4/7}$ & $n^{-3/7}$ & $p<20/7$ & $p>10/3$\\
$1$   & $n^{1/2}$ & $n^{-1/2}$ & $p<3$ & $p>18/5$\\
\bottomrule
\end{tabular*}\endgroup
\end{center}

\subsection{The endpoint at exponent one}

At $a=1$, Theorem~\ref{r:fewmom} gives the root-$n$ bound at $b\asymp\sqrt n$ for every $p>18/5$ under $\Th_{1,p}<\infty$. One may instead assume $\Th_{1/2,p}<\infty$ and $|B_b|=O(b^{-1})$ along this bandwidth. For example, $\sum_h |h|\,|\gamma_h|<\infty$ gives $B_b=o(b^{-1})$. Any fixed normal confidence interval then has coverage error $O(n^{-1/2})$, also when the statistic has atoms, by taking a left limit at its lower endpoint.

The bandwidth order is necessary for a common class guarantee at this endpoint. For a smaller order along a subsequence, Lemma~\ref{r:pivnecessary} produces a single Gaussian process with excessive covariance bias. For a larger order along a subsequence,~\eqref{r:iidexp} gives the i.i.d.\ Gaussian error $-2\phi(1)b_n/n+o(b_n/n)$ at $x=1$. The fourth-moment estimate used there gives $\Prob(\widehat Q<c^2)=O((b/n)^2)$ for fixed $c<1$, so an admissible floor preserves the first-order term.

For comparison, one may retain the smaller choice
\begin{equation}
 b_n=\Bigl\lfloor\sqrt{n/\log(en)}\Bigr\rfloor .                    \label{r:piv-sixband}
\end{equation}
It works for every $a>1$. At $a=1$, the bias condition for this particular choice is implied by
\begin{equation}
 |B_b|=O\big(1/[b\sqrt{\log(eb)}]\big).                            \label{r:piv-logtail}
\end{equation}
Indeed $b_n\sqrt{\log(eb_n)}\asymp\sqrt n$. The choice $b_n\asymp\sqrt n$ in the preceding paragraph only uses $\sum_h |h|\,|\gamma_h|<\infty$.

Section~\ref{pr:pivotal} proves the bandwidth and moment assertions.

\section{Complete windows at two bandwidths}\label{twohalf}
We turn to \eqref{defT}. Its population bias is given in \eqref{m:bias}. The proof under half-power dependence is shorter for this
estimator because each observed window contributes a single square.
The ends of the sample must still be kept when those squares are added.

Write $S_{i,L}=\sum_{t=i-L+1}^i X_t$ for the sum over the complete
window ending at $i$. We use the weighted distance $D_s$ in \eqref{def:weightedmetric}. Here a floor is admissible if it is fixed in
$(0,\sigma)$ or equals $(\log(en))^{-A}$ for some fixed $A>0$.

\begin{theorem}[Growing bandwidths]\label{t:high}
Suppose $\Th_{1/2,p}<\infty$ for some $p\ge6$, $b\to\infty$, and $b=O(n^{1-\epsilon})$ for fixed $\epsilon>0$. Put $R_n=n^{-1/2}+b/n$. Then
\begin{align}
 D_p(F_n,G_b)&\le C R_n, &
 |F_n(x)-\Phi(x)|&\le \frac{CR_n}{(1+|x|)^p}
                   + C|\Delta_b|\,|x|e^{-c x^2}                    \label{t:mainhigh}
\end{align}
for either admissible floor. For the variance floor $d_n^2=n^{-1}$ the same conclusions hold with $p$ replaced by zero in the \emph{weight}. This uniform assertion holds for every $0<d_n\le c_1<\sigma$ eventually. In particular for $b=O(\sqrt n)$ the pivotal root-$n$ bound in the corresponding metric holds if and only if $|\Delta_b|=O(n^{-1/2})$.
\end{theorem}

\begin{theorem}[The pivotal bandwidth below six moments]\label{t:balanced}
Let $1/2\le a\le1$, $b\asymp n^{1/(1+a)}$, and $\Th_{1/2,p}<\infty$
with $p\ge p_*(a)$ as in \eqref{r:few-range}.
Then \eqref{t:mainhigh} holds at rate $R_n=n^{-\rho}$ with the same floor conventions. In particular $|\Delta_b|=O(b^{-a})$ suffices for $D_p(F_n,\Phi)=O(n^{-\rho})$ with an admissible floor and is necessary even for this rate at $x=1$. The single condition $\Th_{a,p}<\infty$ implies the covariance-tail bound. At $a=1/2$, three moments in $\Th_{1/2,3}$ suffice, including for the whole-line cubic weight. At $a=1$, $p=18/5$ suffices for the root-$n$ bound at $b\asymp\sqrt n$.
\end{theorem}

\noindent
The exponent $a$ in Theorem~\ref{t:balanced} measures the signed bias along the chosen bandwidth. The stochastic estimates use only the half-power dependence norm. The table gives the guaranteed pivotal error under $|\Delta_b|=O(b^{-a})$. Its last column is the range of the full weight when the variance floor $n^{-1}$ is used at the indicated moment.
\begin{center}
\begin{tabular}{@{}ccccc@{}}
\toprule
$a$ & $b$ & Pivotal error & $p=p_*(a)$ & Range with $d_n^2=n^{-1}$\\
\midrule
$1/2$ & $n^{2/3}$ & $n^{-1/3}$ & $3$ & $|x|\le n^{1/18}$\\
$3/4$ & $n^{4/7}$ & $n^{-3/7}$ & $10/3$ & $|x|\le n^{1/14}$\\
$1$   & $n^{1/2}$ & $n^{-1/2}$ & $18/5$ & $|x|\le n^{1/12}$\\
\bottomrule
\end{tabular}
\end{center}
Corollary~\ref{t:floors} proves the last column and gives a polynomially decreasing floor that retains the full weight for every $x$. Proposition~\ref{t:floorcounter} shows that the original variance floor can fail on the whole line in every row of the table, even with zero covariance bias.

\noindent Even for independent standard Gaussians, $F_n(1)-\Phi(1)=-(13/3)\phi(1)b/n+o(b/n)$ for the observed two-scale estimate. Lemma~\ref{t:iidcheck} gives the coefficient at any fixed $x$. For $1/2\le a<1$ the Gaussian comparison in Lemma~\ref{c:lower} gives a lower bound $c(b/n+b^{-a})$ for the class supremum at $x=1$, for every common deterministic $b\to\infty$, $b=o(n)$.

The same Gaussian expansion applies to a fixed floor strictly below the long-run standard deviations, by the fourth-moment estimate for the quadratic form. This matches the exponent $\rho$ on bounded $\Th_{a,p}$ classes with the variance bounded below. At $a=1$ the atom at zero for even sample sizes of i.i.d.\ Rademacher variables gives the root-$n$ lower bound.

For a uniform bound, and hence for a bound weighted by the available moment order, the i.i.d.\ median example in Proposition~\ref{r:fewnecessary} excludes $p<2+2\rho$. For $1/2\le a<1$, the moment-class lower bound and the sufficient order $p_*(a)$ leave a gap. At $a=1$, Corollary~\ref{m:pivotaliff} settles the uniform moment threshold when $\Th_{1,3}<\infty$. If the weight is fixed at three, a third moment is necessary for a general whole-line cubic theorem, as shown after Proposition~\ref{t:floorcounter}.

For convergence to $\Phi$ alone, $b\to\infty$ makes $\Delta_b\to0$, and $R_n\to0$ in the stated bandwidth range. For a root-$n$ rate both the sampling term $b/n$ and the signed bias must be $O(n^{-1/2})$ within the root-$n$ bandwidth regime. For example, if $|\Delta_b|\le C b^{-\nu}$ and $p\ge6$, Theorem~\ref{t:high} permits
\[
 n^{1/(2\nu)}\lesssim b\lesssim\sqrt n\qquad(\nu\ge1).
\]
At $b\asymp\sqrt n$, Theorem~\ref{t:balanced} needs only $p\ge18/5$ and $|\Delta_b|=O(b^{-1})$.

For the alternating process $U_t^{(3)}$ in \eqref{m:altmodel},
$b=\lfloor n^{1/8}\rfloor$ makes the two-scale bias $O(n^{-1/2})$.
Theorem~\ref{t:high} therefore gives the sixth-power standard normal bound
on the whole line for a fixed or logarithmic floor. Gaussianity also permits
the smaller variance floor $d_n^2=n^{-1}$ here; see Section~\ref{t:countersec}.

At short bandwidths Theorem~\ref{r:wn} and Corollary~\ref{r:cubic} apply also
to the complete two-scale estimate. They keep the dependence exponent at one
half and permit, respectively, every $p>3$ and the tail condition in Corollary~\ref{r:cubic} at $p=3$.

\subsection{How small can the variance floor be?}\label{t:floorsec}
The choice of floor affects the error on the event that the estimated variance is small. For the complete-window estimator, Lemma~\ref{t:denprob} bounds the probability of this event by $C Q_n$. Put $h=b/n$, let $R_n$ be the rate in the relevant theorem, and write $\ell_n=\log(en)$. The bound and its associated range are
\begin{equation}
 Q_n=\begin{cases}
       h^{p/2-1},                    &p\ge6,\\
       h^{u/2}+n^{1-u/2}, &3\le p<6,\quad u=\min(p,4),
      \end{cases}
 \qquad z_n=(R_n/Q_n)^{1/p}.                  \label{t:defQ}
\end{equation}
The number $z_n$ is the threshold up to which multiplying the exceptional probability by $|x|^p$ still costs at most $O(R_n)$.

\begin{corollary}[Range and weight with a small floor]\label{t:floors}
Under the hypotheses of either theorem, let $0<d_n\le c_1<\sigma$ eventually. For every $x$,
\begin{equation}
 |F_n(x)-G_b(x)|\le C R_n(1+|x|)^{-p}+C Q_n.                        \label{t:twoterm}
\end{equation}
The bound $C R_n(1+|x|)^{-p}$ holds on $|x|\le C_0 z_n$ for each fixed $C_0$. It holds on the whole real line if $d_n\ge c_0\sqrt{\ell_n}/z_n$ for some fixed $c_0>0$. For $d_n^2=n^{-1}$ and $0<s\le p$ one also has
\begin{equation}
 D_s(F_n,G_b)\le C_s\{R_n+(n\ell_n)^{s/2} Q_n\}.                    \label{t:lightweight}
\end{equation}
In all three bounds the additional pointwise error for the standard normal target is $C|\Delta_b|\,|x|e^{-c x^2}$.
\end{corollary}

At equality in the moment hypothesis of Theorem~\ref{t:balanced}, $p=p_*(a)\le 18/5$. The two identities
\[
 p_*(a)\le2(1+a),\qquad \frac{p_*(a)/2-1-\rho}{p_*(a)}=\frac{\rho}{6}
\]
give $Q_n\asymp n^{1-p/2}$ and $z_n\asymp n^{\rho/6}$. In particular the variance floor $n^{-1}$ retains the full weight for $|x|\le n^{\rho/6}$. The standard-deviation floor $d_n\asymp n^{-\rho/6}\sqrt{\log(en)}$ suffices for the full weight on the whole line. If the variance floor $n^{-1}$ is kept,~\eqref{t:lightweight} still gives the whole-line rate $R_n$ for every $0<s<p\rho/3$. The largest full-weight range and the smallest sufficient floor are undetermined.

\subsection{An endpoint obstruction for a variance floor of \texorpdfstring{$n^{-1}$}{1/n}}\label{t:countersec}
The complete windows have different coefficients near the sample boundary. Two neighboring observations there can give a negative contribution even when their sum is positive. We use this fact to test the full polynomial weight at the bandwidth in Theorem~\ref{t:balanced}.

\begin{proposition}[A one-dependent counterexample]\label{t:floorcounter}
For each finite $p\ge3$ there exists a single stationary, centered, one-dependent process with $\Th_{a,p}<\infty$ for every $a\ge0$, $\sigma^2>0$ and $\gamma_j=0$ for every $j\ne0$. For any deterministic $b\to\infty$, $b=o(n)$, put $m=\lceil b^2/n\rceil$. With $d_n^2=n^{-1}$ one has, for all sufficiently large $n$,
\begin{equation}
 D_p(F_n,\Phi)\ \ge\
 c_p\frac{m^{\,1-p/2}}{[\log(en)]^2[\log(em)]^2}.                  \label{t:heavybound}
\end{equation}
In particular $b\asymp\sqrt n$ gives a lower bound of order $1/[\log(en)]^2$. If $b\asymp n^{1/(1+a)}$, $1/2\le a<1$, the right side is of order $n^{-\tau}/[\log(en)]^4$, where
\[
 \tau=\frac{(p-2)(1-a)}{2(1+a)} .
\]
Thus the full weight at the pivotal rate can fail whenever $p<2/(1-a)$, including $p=p_*(a)$ throughout this interval.
\end{proposition}

The same construction tests smaller deterministic floors. If
$0<d_n\le c_1$, a class bound $D_p(F_n,\Phi)=O(R_n)$ under the stated order-$p$ assumption requires

\[
 d_n\gtrsim
 \frac{m^{1/p-1/2}}{\sqrt n\, R_n^{1/p}
    [\log(en)\log(em)]^{2/p}} .
\]
This lower bound and the sufficient floor of Corollary~\ref{t:floors} leave a gap.

\paragraph{Gaussian observations allow the floor $d_n^2=n^{-1}$.}

Suppose $X$ is Gaussian under Theorem~\ref{t:high}. For every fixed $p\ge6$ for which its assumptions hold,~\eqref{t:mainhigh} also holds with the global $p$th-power weight for $d_n^2=n^{-1}$. Section~\ref{pr:floors} proves this by estimating the probability of a small Gaussian quadratic form.

\paragraph{A necessary moment for a prescribed weight.}

For $s>2$ and $p_0<s$ the one-dependent example can instead be chosen
with a finite $p_0$th moment and $D_s(F_n,\Phi)=\infty$ at every large
fixed $n$, for each positive deterministic floor. In particular a
whole-line cubic weight requires a third moment for a general theorem.
Sections~\ref{check:twoabove}--\ref{pr:floors} give the proofs.

\section{Studentized \texorpdfstring{$U$}{U}-statistics with Lipschitz kernels}\label{u:results}

Let $X_i=f((\varepsilon_{i+j})_{j\in\Z})$ be a stationary real Bernoulli shift.
Assume $\Th_{1/2,p}(X)<\infty$ at the stated data moment order, unless an
individual-lag alternative is specified. Let $h$ be symmetric and globally
Lipschitz in each argument with constant $L$.
For independent $X,X'$ with the marginal law $F$ of $X_0$, put
\begin{equation}
 \theta=\E h(X,X'),\qquad g(x)=\E h(x,X')-\theta,\qquad
 r(x,y)=h(x,y)-\theta-g(x)-g(y).                                   \label{u:projection}
\end{equation}
The first projection $g$ is centered, and the canonical kernel $r$ satisfies
$\int r(x,y)\,dF(y)=0$ for every $x$. Write $g_i=g(X_i)$, $r_{ij}=r(X_i,X_j)$
and $\sigma_g^2=\sum_{k\in\Z}\Cov(g_0,g_k)>0$.
From now on in this section $v_b$ is computed from \eqref{m:bias}
with $\gamma_k=\Cov(g_0,g_k)$.

The statistic estimates the product-marginal parameter $\theta$. To estimate
its long-run variance we also need the projection, which depends on the unknown law $F$.
For $n\ge3$ let
\begin{equation}
 U_n=\binom n2^{-1}\sum_{i<j}h(X_i,X_j),\qquad
 \widehat g_i=\frac{n-1}{n-2}
 \biggl(\frac1{n-1}\sum_{j\ne i}h(X_i,X_j)-U_n\biggr).             \label{u:feasible}
\end{equation}
Thus $\widehat g_i$ estimates $g_i-\bar g$ by averaging over the other observations.
Use either variance estimator in \eqref{defR}--\eqref{defT}, applied to the
vector $\widehat g=(\widehat g_i)$. With the notation of \eqref{w:matrix}, put
\begin{equation}
 T^U_{n,b}=\frac{\sqrt n\,(U_n-\theta)}
                  {2\sqrt{\widehat V_A(\widehat g)\vee d_n^2}},\qquad
 G_{g,b}(x)=\Phi\bigl(x\sqrt{v_b}/\sigma_g\bigr).                  \label{u:target}
\end{equation}
The factor two is the coefficient of $\bar g$ in the Hoeffding decomposition.
As $b\to\infty$, $v_b\to\sigma_g^2$.

\begin{theorem}[Nonuniform approximation for a \texorpdfstring{$U$}{U}-statistic]\label{u:main}
For either window take $0<d_n=d<\sigma_g$ or $d_n=(\log(en))^{-A_0}$ with
$A_0>0$. Put $R_{n,b}=n^{-1/2}+b/n$. Under the assumptions above,
\begin{equation}
 \big|\Prob(T^U_{n,b}\le x)-G_{g,b}(x)\big|
 \le C R_{n,b}(1+|x|)^{-p},\qquad x\in\R,                          \label{u:be}
\end{equation}
in the following four cases.
\begin{enumerate}
\item\label{u:rootcase} Let $1/2\le a\le1$, $p>3$ and
$b\asymp n^{1/(1+a)}$. Assume $p\ge p_*(a)$ for two scales or $p>p_*(a)$
for the rectangle, with $p_*(a)$ as in \eqref{r:few-range}. The rate is
$R_{n,b}\asymp n^{-a/(1+a)}$.
At $a=1$ the bandwidth is of order $\sqrt n$ and $p_*(1)=18/5$.

\item\label{u:shortcase} For either window and every $p>3$, $R_{n,b}\asymp n^{-1/2}$
when $b\to\infty$, $b=O(n^\kappa)$ and $0<\kappa<\kappa_p$, where
$\kappa_p=6(u-3)/[u(12-u)]$, $u=\min(p,6)$, as in Theorem~\ref{r:wn}.
The same conclusion holds for every $\kappa$ in \eqref{r:halfshort}.
\item\label{u:threecase} At $p=3$ and $b\asymp n^{2/3}$, $R_{n,b}\asymp n^{-1/3}$.
The same cubic bound holds with $\Phi$ in place of $G_{g,b}$.
\item\label{u:sqrtcase} Let $p>3$ and suppose $\Theta_{\alpha,v_0}(g)<\infty$ for
$(\alpha,v_0)$ satisfying \eqref{lag:momentpower} at $v=p$.
Then $R_{n,b}\asymp n^{-1/2}$ for every $b\to\infty$ with $b\le C_0\sqrt n$,
in particular for $b\asymp\sqrt n$.
\end{enumerate}
In each case \eqref{u:be} holds with $\Phi$ at the stated rate if and only if
$|v_b-\sigma_g^2|=O(R_{n,b})$.
\end{theorem}

In the first case $a$ specifies a bandwidth. To obtain the pivotal
bound it suffices to know that the signed bias of the projection is
$O(b^{-a})$. For instance, if $\Th_{a,p}(X)<\infty$, the Lipschitz
property gives $\Th_{a,p}(g)<\infty$. Lemma~\ref{r:variances} then
gives $\sum_j |j|^a|\Cov(g_0,g_j)|<\infty$, which implies the bias
bound for either window. At $a=3/4$, for example, $b\asymp n^{4/7}$
gives rate $n^{-3/7}$, with $p=10/3$ allowed for two scales.

At $b\asymp\sqrt n$, case~\ref{u:sqrtcase} permits every $p>3$.
Only the individual lag coefficients of the true scores $g(X_i)$ need
the extra $j^\alpha$ weight. In particular the condition follows from
$\Th_{1/2,p}(X)<\infty$ and $\Theta_{\alpha,v_0}(X)<\infty$, since $g$
is Lipschitz. At the same bandwidth, case~\ref{u:rootcase} gives the
weighted rate under the half-power envelope alone for $p>18/5$
(rectangle) or $p\ge18/5$ (two scales). Corollary~\ref{u:lagthird}
gives an alternative involving only the individual coefficients of $X$.

\begin{corollary}[The tail of the first projection]\label{u:logthree}
Let $g_i=g(X_i)$ and $\sigma_g^2>0$. Suppose first that
$\Th_{1/2,3}(X)<\infty$. The logarithmic bandwidths of
Corollary~\ref{r:cubic} with $s=3$, and the polynomial bandwidths
in \eqref{r:thirdpoly}, require the corresponding marginal assumption
only for $g_i$. For both windows and the floors specified there,
\begin{equation}
 \big|\Prob(T^U_{n,b}\le x)-G_{g,b}(x)\big|
 \le C n^{-1/2}(1+|x|)^{-3},\qquad x\in\R .                        \label{u:logroot}
\end{equation}

Suppose now that $p\ge3$ and either $\Th_{1/2,p}(X)<\infty$ or
$\Theta_{1,p}(X)<\infty$. If $g_i$ is bounded, or more generally
satisfies \eqref{r:sixsums}, every diverging $b\le C_0\sqrt n$ is
allowed. With a fixed floor $d_n=d\in(0,\sigma_g)$, the power three in
\eqref{u:logroot} can be replaced by $s=\min(p,5)$. With
$d_n=(\log(en))^{-A}$, $A>0$, any $s\le p$ with $0\le s<5$ is allowed.

There is a further sufficient condition for \eqref{u:logroot} throughout
this bandwidth range. Assume $\Th_{1/2,3}(X)<\infty$ and suppose
that $g_i$ satisfies \eqref{m:conditions} at some order $v>3$.
Both floors just specified are allowed. In all cases $\Phi$ may replace
$G_{g,b}$ at the stated rate precisely when $|v_b-\sigma_g^2|=O(n^{-1/2})$.
\end{corollary}

For $h(x,y)=\min\{|x-y|,1\}$ the projection is bounded. If
$\sigma_g^2>0$, one may thus take $b=\lfloor\sqrt n\rfloor$ with
only three moments for the observations. Boundedness is required
only of $g_i$. The refresh example following
Proposition~\ref{u:weightsharp} has a bounded projection and an
unbounded canonical term. It shows that the cubic weight at $p=3$
cannot be increased for this class. For unrestricted $g$, the
whole-line cubic root-$n$ bound under $\Th_{1/2,3}(X)$ alone at a
diverging bandwidth remains open here.

\begin{corollary}[Standard normal critical values in the tails]\label{u:tails}
In case~\ref{u:rootcase} of Theorem~\ref{u:main} with $a=1$, for each $c>1/\sqrt2$,
\[
 \sup_{|x|\ge c\sqrt{\log n}}(1+|x|)^p
       |\Prob(T^U_{n,b}\le x)-\Phi(x)|\le C_c n^{-1/2}.
\]
In case~\ref{u:sqrtcase} at $b\asymp\sqrt n$, the same conclusion holds
for every $c>\sqrt{1-\alpha}$ if the exponent $\alpha$ in that case
is less than one. In particular $\alpha=3/4$ gives $c>1/2$.
More generally, $\Theta_{a,2}(g)<\infty$ with $1/2\le a<1$ suffices
for every $c>\sqrt{1-a}$. In the bounded-projection case of
Corollary~\ref{u:logthree}, $p=3$, $b\asymp\sqrt n$ and the half-power
envelope alone thus give the cubic bound against $\Phi$ on
$|x|\ge c\sqrt{\log n}$ for every $c>1/\sqrt2$.
With only $\Th_{1/2,3}(X)<\infty$ and a fixed floor $0<d<\sigma_g$, the same
tail bound with $p=3$ holds at every bandwidth for which the estimate is
defined, for every $c>\sigma_g/d$.
\end{corollary}

At $b\asymp\sqrt n$, a covariance bias of order $n^{-a/2}$ is multiplied
in the Gaussian cdf by a factor of order $|x|e^{-x^2/2}$ on the
logarithmic scale. The half-power envelope gives $a=1/2$, and the extra
individual-lag condition on the scores allows $a=\alpha$ when $\alpha<1$. With an arbitrary
bandwidth the floor alone bounds the tail of the ratio by a numerator tail.

\begin{corollary}[Feasible scores up to the square-root bandwidth]\label{u:lagthird}
Let $X_i$ be the stationary Bernoulli shift of this section and $h$ a
symmetric separately Lipschitz kernel with $\sigma_g^2>0$. At the moment order $v$ in each assertion suppose either
\begin{equation}
 \Theta_{1,v}(X)<\infty
 \qquad\text{or}\qquad
 \Th_{1/2,v}(X)<\infty\quad\text{and}\quad\Theta_{\alpha,v_0}(g)<\infty,
                                                                    \label{u:conditions}
\end{equation}
where $(\alpha,v_0)=(3/4,3)$ at $v=3$ and \eqref{lag:momentpower}
applies at $v>3$.
For either window, $b\to\infty$, $b\le C_0\sqrt n$ and any deterministic
floor $0<d_n\le c_1<\sigma_g$ eventually,
\[
 \sup_x\big|\Prob(T^U_{n,b}\le x)-G_{g,b}(x)\big|\le Cn^{-1/2}.
\]
For $d_n=d\in(0,\sigma_g)$ the bound at three moments improves to
$Cn^{-1/2}(1+|x|)^{-3}$ for every real $x$. The bound also holds against
$\Phi$ on $|x|\ge K\sqrt{\log(en)}$ for sufficiently large $K$, even when
the signed bias exceeds $O(n^{-1/2})$.

If \eqref{u:conditions} holds at $v=p>3$, use either floor of
Theorem~\ref{u:main}. The whole-line error is at most
$Cn^{-1/2}(1+|x|)^{-p}$. For every fixed $s,K>0$ it also satisfies
\[
 \big|\Prob(T^U_{n,b}\le x)-G_{g,b}(x)\big|
 \le \frac{C_{p,s,K}}{\sqrt n\,(1+|x|^s)},
 \qquad |x|\le K\sqrt{\log(en)} .
\]
For each whole-line bound and for the last bound on its stated range,
one may replace $G_{g,b}$ by $\Phi$ at the same rate precisely when
$|v_b-\sigma_g^2|=O(n^{-1/2})$.
At $b\asymp\sqrt n$, $\Theta_{1,2}(g)<\infty$ suffices for this bias
condition. It follows automatically from the first alternative in \eqref{u:conditions}.
\end{corollary}
Under the individual-lag assumption a distant innovation may have a
relatively large effect at one particular site. The empirical score
averages over observations, so the proof can sum those replacement
costs before bounding the change of a score. Equation~\eqref{lag:scorechange} gives this sum.

\paragraph{Sharpness.}
For $h(x,y)=x+y$ the canonical term vanishes, and \eqref{u:target} is
exactly the Studentized sum. Lemmas~\ref{r:paretomedian} and~\ref{r:medianinput}
therefore exclude a general root-$n$ rate with a moment below three or a
dependence exponent below one half. Both obstructions occur at $x=0$,
where a positive denominator preserves the sign. At a fixed moment $p_0<3$,
the tail examples in Sections~\ref{r:sharpweight} and~\ref{t:countersec}
also rule out a whole-line cubic weight. For a class of kernels containing $h(x,y)=x+y$, the same reduction
carries over the minimax lower bound $n^{-a/(1+a)}$ of
Proposition~\ref{g:minimax} under its unknown-mean assumption. The
moment thresholds $p_*(a)$ come from the comparison for the true scores.

\begin{proposition}[A necessary moment for a prescribed weight]\label{u:weightsharp}
Fix $p\ge3$. For $h(u,v)=\max(u,v)$ there is a stationary process with
$\sigma_g^2>0$ and $\Th_{a,q}<\infty$ for every $a\ge0$ and every
$1\le q<p$ such
that, for either window and every deterministic floor $d_n>0$,
\[
 \sup_x(1+|x|)^p\big|\Prob(T^U_{n,b}\le x)-\Phi(x)\big|=\infty
\]
at every fixed $n\ge3$ and every admissible $b$. The same conclusion holds
for any nondegenerate Gaussian target.
\end{proposition}
\begin{proof}
Let $Y=Z-\E Z$, where $\Prob(Z>t)=(e/t)^p\log t$ for $t\ge e$.
This tail decreases from one to zero, and $\E|Y|^q<\infty$ for every
$q<p$. At each time independently toss a fair coin.
On heads draw a fresh copy of $Y$, and on tails keep the preceding value.
Taking the value at the last head gives a stationary causal process.
A replacement $j$ steps back can affect $X_0$ only if the intervening
$j$ tosses were tails, so its $L^q$ cost is at most $2\|Y\|_q2^{-j/q}$.
For $g(u)=\E\max(u,Y)-\theta$, conditioning on whether a refresh occurs
gives $\Cov(g_0,g_j)=2^{-|j|}\Var(g(Y))$. The function $g$ is strictly
increasing on the interior of the support of $Y$. Thus
$\sigma_g^2=3\Var(g(Y))>0$.

With probability $2^{1-n}$ there is no refresh at times $2,\ldots,n$,
independently of $X_1$. Then $U_n=X_1$, every empirical score is zero,
and the estimated standard deviation is $d_n$. Hence
\[
 \Prob(T^U_{n,b}>x)\ge 2^{1-n}
       \Prob\bigl(Y>\theta+2d_nx/\sqrt n\bigr)
       \gtrsim_{n,d_n}x^{-p}\log x\qquad(x\to\infty).
\]
Multiplication by $x^p$ gives a divergent lower bound, even after
subtracting a Gaussian tail.
\end{proof}
The factor $2^{1-n}$ explains the scope of the example. Keeping the
weight $p$ rules out even finiteness of every smaller power moment as
a sufficient assumption for this nonlinear kernel. The example leaves
open whether a weak $p$th moment can suffice. The smallest moment giving
the uniform rate at a prescribed bandwidth is a separate question.

There is also a distinction between the moment of the projection and
that of the canonical kernel. In the same refresh process take a
symmetric refresh value $Y$ with
\[
 \Prob(|Y|>t)\asymp
 \frac{1}{t^3\log t\,(\log\log t)^2}\qquad(t\ge e^e).
\]
The third moment is finite since $\int_{e^e}^\infty
dt/[t\log t\,(\log\log t)^2]<\infty$. Multiplying the integrand by
$(\log t)^\epsilon$ makes it divergent for every $\epsilon>0$.
In particular no moment above three exists. Take
\[
 h(x,y)=\tanh x+\tanh y+\tfrac12\bigl(|x+y|-|x-y|\bigr).
\]
This kernel is separately $2$-Lipschitz. The last term is odd in
each argument, so it is canonical and $g(x)=\tanh x$. The refresh
calculation above gives $\gamma_j=2^{-|j|}\Var(g(Y))$. The bounded
score has summable replacement coefficients with every polynomial
weight at every finite moment order. Corollary~\ref{u:logthree}
therefore gives the cubic bound at $b\asymp\sqrt n$ against $\Phi$,
since both covariance biases are $O(2^{-b})$.

On the event of no refresh the canonical value is $|Y|$, all empirical
scores vanish, and $U_n=2\tanh Y+|Y|$. This event is independent of
the initial value and has probability $2^{1-n}$. At any fixed $n\ge3$
and positive deterministic floor, the upper tail of the statistic
is consequently at least $2^{1-n}\Prob(Y>2d_nx/\sqrt n)$ for $x>0$.
Every weight $(1+|x|)^s$ with $s>3$ gives infinite weighted distance
to the Gaussian law. Thus the cubic weight in Corollary~\ref{u:logthree}
can be the largest possible even when the true scores are bounded.
\paragraph{The Gini mean difference.}
Take $h(x,y)=|x-y|$ and $X_i=\varepsilon_i+\varepsilon_{i-1}$ with
i.i.d.\ symmetric innovations. The scores $g_i$ are one-dependent.
Conditioning on the shared innovation gives
$\gamma_1=\Var(\E[g_i\mid\varepsilon_i])\ge0$. In the two cases
below $X_0$ has unbounded support and $g(x)=|x|+O(1)$, by the triangle
inequality. Thus $\gamma_0>0$. Both windows give lag one full weight,
so $v_b=\sigma_g^2$ for every $b\ge1$.

For standard Gaussian innovations the $n-1$ adjacent pairs have mean
distance $2/\sqrt\pi$, whereas an independent pair has mean distance
$\theta=2\sqrt{2/\pi}$. Thus the numerator still has a finite-sample bias,
\[
 \E U_n-\theta=\frac{4(1-\sqrt2)}{n\sqrt\pi}.
\]
Now take innovations with $\Prob(|\varepsilon_0|>t)\asymp
t^{-3}(\log t)^{-4}$ as $t\to\infty$. The same bounds hold for $|X_0|$:
an upper bound is $2\Prob(|\varepsilon_0|>t/2)$ and a lower bound is
$\Prob(|\varepsilon_0|>2t)\Prob(|\varepsilon_{-1}|\le t)$.
Since $g(x)=|x|+O(1)$, the score has this tail too. Thus
\[
 \E|g_0|^3<\infty,\qquad
 \E\bigl[|g_0|^3\log^\mu(e+|g_0|)\bigr]=\infty
 \quad\text{for every }\mu\ge3.
\]
For the second assertion the tail integral dominates
$\int_e^\infty t^{-1}(\log t)^{\mu-4}\,dt$.
Corollary~\ref{u:logthree} with $b=\lceil\ell_n^{1/3}\rceil$ gives
the cubic bound \eqref{u:logroot} against $\Phi$ for this dependent
Gini statistic.

Every empirical score in \eqref{u:feasible} uses the whole sample. Even for
independent observations this can change the estimated variance by order
$n^{-1/2}$. Appendix~\ref{u:rankcheck} gives the exact limiting variance in
a three-point example.

\section{A causal process with summable lag coefficients}\label{causal}
For a causal representation one can formulate a result directly in terms of
the effect of changing one innovation at each lag. This is useful, for instance,
when the large coefficients are at isolated lags. Suppose throughout this
section that \(X_i=g(\varepsilon_i,\varepsilon_{i-1},\ldots)\), with the
same \(g\) at every \(i\). If $X_j'$ replaces $\varepsilon_0$ by an
independent copy, the fixed-lag coefficients in \eqref{normdef} reduce
to $\delta_{j,p}=\|X_j-X_j'\|_p$ for $j\ge0$. Write
$\Delta_{m,p}=\sum_{j\ge m}\delta_{j,p}$ for their tail sum.
The next corollary gives a convenient bandwidth choice when the covariances
have a finite weighted sum. We will also use this range for the moving-window
estimates in Section~\ref{pr:causal}.

\begin{corollary}[Two-scale estimate under lagwise summability]\label{lagwise}
Suppose \(p\ge6\), \(a>1+1/p\), \(\Theta_{a,p}<\infty\) and
\(\sigma^2>0\). If \(b\asymp n^\beta\) with \(0<\beta<p/(2p+2)\), then
for \eqref{defT} and \(0<d_n\le c_1<\sigma\) eventually,
\[
 \sup_x|F_n(x)-G_b(x)|\le C n^{-1/2}.
\]
If \(\sum_{h\ge1}h^\nu|\gamma_h|<\infty\) and \(\beta\nu\ge1/2\),
then the same bound holds with \(\Phi\) in place of \(G_b\).
In particular, at \(p=6\) any \(\theta>7/6\) suffices in the single
condition \(\Theta_{\theta,6}<\infty\), with \(b\asymp n^{1/(2\theta)}\).
\end{corollary}
\begin{proof}
We have $\Theta_{1,3}\le\Theta_{a,p}$ and $\beta<1/2$, so
Theorem~\ref{m:main} gives the comparison with $G_b$. The two-scale bias is
an average of covariance tails. Hence \eqref{m:bias} gives
\[
 |\sigma^2-v_b|\le\frac1b\sum_{r=b}^{2b-1}\sum_{|h|>r}|\gamma_h|
        \le b^{-\nu}\sum_{|h|>b}|h|^\nu|\gamma_h|.
\]
If $\beta\nu\ge1/2$, Corollary~\ref{m:pivotaliff} applies. At $p=6$,
the weighted covariance bound \eqref{r:gammasum} with $\nu=\theta$
applies because $\Theta_{\theta,2}\le\Theta_{\theta,6}$. The choice $\beta=1/(2\theta)$
then satisfies $\beta<3/7$.
\end{proof}

To see the effect of a larger bias, take the Gaussian process in
\eqref{r:gauss} with coefficients $(1+j)^{-1-\tau}$, $\tau>a$.
Then $\Theta_{a,p}<\infty$, and the rectangular and two-scale biases both
have order $b^{-\tau}$.
Whenever $\beta\tau<1/2$ in the stated bandwidth range, the error at
one has order $n^{-\beta\tau}$.

The two dependence sums can also differ for sparse coefficients.
Let $X_i=\sum_{j\ge0}c_j\varepsilon_{i-j}$ with independent,
identically distributed, centered, bounded innovations of positive variance.
Set $c_0=1$, $c_{2^k}=2^{-5k/4}/k^2$ for $k\ge1$, and $c_j=0$ at the
other lags. A replacement at lag $j$ costs
$|c_j|\,\|\varepsilon_0-\varepsilon'_0\|_6$. Thus
\[
 \sum_{j\ge1}j^{5/4}|c_j|=\sum_{k\ge1}k^{-2}<\infty,\qquad
 \sum_{j\ge1}j^{3/4}\sup_{\ell\ge j}|c_\ell|
   \ge c\sum_{k\ge1}2^{k/2}/k^2=\infty .
\]
The long-run variance is positive, since the nonzero coefficients have
the same sign. Corollary~\ref{lagwise} therefore gives the pivotal rate
$n^{-1/2}$ at $b\asymp n^{2/5}$. The same choice works for the dense
sequence $c_j=(j+1)^{-9/4}\{\log(j+2)\}^{-2}$, $j\ge1$. In this case
$\Theta_{5/4,6}<\infty$ while $\Theta_{\theta,6}=\infty$ for every
$\theta>5/4$.

\subsection{A maximal inequality for weighted sums}\label{res:maximal}

The individual lag coefficients also give a maximal inequality for
deterministic weights. Lemma~\ref{causconc} uses it to control the sums
inside the moving windows.

Wu and Wu~\cite[Theorem 2]{wuwu} give a probability bound for weighted
terminal sums. For unit weights see also Zhang and Wu~\cite{zhangwu}.
For the blocking argument see Liu, Xiao and Wu~\cite[Section 3]{liuxiao}
and its dyadic form in Jirak~\cite[proof of Lemma A.1, (A.5)--(A.7)]{jirak}.
Here we retain the positions of the weights and add the contributions
from the individual lags. Let \(u=(u_1,\ldots,u_N)\)
be deterministic, \(q>2\), and \(\beta_q=1/2-1/q\). For each \(k\ge0\)
partition \(\{1,\ldots,N\}\) into consecutive intervals \(\mathcal I_k\)
of length \(k+1\), shortening the last. Set
\[
 A_q(u)=\sum_{k\ge0}\delta_{k,q}
       \biggl(\sum_{J\in\mathcal I_k}\|u_J\|_2^q\biggr)^{1/q},
 \qquad B_2(u)=\|u\|_2\sum_{k\ge0}\delta_{k,2}.
\]
\begin{lemma}[Weighted maximal Fuk--Nagaev bound]\label{causmax}
If \(X_i\) is centered, causal and stationary, and
\(\sum_{k\ge0}\delta_{k,q}<\infty\), then for every \(z>0\),
\[
 \Prob\biggl(\max_{1\le t\le N}\Big|\sum_{i=1}^t u_i X_i\Big|\ge z\biggr)
  \le C_q\bigl(A_q(u)/z\bigr)^q+
              C_q\exp\bigl(-c_q z^2/B_2(u)^2\bigr).
\]
A term with zero scale is taken to be zero. In particular
\(A_q(u)\le\sum_k\delta_{k,q}
              \min\{\|u\|_2,(k+1)^{\beta_q}\|u\|_q\}\).
\end{lemma}

For polynomially decreasing lag tails the scale $A_q(u)$ has the
following explicit bound.

\begin{corollary}[Polynomial decay of the lag tail]\label{lagtail}
Let \(D_{q,\alpha}=\sup_{j\ge0}(j+1)^\alpha\Delta_{j,q}<\infty\).
For \(u\ne0\) write \(m=(\|u\|_2/\|u\|_q)^{1/\beta_q}\). Then
\[
 A_q(u)\le C_{q,\alpha}D_{q,\alpha}\|u\|_q
 \begin{cases}
  1,&\alpha>\beta_q,\\
  1+\log m,&\alpha=\beta_q,\\
  m^{\beta_q-\alpha},&0<\alpha<\beta_q .
 \end{cases}
\]
\end{corollary}

For unit weights, the power in the last case is necessary.

\begin{proposition}[Sharpness below the critical exponent]\label{caus:sharpmax}
For unit weights, \(q>2\) and \(0<\alpha<\beta_q\), a uniform bound
with polynomial term \(C F_N N D_{q,\alpha}^q z^{-q}\) and Gaussian
term \(C\exp(-c z^2/(N\Delta_{0,2}^2))\) requires
\(F_N\ge c_0 N^{q(\beta_q-\alpha)}\).
\end{proposition}

Appendix~\ref{causapp} proves the maximal inequality and its sharpness.

\section{A lower bound for every data-based denominator}\label{gausslower}

The examples in Section~\ref{res:windows} compare specific estimates on
a fixed process. For an entire dependence class, could a different
variance estimate give a faster rate? We allow the denominator to depend
on the full sample in any measurable way.

Fix $1/2\le a<1$, $p\ge3$ finite, and let $\mathcal P_{a,p}(M)$ consist of centered, strictly stationary processes with $\Th_{a,p}\le M$ and $\sigma^2\ge1$. Observe $Y_i=\mu+X_i$. A measurable $D_n\colon\R^n\to[0,\infty)$ may use all observations. Put
\[
 T_{n,D}(\mu)=\frac{\sum_{i=1}^n(Y_i-\mu)}{\sqrt n\,D_n(Y)}
\]
when $D_n(Y)>0$ and set $T_{n,D}(\mu)=0$ otherwise. We write $d_{\rm K}(U,Z)=\sup_x|\Prob(U\le x)-\Phi(x)|$.

\begin{proposition}[Minimax lower bound]\label{g:minimax}
For some finite $M=M(a,p)$ and $c=c(a,p)>0$, for all sufficiently large $n$,
\begin{equation}
\inf_{D_n}\ \sup_{\substack{P\in\mathcal P_{a,p}(M)\\|\mu|\le1}}
      d_{\rm K}(T_{n,D}(\mu),Z)\ \ge\ c\, n^{-a/(1+a)} .\label{g:rate}
\end{equation}
For translation-invariant denominators the same lower bound holds with $\mu=0$. The supremum can be restricted to Gaussian moving averages. For $p\ge6(1+2a)/(3+2a)$, Theorem~\ref{t:balanced} matches this class rate.
\end{proposition}

Cai, Lu and Zhang~\cite[Proposition 2.4]{clz} show that for every sequence
of denominators there is a single Gaussian process and a mean for which the
error, multiplied by $\sqrt n$, is unbounded along a subsequence. In
Proposition~\ref{g:minimax} the law in the supremum may vary with $n$.
This change of quantifiers permits an explicit polynomial lower bound.

To verify that the upper bound is uniform over this same class, take the
two-scale estimate with $b=\lfloor n^{1/(1+a)}\rfloor$ and the fixed
standard-deviation floor $1/2$. Centering removes the unknown mean. On
$\mathcal P_{a,p}(M)$ the covariance convolution bound in
Lemma~\ref{r:variances} gives
\[
 1\le\sigma^2\le C M^2,\qquad
 |\Delta_b|\le b^{-a}\sum_{h\in\Z}|h|^a|\gamma_h|
              \le C M^2 b^{-a}.
\]
The constants in Theorem~\ref{t:balanced} are consequently uniform on
the class. For $p\ge p_*(a)$ this proves the matching upper bound,
with one bandwidth and one floor for all $P$ and $\mu$.

Section~\ref{pr:minimax} proves the lower bound by comparing two
Gaussian moving averages.

\clearpage
\part*{Proofs}
\addcontentsline{toc}{part}{Proofs}

\section{Proofs of the uniform and nonuniform normal bounds}\label{pr:main}

We first prove Theorems~\ref{m:main} and~\ref{mainweighted} under the
simpler sufficient assumption $\Th_{3/4,v}<\infty$, at $v=3$ or $v=p$.
This gives the cell and crossing estimates that will also be used
under \eqref{m:conditions}. Section~\ref{lag:proof} proves the two
alternatives by averaging over sites. The change of Gaussian scale is
the same in all cases.

Here is the difficulty in the upper bound. When \(b\asymp\sqrt n\) the
off-diagonal part of the variance estimate can fluctuate by
\(\sqrt{b/n}\asymp n^{-1/4}\). Its first-order contribution must therefore
be retained. A diagonal term \(X_i^2\), on the other hand, may have only
\(3/2\) moments. We separate the products before taking moments, average
those with disjoint innovation windows, and truncate the others.
After linearization we square only the part that was retained. This is
the reason for the decomposition in Section~\ref{m:split}.

We use Jirak's linearization and his grouping of lag products in the
Fuk--Nagaev argument~\cite[(4.16) and the proof following (4.30)]{jems}.
For ordinary sums we use his dyadic window decomposition and concentration
estimate~\cite[Lemmas 6.1 and 7.1, Section 9]{jirak}. Random-interval
concentration bounds for nonlinear statistics also occur in Chen and
Shao~\cite[Theorem 2.1]{chenshao}.

Cai, Lu and Zhang~\cite[construction preceding Proposition 3.1]{clz}
truncate the dyadic increments of each observation at a height that depends
on the radius. Section~\ref{m:trunc} applies this idea to products whose
innovation windows overlap. A second difference concerns the denominator.
In the proof of their Proposition 3.2, equation (4.31) writes the Bartlett
quadratic form as $Q=n^{-1}\|A^{1/2}Y\|_2^2$. The matrices in
\eqref{defR}--\eqref{defT} can be indefinite. Section~\ref{returnratio}
therefore expands the square root around the positive number $\E V^0$
and estimates the probability of a small denominator separately.
The proof of the lower bound in Section~\ref{pr:minimax} adapts the likelihood
comparison and the two cdf thresholds from the proof of their Proposition 2.4.

\subsection{Products with disjoint innovation windows}\label{m:split}
Write the quadratic form before demeaning as $V^0=n^{-1}X^{\mathsf T}AX$. For the rectangle $A_{st}=\1_{\{|s-t|\le b\}}$. For the complete windows $A_{st}$ is $1/b$ times the difference between the numbers of windows of lengths $2b$ and $b$ containing $s,t$. Both matrices are symmetric, have entries bounded by a constant and vanish for $|s-t|>2b$.

Put $\mu=\E V^0$ and $h=n^{-1/2}$. Counting pairs gives $|\mu-v_b|\le Cb/n$. For the rectangle the difference is $-n^{-1}\sum_{|j|\le b}|j|\gamma_j$. For the second estimator, each stationary length-$L$ square has mean bounded after division by $L$, and its multiplier $(n-L+1)/n$ differs from one by $O(b/n)$. Thus $\mu\to\sigma^2$. In this proof write $\mathring Z_{i,j}=Z_{i,j}-\E Z_{i,j}$.

Take $u=3$ for \eqref{m:uniform}. For \eqref{m:weightedG} take $u=3+\epsilon\le\min(p,13/4)$ with $\epsilon>0$. Put $r=u/2$. For dyadic $j=1,2,4,\ldots$ let $V^+_{s,j}=\E(X_s\mid\F_{[s-2j+1,s+2j-1]})$, $V^-_{s,j}=V^+_{s,j/2}$ if $j\ge2$ and $V^-_{s,1}=0$. Define
\[
 D_{s,j}=V^+_{s,j}-V^-_{s,j},\quad d_j=\sup_s\|D_{s,j}\|_u,\quad
 a_j=C\sqrt{\min(j,b)}\,d_j .
\]
The numbers $d_j$ measure the changes when the radius of a window doubles. The constant in $a_j$ is fixed large enough for the product bound below. Revealing the added innovation coordinates gives $d_j\le C\sqrt j\,\eta_{j,u}$ for $j\ge2$. Monotonicity and a sum over $j/2\le l<j$ give $\sum_{j\ {\rm dyadic}} j^{3/4}\sqrt j\,d_j\le C\Th_{3/4,u}$, with constants allowed to depend on the norm. In particular
\begin{equation}
 \sum_j j^s a_j\le C b^{(s-3/4)_+},\qquad 0\le s\le5/4 .       \label{m:scales}
\end{equation}
For $s>3/4$, use $j^{s-3/4}\min(1,\sqrt{b/j})\le b^{s-3/4}$. All sums indexed by a scale $j$ below are dyadic.

The product $X_sX_t$ is the $L^r$ sum, over $j$, of
\[
 D_{s,j}V^+_{t,j}+V^-_{s,j}D_{t,j}.
\]
If $|s-t|>8j$ the two factors have disjoint innovation windows. For these products we use block averaging as in Jirak's Fuk--Nagaev argument~\cite[proof following (4.30)]{jems}. Partition $I$ into consecutive blocks of lengths between $b$ and $2b$ by adjoining any short last block to its predecessor.

For $i$ in block $B$ let $F_i$ be $|B|^{-1}$ times the sum over $s\in B,t\in I$ of the disjoint-window terms with coefficient $A_{st}$, summed over all scales. They are centered. For the other products, assign each term to the site of its increment. Symmetry of $A$ gives the exact identity
\begin{align}
 Z_{i,j}&=D_{i,j}\sum_{\substack{t\in I\\|t-i|\le8j}}
       A_{it}(V^+_{t,j}+V^-_{t,j}),\qquad
 \|Z_{i,j}\|_r\le a_j,\quad Z_{i,j}\in\F_{[i-10j,i+10j]},\nonumber\\
 V^0-\mu&= n^{-1}\sum_{i\in I}F_i+
                n^{-1}\sum_{i\in I}\sum_j \mathring Z_{i,j} .         \label{m:exact}
\end{align}
The partner sum in $Z_{i,j}$ has $L^u$ norm $O(\sqrt{\min(j,b)})$ by the weighted-sum inequality of Lemma~\ref{m:ordinary}. All diagonal terms belong to this part at every scale. Their sum at site $i$ is $A_{ii}\sum_jD_{i,j}(V^+_{i,j}+V^-_{i,j})=A_{ii}X_i^2$ in $L^r$. This assignment gives each product a local window of length $O(j)$ even though the estimator has bandwidth $b$.

\begin{lemma}[Bounds for the separated products]\label{m:far}
For any interval $J\subset I$, $\|\sum_{i\in J}F_i\|_u\le C\sqrt{|J|b}$ and $|\Cov(S_J,\sum_{i\in J}F_i)|\le C|J|$. Also $\|F_i\|_u\le C$ and its one-coordinate replacement costs at most $C/\sqrt b$, with zero cost past distance $C b$. For $k\le b$, the normalized sum over a cell of $k$ sites, including any prefix divided by $\sqrt k$, has a half-power dependence norm on innovation cells bounded by $Cb/\sqrt k$.
\end{lemma}
\begin{proof}
\emph{The cost of replacing one innovation.}
Let $\rho(m)=C(1+|m|)^{-3/2}$. Monotonicity and the dependence sum with weight $\sqrt j$ bound the cost of changing $V^\pm_{s,j}$ at site $l$ by $\rho(s-l)$. For the increment $D_{s,j}$ we can also use its norm or its support. Thus a majorant for its change is
\[
 e_j(s-l)=C\min\{(1+|s-l|)^{-3/2},j^{-1}\}
                 \1_{\{|s-l|\le2j\}},\qquad \|e_j\|_1\le Cj^{-1/3}.
\]
The last bound follows by splitting the sum at $j^{2/3}$. Fix a changed factor at $s$. All its partners with $|s-t|>8j$ are functions of innovations outside its window, hence independent of the changed factor and its resampled copy. If the changed factor is $D_{s,j}$, its partners have weighted-sum $u$-norm at most $C\sqrt b$.

If the changed factor is $V^\pm_{s,j}$, its increment partners have weighted-sum $u$-norm at most $C\sqrt b\,\|e_j\|_1$. These follow from Lemma~\ref{m:ordinary} since at most $4b+1$ bounded coefficients are involved. Independence allows us to multiply the two $u$-norms. Sum over the changed positions in either orientation of the telescoping product. For $i$ in block $B$ this gives
\[
 \|\Delta_l F_i\|_u
 \le \frac{C\sqrt b}{|B|}\sum_j
       \big(\|e_j\|_1+\|\rho\|_1\|e_j\|_1\big)
 \le C b^{-1/2}.
\]
The change vanishes outside $|l-i|\le Cb$ because a separated pair has $8j<|s-t|\le2b$. The resulting one-site majorant has $\ell^2$ norm $O(1)$ and $\ell^1$ norm $O(\sqrt b)$. The martingale square-sum bound for one variable gives $\|F_i\|_u\le C$. Applying the weighted-sum bound to the indicator of $J$ gives $\|\sum_{i\in J}F_i\|_u\le C\sqrt{|J|b}$.

For a cell of $k\le b$ source innovations, square summation over the source sites, followed by summation over the target cell and division by $\sqrt k$, costs $C k/\sqrt b$. Summing this bound with weight $\sqrt l$ up to $l=O(b/k)$ gives $Cb/\sqrt k$, also for a prefix.

\emph{The mixed covariance, including two partially covered blocks.}
Let $B(s)$ denote the block containing $s$. For the particular interval $J$ define
\[
 \alpha_s=\frac{|J\cap B(s)|}{|B(s)|},\qquad
 \alpha_i^*=\max_{t\in I:\,|t-i|\le2b}\alpha_t .
\]
The two sums of weights satisfy \[ \sum_s\alpha_s=|J|,\qquad \sum_i\alpha_i^*\le5|J|. \] Indeed a block of length $|B|\ge b$ contributes its coefficient at most $|B|+4b\le5|B|$ times to the latter sum when maxima are bounded by sums. Set $Q_\alpha=\sum_{s,t}\alpha_s A_{st}X_sX_t$. To bound $\E(S_JQ_\alpha)$ telescope each triple $X_vX_sX_t$, $v\in J$.

At every scale the three terms have respectively the increment at $v,s,t$, with the other factors equal to $V^+$ or $V^-$. In a nonzero expectation both other sites must be within $8j$ of the increment site. Otherwise the three windows have a disconnected singleton, which is centered and independent of the other factors. We may therefore restrict both partner indices to that interval.

For an increment at $v$, the weighted quadratic sum of the two partners has $L^{3/2}$ norm at most $Cj$ by Lemma~\ref{r:bandlemma}, including the row multiplier $\alpha_s$. For an increment at $s$, the $v$-sum and the $t$-sum factor for fixed $s$, and each has third norm at most $C\sqrt j$. The coefficient $\alpha_s$ remains outside. For an increment at $t$, the two sums again factor, now with third norms $C\sqrt j$ and $C\alpha_t^*\sqrt j$. H\"older and the two identities for the block weights give
\[
 |\E(S_JQ_\alpha)|\le C\sum_j j d_j
        \Bigl(|J|+\sum_s\alpha_s+\sum_t\alpha_t^*\Bigr)
 \le C|J| .
\]
Convergence of the series follows from the dyadic bound preceding \eqref{m:scales}.

To pass from $Q_\alpha$ to $\sum_{i\in J}F_i$, subtract the overlapping products. At site $i$ and scale $j$ their contribution is exactly
\[
 D_{i,j}\sum_{t:\,|t-i|\le8j} A_{it}
                  \big(\alpha_i V^+_{t,j}+\alpha_t V^-_{t,j}\big).
\]
Its $L^{3/2}$ norm is at most $C(\alpha_i+\alpha_i^*) a_j$. It uses only the window $[i-10j,i+10j]$. Replacing one innovation changes $S_J$ by at most $C$ in $L^3$, so its conditional projection onto this window has third norm $C\sqrt j$. The absolute covariance of all the subtracted terms is therefore at most $C|J|\sum_j\sqrt j\,a_j\le C|J|$. This proves the covariance bound for every $J$, including $|J|<b$.
\end{proof}

\subsection{The local quadratic terms at three moments}\label{m:trunc}
Cai, Lu and Zhang~\cite[construction preceding Proposition 3.1]{clz} clip the
dyadic increment of each observation at radius $j$ at height $\sqrt n/j$.
They reconstruct both the numerator and the Bartlett denominator from the
clipped observations. Here we retain the original $S_n$. We truncate the
local products $Z_{i,j}$ in \eqref{m:exact}, since the diagonal belongs to this
part and a third moment of $X_i$ gives only a $3/2$ moment of $X_i^2$.

Fix a threshold $x$. Until the tail argument, assume $|x|\le K\sqrt{\log(en)}$, with $K$ fixed. Write $y=1+|x|$. For a product of overlapping terms we can guarantee only an $r$th moment, where $r=u/2$. Here is how the third moment determines the clipping height. If
$\|Z_{i,j}\|_{3/2}\le a_j$, its truncation at height $H$ has third norm
at most $(a_jH)^{1/2}$. Its window has length $O(j)$, so weighting the
one-site changes by the square root of the distance costs $O(j^{3/2})$.
The linearization multiplies this cost by at most $Cy/\sqrt n$. The choice
\[
  \frac{y}{\sqrt n}\,j^{3/2}(a_j H_j)^{1/2}=j^{3/4}a_j
\]
makes the total cost summable by \eqref{m:scales}. When $u>3$, the
extra moment absorbs powers of $y$ on the range considered here. We use
\[
 j_*=n/10^6,\qquad
 w=\begin{cases}y^{-2},&u=3,\\1,&u>3,\end{cases}
 \qquad H_j=nw\,a_j j^{-3/2}.
\]
For fixed $n,b,x$ the heights $H_j$ are deterministic. This ensures that clipping preserves each innovation window. Omit zero summands. Put $[z]_H=\max(-H,\min(z,H))$ and, for $j\le j_*$, set
\[
 K_{i,j}=[Z_{i,j}]_{H_j}-\E\big([Z_{i,j}]_{H_j}\big),\quad
 L_{i,j}=\mathring Z_{i,j}-K_{i,j},\quad
 K_i=\sum_{j\le j_*}K_{i,j},\quad P_i=F_i+K_i .
\]
For any interval $B$, let $D_B=n^{-1}\sum_{i\in B,\,j\le j_*}L_{i,j}$. The cutoff $j_*$ allows $D_B$ to be tested on a distant interval. The bound on $\sum_j j^{5/4}d_j$ controls the omitted scales. For $D_>=n^{-1}\sum_{i\in I,\,j>j_*}\mathring Z_{i,j}$,
\begin{equation}
 \|D_>\|_r\le C\sqrt b\sum_{j>j_*}d_j\le C\sqrt b\,n^{-5/4}\le Cn^{-1}.
                                                               \label{m:bigscale}
\end{equation}
All these operations are on the proof variables. Identity \eqref{m:exact} retains the raw products in the statistic.

\begin{lemma}[Cost of clipping the local products]\label{m:clip}
Use $q=3$ if $u=3$, and $q=(u+3)/2$ if $u>3$. The dependence norm of the centered row $(K_i)$, using the supremum of its one-site norms in place of $\|X_0\|_q$, satisfies
\begin{equation}
 \Th_{1/2,q}(K)\le
 \begin{cases}
 C\sqrt n/y,&u=3,\\
 Cn^{1/2-\delta_1},&u>3,\quad\delta_1=(r/q-1/2)/4>0 .
 \end{cases}                                                    \label{m:clipdep}
\end{equation}
For any interval $B\subset I$,
\begin{align}
 \|D_B\|_r+n^{-1}\Big\|\sum_{i\in B}K_i\Big\|_r
 &\le Cn^{-1}|B|^{1/r},                                      \label{m:smallraw}\\
 \E|D_B|&\le
 \begin{cases}C h y,&u=3,\\ C h n^{-\delta_2},&u>3,\quad
                  \delta_2=(r-3/2)/4>0 .\end{cases}           \label{m:discardmean}
\end{align}
For $2\le s\le3$,
\begin{equation}
 \Big\|\sum_{i\in B}K_i\Big\|_s\le
 C_s\Bigl\{\sqrt{|B|}(nw)^{1-r/2}
           + |B|^{1/s}(nw)^{1-r/s}\Bigr\}.                  \label{m:clipvar}
\end{equation}
Also $|\Cov(S_B,\sum_{i\in B}K_i)|\le C |B|$.
\end{lemma}
\begin{proof}
Clipping a variable of $r$-norm at most $a_j$ gives, for $s\ge r$,
\[
 \|K_{i,j}\|_s\le 2(nw)^{1-r/s}a_j j^{-\frac32(1-r/s)},\qquad
 \E|L_{i,j}|\le 2(nw)^{1-r}a_j j^{\frac32(r-1)} .
\]
Both centered parts have $r$-norm at most $2a_j$. In the dependence sum with weight $\sqrt j$ each $K_{i,j}$ costs at most $Cj^{3/2}\sup_i\|K_{i,j}\|_q$, since a change outside its window has zero effect. Write $\theta=r/q$. Summing gives $C(nw)^{1-\theta}\sum_j a_j j^{3\theta/2}$. At $u=3$, $\theta=1/2$, and the scale exponent is exactly $3/4$. For $u>3$ we have $\theta>1/2$ and $w=1$. The powers of $n$ on substituting $b\le C\sqrt n$ in \eqref{m:scales} are
\begin{align*}
  1-\theta+\tfrac12(3\theta/2-3/4)
     &=\tfrac12-\tfrac14(\theta-\tfrac12)
       &&\text{for }\Th_{1/2,q}(K),\\
  1-r+\tfrac12\big(3(r-1)/2-3/4\big)
     &=-\tfrac12-\tfrac14(r-\tfrac32)
       &&\text{for }\E|D_B|.
\end{align*}
At $u=3$, $(nw)^{1-r}=h y$, and $\sum_j j^{3/4}a_j\le C$. This proves \eqref{m:clipdep} and \eqref{m:discardmean} also at equality.

At each scale split the sites into $20j+1$ residue classes. Within each class the centered terms are independent. The moment inequality for $1<r\le2$, followed by summation over classes, gives $C|B|^{1/r} j^{1-1/r}a_j$. Its sum over $j$ is finite by \eqref{m:scales}, giving \eqref{m:smallraw}. For $s\ge2$ Rosenthal's inequality in each class gives two terms. Summation over classes contributes respectively $\sqrt{|B|j}$ times the largest second norm and $|B|^{1/s}j^{1-1/s}$ times the largest $s$-norm. The remaining scale weights multiplying $a_j$ are
\[
   j^{-1+3r/4},\qquad j^{-1/2+(3r/2-1)/s}.
\]
Both exponents are below $3/4$ for the stated $u,s$. This proves \eqref{m:clipvar}. Finally, $\|\E(S_B\mid\F_{[i-10j,i+10j]})\|_{r/(r-1)}\le C\sqrt j$ by the projection inequality in Lemma~\ref{m:ordinary}. Centering, conditioning and summing $C\sqrt j\,a_j$ prove the covariance estimate.
\end{proof}

At $u=3$, \eqref{m:discardmean} alone would give $y\E|D_B|=O(hy^2)$ in the comparison. To remove both powers of $y$, we use the innovation window of each discarded product.

\begin{lemma}[Local loss on a large numerator event]\label{m:local}
Let $C$ be an interval of at most $n$ original sites and $U_C^X=\E(S_C\mid\F_C)$. For $|x|\ge1$, put $\mathcal A=\{|U_C^X|\ge c_0 |x|\sqrt n\}$ with fixed $c_0>0$. At $u=3$,
\[
          y\,\E\big[\1_{\mathcal A}|D_B|\big]\le C h .
\]
This holds whether or not $B$ meets $C$. For $|x|<1$ it also holds with $\mathcal A$ equal to the full space.
\end{lemma}
\begin{proof}
Fix $(i,j)$ and write $D=[i-10j,i+10j]$. Average the innovations in this window out of the numerator projection, putting $U^{\rm out}=\E(U_C^X\mid\F_{D^c})$. It is independent of $L_{i,j}$. Its third norm is at most $C\sqrt n$. Replacing one innovation changes $U_C^X$ by at most $C$ in $L^3$, since the changes of the original summands have a summable envelope.

Square summation over $D$ gives $\|U_C^X-U^{\rm out}\|_3\le C\sqrt j$. On $\mathcal A$ one of these two variables has absolute value at least $c_0|x|\sqrt n/2$. Markov's inequality and independence handle the first. For the other use $\1_{\{|V|\ge t\}}\le |V|/t$ and H\"older's inequality at exponents $3/2$ and $3$. Thus
\[
 y\,\E[\1_{\mathcal A}|L_{i,j}|]\le
 C y^{-2}\E|L_{i,j}|+C a_j\sqrt{j/n}.
\]
At this endpoint $\E|L_{i,j}|\le C h y\,a_j j^{3/4}$. Summing the display gives explicitly
\[
 y\,\E[\1_{\mathcal A}|D_B|]
 \le \frac{C|B|}{n\sqrt n}
      \Bigl\{y^{-1}\sum_j j^{3/4}a_j+\sum_j j^{1/2}a_j\Bigr\}
 \le Ch .
\]
The two sums converge by \eqref{m:scales}. For bounded $y$ use \eqref{m:discardmean} directly.
\end{proof}

The estimate just proved loses the cubic weight when the same window produces a large numerator.
With $V=U_C^X-U^{\rm out}$ and threshold proportional to $y\sqrt n$,
the contribution from the same window is bounded by
\[
  y\,\E\bigl[|L_{i,j}|\mathbf1_{\{|V|\ge c y\sqrt n\}}\bigr]
    \le \frac{1}{c\sqrt n}\|L_{i,j}\|_{3/2}\|V\|_3 .
\]
The exponents $3/2$ and $3$ are conjugate. The factor $y$ cancels, leaving
a bound uniform in $x$. Lemma~\ref{cubic3:erase} estimates the probability
of a large local numerator before conditioning, which recovers the cubic weight.

At dependence exponent $1/2$ the dyadic estimate used in \eqref{m:scales} gives $\sum_j j d_j\le C$. The particular quantity needed in Lemma~\ref{m:clip} at $u=3$ then admits only the bound
\[
 \sum_j j^{3/4}a_j
 \le C\sum_j j d_j\,j^{-1/4}\sqrt{\min(j,b)}
 \le C b^{1/4}\sum_j j d_j .
\]
This estimate can grow with the bandwidth. Section~\ref{ex:lagdependence} illustrates how the signed covariance bias can remain small under weaker dependence.

\subsection{Normal approximation to the linearized sum}
Subtracting the sample mean adds the block terms $E_{BC}$ in \eqref{m:meancor}.
Thus for any partition into intervals,
\[
 \widehat V-\mu=n^{-1}\sum_{i\in I}P_i+\sum_B D_B+D_>+\sum_{B,C}E_{BC} .
\]
All three window matrices have row sums of order at most $b$ in absolute
value. Lemma~\ref{center:lemma} and the weighted-sum bound therefore give
$\|E_{BC}\|_r\le Cb/n$. For fixed $c_1<c<\sigma$ we also have
\begin{equation}
  \Prob(\widehat V<c^2)\le C\{ n^{-u/4}+n^{1-r}+(b/n)^r\}.
                                                                  \label{m:low}
\end{equation}
Indeed, $\mu-c^2$ is bounded below for large $n$. The separated part of \eqref{m:exact} divided by $n$ has $u$-norm $O(\sqrt{b/n})$. Apply the residue-class estimate in the proof of \eqref{m:smallraw} to \emph{all} the centered $Z_{i,j}$ for the overlapping part, and use \eqref{m:meancor} with $B=C=I$. Markov's inequality proves \eqref{m:low}.

The linear term in $x\sqrt{\widehat V}$ suggests using
\[
 Y_i=X_i-\frac{xP_i}{2\sqrt{n\mu}},\qquad
 k=\lceil y^4\rceil,\quad M=\lfloor n/k\rfloor,\quad n_0=kM,\quad
 e=\sqrt{k/n}\asymp h y^2 .
\]
Form consecutive cells $C_\ell$ of $k$ original sites, $Y^\#_\ell=k^{-1/2}\sum_{i\in C_\ell}Y_i$, and let $W_c=e\sum_{\ell=1}^M Y^\#_\ell$. Grouping into cells makes the dependence of the separated lag terms small enough at a moving threshold. The incomplete last cell contributes $eV_*$, where $V_*=k^{-1/2}\sum_{n_0<i\le n}Y_i$ (zero for an empty cell). For the last prefix we use the same divisor $\sqrt k$. Values of $F_i,K_i$ beyond the sample are set equal to zero.

\begin{lemma}[The cell sum]\label{m:cell}
The half-power $q$-dependence norm of the cell row, also for the row of prefixes of any one length with the same divisor $\sqrt k$, is bounded uniformly. For $m$ consecutive complete cells $J$,
\[
 \Bigl|\Var\Big(\sum_{\ell\in J}Y^\#_\ell\Big)-m\sigma^2\Bigr|
              \le C\sqrt m .
\]
On the central range $|x|\le K\sqrt{\log(en)}$ this gives
\begin{equation}
 |\Prob(W_c\le x\sqrt\mu)-G_b(x)|\le
 \begin{cases}
 Ch,&u=3,\\
 C_{t,K}h y^{-t}\quad\text{for every fixed }t>0,&u>3 .
 \end{cases}                                                     \label{m:linapprox}
\end{equation}
\end{lemma}
\begin{proof}
Regrouping preserves a bounded half-power norm. At cell distances $l\ge3$, square-sum the changes over the $k$ source innovations and sum over at most $k$ target sites, with divisor $\sqrt k$. The resulting replacement bound is \[ Ck\,\eta_{\lfloor kl/3\rfloor,q}. \] For $k\ge3$, charge $k\sqrt l\,\eta_{\lfloor kl/3\rfloor,q}$ to the sum of $\sqrt m\,\eta_{m,q}$ over the disjoint sets $\lfloor k(l-1)/3\rfloor<m\le\lfloor kl/3\rfloor$.

Each set has at least $k/6$ indices of order $kl$. For $k=1,2$ each original index is used at most three times. The first two cell distances are bounded by the moment of a normalized weighted sum. Apply this estimate to $X$ and to $|x|K/\sqrt n$ using \eqref{m:clipdep}.

For $F$, Lemma~\ref{m:far} costs $C y b/\sqrt{nk}$ if $k\le b$. If $k>b$, only $O(1)$ cell distances contribute and the normalized moment costs $C\sqrt b$ before multiplication by $y/\sqrt n$. The same bounds hold when the target cell is restricted to a prefix.

Write $J^*$ for the $km$ original sites and put $P_J^*=\sum_{i\in J^*}P_i$. Stationarity of $X$ and Lemma~\ref{m:ordinary} give
\[
 |\Var S_{J^*}-km\sigma^2|
 \le\sum_h\min(|h|,km)|\gamma_h|
 \le\sqrt{km}\sum_h |h|^{1/2}|\gamma_h| .
\]
Lemmas~\ref{m:far} and~\ref{m:clip} give $|\Cov(S_{J^*},P_J^*)|\le Ckm$. Equation \eqref{m:clipvar} at $s=2$ and Lemma~\ref{m:far} yield $\Var P_J^*\le Ckm\{b+(nw)^{2-r}\}\le Ckm\sqrt n$. These are estimates for the actual interval $J^*$. The cell summands can have different distributions. Expanding their variance gives
\[
 \Var\Big(\sum_{\ell\in J}Y^\#_\ell\Big)
  =\frac{\Var S_{J^*}}k-
    \frac{x\Cov(S_{J^*},P_J^*)}{k\sqrt{n\mu}}+
    \frac{x^2\Var P_J^*}{4kn\mu}.
\]
Consequently its difference from $m\sigma^2$ is at most
\[
 C\Bigl\{\sqrt{m/k}+m(y+y^2)/\sqrt n\Bigr\}\le C'\sqrt m ,
\]
because $m\le n/k$. The same scale $\sigma$ works for every subinterval, as required in Theorem~\ref{r:centrallemma}. Its ordinary-sum bound at $z=x\sqrt{\mu n/(n_0\sigma^2)}$ costs $C M^{-1/2}y^{-3}$ at $q=3$, or $C_t M^{-1/2}y^{-t-2}$ at $q>3$. Here $M^{-1/2}\asymp e$. The change from $\Phi(z)$ to $G_b(x)$ costs $C(b/n+k/n)|x|e^{-c' x^2}$ since $\mu,v_b$ stay bounded away from zero. This proves \eqref{m:linapprox}.
\end{proof}

\subsection{Returning to the studentized statistic}\label{returnratio}
\subsubsection*{Expanding the square root}
Keep $c_1<c<\sigma$ fixed, set $f_c(v)=\sqrt{\max(v,c^2)}$ and put
\[
 P=n^{-1}\sum_{i\in I}P_i,\qquad
 R=D_>+\sum_B D_B+\sum_{B,C}E_{BC},\qquad \widehat V=\mu+P+R .
\]
We first use the denominator $f_c(\widehat V)$. Its statistic agrees with the one in Theorem~\ref{m:main} on $\{\widehat V\ge c^2\}$, and \eqref{m:low} bounds the cost of the other event. The estimate below separates the two errors. The clipped contribution $P$ has
a second moment. For the discarded contribution $R$, we have only an absolute
first moment of the required size. For all real $t,z$ and all sufficiently large $n$,
\begin{equation}
 \Bigl|f_c(\mu+t+z)-\sqrt\mu-\frac{t}{2\sqrt\mu}\Bigr|
              \le C_c (|z|+t^2).                                \label{m:splitroot}
\end{equation}
Indeed $f_c$ is $(2c)^{-1}$-Lipschitz. For $\mu+t\ge c^2$ use the identity
\begin{equation}
 \sqrt Q-\sqrt v-\frac{Q-v}{2\sqrt v}
   =-\frac{(Q-v)^2}{2\sqrt v\,(\sqrt Q+\sqrt v)^2},\qquad Q,v>0,
                                                            \label{r:sqrtexact}
\end{equation}
with $Q=\mu+t$, $v=\mu$.
For $\mu+t<c^2$, $|t|\ge\mu-c^2$ is bounded below, so $|c-\sqrt\mu|+|t|/(2\sqrt\mu)\le C_c t^2$. This proves \eqref{m:splitroot}. Apply it with $t=P,z=R$. Since $n^{-1/2}S_I=W_c+eV_*+xP/(2\sqrt\mu)$, a disagreement between the auxiliary statistic's cdf event and $\{W_c\le x\sqrt\mu\}$ implies
\begin{equation}
 |W_c-x\sqrt\mu|\le e|V_*|+C y\big(|R|+P^2\big).              \label{m:crossing}
\end{equation}
Thus the discarded products require only a first absolute moment in the interval width, even on a sample for which $|R|$ is large. The next estimates keep that first moment on the event from Lemma~\ref{m:local}.

Divide the complete cells into fifteen consecutive intervals $J$ of nearly equal lengths. Denote the corresponding interval of original sites by $B=J^*$. Include the last, possibly incomplete, cell as one extra $B$ in sums over original sites. Let
\begin{align*}
 U_J^Y&=\E\Big(\sum_{\ell\in J}Y^\#_\ell\ \Big|\ \F_B\Big),
 & R_J&=\sum_{\ell\in J}Y^\#_\ell-U_J^Y,\\
 W_0&=e\sum_J U_J^Y,
 & A_B^H&=\E\Big(\sum_{i\in B}H_i\ \Big|\ \F_B\Big)\quad(H=F,K).
\end{align*}
The projected sums on the complete intervals are independent. Lemmas~\ref{m:cell} and~\ref{m:ordinary} bound $\|V_*\|_3+\max_J\|R_J\|_3$ by a constant. On the original-site scale $\Th_{1/2,3}(F)\le Cb$ by Lemma~\ref{m:far}, and $\Th_{1/2,3}(K)\le C\sqrt n$ by \eqref{m:clipdep}. The boundary estimate of Lemma~\ref{m:ordinary} consequently gives
\[
 \Big\|\sum_{i\in I}P_i-\sum_B(A_B^F+A_B^K)\Big\|_3\le C\sqrt n .
\]
After division by $n$ the boundary error has third norm at most $Ch$. Its square exceeds $e/y$ with probability at most $Ch^3(y/e)^{3/2}\le C n^{-3/4}$. Equation \eqref{m:bigscale} removes $|D_>|>h/y$ at cost $C n^{-r/2}y^r$. For $P^2$, bound the square of the remaining sum of projections by their number times the sum of the squares.

It follows from \eqref{m:crossing} and the finite number of intervals that, outside the exceptional events described above, $|W_0-x\sqrt\mu|\le C v$ for at least one of the widths
\begin{equation}
 e,\quad e|V_*|,\quad e|R_J|,\quad
 y(A_B^F/n)^2,\quad y(A_B^K/n)^2,\quad y|E_{BC}|,\quad y|D_B| .
                                                                  \label{m:widths}
\end{equation}
We may assume $n$ large, so each complete interval has order $n$ original sites. When $|x|\ge1$, first exclude widths larger than a sufficiently small multiple of $|x|$, and discard any $|A_B^F/n|+|A_B^K/n|$ larger than a sufficiently small constant. For the squared $F$ width the probability cost is $O(n^{-u/4})$ by Lemma~\ref{m:far}.

For the squared $K$ width it is $O(n^{1-r})$ by \eqref{m:smallraw} and conditional contraction. The same two bounds apply to the discarded projections. The unsquared widths use $\|V_*\|_3+\max_J\|R_J\|_3\le C$, \eqref{m:smallraw} and \eqref{m:meancor}. Together with \eqref{m:low}, all exceptions so far have total probability
\begin{equation}
   O(h)\quad (u=3),\qquad O(h n^{-\delta})\quad(u>3)             \label{m:exceptions}
\end{equation}
for some $\delta>0$ depending on $u$. In detail the preceding bounds sum to at most
\[
 C\big\{n^{-u/4}+n^{1-r}+(b/n)^r+n^{-3/4}
            +n^{-r/2}y^r+n^{-3/2}y^6\big\}.
\]
The last term comes from the third moments of the two boundary widths. At $u=3$ the only displayed term of order $h$ is $n^{1-r}$. At $u>3$ every power is strictly smaller in order, even after multiplication by any fixed power of $y$ on the central range.

\subsubsection*{A crossing forces a large partial sum}
For complete $B=J^*$ the definition of $Y$ gives exactly
\[
 W_0=n^{-1/2}\sum_{J}U_{J^*}^X-
      \frac{x}{2n\sqrt\mu}\sum_{J}(A_{J^*}^F+A_{J^*}^K).
\]
On a crossing with a small width, $|W_0|\ge c'|x|$. By the preceding restriction on the projections, the second term is at most $c'|x|/2$. Consequently for one complete $C$ we have $\mathcal A=\{|U_C^X|\ge c_0 |x|\sqrt n\}$. This step identifies a large event in the \emph{ordinary} numerator, so that erasing one local window changes it by only $O(\sqrt j)$ in third norm. For $|x|<1$ take $\mathcal A=\Omega$. The Fuk--Nagaev estimate \eqref{m:FN} for $S_C$ and the $O(1)$ boundary estimate for $S_C-U_C^X$ give, in the central range,
\begin{equation}
 \Prob(\mathcal A)\le C\{ n^{1-u/2}|x|^{-u}
                  + e^{-c' x^2}+n^{-u/2}|x|^{-u}\}\quad(|x|\ge1).
 \quad
 y^t\Prob(\mathcal A)^\alpha\le C_{t,\alpha,K}\quad(t,\alpha>0).
                                                               \label{m:largeevent}
\end{equation}

\subsubsection*{Concentration on a distant interval}
Let $\mathcal E$ be the union of the exceptions in \eqref{m:exceptions}, and denote the event for a particular complete interval by $\mathcal A_C$. The preceding inclusions give
\[
 |\Prob(T_n\le x)-\Prob(W_c\le x\sqrt\mu)|
 \le\Prob(\mathcal E)+\sum_{C,v}
        \Prob\{\mathcal A_C,\ |W_0-x\sqrt\mu|\le C_*v\}.
\]
The sum ranges over the deterministic block labels and widths in \eqref{m:widths}. The event $\mathcal E$ may depend on every innovation. For this reason it has already been removed before we condition on a block.

Fix one pair $(C,v)$ and write $\mathcal A=\mathcal A_C$. Choose a test interval $I_0$ of cells deterministically from the labels. Its original sites $I_0^*$ avoid $C$ and the intervals that define $v$. When separation is needed, leave at least one complete interval between them.

There are at most two specified intervals, their immediate neighbors and $C$ to avoid. Each complete interval contains at least $n/20$ original sites for large $n$, since $k=O_K(\log^2(en))$. In particular a width $D_B$ depends on $B$ enlarged by at most $10j_*$ on each side, still disjoint from $I_0^*$. The center
$x\sqrt\mu/e-\sum_{J\ne I_0}U_J^Y$ is exterior to $I_0$. For an exterior width, conditioning on that exterior and applying Lemma~\ref{m:ordinary} gives
\begin{equation}
 \Prob(\mathcal A,\ |W_0-x\sqrt\mu|\le C v)
       \le C\{e\,\Prob(\mathcal A)+\E(\1_{\mathcal A} v)\}.       \label{m:exttest}
\end{equation}
Indeed the interval in units of $U^Y_{I_0}$ has width $C v/e$, and $|I_0|^{-1/2}\asymp e$.

For $v=e$ this costs $Ce\Prob(\mathcal A)$. For the squared $F$ term, $\|A_B^F/n\|_3\le C\sqrt{b/n}$ gives $\E(\1_{\mathcal A}v)\le Cy h\Prob(\mathcal A)^{1/3}$. For the squared $K$ term, at $u=3$ \eqref{m:clipvar} gives
\[
 y\,\E(A_B^K/n)^2\le Cy\,n^{-1}(n/y^2)^{1/2}=Ch .
\]
At $u=3+\epsilon$ use $s=2+\epsilon$ in \eqref{m:clipvar}. Both terms after division by $n$ are $O(n^{-1/4})$ because $(r-1)/s\ge1/4$. Thus $\E(\1_{\mathcal A}v)\le Cyh\Prob(\mathcal A)^{1-2/s}$. For $v=y|D_B|$, use Lemma~\ref{m:local} at $u=3$. At $u>3$, \eqref{m:discardmean} gives $Cyh n^{-\delta_2}$ directly.

For $E_{BC}$, replace the innovations in $I_0^*$ by independent copies. Every $X_i$ in \eqref{m:meancor} is at distance at least $c'n$ from $I_0^*$. Replacing the whole block changes each such $X_i$ by at most $C\sqrt n\,\eta_{\lfloor c'n\rfloor,u}\le C/n$ in $L^u$.
Summing over the sites gives $\lambda=O(1)$ in \eqref{center:replace}, hence
\[
 \|E_{BC}-E'_{BC}\|_r\le C(b/n)n^{-1/2},\qquad
 \Prob(|E_{BC}-E'_{BC}|>h)\le C n^{-r/2}.
\]
The exterior width $y|E'_{BC}|+yh$ can therefore be used in \eqref{m:exttest}. It costs $Ce\Prob(\mathcal A)+Cyh\Prob(\mathcal A)^{1-1/r}$ in addition to this exception.

For the two boundary widths $e|R_J|,e|V_*|$ use the random-width inequality \eqref{m:randomtest} below. In cell units the width has bounded second norm. For a test-cell innovation in $I_0$ its replacement costs $CM^{-1/2}$ for $R_J$ by the remote boundary bound in Lemma~\ref{m:ordinary}. For $V_*$ the cost is $CM^{-3/2}$, since the prefix row has bounded half-power norm and the distance is of order $M$. The total probability is $Ce\Prob(\mathcal A)^{1/2}$.

There are only finitely many choices of $C$ and $v$, independently of $n$. Apply \eqref{m:largeevent} to the bounds above. Together with \eqref{m:exceptions} and \eqref{m:linapprox}, this proves the central bounds $Ch$ at $u=3$ and $C_{t,K}h y^{-t}$ for each fixed $t>0$ at $u>3$, all relative to $G_b$.

\subsubsection*{Tails, the pivot and sharpness of the rate}
Take $K$ sufficiently large. On $\widehat V\ge c^2$, $|T_n|\ge |x|$ forces $|S_I|\ge c\sqrt n|x|$. For $|x|>K\sqrt{\log(en)}$, numerator Fuk--Nagaev and \eqref{m:low} thus prove the uniform bound at $u=3$ for all allowed floors and for the original convention. At $p\ge3$ a fixed floor $d$ gives numerator tails $C n^{1-p/2}(d|x|)^{-p}+C e^{-c' d^2 x^2}$ and hence $Ch y^{-p}$ on enlarging $K$.

In particular at $p=3$ the cubic weight holds in these outer tails. In the intermediate range, both the window estimate in Lemma~\ref{m:local} and the exceptional probability $n^{1-r}$ in \eqref{m:exceptions} give $O(h)$ with no decaying factor in $y$. For scores satisfying \eqref{r:sixsums}, Section~\ref{r:boundedproof}
controls this term in second moment. For general scores and a fixed floor,
Appendix~\ref{cubic3:appendix} uses interval deletion and a lower clipping height
to prove the whole-line cubic assertion.

For $p>3$ use Lemma~\ref{journal:floor-tail} with the numerator at its
original moment order $p$ and $R_n=h=n^{-1/2}$. For a logarithmic
floor, \eqref{m:low} gives the required $O(hn^{-\delta})$ probability,
and $n^{1-p/2}\{\log(en)\}^{Ap}=O(h)$ since $p>3$.

Together with the central estimates, these tail bounds prove
Theorems~\ref{m:main} and~\ref{mainweighted} under $\Th_{3/4,v}<\infty$.
Section~\ref{lag:proof} proves the assertions under \eqref{m:conditions}. Corollary~\ref{m:weightedpivot}
then gives the nonuniform bound against $\Phi$.

\subsection{From the calibrated law to the standard normal law}\label{pr:scale}

\begin{proof}[Proof of Corollaries~\ref{m:pivotaliff} and~\ref{m:weightedpivot}]
Apply Lemma~\ref{check:scalebias} with $R=n^{-1/2}$ and $v=v_b$ to
Theorems~\ref{m:main} and~\ref{mainweighted}, with weights $0$ and $p$,
respectively. Equation~\eqref{r:piv-bias} gives \eqref{m:weighted} and
its expansion at $x=1$ gives necessity in both corollaries. The point $1$
also lies in every stated logarithmic range for large $n$. Sufficiency
there follows since $(1+|x|^s)|x|e^{-c x^2}$ is bounded. The exact
Gaussian distance in the lemma and the triangle inequality also give
\eqref{check:distance}. Under $\Theta_{1,2}<\infty$, \eqref{r:gammasum}
gives $\sum_h|h|\,|\gamma_h|<\infty$. Each bias
in \eqref{m:bias} is at most $b^{-1}\sum_{|h|>b}|h|\,|\gamma_h|=o(b^{-1})$
in absolute value.
\end{proof}

\begin{proof}[Proof of Corollary~\ref{m:outerpivot}]
At $p=3$, $a\ge3/4$ gives both $\Th_{1/2,3}<\infty$ and
$\Theta_{3/4,3}<\infty$, so Theorem~\ref{mainweighted} gives the cubic
error about $G_b$. For $p>3$ and $a\ge1/4+3/(2\min(p,4))$, apply the
same theorem with $v_0=\min(p,4)$ and $\alpha=a$. In the remaining range the stated
moment hypothesis gives the same bound about $G_b$ by
Lemma~\ref{r:recttransfer} and Theorem~\ref{t:balanced}, with their
bandwidth parameter set to one. These comparisons use only $\Th_{1/2,p}$.
Lemma~\ref{r:variances} gives $|\Delta_b|\le C b^{-a}\le C n^{-a/2}$
for both windows. At $x=c\sqrt{\log n}$ the weighted Gaussian difference
is therefore at most
\[
 C n^{-(a+c^2)/2}(\log n)^{(p+1)/2}.
\]
When $c^2>1-a$, the extra power of $n$ absorbs the logarithm.
Lemma~\ref{m:tailscale} gives the bound on the entire tail and at $r_n$.
For sharpness, the Gaussian moving averages in Lemmas~\ref{r:midlower}
and~\ref{c:lower} have $|\Delta_b|\asymp b^{-a}$ at the bandwidth under
test, with uniformly bounded $\Th_{a,p}$. The lower estimate in
Lemma~\ref{m:tailscale} then proves the last assertion.
\end{proof}

\section{Proofs of the Bartlett comparisons}\label{pr:windowex}

The population identities are exact for the true covariances. To obtain
a lower bound for the Studentized cdf we must also control the change
from estimating the mean. The Gaussian comparison in
Lemmas~\ref{t:singlebartlett} and~\ref{t:harmoniclower} keeps the sign
of that change at $x=1$.

\subsection{The power examples and the endpoint at exponent zero}\label{pr:power}

\begin{proof}[Proof of Proposition~\ref{m:powergap}]
We first realize the covariance sums prescribed in \eqref{ex:powerlaw}.

The derivatives satisfy $H'(t)=O(t^{-\beta})$ and $H''(t)=O(t^{-1-\beta})$, so
Lemma~\ref{t:prescribebias} applies with $w_j=(1+j)^{-1-\beta}$
and small fixed $\lambda>0$. It gives $\Th_{a,r}<\infty$ for $a<\beta$.
Since $0<\rho<1$, we have $A_b/b\asymp b^{-\beta}$. In particular
$\Th_{\beta,2}$ must be infinite. Otherwise \eqref{r:gammasum} and
dominated convergence would give
\[
 b^\beta|\Delta_{{\rm B},b}|
 \le\sum_{j\in\Z}b^\beta(1\wedge |j|/b)|\gamma_j|\ \longrightarrow\ 0 .
\]
Here the weight is at most $|j|^\beta$ and tends to zero at each fixed lag.
In the given Gaussian linear representation all single-innovation $L^r$
norms are constant multiples of their $L^2$ norms.

For a single Bartlett window,
$\tau_n^2-v=\Delta_{{\rm B},b}-\Delta_{{\rm B},n}\asymp b^{-\beta}$
whenever $b=o(n)$, since $n^{-\beta}=o(b^{-\beta})$.
Lemma~\ref{t:harmoniclower} now gives \eqref{m:polybartlett}, including the
lower bound at one. Balancing its two terms gives the stated best rate.

For the two-scale estimate, \eqref{m:cosinebias} gives zero bias at $b=4^j$. When $\beta\ge1/2$, the numerator correction
$A_n/n=O(n^{-\beta})$ is already $O(n^{-1/2})$. The largest such $b$
at most $\sqrt n$ has $b/n\le n^{-1/2}$, so \eqref{t:windowgaussian}
and a change of Gaussian scale prove \eqref{m:polytwo}. At $\beta=1/2$ and $\beta=4/5$, the single-window rates are $n^{-1/3}$ and $n^{-4/9}$, respectively.

We can also say how much this bandwidth may be perturbed. Suppose
$1/2\le\beta<1$, $b\asymp\sqrt n$, and let $m$ be the power of four
nearest to $b$ on the logarithmic scale. Since $A_n/n=O(n^{-1/2})$,
\eqref{t:windowgaussian} and the derivative of $\Phi$ at one give
$D_p(F_{{\rm T},n},\Phi)=O(n^{-1/2})$ exactly when
$\Delta_{{\rm T},b}=O(n^{-1/2})$. Put $u=\log_4(b/m)$, so $|u|\le1/2$.
The identity $1-\cos(2\pi u)=2\sin^2(\pi u)\asymp u^2$ and
\eqref{m:cosinebias} give
\[
 \Delta_{{\rm T},b}\asymp b^{-\beta}\Bigl(\frac{b-m}{b}\Bigr)^2 .
\]
The two-scale bound therefore holds exactly when
$|b-m|=O(n^{(1+\beta)/4})$ on this range of bandwidths.

For $\beta<1/2$ the numerator correction is larger. At a power of four
of order $\sqrt n$, \eqref{t:windowgaussian} gives
$|F_{{\rm T},n}(1)-\Phi(1)|\asymp n^{-\beta}$, since $v=\sigma^2$
and $A_n/n\asymp n^{-\beta}$. We therefore choose $b$ so that the
population two-scale variance agrees with $\tau_n^2$ to the required
precision. Let $m$ be the largest power of four at most
$\sqrt n/2$. As the real argument $t$ runs from $m$ to $2m$, the
right side of \eqref{m:cosinebias} goes from zero to
$2\lambda(2^{1-\beta}-1)(2m)^{-\beta}$. The latter exceeds $A_n/n$
for all large $n$, since $m\asymp\sqrt n$. Take the first crossing of
$A_n/n$ and round to the nearest integer $b$. The derivative on this
interval is $O(m^{-1-\beta})$, hence
\[
 |\tau_n^2-v|=|\Delta_{{\rm T},b}-A_n/n|
        \le C m^{-1-\beta}=o(n^{-1/2}).
\]
Since $b\asymp\sqrt n$, another application of \eqref{t:windowgaussian}
proves \eqref{m:polytwo}. This bandwidth uses the specified covariance
law through $\beta$.
\end{proof}

\begin{proof}[Proof of Proposition~\ref{m:zerogap}]
Put $L(t)=(\log(et))^{-2}$ for $t\ge1$. With $H(0)=0$ prescribe
\[
 A_m=\lambda H(m),\qquad H(t)=tL(t)\{1+\tfrac13\cos(\pi\log_2 t)\}.
\]
Here $H'(t)=O(L(t))$ and $H''(t)=O(L(t)/t)$. Lemma~\ref{t:prescribebias}
applies with $w_j=L(j)/j$, which is summable. It gives the claimed
process with $\Th_{0,r}<\infty$. Since $A_b/b\asymp L(b)$, the
covariance bound following Proposition~\ref{m:powergap} excludes every
positive dependence exponent in this representation.

For two scales use the same interval $[m,2m]$ as in the power example,
where $m$ is a power of four and $m\asymp\sqrt n$. The endpoint values of
$(H(2t)-H(t))/t$ are
\[
 \tfrac43\{L(2m)-L(m)\}<0,\qquad
 \tfrac83L(4m)-\tfrac23L(2m)\sim 2L(2m).
\]
Since $H(n)/n\le\tfrac43 L(n)$ and $L(2m)/L(n)\to4$, these endpoints
bracket $H(n)/n$ for all large $n$. On this interval the derivative of
$(H(2t)-H(t))/t$ is $O(L(m)/m)$. Rounding a crossing to an integer
therefore gives $|\tau_n^2-v|=O(L(m)/m)=o(n^{-1/2})$ by
\eqref{m:twobiassums}. The weighted bound follows from
\eqref{t:windowgaussian}.

For a single Bartlett window take $n=2\cdot4^k$. Its cosine is $-1$,
so among all phases this sample size has the smallest factor $2/3$.
For every $b\le n$, writing $\ell=\log(en)$, we get
\[
 \tau_n^2-v=\frac{A_b}{b}-\frac{A_n}{n}
 \ge \tfrac{2\lambda}3\{L(b)-L(n)\}
 \ge \frac{4\lambda}{3\ell^3}\log(n/b).
\]
The last inequality is the tangent bound for $u\mapsto u^{-2}$ at
$u=\ell$. By Lemma~\ref{t:harmoniclower} the deficit at one is bounded
below by a constant times $z+\ell^{-3}\log(1/z)$ with $z=b/n$. This
function is minimized at $z=\ell^{-3}$, where its value is
$(1+3\log\ell)/\ell^3$. This proves \eqref{m:logonlyrate}.

For the matching upper bound at arbitrary $n$, take
$j=\lfloor\log_4(\ell^3)\rfloor$ and round $t=n4^{-j}$ to the nearest
integer $b$. Then $b/n\asymp\ell^{-3}$. The cosine at $t$ equals the
cosine at $n$, while $|L(t)-L(n)|=O(\ell^{-3}\log\ell)$ by the mean
value theorem. Rounding changes $H(t)/t$ by $O(L(t)/t)$.
Thus $|\tau_n^2-v|=O(\ell^{-3}\log\ell)$ and \eqref{t:windowgaussian}
gives the claimed upper bound.
\end{proof}

\subsection{A positive covariance tail of order \texorpdfstring{$1/r$}{1/r}}\label{pr:harmonic}

\begin{proof}[Proof of Proposition~\ref{m:bdgap}]
For a standard normal $Z$, replacing the innovation pair $j$ lags back gives
\[
 \eta_{j,r}=\sqrt2\,\|Z\|_r
 \bigl((j+1)^{-2-2\beta}+(j+1)^{-4}\bigr)^{1/2}
 \asymp (j+1)^{-1-\beta}.
\]
This proves the assertion about $\Th_{a,r}$. Independence makes the
covariances of the two processes add. At lag $h>0$ the second process
has covariance
\[
 \sum_{j\ge0}(j+1)^{-2}(j+h+1)^{-2}
 \sim c_2 h^{-2},\qquad c_2=\sum_{j\ge1}j^{-2},
\]
by dominated convergence. By Lemma~\ref{t:alternating}, the alternating
component dominates the magnitude of each covariance, so
$|\gamma_h|\asymp h^{-1-\beta}$ and
$\sum_h|h|^{1/2}|\gamma_h|=\infty$. By \eqref{r:gammasum} any innovation
representation satisfying the half-power condition at moment order two
would contradict this divergence. In the signed tail the alternating
component contributes only $O(r^{-1-\beta})$. Hence $B_r\sim K/r$
with $K=2c_2>0$. Averaging these tails gives
\begin{equation}
 \Delta_{{\rm B},b}\sim K\frac{\log b}{b},\qquad
 \Delta_{{\rm T},b}\sim\frac{K\log 2}{b},\qquad
 \Delta_{{\rm R},b}\sim\frac Kb .                                   \label{m:bdbias}
\end{equation}
The covariances are absolutely summable.
Lemma~\ref{t:alternating} bounds the covariance matrices of the first
process away from zero, and adding an independent process preserves this
bound. Also $|\Delta_{{\rm B},n}|=O((\log n)/n)=o(\Delta_b+b/n)$
in all cases, since $\Delta_b\gtrsim 1/b$ and $1/b+b/n\ge2/\sqrt n$.
Lemma~\ref{t:harmoniclower} now gives the matching upper and lower bounds
from \eqref{m:bdbias}. At $x=1$ the positive lag bias and the loss from
estimating the mean enter with the same sign.

Balancing $1/b$ and $b/n$ gives $b\asymp\sqrt n$. To minimize the
right-hand side of \eqref{m:bdsinglerate}, put $b_*=\sqrt{n\log n}$.
For $b\le b_*$ use that $(\log b)/b$ decreases for $b>e$.
For $b\ge b_*$ use $b/n\ge b_*/n$. Both bounds have order
$\sqrt{\log n/n}$ and $b\asymp b_*$ attains it.
\end{proof}

\subsection{Changing the bandwidth by a constant factor}\label{pr:reversewindow}

Put $u_0=0$. For each $q=4^k$, $k\ge0$, give the first $q$ terms of
$[q,4q)$ the value $q^{-2}$ and the remaining $2q$ terms the value
$-q^{-2}/2$. Each block sums to zero. With $H(0)=0$ and $H(m)=\sum_{r=0}^{m-1}u_r$,
we have $H(q)=0$, $H(2q)=q^{-1}$ and $0\le H(m)\le q^{-1}$ on $[q,4q)$.
Since $u_j\to0$ and $|u_j-u_{j-1}|\le Cj^{-2}$, Lemma~\ref{t:prescribebias}
realizes $B_r=\lambda u_r$, for small fixed $\lambda>0$, as the covariance
tails of a stationary causal Gaussian linear process. The block values
give $|B_r|\asymp r^{-2}$, and the bound $O(j^{-2})$ on the dependence
coefficients at each finite moment order verifies the hypotheses of both main theorems.

For $q\le m\le2q$, summation gives $H(m)=(m-q)/q^2$ and
$H(2m)=(2q-m)/q^2$. Substituting in \eqref{m:twobiassums} gives
\[
 \Delta_{{\rm B},q}=0,\qquad
 \Delta_{{\rm T},m}=\frac{\lambda(3q-2m)}{mq^2},\qquad
 0\le\sigma^2-\tau_n^2=\frac{\lambda H(n)}n=O(n^{-2}).
\]
Take $q=b=4^{\lfloor\log_4(n^{1/8})\rfloor}$. At $m=b$ the two-scale
bias is $\lambda b^{-2}$. Expanding $\Phi(\sqrt{v_b}/\tau_n)$ at one
and applying Lemma~\ref{t:singlebartlett} gives
\[
 \Phi(1)-F_{{\rm T},n}(1)=\frac{\lambda\phi(1)}{2\sigma^2}\,b^{-2}
       +O\bigl(b^{-4}+b/n+n^{-2}\bigr).
\]
Since $b\asymp n^{1/8}$, the leading term has order $n^{-1/4}$.

At any admissible Bartlett bandwidth $b$, the population variance
$v=\sigma^2-\lambda H(b)/b$ satisfies $(v-\tau_n^2)_+\le Cn^{-2}=o(b/n)$.
Lemma~\ref{t:harmoniclower} gives error at least $c\,b/n$ at one.
For every power of four $q\ge4$, Bartlett at $q$ and two scales at
$3q/2$ both have $v=\sigma^2\ge\tau_n^2$. The same lemma gives weighted error of order
$q/n$ at both choices. This proves \eqref{m:reversewindow} and the claim
at $3b/2$. For general $b$, take the first $m=(3/2)4^k\ge b$, $k\ge1$.
Then $b\le m<4b$ and the two-scale error has order $m/n\asymp b/n$.

\section{Proofs for short bandwidths under half-power dependence}\label{pr:rect}

We use the rectangular statistic and floor conventions of
Section~\ref{r:weightednew}. For the normal approximation in
Theorem~\ref{r:wn} we expand the Studentization
event, approximate the resulting sum at moderate thresholds, and
return to the original numerator in the tails.

\subsection{From the ratio to a sum}\label{r:lin}

\subsubsection{Expand the event before estimating its probability}

On $\{\widehat Q>0\}$ the event of interest is exactly
\[
 \{T_{n,b}\le x\}=\{S_n/\sqrt n\le x\sqrt{\widehat Q}\}.
\]
A direct replacement of $\widehat Q$ by its mean would leave a term of first order in the fluctuation of the variance estimate. With six moments its $L^2$ bound is $C\sqrt{b/n}$. Applying that bound directly loses a factor $\sqrt b$. We therefore keep the first-order term as part of the sum to which we apply Berry--Esseen, as in Jirak's comparison~\cite[(4.16)]{jems}. The exact expansion
\eqref{r:sqrtexact} leaves a remainder quadratic in $\widehat Q-v$.
With six moments its expected absolute value on $\{\widehat Q>0\}$ is
$O(b/n)$, which is at most $O(n^{-1/2})$ for $b\le\sqrt n$.

To use~\eqref{r:sqrtexact} when $3<p<6$ we clip the observations entering the variance. The reason is that a lag product $X_sX_t$ need only have a $p/2$ moment. Put
\[
 C_k=[X_k]_{-M}^M-\E[X_k]_{-M}^M,\qquad
 Q=\frac1n\sum_{\substack{i,j\in I\\|i-j|\le b}}(C_i-\bar C)(C_j-\bar C).
\]
On $\max_{k\in I}|X_k|\le M$, demeaning cancels the centering constant and $Q=\widehat Q$. We keep $X_k$ in the numerator. For $u=\min(p,6)$ and $M=n^\alpha$,
\begin{align}
 \Prob(Q\ne\widehat Q)&\le n\Prob(|X_0|>M)\le C n^{1-u\alpha}, \label{r:clipevent}\\
 \alpha_0&=\frac{3}{2u}
 \quad\Longrightarrow\quad n^{1-u\alpha_0}=n^{-1/2}. \nonumber
\end{align}
We use $\alpha=\alpha_0$ in the uniform proof. In the nonuniform proof we take it slightly larger. The extra negative power of $n$ absorbs polynomial weights on $|x|\le K\sqrt{\ell_n}$.

For the centered clipped series define the full lag product and its mean by
\[
 H_s=C_s\sum_{|h|\le b}C_{s-h},\qquad v=\E H_s.
\]
If $u'=u/(u-1)$, then $\|X_k-C_k\|_{u'}\lesssim M^{2-u}$. Indeed $\|\,|X_k|\mathbf1_{\{|X_k|>M\}}\|_{u'}\le \|X_0\|_u^{u/u'}M^{1-u/u'}$. Subtract the two products in each covariance and apply H\"older to get
\begin{equation}
 |v-q_b|\le C b M^{2-u}=O(n^{-1/2}).                              \label{r:clipbias}
\end{equation}
Here $\kappa<\kappa_p\le(u-3)/u$. Thus $v\to\sigma^2$.

\subsubsection{Average the lag products and identify the new summands}

In Jirak's Fuk--Nagaev argument the off-diagonal term and the sum over a disjoint block $\mathcal I_{lb}$ of length $b$ are
\[
 W_k^{\rm J}=2b^{-1/2}X_k\sum_{h=1}^b X_{k-h},\qquad
 V_{lb}^{\rm J}=\sum_{k\in\mathcal I_{lb}}\bigl(b^{-1/2}X_k^2+W_k^{\rm J}\bigr).
\]
The factor two counts both orientations of each off-diagonal pair. These are the definitions immediately before Lemma~4.8 and just after (4.30) in~\cite{jems}. We use disjoint blocks in Section~\ref{r:tails} to estimate a large deviation of the denominator. The present step has a different purpose. We need a stationary summand for every $k$, with a small response to one replaced innovation. For this we use the sliding average of the symmetric products,
\[
 H_k^\circ=\frac1b\sum_{j=0}^{b-1}H_{k+j}.
\]
Summing over $k$ makes all interior terms cancel in the difference, leaving
\[
 \sum_{k=1}^n(H_k^\circ-H_k)
 =\frac1b\sum_{j=1}^{b-1}
       \Bigl(\sum_{s=n+1}^{n+j}H_s-\sum_{s=1}^j H_s\Bigr).
\]
After also accounting for the sample endpoints in the lag sum and for demeaning, this gives
\begin{equation}
 Q-v=V_n+E_n,\qquad V_n=\frac1n\sum_{k=1}^n(H_k^\circ-v),
 \qquad \|E_n\|_{u/2}\lesssim b/n.                               \label{r:edge}
\end{equation}
Lemma~\ref{r:edgelemma} proves the last estimate by counting the two sample endpoints and expanding the demeaning terms.

Moving the linear term in $V_n$ across the inequality $S_n/\sqrt n\le x\sqrt Q$ gives
\begin{align}
 W_x&=\frac{S_n}{\sqrt n}-\frac{x}{2\sqrt v}V_n
     =\frac{1}{\sqrt n}\sum_{k=1}^n Y_k(x),&
 Y_k(x)&=X_k-\frac{x}{2\sqrt{nv}}\,(H_k^\circ-v),&
 t_x&=x\sqrt v .                                                  \label{r:newrow}
\end{align}
Each $Y_k(x)$ is centered. Substituting~\eqref{r:edge} into~\eqref{r:sqrtexact} gives the exact difference
\[
 \frac{S_n}{\sqrt n}-x\sqrt Q=W_x-t_x-\frac{xE_n}{2\sqrt v}
       +\frac{x(Q-v)^2}{2\sqrt v(\sqrt Q+\sqrt v)^2}.
\]
Thus, on $\{Q=\widehat Q>0\}$, the two events can disagree only if
\begin{equation}
 |W_x-t_x|\le C|x|\big\{|E_n|+(Q-v)^2\big\}.                    \label{r:cross}
\end{equation}
Equation~\eqref{r:cross} leaves two probabilities to estimate. The cdf of $W_x$ comes from normal approximation. The chance of hitting the random interval comes from concentration.

\subsubsection{Derive the bandwidth from one replaced innovation}

One change in an innovation can affect every product in a row of the lag sum. Averaging over $b$ possible row origins divides that change by $b$. To estimate the change, put $3\le r\le u$, $h=u/r-1$ and $K_b=b^{1-h/2}M^{1-h}$. An interval sum of at most $2b+1$ clipped observations costs $C\sqrt b$ in $L^u$ by Lemma~\ref{r:projection} and $CbM$ in $L^\infty$. Interpolating bounds the partner of a changed factor by $CK_b$ in $L^{u/h}$ (with $L^\infty$ at $h=0$). Lemma~\ref{r:averages} expands the two changed factors and gives
\[
 \|\Delta_i H_k^\circ\|_r\lesssim
 \begin{cases}
 K_b/b,& |i-k|\le4b,\\
 K_b\,\eta_{\lfloor |i-k|/2\rfloor,u},& |i-k|>4b .
 \end{cases}
\]
There are order $b$ nearby lags, each with a weight of order at most $\sqrt b$. Their contribution to $\Th_{1/2,r}$ is at most $(K_b/b)\sum_{j\le4b}\sqrt j\lesssim K_b\sqrt b$. The far lags are already summable in the original dependence norm. Thus
\[
 \Th_{1/2,r}(H^\circ-v)\lesssim K_b\sqrt b=M^{1-h}b^{(3-h)/2}.
\]
For $u=6$ and $r=3$, this is simply $O(b)$.

Put $L=K\sqrt{\ell_n}$. By~\eqref{r:newrow}, a sufficient condition for $\Th_{1/2,r}(Y(x))$ to be bounded for all $|x|\le L$ is
\[
 \frac L{\sqrt n}\,M^{1-h}b^{(3-h)/2}\lesssim1 .
\]
At $r=3$, $\alpha=\alpha_0$, the exponent of $n$ in $M^{1-h}b^{(3-h)/2}$ is bounded above by
\[
 \frac{6-u}{2u}+\kappa\frac{12-u}{6}.
\]
Requiring this expression to be strictly less than $1/2$ gives exactly $\kappa<6(u-3)/[u(12-u)]$. The strict inequality leaves room to take both $r>3$ and $\alpha>\alpha_0$ in the weighted proof.

For the example $p=6$, $b=\lfloor n^{1/4}\rfloor$, we can give all the choices explicitly. Take $M=n^{1/3}$ and $r=4$, so $h=1/2$. Then
\[
 n\Prob(|X_0|>M)\lesssim n^{-1},\qquad
 \frac{|x|}{\sqrt n}\Th_{1/2,4}(H^\circ-v)
 \lesssim |x|\,n^{-1/2}M^{1/2}b^{5/4}
 \le |x|\,n^{-1/48}.
\]
Thus the new summands have a bounded fourth-order dependence norm throughout $|x|\le K\sqrt{\ell_n}$. Theorem~\ref{r:centrallemma} will use this fourth moment for the central approximation. The original sixth moment will give the sixth power in the far tail.

\subsection{The cdf at moderate thresholds}\label{r:centralsec}

\subsubsection{Approximate the linearized sum}

Write $B_n=\sum_{k\in I}(H_k^\circ-v)$. We will use the two moment estimates
\begin{equation}
 \Bigl|\Cov(S_n,B_n)\Bigr|\lesssim n,\qquad
 \Var\!\Bigl(\sum_{k\in J}H_k^\circ\Bigr)\lesssim |J|D\quad (|J|\ge b),
 \qquad
 D=\begin{cases}
 b^2M^{4-u},&3<u<4,\\
 b,&4\le u\le6 .
 \end{cases}                                                       \label{r:Hbounds}
\end{equation}
Lemma~\ref{r:cov} gives the mixed covariance and the variance for $u\ge4$. For $u<4$, Lemma~\ref{r:lowvariance} gives the variance after clipping. Expanding the variance of~\eqref{r:newrow} gives
\[
 s_x^2:=\Var W_x
 =\frac{\Var S_n}{n}
 -\frac{x}{n^{3/2}\sqrt v}\Cov(S_n,B_n)
 +\frac{x^2}{4n^2v}\Var B_n .
\]
Since $|\Var S_n/n-\sigma^2|\lesssim n^{-1/2}$ at $a=1/2$ by Lemma~\ref{r:variances},
\begin{equation}
 |s_x^2-\sigma^2|\lesssim (1+|x|)n^{-1/2}+x^2 D/n .              \label{r:vary}
\end{equation}
The same variance bound on intervals of length $m\ge b$ shows that the long-run standard deviations of $Y(x)$ and $X$ differ by at most $CL\sqrt{D/n}=o(1)$. Apply the $L^2$ triangle inequality to the $m$-term sums divided by $\sqrt m$ and let $m\to\infty$. Thus the long-run variance required in Lemmas~\ref{r:uniforminput} and~\ref{m:ordinary} stays bounded away from zero throughout $|x|\le L$.

Take $r>3$ in \eqref{r:rowsensitivity} and apply Theorem~\ref{r:centrallemma}
to $W_x$. At $t_x=x\sqrt v$ it gives
\begin{equation}
 |\Prob(W_x\le t_x)-\Phi(t_x/s_x)|\lesssim_{K,s} n^{-1/2}/w_s(x).
                                                                    \label{r:rowbe}
\end{equation}
Indeed $|t_x/s_x|\asymp |x|$ and $|t_x/s_x|\le C K\sqrt{\ell_n}$. To identify the target, differentiate $a\mapsto\Phi(ax)$ for $a$ in a fixed neighborhood of $1$. Equations~\eqref{r:clipbias} and~\eqref{r:vary} yield
\[
 |\Phi(t_x/s_x)-G_b(x)|
 \lesssim |x|e^{-c x^2}
 \Bigl\{(1+|x|)n^{-1/2}+x^2D/n+|v-q_b|\Bigr\}.
\]
The Gaussian density absorbs every fixed polynomial weight.

\subsubsection{Estimate the probability of crossing the random interval}

We must still bound~\eqref{r:cross}. A typical term is $(Q-v)^2$. It depends on $W_x$, so one cannot insert its expected value as the width of a deterministic interval. We separate the innovations that determine a width from those that give concentration.

Partition $I$ into seven adjacent intervals of comparable length. For each such interval $B$ put $\F_B=\sigma(\varepsilon_i:i\in B)$ and define
\[
 A_B=\E\!\Bigl[\sum_{k\in B}(H_k^\circ-v)\,\Bigm|\,\F_B\Bigr],
 \qquad R_B^H=\sum_{k\in B}(H_k^\circ-v)-A_B .
\]
The projected part has $\E A_B^2\lesssim nD$ by~\eqref{r:Hbounds}. Set $A_M=M^{(6-u)/3}b^{(12-u)/6}$, the bound in~\eqref{r:rowsensitivity} at $r=3$. Lemma~\ref{r:windows} applied to $H^\circ-v$ gives $\|R_B^H\|_3\lesssim A_M$. The bandwidth calculation above and the definition of $D$ imply
\begin{equation}
 L A_M\lesssim\sqrt n,\qquad LD\lesssim\sqrt n,\qquad
 (Lb/\sqrt n)^{u/2}\lesssim n^{-1/2}\quad(3<u<4).                  \label{r:powers}
\end{equation}
For $u<4$, the second and third inequalities at $\alpha_0$ require respectively $\kappa<(u-3)/u$ and $\kappa<1/2-1/u$. Both follow from $\kappa<\kappa_p$. For $u\ge4$ the second follows from $\kappa<1/2$. These inequalities still hold if $\alpha$ is increased sufficiently little.

Markov's inequality at level $n^{3/4}/\sqrt L$ gives $\Prob(\max_B|R_B^H|>n^{3/4}/\sqrt L)\lesssim n^{-3/4}$. On its complement, if $|E_n|\le1$, equation~\eqref{r:edge} and the inequality $(\sum_{j=1}^k a_j)^2\le k\sum_{j=1}^k a_j^2$ give
\begin{equation}
 L\{|E_n|+(Q-v)^2\}
 \lesssim n^{-1/2}+ L|E_n|+\sum_B D_B,\qquad
 D_B=\frac{L A_B^2}{n^2},\qquad \E D_B\lesssim LD/n .              \label{r:width}
\end{equation}
The cost of $Q\le0$ is at most $C[D/n+(b/n)^{u/2}]$ by~\eqref{r:edge},~\eqref{r:Hbounds} and $v\to\sigma^2>0$. If $u<4$, discard also $L|E_n|>n^{-1/2}$ at cost $C(Lb/\sqrt n)^{u/2}$. These exceptions, the clipping probability, and $\E D_B$ are bounded in total by a constant times
\[
 e_n=n\Prob(|X_0|>M)+n^{-3/4}+\frac{LD}{n}
       +(b/n)^{u/2}+\mathbf1_{\{u<4\}}(Lb/\sqrt n)^{u/2}.
\]
Thus $e_n=O(n^{-1/2})$ for the uniform proof. With $\alpha>\alpha_0$ sufficiently close to $\alpha_0$, the strict bandwidth inequalities give $e_n=O(n^{-1/2-\epsilon})$ for some $\epsilon>0$. In the range $|x|\le L$ this implies $w_s(x)e_n\lesssim n^{-1/2}$ for every fixed $s$.

For the concentration argument put
\[
 U_J=\E\!\Bigl[\sum_{k\in J}Y_k(x)\,\Bigm|\,\F_J\Bigr],\qquad
 R_J^Y=\sum_{k\in J}Y_k(x)-U_J,\qquad W_0=\frac1{\sqrt n}\sum_J U_J .
\]
The seven $U_J$ are independent. In~\eqref{r:cross}, replace $W_x$ by $W_0$ at the expense of the widths $|R_J^Y|/\sqrt n$. A crossing therefore requires $|W_0-t_x|\le C d$ for at least one of the widths
\[
 d=n^{-1/2},\qquad d=D_B,\qquad
 d=|R_J^Y|/\sqrt n,\qquad d=L|E_n|.
\]
For $1\le |x|\le L$, widths exceeding a sufficiently small multiple of $|x|$ have total probability $O(e_n)$. For $D_B$ use $\E D_B$, for $R_J^Y$ use $\|R_J^Y\|_r\lesssim1$, and for $L|E_n|$ use~\eqref{r:edge}. For the remaining widths, $t_x=x\sqrt v$ and the triangle inequality give
\[
 |W_0-t_x|\le C d
 \quad\Longrightarrow\quad
 \max_j |U_j|\ge c'\sqrt n\,|x|.
\]
Write $F_j=\{|U_j|\ge c'\sqrt n\,|x|\}$. Lemma~\ref{r:fninput} for $\sum_{k\in j}Y_k(x)$ and Markov's inequality for the boundary error in Lemma~\ref{r:windows} show that
\[
 \Prob(F_j)\lesssim n^{1-r/2}|x|^{-r}+e^{-c x^2}+n^{-r/2}|x|^{-r},
 \qquad
 \Prob(F_j)^{1/2}\lesssim_{K,s} w_s(x)^{-1}.
\]
The last step uses $|x|\le K\sqrt{\ell_n}$. This is where the factor $w_s(x)^{-1}$ enters the interval estimate.

For instance, take $d=D_B$ and choose a block $I'$ distinct from $j$ and $B$. Condition outside $I'$. Then $F_j$, $D_B$ and $z=\sqrt n\,t_x-\sum_{J\ne I'}U_J$ are fixed. The exterior-width estimate~\eqref{r:concext} in Lemma~\ref{m:ordinary} applies even if $D_B$ has only a first moment. It gives
\begin{align*}
 \Prob(F_j,\ |W_0-t_x|\le C D_B)
 &\le \E\!\Bigl[\mathbf1_{F_j}\,
       \frac{C(1+\sqrt n D_B)}{\sqrt n}\Bigr]\\
 &\le Cn^{-1/2}\Prob(F_j)+C\E D_B .
\end{align*}
It gives $C n^{-1/2}\Prob(F_j)$ for the deterministic width.

For $d=|R_J^Y|/\sqrt n$, choose $I'$ distinct from $j$ and separated from $J$ by a full block. Write $D'=C|R_J^Y|$. Then $\|D'\|_2\lesssim1$ and, for $i\in I'$,
\[
 \|\Delta_i D'\|_2\lesssim\sum_{l\ge c n}\eta_{l,3}(Y)\lesssim n^{-1/2}.
\]
Here the width can change when an innovation in $I'$ changes. Its resampling cost is bounded by~\eqref{r:remote}. We therefore use the $L^2$ form~\eqref{m:randomtest} of Lemma~\ref{m:ordinary}, which gives
\[
 \Prob(F_j,\ |U_{I'}-z|\le D')
 \lesssim \Prob(F_j)^{1/2}
 \Bigl(\frac{1+\|D'\|_2}{\sqrt n}
       +\frac1n\sum_{i\in I'}\|\Delta_iD'\|_2\Bigr).
\]
For the edge width when $u\ge4$, use $D'=C\sqrt n L|E_n|$ and an interior $I'$ distinct from $j$. Lemma~\ref{r:edgelemma}, equation~\eqref{r:edgewidth}, gives $\|D'\|_2=O(1)$ and $\|\Delta_iD'\|_2=O(n^{-1/2})$. When $u<4$ this width has already been reduced to $n^{-1/2}$. Seven blocks leave a choice of $I'$ in each case.

Summing over the finitely many pairs of blocks and applying~\eqref{r:rowbe} gives, for fixed $s,K>0$,
\begin{equation}
 |\Prob(T_{n,b}\le x)-G_b(x)|
 \lesssim_{K,s}\frac1{\sqrt n\,w_s(x)},\qquad |x|\le K\sqrt{\ell_n}.
                                                                    \label{r:rcentral}
\end{equation}
For $|x|\le1$ take $F_j=\Omega$ and use the uniform ordinary-sum bound.
The weight $w_s$ is bounded on this interval.

\subsection{The denominator at large thresholds}\label{r:tails}

For any fixed $c<\sigma$ with $c>0$, eventually
$q_b-c^2>(\sigma^2-c^2)/2$. Apply the fixed-deviation bound
\eqref{r:denfn} of Lemma~\ref{r:denominatorlemma} to the untruncated
observations. With \eqref{r:raremargin}, it gives
\[
 \Prob(\widehat Q<c^2)\le C(b/n)^{p/2-1}=O(n^{-1/2-\epsilon}) .
\]
This proves \eqref{r:rare} and also counts nonpositive estimates.

\subsubsection{Pass from the numerator tail to the cdf error}

Apply Lemma~\ref{r:fninput} to the original observations $X_k$, which retain the full moment order $p$. At threshold $\sqrt n\,y$ it reads
\begin{equation}
 \Prob(|S_n|\ge\sqrt n\,y)\le C n^{1-p/2}y^{-p}+C e^{-c_1 y^2}.
                                                                    \label{r:numtail}
\end{equation}
For $x>0$ the cdf error is bounded by the sum of two right tails. For $x<0$ use the two left tails. In either case the absolute tail of the numerator bounds the relevant one-sided tail once the denominator has a positive lower bound. Take $K$ so large that for $|x|\ge L=K\sqrt{\ell_n}$ the Gaussian tail and $e^{-c_2x^2}$ are both $O_s(n^{-1/2}/w_s(x))$, with $c_2$ as small as needed for the fixed positive thresholds below.

\paragraph{Raw denominator.}
Choose $0<c<\min(1,\sigma)$. Then
\[
 \{|T_{n,b}|\ge z\}
 \subseteq \{|S_n|\ge c\sqrt n\,z\}
 \ \cup\
 \{0<\widehat Q<c^2,\ |T_{n,b}|\ge z\}.
\]
Indeed $\widehat d=1$ on $\widehat Q\le0$. Combining this inclusion with~\eqref{r:numtail} for $z=|x|\ge L$ and with~\eqref{r:rcentral} for $|x|\le L$ proves~\eqref{r:rawsharp}. At $s=p$, $n^{1-p/2}\le n^{-1/2}$. The residual term~\eqref{r:rare} can also be absorbed so long as
\[
 (1+|x|)^p (b/n)^{p/2-1}\lesssim n^{-1/2}.
\]
Solving this inequality gives~\eqref{r:rawwindow}.

\paragraph{Fixed and logarithmic floors.}
Choose $c<\sigma$ above the floor for all large $n$. Changing the raw
convention then costs $O(n^{-1/2-\epsilon})$ on $|x|\le K\sqrt{\ell_n}$
by \eqref{r:denfn} and \eqref{r:raremargin}. This preserves the
central estimate for every fixed $s$. Apply Lemma~\ref{journal:floor-tail}
with $Z_n=S_n/\sqrt n$, $R_n=n^{-1/2}$ and $r=p$. A fixed $d$ gives
$\pi_n=0$. For $d_n=\ell_n^{-A}$ take $\pi_n=O(n^{-1/2-\epsilon})$;
then $\pi_n\ell_n^{s(A+1/2)}=O(n^{-1/2})$. Equation~\eqref{floor:weighted}
gives \eqref{r:floortwo} in both cases. Finally $p>3$ gives
$n^{1-p/2}\ell_n^{Ap}=O(n^{-1/2})$, which proves \eqref{r:floorp}.
Jirak uses a floor of order $(\log n)^{-1/2}$ for Wasserstein
approximation~\cite[(2.11), Theorem 2.6]{jems}.

\subsubsection{When is the standard normal the correct target?}

For the rectangle $\Delta_b=B_b$. The first line of \eqref{r:piv-bias}
shows that $|B_b|=O(n^{-1/2})$ suffices for every fixed polynomial
weight. The second gives necessity at $x=1$, using the calibrated
error there. This proves the equivalence in Theorem~\ref{r:wn}.

\subsection{Clipping at three moments}\label{pr:rectthird}

Write $\ell=\log(en)$, $h=n^{-1/2}$ and $L=K\sqrt\ell$, with $K$ fixed
and sufficiently large. At $|x|\ge L$ a fixed floor reduces the upper
and lower tails to tails of the numerator. Jirak's Fuk--Nagaev
inequality~\cite[Lemma A.1]{jirak} gives $Ch(1+|x|)^{-3}$ there.
On $|x|\le L$ an exceptional probability $ChL^{-s}$ is small enough
for weight $s$. We keep the original numerator and clip the observations
only in the quadratic form.

\begin{lemma}[Moments after clipping]\label{r:cubictrunc}
Let $Z$ be centered, $\E|Z|^3<\infty$, and
$C_M=[Z]_{-M}^M-\E[Z]_{-M}^M$, $M\ge4$. If
$t^3\Prob(|Z|>t)\le Q$ for $t\ge\sqrt M$, then
\[
 \Prob(|Z|>M)\le Q M^{-3},\qquad \|Z-C_M\|_{3/2}\le C Q^{2/3}/M .
\]
For $k=4,6$ we also have
$\E|C_M|^k\le C_k\{M^{(k-3)/2}\E|Z|^3+QM^{k-3}\}$.
\end{lemma}
\begin{proof}
Integrating $t^{1/2}\Prob(|Z|>t)$ above $M$, including the boundary
term at $M$, gives $\E[|Z|^{3/2}\mathbf1_{\{|Z|>M\}}]\le2QM^{-3/2}$.
For the clipped $k$th moment split the tail integral at $\sqrt M$.
Below it use $(|Z|\wedge\sqrt M)^k\le M^{(k-3)/2}|Z|^3$.
Above it integrate $kQt^{k-4}$ up to $M$. Centering costs at most
a factor two in each norm.
\end{proof}

\begin{lemma}[Dependence and variance of the clipped lag sum]\label{r:thirdrow}
Suppose $\Th_{1/2,3}(X)<\infty$. Put $C_i=[X_i]_{-M}^M-\E[X_i]_{-M}^M$,
$B_k=\|C_0\|_k$, and let $P_i=H_i^\circ-\E H_i^\circ$ be the sliding
lag sum of \eqref{r:newrow}. The same bounds hold for its average over
$b,\ldots,2b-1$. Take $e_j=2\eta_{j,3}(X)$ at positive lags and
$e_0$ large enough to dominate $e_1$ and the lag-zero replacement. Set
\[
 T(t)=\sum_{j\ge0}\sqrt{1+j}\,\min(e_j,t),\qquad \tau=B_6^2/M .
\]
Then $T(t)\to0$ as $t\downarrow0$, and the following bounds hold with
constants independent of $M\ge1$ and $b$.
\begin{align}
 A:=\Th_{1/2,3}(P)
 &\le C M\big\{b^{3/2}\min(b^{-1/6},\tau^{1/3})+bT(\tau)\big\}
 \le C M b^{4/3},                                                   \label{r:clippedrow}\\
 \Var\bigg(\sum_{i\in J}P_i\bigg)
 &\le C|J|\,D,\quad |J|\ge2b,\qquad
 D=\min\{b^2 B_6^{4/3} B_4^{4/3},\ b(1+B_6^2)\}.                  \label{r:clippedvariance}
\end{align}
\end{lemma}
\begin{proof}
In a row of $H_i^\circ$ the partners of a changed factor $C_z$ form
an interval of length $O(b)$. Their sum has third norm $C\sqrt b$ by
\eqref{r:linear} and absolute value at most $CbM$. The changed factor
has third norm at most $e_{|l-z|}$ when innovation $l$ is replaced.
A third estimate puts both factors of each individual product in $L^6$.
After dividing by $b$ in the sliding average, the resulting bound is
\[
 \|\Delta_l P_i\|_3\le C M\sum_{|z-i|\le2b}
              \min\{b^{-1/2},e_{|z-l|},\tau\}.
\]
It includes both orientations of the changed factor. For $0<t\le1$,
$\sum_j\min(e_j,t)\le (R+1)t+C R^{-1/2}$ at every $R\ge1$.
Taking $R=\lceil t^{-2/3}\rceil$ gives $Ct^{1/3}$, also valid for
$t\ge1$ by summability. Thus $CM\min(b^{-1/2},\tau)^{1/3}$ bounds
every single-site change. Its contribution to the decreasing envelope
through lag $4b$ gives the first term of \eqref{r:clippedrow}.
For $|l-i|>4b$ the one-site bound is
$CMb\min(e_{\lfloor|l-i|/2\rfloor},\tau)$, a decreasing majorant.
Its weighted sum gives the other term. The row moment is at most
$CM\min(\sqrt b,b\tau)$ by the same partner estimates. Two single-site
changes cover a paired replacement. Dominated convergence gives the
assertion about $T$.

For the first variance bound start with $H_i$ before sliding. For
each changed product, H\"older's inequality gives both
$C B_6 e_{|l-z|}$ and $C B_4^2$ in $L^2$. Both orientations, summed
over $l$, therefore cost at most
\[
 Cb B_6\sum_j\min(e_j,B_4^2/B_6)
       \le Cb B_6^{2/3}B_4^{2/3}.
\]
If $B_6=0$ the assertion is immediate. The projection inequality
\eqref{r:linear} gives the first variance bound, also after averaging
the translates.

For the second bound use Lemma~\ref{w:separated} at order three,
applied to $C_i$. The separated part on $J$ has $L^2$ norm
$O(\sqrt{|J|b})$. At dyadic radius $j$ write $d_j$ for the third norm
of the increment of the window projection of $C_i$. Equation~\eqref{r:dyad}
gives $\sum_j j d_j\le C$. For one translate of $J$, collect the
overlapping products by the site of their increment. There are
$O(\min(j,b))$ partners, each of sixth norm at most $B_6$ by conditional
Jensen. The centered sum at one site thus has second norm at most
$C\min(j,b)d_j B_6$. At bandwidth $l\in[b,2b)$ the same argument
uses $\min(j,l)$ and at most $|J|+2l\le3|J|$ sites in either orientation. Their variables have innovation windows of radius $10j$.
Splitting into $20j+1$ residue classes and using independence within
each class bounds the second norm of this level by
$C\sqrt{|J|j}\min(j,b)d_j B_6$. Since
$\sqrt j\min(j,b)\le\sqrt b\,j$, summing the levels gives
$C\sqrt{|J|b}\,B_6$. Averaging the translates and then, if needed, the
bandwidths proves \eqref{r:clippedvariance}.
\end{proof}

\begin{proof}[Proof of Corollaries~\ref{r:cubic} and~\ref{r:logmoment}]
We first record sufficient inequalities. Set $Z=X_0$, take $M\ge1$,
use $A,D$ from Lemma~\ref{r:thirdrow}, and suppose $b\le C n^{3/8}$ and
\begin{equation}
 n\Prob(|Z|>M)\le C hL^{-s},\qquad
 LA\le C\sqrt n,\qquad L^{s+1}D\le C\sqrt n,\qquad
 b\|Z-C_M\|_{3/2}\le C h .                                         \label{r:cubicbudgets}
\end{equation}
When all observations are within the clipping interval, demeaning gives
exactly the same sample quadratic form as before. In the population
quadratic form each lag costs $C\|Z-C_M\|_{3/2}$ in bias by H\"older.
Thus the first and fourth inequalities control changing the observations
in the denominator and changing its Gaussian scale, respectively.
The stationary row $Y_i(x)$ in \eqref{r:newrow} has bounded half-power
norm at order three by the second inequality. Its long-run standard
deviation stays bounded away from zero since its distance from
$\sigma$ is at most $CL\sqrt{D/n}=o(1)$ by \eqref{r:clippedvariance}.
Use Theorem~\ref{r:centrallemma} at order three on the original sites.
Equations~\eqref{r:mixed} and~\eqref{r:vary} control the change to the
finite-sample Gaussian scale. The cubic weight for this row covers
every $s\le3$.

Here is the detail for the sample ends when $b$ is a power of $n$.
In \eqref{r:edge} first separate the demeaning terms as in
\eqref{m:meancor}, using the observation blocks of the concentration
argument. The remaining terms are bands at the sample ends, with
total absolute coefficient weight $O(b^2/n)$ and $L^{3/2}$ norm
$O(b/n)$ by Lemma~\ref{r:edgelemma}. Lemma~\ref{w:ends} gives the
same bounds for the two complete scales, applied before demeaning.
Each demeaning term also has $L^{3/2}$ norm $O(b/n)$.

For any one such term $E$ choose a test block at distance $cn$ from
its observation sites and distinct from the block defining the large
event in Section~\ref{r:centralsec}. Splitting the demeaning sums uses
at most two observation blocks per term; one may use fifteen blocks
as in Section~\ref{returnratio}. Replace all test-block innovations
by an independent copy to obtain $E'$. The $L^3$ change of each
observation in $E$ is $O(\sqrt n\,\eta_{\lfloor cn/2\rfloor,3})=O(n^{-1})$
by \eqref{r:groupreplace}. Consequently
\[
 \|E-E'\|_{3/2}\le C\bigl(b^2/n^2+b/n^{3/2}\bigr).
\]
The first term counts the end products. The second follows from
\eqref{center:replace} with $\lambda=O(1)$. At threshold $h/L$, Markov's inequality now costs at most
\[
 C L^{3/2}\big(b^2/n^{3/2}+b/n\big)^{3/2}
 \le C L^{3/2}n^{-15/16}=O(hL^{-s}).
\] The exterior width $L|E'|$
has mean $O(Lb/n)=O(hL^{-s})$. Test it by \eqref{r:concext} on the
chosen block. The extra deterministic width $h$ is tested on the same
large event as in \eqref{r:width}.

The other widths are precisely those in Section~\ref{r:centralsec}.
In particular the projected square has mean $O(LD/n)\le ChL^{-s}$
and the projection boundary exception is $O(n^{-3/4})$ since
$LA\le C\sqrt n$. The ordinary projected-block tail gives
$O(h(1+|x|)^{-s})$ for the deterministic and boundary widths there.
All their estimates hold with any fixed multiple of the width, as
needed for the empirical scores. One can expand the floored square
root directly by \eqref{m:splitroot}. For the original rectangular
convention at $s=0$, a variance below a fixed $c^2<\sigma^2$ costs
$O(n\Prob(|Z|>M)+D/n+(b/n)^{3/2})=O(h)$. The fixed-floor tail
argument at the beginning of this section finishes the comparison.
For the uniform assertion the same numerator tail applies off this
small-variance event.

\emph{Logarithmic bandwidths.} Put $t_s=(3+s)/6$ and
$Q=C\ell^{-\lambda}$, an upper bound for
$\sup_{z\ge n^{1/8}} z^3\Prob(|Z|>z)$. Take
$M=\sqrt n\,\ell^{s/6}Q^{1/3}$. Then $\sqrt M\ge n^{1/8}$ for
large $n$ and $nM^{-3}Q=h\ell^{-s/2}$. Lemma~\ref{r:cubictrunc} gives
\[
 B_6^2\le C M Q^{1/3},\qquad B_4^2\le C M^{1/2}Q^{1/2}.
\]
Indeed $Q$ is an inverse power of $\ell$, so the lower parts of the
two moment integrals are smaller. By \eqref{r:clippedrow} the second
test in \eqref{r:cubicbudgets} follows if
\[
 \ell^{t_s} Q^{1/3}\big\{b^{3/2}Q^{1/9}+bT(CQ^{1/3})\big\}=O(1).
\]
Using $T\le C$ gives exactly \eqref{w:logband}. The first variance
bound in \eqref{r:clippedvariance} gives $D\le C b^2 M Q^{5/9}$,
so the third test reduces to
$b^2\ell^{t_s+s/2}Q^{8/9}=O(1)$. For $\delta\le\lambda/3-t_s$
its exponent is at most $s/3-1/2-2\lambda/9<0$ when
$\lambda\ge3t_s$ and $s\le3$. The bias test follows from
$b\|Z-C_M\|_{3/2}\le C h b\ell^{-s/6}Q^{1/3}$.

At $\lambda=3t_s$ the prefactor $\ell^{t_s}Q^{1/3}$ is bounded.
An admissible integer bandwidth is
\begin{equation}
 b=\big\lfloor\min\{\ell^{1/12},\,1/T(\ell^{-\lambda/3})\}\big\rfloor,
 \qquad 1/0=+\infty .                                                \label{r:adaptiveband}
\end{equation}
It diverges by dominated convergence. The near contribution
$b^{3/2}Q^{1/9}$ is bounded since $\lambda\ge3/2$. The far contribution
is bounded since $T(Ct)\le\max(1,C)T(t)$. The variance test has
exponent at most $1/6+t_s+s/2-8\lambda/9=(2s-6)/9\le0$.
The bias test is also bounded. This proves the claimed boundary
under the big-$O$ tail condition.

\emph{Polynomial bandwidths.} For $3<q<\infty$ take
$M=(n\ell)^{3/(2q)}$. At $s=3$ Markov's inequality gives the first
test, and $LA\le C LM b^{4/3}\le C\sqrt n$ is precisely
\eqref{r:thirdpoly}. Also
\[
 B_6^2\le C\big(1+M^{(6-q)_+/3}\big),\qquad
 \|Z-C_M\|_{3/2}\le C M^{1-2q/3}.
\]
Use the second variance bound in \eqref{r:clippedvariance}. For
$3<q\le6$ the power of $n$ in $b(1+B_6^2)$ is at most
$(15-q)/(8q)<1/2$. For $q\ge6$ it is at most $3/8$. The power in
the bias is at most $-1/2-(q-3)/(8q)$. Both strict inequalities
absorb the fixed powers of $\ell$. This proves the fixed-floor
bound in \eqref{r:thirdpoly}. Section~\ref{r:boundedproof} treats
the logarithmic floor and the square-root bandwidth.
Lemma~\ref{check:scalebias} gives the stated criterion for $\Phi$.
\end{proof}

\subsection{Bounded scores at the square-root bandwidth}\label{r:boundedproof}

We prove the last part of Corollary~\ref{r:cubic}. The term that
needs attention is a product of an increment of the score and a sum of
its neighbors. The increment is in $L^3$. A sixth-moment bound for the
sum of the neighbors therefore puts the product in $L^2$. We first
explain why such a bound is available for a bounded score.

\begin{lemma}[Sixth moments on intervals]\label{r:sixlemma}
Write $Z_{i,m}=\E(Z_i\mid\F_{[i-m+1,i+m-1]})$, with
$Z_{i,\infty}=Z_i$. Suppose the scores are centered. Each of the
following assumptions gives \eqref{r:sixsums}.
\begin{enumerate}
\item $\sup_i\|Z_i\|_\infty<\infty$ and $\Theta_{1/2,3}(Z)<\infty$.
\item $\Theta_{0,6}(Z)<\infty$.
\item For some $6<q<\infty$, $\sup_i\|Z_i\|_q<\infty$ and
$\Theta_{a,3}(Z)<\infty$ with $a\ge 1/2+3/(q-6)$.
\end{enumerate}
\end{lemma}
\begin{proof}
For the second assertion, apply \eqref{r:linear} with the summable
majorant $2\delta_{|r|,6}$ at positive distances. Projection onto a
coordinate window preserves this bound up to a constant. For the other
two assertions put $q=\infty$, $a=1/2$ in the bounded case. Write
$D_{i,j}=Z_{i,2j}-Z_{i,j}$ at dyadic $j\ge2$ and $D_{i,1}=Z_{i,2}$.
Put $c_j=\sum_{j\le r<2j}\delta_{r,3}$, adding the marginal norm
at $j=1$. The endpoint martingale estimate \eqref{lag:endpoint} gives
\[
 \bigg\|\sum_{i\in B}D_{i,j}\bigg\|_3
        \le C\sqrt{|B|}\,c_j,\qquad \sum_j j^a c_j<\infty .
\]
In particular, on a block $B$ of at most $j$ sites the third norm is
$O(j^{1/2-a})$, and the $q$th norm is $O(j)$. Choose $\theta$ from
$1/6=\theta/3+(1-\theta)/q$. Interpolation gives
\[
 \bigg\|\sum_{i\in B}D_{i,j}\bigg\|_6
 \le Cj^{1-\theta(a+1/2)}\le C\sqrt j .
\]
For bounded scores $\theta=1/2$. For finite $q$ the last inequality
is exactly $a\ge1/2+3/(q-6)$.

Let $N=|J|$ and first take $j\le N$. Partition $J$ into blocks of
$j$ sites, shortening the last one. Blocks in the same class modulo
six have disjoint innovation windows. Rosenthal's inequality in each
class, followed by addition of the six estimates, gives
\[
 \bigg\|\sum_{i\in J}D_{i,j}\bigg\|_6
   \le C\big\{\sqrt N c_j+N^{1/6}j^{1/3}\big\}.
\]
The first term uses the second moment of each block, bounded by its
third moment. The second uses its sixth moment. The sum over dyadic
$j\le N$ is $O(\sqrt N)$. For the remaining radii let $j_0$ be the
first dyadic integer larger than $N$. Telescope them first in $L^3$.
Their sum has third norm $O(\sqrt N\,j_0^{-a})$ and $q$th norm
$O(N)$ since it equals $\sum_{i\in J}(Z_i-Z_{i,j_0})$.
The same interpolation bounds its sixth norm by $C\sqrt N$.
Finally apply the argument to $Z_{i,m}$ for each $m$. Conditioning on
a coordinate window contracts the marginal norms and the changes at
each retained coordinate. The proof is uniform in $m$.
\end{proof}

\begin{lemma}[A tail estimate with individual lag coefficients]\label{r:ordinarysix}
Suppose $\Theta_{1/2,3}(Z)<\infty$. Write $S_J=\sum_{i\in J}Z_i$,
$N=|J|$, and $z\ge1$. Under \eqref{r:sixsums},
\begin{equation}
 \Prob(|S_J|\ge\sqrt N\,z)\le C e^{-cz^2}
               +C\min\{N^{-1}z^{-4},\ z^{-6}\}.                    \label{r:sixordinary}
\end{equation}
If only $\sup_i\|Z_i\|_q<\infty$ is given at some finite $q>3$,
then with $\epsilon=(q-3)/(2q)$ the bound is
$Ce^{-cz^2}+C N^{-1/2-\epsilon}(z^{-3}+z^{-q})$.
\end{lemma}
\begin{proof}
Jirak~\cite[Lemma A.1, (A.2)--(A.7)]{jirak} compares the original
sum to $S_{J,m}=\sum_{i\in J}Z_{i,m}$ by grouping the omitted radii.
Here his argument needs only the individual coefficients. Indeed
\eqref{lag:endpoint} gives $C\sqrt{|B|}\,j^{-1/2}$ in $L^3$ for the
difference between radii $j$ and $2j$ on any interval $B$, including
nondyadic starting $j$ by the same endpoint expansion. On blocks of
length at most $4j$, the sums of second and third moments of these
differences are at most $CN/j$ and $CN/j$, respectively. Alternate
blocks are independent. The independent Fuk--Nagaev inequality
\cite[(A.6)]{jirak}, summed over $j=2^\nu m$ at thresholds proportional
to $2^{-\nu/6}\sqrt N\,z$, gives
\[
 \Prob(|S_J-S_{J,m}|>\sqrt N\,z)
   \le C\big\{N^{-1/2}m^{-1}z^{-3}+e^{-c m z^2}\big\}.
\]
The polynomial series is bounded by $\sum_{\nu\ge0}2^{-\nu/2}$.
The exponential terms have exponents at least $c m z^2 2^{2\nu/3}$.

It remains to bound $S_{J,m}$. Partition $J$ into blocks of $m\le N$
sites, with a possible shorter last block. Three residue classes
suffice for independence within each class. Their total variance sum
is $O(N)$ by \eqref{r:linear}. Under \eqref{r:sixsums} the sum of
their sixth moments is $O(Nm^2)$. Fuk--Nagaev gives a polynomial term
$CN^{-2}m^2z^{-6}$. For $1\le z\le\sqrt N$ take
$m=\min(N,\lceil\sqrt N\,z\rceil)$. Both polynomial terms are now
$O(N^{-1}z^{-4})$. For $z\ge\sqrt N$ apply Markov's inequality at
order six to $S_J$ itself. This proves \eqref{r:sixordinary}.

With only the marginal $q$th moment, the sum of the $q$th moments
of the blocks is at most $C N m^{q-1}$. Take
$m=\lceil N^\epsilon\rceil$. Then
$N^{1-q/2}m^{q-1}\le C N^{-1/2-\epsilon}$, as required.
\end{proof}

\begin{lemma}[The overlapping products in second moment]\label{r:overlapsix}
Let $Z$ satisfy \eqref{r:sixsums} and either
$\Th_{1/2,3}(Z)<\infty$ or $\Theta_{1,3}(Z)<\infty$.
Use the finite-sample matrix $A$ of \eqref{w:matrix}.
For an interval $B\subset I$ of length $N\ge b$, let $L_B$ be the
following sum minus its expectation,
\[
 \sum_{s\in B,\,t\in I} A_{st}
    \sum_{j:\,8j\ge |s-t|}
       \big(D_{s,j}V^+_{t,j}+V^-_{s,j}D_{t,j}\big).
\]
Here $V^+_{i,j}=Z_{i,2j}$ and $V^-_{i,j}=V^+_{i,j}-D_{i,j}$.
These are exactly the products with overlapping or nearby windows
in Section~\ref{m:split}. Then
\begin{equation}
 \|L_B\|_2\le C\sqrt N,\qquad
 \|\Delta_D(L_B/n)\|_2\le C_c\sqrt{b|D|}\,n^{-3/2} .                \label{r:sixlocal}
\end{equation}
The second assertion holds for $b=O(\sqrt n)$ and a set $D$ of at most
$n$ innovations at distance at least $cn$ from $B$, for large $n$.
\end{lemma}
\begin{proof}
Write $d_j=\sup_i\|D_{i,j}\|_3$. Under the envelope assumption
$\sum_j j d_j\le C$ by \eqref{r:dyad}. Under the individual-lag
assumption, \eqref{lag:endpoint} gives $d_j\le Cc_j$, hence the same
summability. Collect the products at radius $j$ by the site of their
increment. For a fixed site its partners lie in an interval of
length $O(\min(j,b))$. A rectangular row sums that interval. A row of
a complete-window matrix is the mean, divided by its window length,
of the interval sums over the windows containing the site. At most
that many windows occur. Restricting the first index to $B$ cuts each
interval in the transposed sum to another interval. Thus
\eqref{r:sixsums} bounds the partner sum by
$C\sqrt{\min(j,b)}$ in $L^6$, including both sample ends. H\"older
bounds each centered product in $L^2$ by $C d_j\sqrt{\min(j,b)}$.

There are at most $N+4b\le5N$ possible centers. Each variable uses
innovations within distance $10j$ of its center. Independence on
residue classes modulo $20j+1$, followed by Cauchy--Schwarz over the
classes, gives
\[
 \|L_B\|_2\le C\sqrt N\sum_j\sqrt{j\min(j,b)}\,d_j
               \le C\sqrt N\sum_j j d_j .
\]
This also proves convergence in $L^2$ to the sum defined by telescoping
the products.

For the second assertion subtract the separated products from the full
quadratic sum with first index in $B$. Each separated product uses
only innovations within $Cb$ of $B$, so it is unchanged. For the full
sum put $a_i=\|\Delta_D Z_i\|_3$. In either orientation the partners
of a changed score have sixth norm at most $C\sqrt b$, also on the
resampled sequence, which has the original joint law. It follows that
\[
 \|\Delta_D L_B\|_2\le C\sqrt b
             \sum_{\operatorname{dist}(i,B)\le2b} a_i .
\]
The sum of the $a_i$ is $O_c(\sqrt{|D|/n})$ by \eqref{lag:scorechange},
under either of the two lag assumptions at order three. This proves \eqref{r:sixlocal}.
\end{proof}

\begin{proof}[Proof of the square-root bandwidth assertion in Corollary~\ref{r:cubic}]
\emph{The sum to approximate.}
Put $h=n^{-1/2}$, $y=1+|x|$, and first suppose
$|x|\le K\sqrt{\log(en)}$. Let $F_i$ be the separated products of
Section~\ref{m:split}, averaged over blocks there. Put
$\mu=\E(n^{-1}Z^{\mathsf T}AZ)$, so $|\mu-v_b|\le Cb/n$. With the
half-power envelope take $Z_i^*=Z_i$. With the individual-lag
condition take the averaged numerator of Lemma~\ref{lag:num}.
Form cells of $k=\lceil y^4\rceil$ sites, with $M=\lfloor n/k\rfloor$
complete cells and $e=\sqrt{k/n}$. The summand before grouping is
\[
 Y_i=Z_i^*-\frac{xF_i}{2\sqrt{n\mu}} .
\]
Lemma~\ref{m:far} and its individual-lag proof in
Section~\ref{lag:proof} give, for every interval $J$,
\[
 \|S_J(F)\|_3\le C\sqrt{|J|b},\qquad
 |\Cov(S_J(Z^*),S_J(F))|\le C |J| .
\]
The cell and prefix half-power norms of $Y$ are therefore bounded as
in Lemma~\ref{m:cell}, using only its estimates for the numerator
and $F$. For $m$ complete cells the error in their variance relative
to $m\sigma^2$ is at most
$C\{\sqrt{m/k}+my/\sqrt n+my^2 b/n\}\le C'\sqrt m$ since
$m\le n/k$. These estimates allow the underlying representation to
depend on the observation site.

To obtain a weight at the moving threshold, fix $k,x,n$ and apply
Lemma~\ref{r:exitweight}. On an interval of $m$ complete cells put
$N=km$. For $z\ge1$ the probability that its normalized cell sum
exceeds a fixed positive multiple of $\sqrt m\,z$ in absolute value
is bounded by
\[
 C\big\{e^{-cz^2}+N^{-1}z^{-4}+N^{-3/2}z^{-3}
                         + y^3(b/n)^{3/2}z^{-3}\big\}.
\]
These terms come from \eqref{r:sixordinary}, the $O(1)$ third norm
of $S_J(Z^*)-S_J(Z)$ in Lemma~\ref{lag:num}, and the third norm of
$S_J(F)$, respectively. On $K_0\sqrt{\log(em)}\le z\le
8K_0\sqrt{\log(em)}$, multiply by $\sqrt m\, z^t$. The first two
polynomial coefficients are then bounded by $m^{-1/2}$ before the
powers of $z$. The last is at most $C y^3 n^{-1/4}$. These bounds
absorb every fixed logarithmic power, including when $m$ is small.
Taking $K_0$ large handles the Gaussian tails on both sides.
Lemma~\ref{r:exitweight} now gives error $C_t e y^{-t}$ for the
complete-cell sum at $x\sqrt\mu$. The change to $G_b(x)$ costs at
most $C(b/n+k/n)|x|e^{-c x^2}$. Since $e\le C h y^2$, the total
error is $C_{s,K}h y^{-s}$ for every fixed $s$.

\emph{Putting back the overlapping products.}
Partition the complete cells into 21 intervals and adjoin the final
incomplete cell to the last interval of observation sites. Call these
site intervals $B$. With $E_{BC}$ the demeaning terms of
\eqref{m:meancor}, the finite-sample identity is
\[
 \widehat V=\mu+n^{-1}\sum_i F_i+\sum_B L_B/n+\sum_{B,C}E_{BC}.
\]
Indeed summing $F_i$ restores each separated product with its original
coefficient. The first random term has third norm $O(\sqrt{b/n})$,
the second terms have second norm $O(h)$, and
$\|E_{BC}\|_{3/2}\le C b/n$. Thus for any fixed $0<c<\sigma$,
\begin{equation}
 \Prob(\widehat V<c^2)\le C_c\big\{(b/n)^{3/2}+n^{-1}\big\}
                                      \le C_c n^{-3/4}.             \label{r:sixsmall}
\end{equation}

Expand the square root by \eqref{m:splitroot}, retaining only
$n^{-1}\sum_iF_i$ in the linear term. All original widths in
\eqref{m:widths} involving $F$, demeaning, the final prefix or a
block boundary keep the estimates in Section~\ref{returnratio}.
For clarity, the projected $F$-square has $L^{3/2}$ norm $O(b/n)$
before multiplication by $y$. Its contribution on the exterior large
event $\mathcal A$ of \eqref{m:largeevent} is therefore
$O(yh\Prob(\mathcal A)^{1/3})$. At a boundary the unnormalized
projection error for $F$ has third norm $O(b)$ by its support and
half-power bound. The incomplete cell costs $O(\sqrt{kb})$.
Testing the square of their sum, divided by $n^2$, at $e/y$ costs
$C((b+\sqrt{kb})/n)^3(y/e)^{3/2}=O_K(n^{-3/4}y^3)$.
The distant exterior copy of $E_{BC}$ costs $O(n^{-3/4})$ at width
$h$, under either lag condition as in Section~\ref{lag:proof}.
For the averaged numerator the full-sample error divided by $\sqrt n$
has third norm $O(n^{-1})$, so a width $h$ costs $O(n^{-3/2})$.
All these exceptions absorb every fixed power of $y$ on this range.

Only $y|L_B|/n$ needs a new crossing estimate. If $|x|\ge1$, the
probability that this width exceeds a small fixed multiple of $|x|$
is $O(n^{-1})$. On the remaining crossings use the large event
$\mathcal A$ and test on a different block at distance at least $c'n$
from $B$. For $|x|<1$ take $\mathcal A=\Omega$. In cell units the
width is $W=y|L_B|/(ne)$. For one test cell $D$,
\[
 \|W\|_2\le Cy/\sqrt k\le C,\qquad
 \|\Delta_D W\|_2\le C y\sqrt b/n\le Ce
\]
by \eqref{r:sixlocal}. The random-width inequality
\eqref{m:randomtest} gives $Ce\Prob(\mathcal A)^{1/2}$.
The projected-block tail \eqref{m:largeevent} makes this
$O_{s,K}(hy^{-s})$ for each fixed $s$. These bounds hold for any fixed
multiple of a width, and they compare the signed margins before taking
their signs. This is the form needed for the empirical kernel scores.

\emph{The outer tails.}
For a fixed floor $d$, take $z=d|x|$ in \eqref{r:sixordinary}. For
$z\ge1$ its polynomial term satisfies
\[
 \min\{n^{-1}z^{-4},z^{-6}\}\le n^{-1/2}z^{-5}.
\]
For a logarithmic floor use \eqref{r:sixsmall} between
$K\sqrt{\log(en)}$ and $K'\sqrt{\log(en)}/d_n$, testing the numerator
at a fixed multiple of $|x|$ when $\widehat V\ge c^2$.
Beyond that interval test it at $z=d_n|x|$. For $s\le4$, the
polynomial term times $|x|^s$ is at most $n^{-1}d_n^{-4}$ there.
For $4<s<5$, interpolation bounds it by
$n^{-(6-s)/2}d_n^{-s}$. Both are $O(h)$ for $d_n=(\log(en))^{-A}$.
Choose $K,K'$ large enough for the exponential and normal tails.
The bias criterion follows by testing the two Gaussian scales at
$x=1$ and applying the mean value theorem on the whole line, as in
Lemma~\ref{check:scalebias}.
\end{proof}

To finish the logarithmic-floor assertion for \eqref{r:thirdpoly}
at finite $q>3$, the fixed-floor comparison is already proved in
Section~\ref{pr:rectthird}. We only need a smaller probability of a
fixed downward deviation. For that estimate alone clip at
$M=n^{3/(2q)+\delta}$, with $\delta>0$ small. The sample clipping
probability is $O(n^{-1/2-q\delta})$. By \eqref{r:clippedvariance}
the centered clipped quadratic average has variance at most
$C b(1+M^{(6-q)_+/3})/n$. At $\delta=0$ its power of $n$ is at most
$-1+(15-q)/(8q)$ for $q\le6$, and at most $-5/8$ for $q\ge6$.
Both are strictly below $-1/2$. The population bias from clipping is
$O(bM^{1-2q/3})=o(1)$ and the ends and demeaning cost $O((b/n)^{3/2})$
in probability at a fixed threshold. A sufficiently small $\delta$
therefore gives $\Prob(\widehat V<c^2)=O(hn^{-\eta})$ for some
$\eta>0$. Use the last assertion of Lemma~\ref{r:ordinarysix} for the
outer tails. The factor $n^{-\epsilon}$ absorbs $d_n^{-q}$. The
same two ranges of $|x|$ now give the cubic bound.

The same proof for sums covers the all-pairs single Bartlett matrix of
Corollary~\ref{lag:third}. Its row is an average of rectangular
rows of radii $0,\ldots,b-1$. This gives the same interval estimates
in Lemma~\ref{r:overlapsix}. The separated product and covariance
estimates follow by the same averaging in the proof of
Lemma~\ref{m:far}, with the original blocks of length between $b$
and $2b$ throughout, as in Section~\ref{lag:proof}.

\subsubsection{A bounded score at the dependence endpoint}\label{r:boundedexample}
Let $U_i$ be independent uniforms on $(0,1)$, and let $\xi_i$ be
independent Rademacher variables, independent of the uniforms. Put
\[
 p_r=\tfrac14(1+r)^{-9/2}\{\log(er)\}^{-6},\qquad
 H_i=\1_{\{U_{i-r}\le p_r\text{ for some }r\ge1\}},\qquad
 Z_i=\xi_i+H_i-\E H_i .
\]
The long-run variance is at least one, by independence of the two
summands. Replacing $U_{i-r}$ changes $H_i$ precisely when the
indicator at lag $r$ changes and all the others vanish. For $r\ge1$,
\[
 \delta_{r,v}(Z)^v=2p_r(1-p_r)\prod_{t\ne r}(1-p_t)
                  =2p_r\prod_{t\ge1}(1-p_t)\asymp p_r .
\]
Thus $\sum_r\sqrt r\,\eta_{r,3}$ converges as
$\sum_{r\ge2}r^{-1}(\log r)^{-2}$. Every larger lag power at order three,
and the half-power sum at every order $v>3$, diverge for this
representation. Even $\Theta_{0,6}(Z)=\infty$.

The signed bias can also be evaluated. Put $c_h=\prod_{r=1}^h(1-p_r)$
and $c_*=\prod_{r\ge1}(1-p_r)$. Since $p_r$ decreases, the event
$H_0=H_h=0$ imposes the original thresholds on the common past, and
$h$ additional thresholds on new uniforms. Its probability is
$c_*c_h$. Hence for $h\ge1$,
\[
 0<\gamma_h=c_*(c_h-c_*)\le C\sum_{r>h}p_r\le C h^{-7/2}.
\]
Both the rectangular tail bias and its average over $b,\ldots,2b-1$
are $O(b^{-5/2})$. To obtain these same scores from a nonlinear kernel,
set $f(z)=\tanh z-\E\tanh Z_0$ and take $h(u,v)=u+v+f(u)f(v)$.
Its first projection is $g(z)=z$. Corollary~\ref{u:logthree} thus
gives the cubic bound against $\Phi$ already at
$b=\lceil n^{1/5}\rceil$.

\subsection{Passing from a rectangular window to two complete windows}\label{w:shortproof}

\begin{lemma}[Averaging the short bandwidths]\label{w:short}
The central comparison in Section~\ref{r:centralsec} and its cubic version
in Section~\ref{pr:rectthird} apply to $\widehat V_{\rm T}$, with population
target $v_b$ from \eqref{m:bias}. In particular the floored bound
\eqref{r:floorp} of Theorem~\ref{r:wn} and the clipping bounds in Corollary~\ref{r:cubic}
hold for this window. Section~\ref{r:boundedproof} treats its longer
bandwidth directly with the complete-window matrix.
\end{lemma}
\begin{proof}
Use the same clipped observations $C_i$ at every bandwidth, keeping $X_i$
in the numerator. For $b\le l<2b$, write $P_{i,l}=H_{i,l}^{\circ}-\E H_{i,l}^{\circ}$
for the centered sliding lag sum in Section~\ref{r:lin} with bandwidth $l$.
Set $P_i=b^{-1}\sum_{l=b}^{2b-1}P_{i,l}$ and
$v=b^{-1}\sum_{l=b}^{2b-1}\E H_{i,l}^{\circ}$. The finite-sample identity
\eqref{w:completeidentity} gives
\[
 \widehat V_{\rm T}(C)-v
 =n^{-1}\sum_{i=1}^nP_i+E,\qquad
 E=b^{-1}\sum_{l=b}^{2b-1}E_l-2R_{2b}+R_b ,
\]
where $E_l$ is the rectangular endpoint and demeaning error in \eqref{r:edge}.
It is this single row $P_i$ that enters the square-root expansion \eqref{r:sqrtexact}.

All rectangular estimates are uniform for $b\le l<2b$. The dependence
norm in \eqref{r:rowsensitivity}, the clipping bias in \eqref{r:clipbias},
and the mixed covariance in \eqref{r:Hbounds} pass to the average by the
triangle inequality. For $|J|\ge2b$, Minkowski's inequality gives
\[
 \Big\|\sum_{i\in J}P_i\Big\|_2
 \le b^{-1}\sum_{l=b}^{2b-1}\Big\|\sum_{i\in J}P_{i,l}\Big\|_2
 \le C\sqrt{|J|D}.
\]
Conditional expectation is linear, so the projected-block boundary bound
used in \eqref{r:width} also passes to the average. Consequently the
bandwidth calculation in Section~\ref{r:lin} applies to $Y_i=X_i-xP_i/(2\sqrt{nv})$.
At $p=3$ Lemma~\ref{r:thirdrow} gives \eqref{r:clippedrow}
and \eqref{r:clippedvariance} for the averaged row. The half-power norm of $Y$ is bounded
throughout $|x|\le L=K\sqrt{\ell_n}$. Its long-run standard deviation
differs from $\sigma$ by $O(L\sqrt{D/n})=o(1)$ by the preceding $L^2$
bound. Lemma~\ref{r:variances} now gives the required variance estimate
on \emph{every} interval, including those shorter than $2b$.

It remains to check $E$, since the two sample ends have different weights.
Lemma~\ref{w:ends} and \eqref{r:edge} give $\|E\|_{u/2}\le Cb/n$.
At $u=3$ the exterior-copy argument in Section~\ref{pr:rectthird}
covers the bandwidths obtained there by clipping.
For $3<u<4$, discard $L|E|>n^{-1/2}$ at cost
$C(Lb/\sqrt n)^{u/2}$, as in \eqref{r:powers}. This is
$O(n^{-1/2-\epsilon})$ in that range.
For $u\ge4$, $\sqrt n L E$ has bounded $L^2$ norm. On an interior
test block, \eqref{r:edgewidth} and Lemma~\ref{w:ends} give
$\|\Delta_i(\sqrt n L E)\|_2=O(n^{-1/2})$, as required by
\eqref{m:randomtest}. Finally, for fixed $0<c<\sigma$,
\[
 \Prob(\widehat V_{\rm T}<c^2)
 \le C_c\{n\Prob(|X_0|>M)+D/n+(b/n)^{u/2}\}
\]
for all large $n$, by clipping, the variance bound and the bound on $E$.
This controls a small denominator in the central and intermediate ranges.
Beyond them the floor gives the same numerator tail as in Section~\ref{r:tails}.
\end{proof}

\subsection{Counterexamples for the rectangular statistic}\label{pr:rectexamples}

\subsubsection*{The raw denominator}

The raw correction in~\eqref{r:rawsharp} cannot generally be removed. One bounded i.i.d.\ law works for all large $n$. Let $U$ be uniform on $(0,1)$, put $D=e^{-1/U}$, and choose $X$ by the mixture
\[
 X=\begin{cases}
 1 &\text{with probability }1/2,\\
 1+D &\text{with probability }1/4,\\
 -(3+\E D)&\text{with probability }1/4.
 \end{cases}
\]
The last atom makes $\E X=0$. Consider samples of the form $(1+D,1,\ldots,1)$. Their mixing probability is $2^{-(n+1)}$. Conditional on this choice, $D$ retains its original law. Here $C_n X=D C_n e_1$. For the rectangular matrix in \eqref{defR},
\[
 c_{n,b}:=e_1^T C_n A C_n e_1
 =1-\frac{2(b+1)}n+\frac{n(2b+1)-b(b+1)}{n^2}
 =1-\frac1n-\frac{b(b+1)}{n^2}.
\]
For $b=o(n)$ and large $n$, $0<c_{n,b}<1$. It follows that
\[
 \widehat Q=D^2c_{n,b}/n>0,\qquad
 T_{n,b}=\frac{n+D}{D\sqrt{c_{n,b}}}>\frac nD .
\]
For $0<t<e^{-1}$ one has $\Prob(D<t)=\Prob(U<1/\log(1/t))=1/\log(1/t)$. Putting $t=n/x$ gives
\[
 \Prob(T_{n,b}>x)\ge\frac{2^{-(n+1)}}{\log(x/n)},\qquad x>en .
\]
At each fixed large $n$ this lower bound eventually exceeds every constant multiple of $x^{-s}$ for $s>0$. It proves the obstruction for the cdf error because $1-G_b(x)$ has a Gaussian tail. For the ordinary i.i.d.\ Student statistic with the sample-variance denominator, Leung and Shao~\cite{leungshao} obtain an additive correction exponentially small in sample size.

There is also a Gaussian example. Under i.i.d.\ $N(0,1)$ sampling, $S_n/\sqrt n$ is independent of $C_n X$. The band matrix has both signs on the mean-zero hyperplane. A difference of two coordinate vectors at distance $>b$ is a positive direction. For a negative direction take $v=e_i-e_{i+b}+e_{i+2b}$ with the three sites at least $b$ from the sample ends. Then
\[
 v^T A v=-1,\qquad
 v^T C_n A C_n v=-1-(2b+1)/n-b(b+1)/n^2<0 .
\]
A nonzero combination of a positive and a negative eigenvector can be chosen to be a regular point of the zero level. The Gaussian density is positive near it, so a change of coordinates gives $\Prob(0<\widehat Q<t)\ge c_{n,b}' t$ for all sufficiently small $t>0$. Independence now yields
\[
 \Prob(T_{n,b}>x)
 \ge \Prob(S_n/\sqrt n>1)\Prob(0<\widehat Q<x^{-2})
 \gtrsim_{n,b} x^{-2}.
\]
Thus even Gaussian inputs can violate a global cubic bound for the raw statistic.

\subsubsection*{The largest possible weight with a floor}

For a theorem on this class, input moment $p$ cannot in general support a weight $w_s$ with $s>p$, even under exponentially decaying dependence coefficients. Fix $p<\beta<s$. At each time $i$ take independent marks consisting of a centered Pareto variable $Y_i$ of upper-tail index $\beta$, a positive geometric integer $D_i$, and a standard normal $G_i$. Make all marks mutually independent across time. Use the causal process
\[
 X_k=G_k+\sum_{i\le k}Y_i
 \big(\1_{\{k=i\}}-\1_{\{k=i+D_i\}}+\1_{\{k=i+2D_i\}}\big).
\]
The delayed series converges absolutely in $L^p$ by geometric decay. Its lag-$r$ replacement cost for $r>0$ is bounded by a constant times $\Prob(D=r)^{1/p}+\1_{\{2\mid r\}}\Prob(D=r/2)^{1/p}$. The independent Gaussian component gives positive long-run variance. Choose an interior mark $i$ with $i,i+b,i+2b$ all in the interior at distance at least $b$ from the ends, possible for every large $n$.

On $D_i=b$, its contribution to the data vector is $Y_i v$ for the three-site vector above. The other contributions form a vector independent of $Y_i$ and have positive probability of lying in a bounded ball. On that event, all sufficiently large $Y_i$ force $\widehat Q<0$, while $S_n=Y_i+O_n(1)$.

Thus $\Prob(T^{[d]}_{n,b}>x)\gtrsim_{n,b} x^{-\beta}$ as $x\to\infty$ at every such $n$, for each positive deterministic floor in Theorem~\ref{r:wn}. Since $\beta<s$, the weight $w_s$ fails. For the rate in $n$, the Rademacher calculation \eqref{m:rademacher}
gives an error of order $n^{-1/2}$ at zero for every positive floor.

\begin{proof}[Proof of Proposition~\ref{r:free}]
The bandwidth can exceed the range of Corollary~\ref{r:main}. We therefore calculate the cdf at a single point directly under a Gaussian law. Let $\Gamma$ be its sample covariance matrix and $\tau_n^2=\Var S_n/n$. In the notation of \eqref{w:matrix}, $\widehat Q=X^T C_n A C_n X/n$ for the rectangular window. With absolutely summable covariances, positive long-run variance and $b\to\infty$, $b=o(n)$, Lemma~\ref{r:gaussone} gives $\E\widehat Q=q_b+O(b/n)$ and
\begin{equation}
 \Prob(T_{n,b}\le1)=\Phi(\sqrt{\E\widehat Q}/\tau_n)+O(b/n).        \label{r:onepoint}
\end{equation}

When $b=O(\sqrt n)$ choose $\max(a,1/2)<\beta<1$ in~\eqref{r:gauss}. Then $\tau_n^2=\sigma^2+O(n^{-\beta})$ by summing $(1\wedge |h|/n)|\gamma_h|$. The deficit in $\E\widehat Q$ is of order $b^{-\beta}$, which dominates $n^{-\beta}$, $b/n$ and $n^{-1/2}$. Formula~\eqref{r:onepoint} proves the assertion.

If $b/\sqrt n$ is unbounded, take independent standard normals and a subsequence with $b/\sqrt n\to\infty$. In fact, for this law and any $b\to\infty$, $b=o(n)$, the first-order error at each fixed $x$ is
\begin{equation}
 \Prob(T_{n,b}\le x)-\Phi(x)
 =-\frac{x(x^2+3)}2\,\phi(x)\frac bn+o(b/n),                       \label{r:iidexp}
\end{equation}
where $\phi=\Phi'$. This is the rectangular row of Lemma~\ref{t:iidcheck}.
At $x=1$ the mean shift and variance term each contribute $-\phi(1)b/n$,
so their sum rules out the root-$n$ bound on the chosen subsequence.
The same expansion holds for any positive completion on $\{\widehat Q\le0\}$,
since that event has probability $O((b/n)^2)$ by Lemma~\ref{r:gaussianform}.

\end{proof}

\section{Proofs for the pivotal bandwidth}\label{pr:pivotal}

Throughout this section $B_b=\sigma^2-q_b$ is the rectangular bias.
We first use the Gaussian scale comparison at short bandwidths. A longer
bandwidth requires an estimate for the fluctuation of the denominator
itself.

\subsection{The bandwidth criterion and the class rate}\label{pr:pivclass}

\begin{proof}[Proof of Corollary~\ref{r:pivcor}]
For each fixed process,
\[
 |B_b|\le b^{-a}\sum_{|h|>b}|h|^a|\gamma_h|=o(b^{-a}).
\]
At $b\asymp n^\kappa$ the right side is $o(n^{-1/2})$ already at $\kappa a=1/2$. Apply \eqref{r:piv-bias} to Theorem~\ref{r:wn} and Corollary~\ref{r:main}. For~\eqref{r:pivcompact}, apply the same comparison to Lemma~\ref{r:pivendpoint}, taking the $x$-range fixed at the outset. Lemma~\ref{r:variances} shows that $\Th_{a,2}<\infty$ suffices for the covariance assumption. Only the second-moment dependence norm needs the larger exponent $a$.
\end{proof}

\begin{proof}[Proof of Theorem~\ref{r:wide-pivotal}]
Fix a threshold $x$ and write $v=q_b$. For large $n$, $v$ is bounded away from zero. On $\widehat Q>0$ the raw cdf tests $S_n/\sqrt n\le x\sqrt{\widehat Q}$, for either sign of $x$. To see which fluctuation matters, put
\[
 H_i=X_i\sum_{|h|\le b}X_{i-h},\qquad
 P_i=b^{-1}\sum_{\ell=0}^{b-1}H_{i+\ell}-v,\qquad
 E_n=\widehat Q-v-\frac1n\sum_{i=1}^nP_i .
\]
Each $H_i$ counts the lag products at one site. Averaging $b$ translates preserves their sum except at the two sample ends. Demeaning also enters $E_n$. Lemma~\ref{r:edgelemma} and~\eqref{r:pivpert} give
\[
 \|E_n\|_3\le Cb/n,\qquad
 \Bigl\|n^{-1}\sum_{i=1}^n P_i\Bigr\|_3\le C\sqrt{b/n}.
\]
The second bound is too large to discard its term in the cdf. Move that term to the numerator instead. By the square-root identity~\eqref{r:sqrtexact}, with $Y_i(x)=X_i-xP_i/(2\sqrt{nv})$,
\begin{equation}
 \frac{S_n}{\sqrt n}-x\sqrt{\widehat Q}
 =\frac{1}{\sqrt n}\sum_{i=1}^nY_i(x)-x\sqrt v
   -\frac{x E_n}{2\sqrt v}
   +\frac{x(\widehat Q-v)^2}{2\sqrt v(\sqrt{\widehat Q}+\sqrt v)^2}.
                                                                    \label{r:wide-exact}
\end{equation}
The last term now has expected absolute size $O(|x|b/n)$ on $\widehat Q>0$.
Its dependence on the numerator matters when the sum lies close to the threshold. This is the reason for the concentration argument below.

First consider $|x|\le K\sqrt{\log(en)}$. To approximate the sum in~\eqref{r:wide-exact}, group $k$ consecutive $Y_i(x)$ and divide their sum by $\sqrt k$. Denote the resulting stationary sequence by $Z_j$. Lemma~\ref{r:regroup} gives
\[
 \Th_{1/2,3}(Z)\le C\Bigl(1+\frac{|x|b}{\sqrt{nk}}\Bigr).
\]
Use the smallest integer at least $(1+|x|)^2b^2/n$ for $k$. It keeps this norm bounded while retaining $N=\lfloor n/k\rfloor$ complete groups. Consequently
\[
 N^{-1/2}\asymp\sqrt{k/n}\le n^{-1/2}+(1+|x|)b/n .
\]
Lemma~\ref{r:widecal} uses the numerator tail for shorter sums (Lemma~\ref{r:exitweight}) to gain any fixed power of $(1+|x|)^{-1}$ in this central range. It also bounds the probability that the last, incomplete group or either remainder in~\eqref{r:wide-exact} changes the side of the threshold. Taking one extra power absorbs the factor $1+|x|$ in the last display. For either statistic the result is
\[
 |F_{n,b}(x)-G_b(x)|\le C_{K,s}h_n(1+|x|)^{-s},
 \qquad |x|\le K\sqrt{\log(en)} .
\]

For larger $|x|$ a fixed floor gives $|S_n|/\sqrt n\ge d|x|$ on the relevant tail. A logarithmic floor requires one intermediate interval, where Lemma~\ref{r:denominatorlemma} controls a small variance estimate. With the raw denominator the same reasoning leaves the probability in~\eqref{r:rawsharp}, bounded by $C(b/n)^{p/2-1}\le Ch_n$. The end of Lemma~\ref{r:widecal} gives these tail estimates. It remains to compare $G_b$ and $\Phi$. By~\eqref{r:piv-bias}, their difference is at most $C|B_b|\,|x|e^{-c x^2}$, which can be multiplied by any fixed polynomial weight.
\end{proof}

\begin{proof}[Proof of Corollary~\ref{r:middle-power}]
Set $L_a=\sum_h |h|^a|\gamma_h|$. Then
\[
 |B_b|\le b^{-a}\sum_{|h|>b}|h|^a|\gamma_h|\le L_a b^{-a}.
\]
The bound in Theorem~\ref{r:wide-pivotal} thus contains a decreasing term $L_ab^{-a}$ and an increasing term $b/n$. Their powers agree when $b^{1+a}\asymp n$. At this choice both have order $n^{-a/(1+a)}$, larger than $n^{-1/2}$ because $a<1$.

To see that the balance is necessary for a common bandwidth, consider $x=1$. Independent standard normals have cdf error $-2\phi(1)b/n+o(b/n)$ by~\eqref{r:iidexp}. Lemma~\ref{r:midlower} constructs, in the same bounded class, Gaussian moving averages with $B_b\ge c b^{-a}$. For them the cdf error is at least $c' b^{-a}-C b/n$ in absolute value for large $n$.

Thus one of the two examples gives an error of order at least $\max(b/n,b^{-a})$. If $b\ge n^{1/(1+a)}$ the first term is at least $n^{-a/(1+a)}$. If $b\le n^{1/(1+a)}$ the second is at least that large. The last part of the lemma treats estimates whose constant may depend on the individual process.
\end{proof}

\subsection{Fewer moments and the endpoint at three}\label{pr:pivmoments}

\begin{proof}[Proof of Theorem~\ref{r:fewmom}]
Put $h=b/n\asymp b^{-a}$ and $u=\min(p,4)$. We keep $p$ for the tails of the numerator. The third moment needed to approximate the linearized sum will come from an auxiliary quadratic term. To construct it, write $S_A=\sum_{t\in A}X_t$ for each interval $A$. In $bH_i^\circ$ the terms inside the middle block form one square.

The terms joining it to each adjacent block form a triangle. Splitting each triangle in halves writes it as a sum of products $S_A S_B$. At each depth every site occurs a bounded number of times. Lemma~\ref{r:rectscore} gives the identity.

Replace each $S_A$ in these products by $[S_A]_H=\max(-H,\min(H,S_A))$, and call the resulting average $L_i$. The statistic still uses the original observations. There are two requirements on $H$. First, the mean error in changing the lag sum must be smaller than $h$. The ordinary Fuk--Nagaev estimate, integrated over $|S_A|>H$, gives
\[
 \E|H_i^\circ-L_i|\lesssim \log(2b)H^{2-u}
 \qquad\text{when }H=b^\theta,\quad \theta>1/2.
\]
Second, one innovation must have sufficiently small influence on $L_i$. To estimate the changed factor against its partner $S_B$, expand the changed observation in its innovation windows. At each window the exterior part of $S_B$ can be projected onto independent innovations. Its $L^3$ norm is at most $C\sqrt{|B|}$.

The part inside the window and the boundary error require H\"older's inequality, with $1/3=1/u+1/q$. Summing these local contributions gives a cost $C H^{1-u/q}\log(2b)$ across the depths of the triangle (Lemmas~\ref{r:rectpartner} and~\ref{r:rectscore}). It suffices that this be at most $C\sqrt b$. Thus we choose
\begin{equation}
 \max\{1/2,\ a/(u-2)\}<\theta<\frac{3}{2(6-u)},\qquad
 q=\frac{3u}{u-3},\qquad 1-\frac uq=\frac{6-u}{3}.                \label{r:few-cut}
\end{equation}
The interval is nonempty precisely when $u>p_*(a)$, since $p_*(a)\ge3$. For example, $u=11/3$ works for every $a$ in the theorem. With $\theta=5/8$ the mean error is $O(\log(2b)b^{-25/24})$, and the second cost is $O(\log(2b)b^{35/72})$.

To identify the variance of the linearized sum we must also control the covariance of the clipping error with $S_n/\sqrt n$. Lemma~\ref{r:centredband} first estimates the products with well-separated innovation windows and then sums the remaining pairs. It gives an $O(\sqrt h)$ bound in $L^{u/2}$ after division by $n$.

Lemma~\ref{r:rectcov} combines this with the small mean error above. To return to the original denominator, Lemmas~\ref{r:rectremote} and~\ref{r:recttransfer} estimate the probability of crossing the threshold $x$ on a distant interval. These steps use $\Th_{1/2,p}$ and give~\eqref{r:few-cdf} with $G_b(x)$ in place of $\Phi(x)$. By~\eqref{r:piv-bias} the last change of scale costs at most $C |B_b|\,|x|e^{-c x^2}$. Conversely, for either cdf $F_{n,b}$ the same comparison at one gives
\[
 F_{n,b}(1)-\Phi(1)=-\frac{\phi(1)}{2\sigma^2}B_b+O(h+B_b^2).
\]
Since $B_b\to0$, a pivotal error $O(h)$ at this single threshold forces $|B_b|=O(h)$. Lemma~\ref{r:variances} gives $|B_b|\le Cb^{-a}$ under $\Th_{a,p}<\infty$.

For $a<1$, Lemma~\ref{r:midlower} gives the matching lower bound at $x=1$ on a Gaussian class. For a prescribed fixed floor $d$, rescale that class by a common $L>d$ so its effective floor is $d/L<1$. At $a=1$ use independent Rademacher variables. For even $n$ and any positive denominator the cdf error at zero is $\frac12\,2^{-n}\binom{n}{n/2}\asymp n^{-1/2}$.
\end{proof}

\begin{proof}[Proof of Proposition~\ref{r:fewnecessary}]
Choose $\max(2,p)<\nu<2+2\rho\le3$ and use the i.i.d.\ Gaussian-smoothed Pareto variables in Lemma~\ref{r:paretomedian} at tail index $\nu$. Their $p$th moment is finite and their positive-lag replacement coefficients vanish. For any positive $D_n$,
\[
 \Prob\!\Bigl(S_n/(\sqrt n D_n)\le0\Bigr)-\Phi(0)
 =\Prob(S_n\le0)-\tfrac12\sim c_\nu n^{1-\nu/2},\qquad c_\nu>0 .
\]
Since $\nu/2-1<\rho$, this proves the assertion. At $a=1/2$ this example rules out $p<8/3$.
\end{proof}

\begin{proof}[Proof of Theorem~\ref{r:thirdpiv}]
Put $h=b/n$. Both the covariance tail and the error we can allow in the cdf now have order $n^{-1/3}$. Indeed Lemma~\ref{r:variances} gives
\[
 |q_b-\sigma^2|\le b^{-1/2}\sum_{|\ell|>b}|\ell|^{1/2}|\gamma_\ell|
                 \le Cb^{-1/2}\asymp h .
\]
It remains to approximate the statistic with $q_b$ as its deterministic denominator variance. At three moments the diagonal term $X_i^2$ can have infinite third moment. We therefore split the lag sum at each dyadic innovation window. Products whose two windows are disjoint have a third moment by independence. Their centered sliding average, denoted by $F_i$, goes into the linearized sum. Write $N_i$ for the remaining centered terms. On every interval $J$ with $|J|\asymp n$ their respective sizes satisfy
\[
 \Bigl\|n^{-1}\sum_{i\in J}F_i\Bigr\|_3\le C\sqrt h,\qquad
 \Bigl\|n^{-1}\sum_{i\in J}N_i\Bigr\|_{3/2}\le C n^{-1/3}\asymp h .
\]
Lemma~\ref{w:separated} proves both estimates. The first is the size of the fluctuation that has to be retained. The second is small enough to use as the width of an interval in the cdf comparison. Lemma~\ref{r:thirdcentral} approximates the resulting sum by a Gaussian. Lemma~\ref{r:thirdtransfer} puts the overlapping products and the sample ends back into the statistic, and proves the cubic tail estimate. Finally~\eqref{r:piv-bias} changes $G_b$ to $\Phi$ at cost $Ch|x|e^{-c x^2}$, which proves the three upper bounds.

For sharpness of the rate, the Gaussian examples in Lemma~\ref{r:midlower} already belong to this class. For sharpness of the cubic weight, fix $1\le p<3$ and choose $\max(p,2)<\beta<3$. The delayed Pareto shocks in Section~\ref{r:sharpweight} have a finite $p$th moment and geometrically decreasing replacement coefficients. At every sufficiently large fixed $n$, conditioning on one delay equal to $b$ gives
\[
 \Prob(T^{[d]}_{n,b}>x)\ge c_{n,b,d}\,x^{-\beta}
 \qquad(x\ \text{sufficiently large}).
\]
On that event the large shock makes the estimated variance negative, so the floor fixes the denominator and the numerator retains its Pareto tail. Since $3-\beta>0$, multiplying the cdf error by $x^3$ makes it unbounded. This establishes sharpness within the stated scale of moment assumptions.
\end{proof}

\section{Proofs for complete windows at two bandwidths}\label{pr:two}

We now prove Theorems~\ref{t:high} and~\ref{t:balanced}.
We work first at $p>3$, then treat the endpoint $p=3$, $a=1/2$.
The floor estimates use the same comparison at moderate thresholds.

\subsection{Proof for more than three moments}\label{check:twoabove}
We work with one stationary quadratic summand. For $L=b,2b$ put $Q_{i,L}=S_{i,L}^2/L$. Then
\begin{equation}
 U_i=2Q_{i,2b}-Q_{i,b}=\frac{S_{i,2b}^2-S_{i,b}^2}{b},
 \qquad \widehat V=\frac1n\sum_{i=1}^n U_i+E_n .                  \label{t:row}
\end{equation}
The lag weights in \eqref{flat} give $\E U_i=v_b$.
Lemma~\ref{t:edge} below computes $E_n$ for the observed windows. In particular $\|E_n\|_{p/2}\le Cb/n$. The random fluctuation of the first term in~\eqref{t:row} can be larger. Following the Studentization argument of Jirak~\cite{jems}, we move its linear contribution to the numerator before estimating the crossing probability.

Write $h=b/n$, $R=n^{-1/2}+h$, $y=1+|x|$, and first work on $|x|\le K\sqrt{\log(en)}$. The following choices can depend on the desired central weight $s$.
For $p\ge6$ use $L_i=U_i$, $\Lambda=1$ and $r=3$ in the central comparison.
The numerator tail will still use the full moment order $p$.
In Theorem~\ref{t:balanced} when $3<p<6$ put
\[
 u=\min(p,4),\qquad r=u/2,\qquad \alpha=(6-u)/3,\qquad H_0=b^{1/(2\alpha)}.
\]
Take $H=H_0 y^D$, $\Lambda=1+y^{D\alpha}$, where $D(u-2)>s+2$, and write $[z]_H=\max(-H,\min(z,H))$. Form a truncated summand
\begin{equation}
 L_i=b^{-1}\big([S_{i,2b}]_H^2-[S_{i,b}]_H^2\big),\quad
 v=\E L_i,\quad P_i=L_i-v,\quad D_B=n^{-1}\sum_{i\in B}(U_i-L_i).
                                                                    \label{t:clip}
\end{equation}
For $p\ge6$ read $v=v_b$ and $D_B=0$. Lemma~\ref{t:score} gives
\begin{align}
 |v-v_b|+\sup_{B\subset[1,n]}\E|D_B|
   &\le C H^{2-u}\le C h y^{-D(u-2)}\quad(3<p<6),                  \label{t:rareclip}\\
 \Big\|\sum_{i\in J}P_i\Big\|_3&\le C\Lambda\sqrt{|J|b},&
 \Bigl|\Cov\Bigl(S_J,\sum_{i\in J}P_i\Bigr)\Bigr|&\le C|J| .    \label{t:normcov}
\end{align}
The covariance bound in~\eqref{t:normcov} is uniform in $H$. Thus raising the clipping threshold to retain a tail weight does not increase the mixed term in the variance. There are just two squares in~\eqref{t:clip}, so their clipping errors add without a factor $\log b$. Also $H_0^{2-u}=b^{-3(u-2)/(2(6-u))}\lesssim h$ precisely when $u\ge p_*(a)$ on this bandwidth. Increasing $H$ with $y$ supplies the weight in \eqref{t:rareclip}. It increases $\Lambda$ by a power of $y$, which is absorbed by the block normal approximation.

\paragraph{Normal approximation to the linear term.}
Put $Y_i=X_i-xP_i/(2\sqrt{nv})$, $k=\lceil (y\Lambda)^4 b^2/n\rceil$, $M=\lfloor n/k\rfloor$, $n_0=kM$ and $e_x=\sqrt{k/n}$. Divide the line into cells $C_j$ of $k$ sites and set $Z_j=k^{-1/2}\sum_{i\in C_j}Y_i$, $W_c=e_x\sum_{j=1}^M Z_j$. For large $n$, $k\le b$, $e_x\asymp M^{-1/2}$, $e_x\ge(y\Lambda)^2 h$ and $e_x\le C(y\Lambda)^2R$. Since $h$ decreases polynomially, $\log(eM)\asymp\log(en)$ here.

Lemma~\ref{t:score} gives a bounded half-power $L^3$ dependence norm for $Z$ and for its cell prefixes. The row is stationary because each $L_i$ is the same function of a translated data window. Applying the triangle inequality for standard deviations to an arbitrarily long group of cells in~\eqref{t:normcov} gives $|\sigma_Z-\sigma|\le C|x|\Lambda\sqrt h=o(1)$ upon passage to the limit.

For a threshold that can grow with $n$, Lemma~\ref{r:exitweight} requires tail control on shorter intervals. To check its hypothesis keep the row and $k$ fixed. For every $m\le M$, Jirak's ordinary-sum Fuk--Nagaev bound~\cite[Lemma~A.1]{jirak} for the numerator, and the cubic moment in~\eqref{t:normcov} for the perturbation, give
\begin{equation}
 \Prob\Bigl(\Bigl|\sum_{j\in I}Z_j\Bigr|\ge c_0\sqrt m\,z\Bigr)
 \le C(km)^{1-p/2}z^{-p}+Ce^{-c z^2}+C(y\Lambda)^3h^{3/2}z^{-3}
 \quad (|I|=m,\ z>0).                                             \label{t:child}
\end{equation}
At $K_0\sqrt{\log(em)}\le z\le8K_0\sqrt{\log(em)}$ multiply by $\sqrt m\,z^t$ for any fixed $t>3$. The first term is bounded since $p>3$. For the last use $\sqrt m\le 1/e_x$ and $(y\Lambda)\sqrt h$ times any fixed power of $\log(en)$ is bounded. Increasing $K_0$ handles both Gaussian tails and ensures that $|x|\sqrt v/(\sigma_Z e_x\sqrt M)\le K_0\sqrt{\log(eM)}$.

The shorter-interval criterion now gives error $Ce_x y^{-t}$ at $x\sqrt v$ on the scale of the long-run standard deviation of $Z$. Switching to $s_c^2=\Var W_c$ costs $Ce_x|x|e^{-c x^2}$ by Lemma~\ref{r:variances}. The numerator variance estimate, \eqref{t:normcov}, and $n-n_0<k$ give
\[
 |s_c^2-\sigma^2|
 \le C\big((1+|x|)n^{-1/2}+x^2\Lambda^2 h+k/n\big).
\]
For example, the mixed term in this expansion is
$-x\,\Cov(S_{[1,n_0]},\sum_{i=1}^{n_0}P_i)/(n^{3/2}\sqrt v)$.
The derivative of the Gaussian cdf with respect to its scale at this threshold is bounded by $C|x|e^{-c x^2}$. The change from $v$ to $v_b$ costs at most $C|x|e^{-c x^2}|v-v_b|$ by~\eqref{t:rareclip}, with zero cost in the raw case. Choose $t$ larger than $s$ plus the power of $y$ in $(y\Lambda)^2$. We obtain
\begin{equation}
 |\Prob(W_c\le x\sqrt v)-G_b(x)|\le C_{K,s} R y^{-s}.              \label{t:central}
\end{equation}

\paragraph{Returning to the observed ratio.}
Fix $c_1<c<\sigma$ above the floor for all sufficiently large $n$. Lemma~\ref{t:denprob} bounds the probability of evaluating the square root near zero. In the notation of~\eqref{t:defQ}, for some $\delta>0$,
\begin{equation}
 \Prob(\widehat V<c^2)\le C Q_n\le C R n^{-\delta}.                  \label{t:lowprob}
\end{equation}
Indeed, for $p\ge6$ the bound is $Ch^{p/2-1}$. On the balanced bandwidth with $3<p<6$ it is $C(h^{u/2}+n^{1-u/2})$, and $u/2-1>\rho$ on the whole stated moment range. We will use the stronger, explicit form again in the tails. In what follows write $D=\sum_B D_B$, where the sample partition is specified below. In the raw case put $r=3$.

On $\widehat V\ge c^2$ the cdf decision compares $S_n/\sqrt n$ with $x\sqrt{\widehat V}$. Apply \eqref{r:sqrtexact} at $w=\widehat V$ and subtract the linear contribution of $n^{-1}\sum P_i$ on both sides. A discrepancy from $W_c\le t_x$, with $t_x=x\sqrt v$, requires
\begin{equation}
 |W_c-t_x|\le e_x|V_*|+Cy\big(|E_n+D|+(\widehat V-v)^2\big),\qquad
 V_*=k^{-1/2}\sum_{n_0<i\le n}Y_i .                              \label{t:cross}
\end{equation}
A direct moment bound on a random width loses a power of the rate. Instead we test each width against the sum on a distant interval.

Divide the $M$ complete cells into eleven consecutive intervals of nearly equal length. For each such interval $J$, let $J^*$ denote its original sites and put
\[
 U_J^Z=\E\Big(\sum_{j\in J}Z_j\,\Big|\F_{J^*}\Big),\quad
 R_J^Z=\sum_{j\in J}Z_j-U_J^Z,\quad
 A_J=\E\Big(\sum_{i\in J^*}P_i\,\Big|\F_{J^*}\Big).
\]
The $U_J^Z$ are independent. In partitioning the $n$ original sites into intervals $B$, append the incomplete last cell to the last interval. Lemma~\ref{t:score} and the projection boundary estimate in Lemma~\ref{r:windows} give
\begin{equation}
 \|V_*\|_3+\max_J\|R_J^Z\|_3\le C,\quad
 \max_J\|A_J\|_3\le C\Lambda\sqrt{nb},\quad
 \Bigl\|\sum_{i=1}^nP_i-\sum_J A_J\Bigr\|_3\le C\Lambda b .
                                                               \label{t:widthnorm}
\end{equation}
The last bound charges $C\Lambda b$ to each of eleven interval boundaries and $C\Lambda k$ to the last cell. Discard $|E_n|+\sum_B |D_B|>1$ and the event that the last difference in~\eqref{t:widthnorm} exceeds $n\sqrt{e_x/y}$. Their total probability is at most
\[
 C\big(h^r+\sum_B\E|D_B|+\Lambda^3h^3(y/e_x)^{3/2}\big)
 \le C_{K,s}R y^{-s}.
\]
Indeed $e_x\ge (y\Lambda)^2h$, and all fixed powers of $y$ are bounded by powers of $\log(en)$ on the present range. Expand the square in~\eqref{t:cross} with these exceptions removed. Splitting $E_n$ as in Lemma~\ref{t:edge}, and replacing $W_c$ by $W_0=e_x\sum_J U_J^Z$, yields $|W_0-t_x|\le Cw$ for at least one of the widths
\begin{equation}
 e_x,\quad e_x|V_*|,\quad e_x|R_J^Z|,\quad yA_J^2/n^2,\quad
 y|E_-|,\quad y|E_{BC}|,\quad y|D_B| .                              \label{t:widths}
\end{equation}
For $|x|\ge1$, widths larger than a sufficiently small multiple of $|x|$ have total probability $O_{K,s}(Ry^{-s})$. In order, the random terms cost at most $C(e_x/|x|)^3$, $C(e_x/|x|)^3$, $C\Lambda^3h^{3/2}$, $Ch^r$, $Ch^r$, and $C\E|D_B|$. For smaller widths a crossing forces $\mathcal A=\{|U_j^Z|\ge c'|x|/e_x\}$ for some interval $j$. For $|x|<1$ take $\mathcal A=\Omega$. Applying the ordinary-sum tail at moment three to the block and using $\|R_j^Z\|_3\le C$ gives, for $|x|\ge1$,
\[
 \Prob(\mathcal A)\le C\{M^{-1/2}|x|^{-3}+e^{-c' x^2}
                      +M^{-3/2}|x|^{-3}\}.
\]
In particular $y^l\Prob(\mathcal A)^\eta$ is bounded for every fixed $l,\eta>0$. This factor restores the weight lost in choosing $k$ at a moving threshold.

We estimate each interval width separately. Choose a test interval $I$ distinct from $j$. A width $w$ measurable outside $I^*$ costs at most $Ce_x\Prob(\mathcal A)+C\E[\1_{\mathcal A} w]$ by \eqref{r:concext}, with the other block projections fixed. For $A_J^2$ choose $I\ne J$ as well.

H\"older bounds the last term by $Cy\Lambda^2h\Prob(\mathcal A)^{1/3}$. For $R_J^Z$ and $V_*$ take $I$ separated by at least one full interval from $J$ or the last cell, respectively. Their $L^2$ changes on resampling a cell of $I$ are at most $CM^{-1/2}$ and $CM^{-3/2}$ by the boundary and prefix dependence bounds. The random-width inequality \eqref{m:randomtest}, in units of $e_x$, costs $Ce_x\Prob(\mathcal A)^{1/2}$ for each.

For $V=E_-,E_{BC},D_B$, avoid the one or two original-site intervals on which the displayed factors depend, and their immediate neighbors. Eleven intervals leave a test interval $I\ne j$ at distance at least $c_*n$ even after enlarging the observed windows by $2b$. Replace the innovations in $I^*$ by an independent copy to obtain $V'$.

For an end or demeaning term, Lemma~\ref{t:edge} gives $y|V|\le y|V'|+e_x$ except on an event of probability $C(h^r+n^{-r/2})$. The exterior width costs at most $Ce_x\Prob(\mathcal A)+Cyh\Prob(\mathcal A)^{1-1/r}$. For $V=D_B$ the exterior part costs $Ce_x\Prob(\mathcal A)+Cy\E|D_B'|$, with~\eqref{t:rareclip} supplying its weight.

It remains to test the difference between the two clipping errors when $u<4$, for which a second moment of the raw difference may be unavailable. In units of $e_x$, put $W=(y/e_x)|D_B-D_B'|$. Lemma~\ref{t:edge}, first on $I^*$ and then on a cell $C_l\subset I^*$, yields
\[
 \|W\|_r\le Cb^{-1/2},\qquad
 \|\Delta_{C_l}W\|_r\le C e_x b^{-1/2}.
\]
The first inequality uses $e_x\ge yh$, and the second uses $|C_l|=k$.
Apply Lemma~\ref{width:third} with $L=b$, $M=O(1)$ and
$m=|I|\asymp e_x^{-2}$. Its hypotheses follow from $r\ge3/2$ and
$e_x\gtrsim b^{-1}$. The cost is
\[
 C e_x\Prob(\mathcal A)^{1/2}+C b^{-9/8} .
\]
Here $b^{-9/8}/h=O(b^{-1/8})$ since $h\asymp b^{-a}$ and $a\le1$.
The strict power saves every fixed logarithmic weight in this range.
These bounds cover~\eqref{t:widths}. Combining them with~\eqref{t:central} and~\eqref{t:lowprob} proves, for any of the stated floors,
\begin{equation}
 |F_n(x)-G_b(x)|\le C_{K,s}R(1+|x|)^{-s},
          \qquad |x|\le K\sqrt{\log(en)}.                          \label{t:centralratio}
\end{equation}

\paragraph{The change to standard normal.}
The proof of Corollary~\ref{t:floors} in Section~\ref{pr:floors} uses the numerator tail and~\eqref{t:lowprob} to extend~\eqref{t:centralratio} to larger thresholds. For the pivotal approximation, \eqref{r:piv-bias} bounds the scale
error by $C|\Delta_b|\,|x|e^{-cx^2}$ and gives its first-order term at
$x=1$. The first estimate gives sufficiency of the bias condition and the
expansion at one gives necessity.
Under $\Th_{a,2}<\infty$, Lemma~\ref{r:variances} gives
$\sum_j(1+|j|)^a|\gamma_j|<\infty$. For each fixed process,
\[
 b^a|\Delta_b|\le 2\sum_{j>b}j^a|\gamma_j|\longrightarrow0 .
\]
Proposition~\ref{g:minimax} takes the supremum over processes separately at each $n$.

\subsection{Exactly three moments}\label{check:twoexact}
Here $a=1/2$, $b\asymp n^{2/3}$ and $h=b/n\asymp n^{-1/3}$. The cutoff $H_0$ used above would now have order $\sqrt b$. This is the scale of an ordinary block sum, so its Gaussian tail gives no small clipping error. We use independence of separated innovation windows instead.

Lemma~\ref{w:separated} decomposes $U_i-v_b=F_i+N_i$. The retained products $F_i$ have third moments. The products with overlapping windows obey $\|\sum_{i\in B}N_i\|_{3/2}\le C |B|^{2/3}$ for $|B|\ge2b$. Hence on each of the eleven sample intervals their contribution $D_B=n^{-1}\sum_{i\in B}N_i$ has norm at most $Cn^{-1/3}\asymp h$. Put
\[
 v=v_b,\quad Y_i=X_i-\frac{xF_i}{2\sqrt{nv_b}},\quad
 k=\lceil y^4 b^2/n\rceil,\quad e_x=\sqrt{k/n}\asymp y^2 h .
\]
Lemma~\ref{r:thirdcentral}, with this $F_i$ and $v_b$, gives
\eqref{t:central} for $R=h$. It verifies the variance and the tail
on every shorter interval for both windows. The remaining terms depend
on which windows meet the ends of the sample.

To return to the ratio, use the exact identity
\[
 \widehat V-v_b=n^{-1}\sum_{i=1}^n F_i+E_n+\sum_B D_B.
\]
The three terms have respectively $L^3$ norm $C\sqrt h$, $L^{3/2}$ norm $Ch$ and $L^{3/2}$ norm $Ch$. In particular $\Prob(\widehat V<c^2)\le Ch^{3/2}$ for fixed $0<c<\sigma$. Bounds~\eqref{t:cross}--\eqref{t:widthnorm} hold with $P_i=F_i$, $\Lambda=1$ by Lemma~\ref{w:separated}. Discarding $|E_n|+\sum_B|D_B|>1$ and any large width now costs $O(h^{3/2})$ up to the smaller $O(e_x^3)$ term. The only changed width estimate is for $D_B$. Upon replacing the innovations in the distant $I^*$, all $F_i$, $i\in B$, stay fixed. By the raw-square bound~\eqref{t:remotecost} at $u=3$,
\[
 \|D_B-D_B'\|_{3/2}\le C\sqrt{nb}\,\eta_{\lfloor c_*n\rfloor,3}
       \le C\sqrt b/n,\qquad
 \Prob(|D_B-D_B'|>h)\le C b^{-3/4}\lesssim h^{3/2}.
\]
The exterior term $y|D_B'|$ costs $Ce_x\Prob(\mathcal A)+Cyh\Prob(\mathcal A)^{1/3}$ by H\"older. Thus~\eqref{t:centralratio} follows at the endpoint.

The numerator-tail comparison in Corollary~\ref{t:floors} now completes the proof at $p=3$. Its required exceptional probability is $O(n^{-1/2})$, as just shown, while the target rate is $n^{-1/3}$.

\subsection{Small variance estimates and the choice of floor}\label{pr:floors}

\begin{proof}[Proof of Corollary~\ref{t:floors}]
Apply Lemma~\ref{journal:floor-tail} to $Z_n=S_n/\sqrt n$.
The numerator bound is Lemma~\ref{r:fninput}, and \eqref{t:centralratio}
gives the central estimate with $s=p$. For $c_1<c<\sigma$,
Lemma~\ref{t:denprob} gives $\pi_n=C Q_n$. Since
$a_n=n^{1-p/2}\lesssim R_n$, \eqref{floor:exception} gives
\eqref{t:twoterm}. Multiplication by $(1+|x|)^p$ gives the asserted range
$|x|\le C_0 z_n$, since $Q_n z_n^p=R_n$ and $Q_n=O(R_n)$.

For the whole line use \eqref{floor:weighted} with $r=s=p$. Since
$d_n\le c_1$, we have $d_*^{-1}\le\max(1,c_1)d_n^{-1}$. The lower bound
$d_n\ge c_0\sqrt{\ell_n}/z_n$ therefore gives
\[
 Q_n d_*^{-p}\ell_n^{p/2}\lesssim Q_n z_n^p=R_n,
 \qquad a_n d_*^{-p}\lesssim R_n,
\]
where the second inequality uses $a_n\lesssim Q_n$.
For $d_n=n^{-1/2}$ use \eqref{floor:weighted} with $r=s\le p$. The two
terms together cost $O(R_n+(n\ell_n)^{s/2}Q_n)$ in weight $s$.
Equation~\eqref{r:piv-bias} gives the stated change of Gaussian scale.
\end{proof}

\begin{proof}[Proof of Proposition~\ref{t:floorcounter}]
\emph{The process.} At each time $i$ independently draw a symmetric $Y_i$, an integer $J_i\ge1$ and a uniform sign $\xi_i$. The three marks are independent, with
\[
 \Prob(|Y_i|>t)=\frac{t^{-p}}{[\log(et)]^2}\quad(t\ge1),
 \qquad \Prob(J_i=j)=\frac{j^{-2}}{\sum_{k\ge1} k^{-2}}.
\]
Write $s_i=2^{-J_i}$ and set $X_t=Y_t+\xi_{t-1}(1-s_{t-1})Y_{t-1}$. The tail integral gives $\E|Y_i|^p<\infty$. Only lags zero and one respond to an innovation replacement. The independent sign gives $\gamma_1=0$ and observations at distances greater than one are independent. In particular $\sigma^2=\gamma_0=(1+\E(1-s_0)^2)\E Y_0^2>0$ and $\Delta_b=0$ for every $b$.

\emph{The two adjacent coefficients.} Use the observed-window matrix $A$ in Lemma~\ref{t:edge}. For $i=b+j$, $0\le j<m$, the indices $i,i+1$ lie between $b$ and $2b$ for all large $n$. On these two sites the submatrix is
\[
 \begin{pmatrix} A_{ii}&A_{i,i+1}\\A_{i+1,i}&A_{i+1,i+1}\end{pmatrix}
 =\frac1b\begin{pmatrix} j&j+1\\j+1&j+1\end{pmatrix}.
\]
Indeed, at length $2b$ the earlier of the two indices specifies how many complete windows can contain both. At length $b$ a pair of adjacent indices occurs in $b-1$ windows and an individual site in $b$. The row sums are $d_i=2i-b$, $d_{i+1}=d_i+2$, and the sample average is $\bar d=3b-(7b^2-3b)/n$. For the coordinate vector $v=e_i-(1-s)e_{i+1}$, the sum of its entries is $s$, so \eqref{center:bilinear} gives
\begin{equation}
 v^TC_n A C_n v=\frac{-1+(j+1)s^2}{b}
       +\frac{(\bar d-2d_i)s^2+4s(1-s)}{n}.                        \label{t:negativepair}
\end{equation}
Take $s=s_m=2^{-\lceil\log_2(8\sqrt m)\rceil}$. Then $1/(16\sqrt m)\le s_m\le1/(8\sqrt m)$. Since $b^2/n\le m$, $j+1\le m$, and $\bar d-2d_i\le b$, the positive terms in $b\,v^TC_n A C_n v$ total at most $2m s_m^2+4b s_m/n$. Thus $v^TC_n A C_n v\le-1/(2b)$ for large $n$, at each of the $m$ positions.

\emph{One large mark.} Require $Y_i>n^3$, $\xi_i=-1$, and $s_i=s_m$. This event has probability
\[
 \pi_n\asymp n^{-3p}[\log(en)]^{-2}[\log(em)]^{-2}.
\]
The remaining observations produced by all other marks form a vector $W_i$, independent of the chosen mark. Since $\E\|W_i\|_2^2\le Cn$, the event $\|W_i\|_2\le C'\sqrt n$ has probability at least $3/4$ for a fixed $C'$. On the intersection, $X=Y_i v+W_i$ and $\|C_n A C_n\|_{\rm op}\le5b$. Consequently
\[
 n\widehat V\le-Y_i^2/(2b)+C b\sqrt n\,Y_i+C b n<0,\qquad
 S_n\ge s_mY_i-C'n>x_n,\quad x_n=\frac{n^3}{32\sqrt m}.
\]
Here $b=o(n)$ ensures that the quadratic term dominates, and $m\le n$ for large $n$. The variance floor gives $T_n=S_n$ on this event.

Sum the single-site probabilities over the $m$ positions. At two different positions the required marks are independent, even though the bounds on the remainders $W_i$ can be dependent. Inclusion--exclusion of pairs gives
\[
 \Prob(T_n>x_n)\ge (3/4)m\pi_n-\tbinom m2\pi_n^2\ge m\pi_n/2
\]
for large $n$. Multiply by $x_n^p$ and subtract the exponentially smaller weighted Gaussian tail to obtain~\eqref{t:heavybound}. Finally $\tau<\rho$ is equivalent to $p<2/(1-a)$. This inequality holds at $p_*(a)$ for $1/2\le a<1$, since $p_*(a)<4$ and $2/(1-a)\ge4$.
\end{proof}

The same construction gives a necessary condition on other floors. Keep $0<d_n\le c_1$ and the threshold $x_n$ in the preceding proof. On its negative-variance event $T_n=S_n/(\sqrt n\,d_n)$, so test at $x_n/(\sqrt n\,d_n)$ instead. The Gaussian tail there is still negligible compared with $m\pi_n$. The right side of~\eqref{t:heavybound} is multiplied by $(\sqrt n\,d_n)^{-p}$. This gives the necessary bound on $d_n$ in Section~\ref{t:countersec}.

\paragraph{The Gaussian case.}

We verify the claim following Proposition~\ref{t:floorcounter}. Choose $0<c<\sigma$ and compare with the fixed floor $c$. The laws can differ only on $E=\{\widehat V<c^2\}$. Write $\widehat V=G^TKG$ as in Lemma~\ref{r:gaussone}. The matrix
bounds in its proof give
\[
 \|K\|_{\rm op}\le Cb/n,\qquad \|K\|_{\rm F}^2\le C b/n,\qquad
 \E\widehat V=v_b+O(b/n)\longrightarrow\sigma^2 .
\]
For $|t|\le 1/(4\|K\|_{\rm op})$ diagonalization gives
$\log\E\exp(t(\widehat V-\E\widehat V))\le C t^2\|K\|_{\rm F}^2$
by the one-dimensional Gaussian square formula. Applying it with $t$ a sufficiently small negative multiple of $n/b$ yields $\Prob(E)\le C e^{-c'n/b}$. On $E$, both ratios have absolute value at most $\sqrt n\,|S_n/\sqrt n|$ for large $n$. Thus the difference of the two cdfs, multiplied by $|x|^p$ for $|x|\ge1$, is at most
\[
 n^{p/2}\E\big[|S_n/\sqrt n|^p\1_E\big]
 \le C_p n^{p/2}\Prob(E)^{1/2}=o(n^{-1/2}).
\]
For $|x|<1$ use $\Prob(E)$ directly. This proves the assertion and applies in particular to $U_t^{(3)}$ in \eqref{m:altmodel}.

\paragraph{The lower bound for a prescribed weight.}

Fix $s>2$ and $p_0<s$. In Proposition~\ref{t:floorcounter} replace
the amplitude law by a symmetric one with tail $t^{-\nu}$, where
$\max(2,p_0)<\nu<s$. The $p_0$th moment is finite and the same
one-dependent construction works. At each fixed sufficiently large $n$,
the chosen position, sign and value of $s_m$ in~\eqref{t:negativepair}
have positive probability.

On the bounded-background event there, a sufficiently large positive
amplitude gives $\widehat V<0$ and $S_n\ge s_mY_i-C'n$. For any
deterministic $d_n>0$ it follows that $\Prob(T_n>x)\ge c_{n,b,d}x^{-\nu}$
for all large $x$, so $D_s(F_n,\Phi)=\infty$. In particular, a third
moment is necessary for a general theorem with a prescribed cubic weight.
Under half-power dependence with a separate signed-bias hypothesis,
Proposition~\ref{r:fewnecessary} and Theorem~\ref{t:balanced} give the
respective necessary and sufficient moment bounds for the uniform rate.

\section{Estimates for causal moving windows}\label{pr:causal}
Under the hypotheses of Corollary~\ref{lagwise}, put $q=p/2$ and
\[
 Q_{i,L}=S_{i,L}^2/L,\qquad F_i=2Q_{i,2b}-Q_{i,b},\qquad \E F_i=v_b .
\]
Here the sums use the stationary process, including observations outside the
sample. Lemma~\ref{causvar} controls their fluctuations and their covariance
with the numerator. Lemma~\ref{causconc} quantifies the cost of deleting
incomplete windows and subtracting the sample mean. Lemma~\ref{causrow}
gives a normal approximation for a triangular array of causal rows under
joint replacement of the past.

\begin{lemma}[The variance of the linearized sum]\label{causvar}
For every interval \(J\) of length \(N\),
\[
 \Big\|\sum_{i\in J}(F_i-v_b)\Big\|_q\le C\sqrt{Nb},
 \qquad
 \Big|\Cov\Big(S_J,\sum_{i\in J}F_i\Big)\Big|\le CN .
\]
Moreover \( |\Var S_J-N\sigma^2|\le C\).
\end{lemma}
\begin{proof}
A centered causal row \(H_i\) satisfies
\(\|\sum c_iH_i\|_r\le C_r\|c\|_2\sum_{j\ge0}\delta_{j,r}(H)\),
\(r\ge2\). Indeed, expand in past martingale differences, apply the
martingale moment inequality at each lag, and sum. Factoring the difference
of two squares gives
\[
 \delta_{j,q}(Q_{\cdot,L})\le
 C L^{-1/2}\sum_{h=0}^{L-1}\mathbf1_{\{j\ge h\}}\delta_{j-h,p}.
\]
Summing over $j$ proves the first assertion. Since $\Theta_{1,2}<\infty$,
\eqref{r:gammasum}--\eqref{r:varidentity} give $|\Var S_J-N\sigma^2|\le C$.

For the mixed covariance, fix \(i,L\) and expand each triple
\(X_v X_s X_t\), \(v\in J,\ s,t\in[i-L+1,i]\), by telescoping the products
of their dyadic conditional expectations. At radius \(j\) the changed
factor has third norm \(e_j\le C\sum_{j\le h<2j}\delta_{h,3}\), with the
first scale bounded by a constant. Hence \(\sum_j j e_j<\infty\).
In any triple with nonzero expectation both partners lie within \(8j\) of
the changed factor. Otherwise one centered factor is independent of the
other two. The sum of projected variables on \(k\) sites has third norm
\(O(\sqrt{k})\) by the first inequality of the proof.
If the changed factor is \(X_v\), at most \(L+16j\) choices of \(v\)
contribute, and each partner sum has third norm \(O(\sqrt{\min(j,L)})\).
The factor \(1/L\) in \(Q_{i,L}\) leaves a bound \(Cj e_j\). If the
changed factor is \(X_s\) or \(X_t\), there are \(L\) choices for its
center and the other two norms are \(O(\sqrt j)\) and
\(O(\sqrt{\min(j,L)})\). This gives the same bound. Sum over scales and
then over \(i\in J\).
\end{proof}

\begin{lemma}[Concentration of the moving squares]\label{causconc}
Under the assumptions of Corollary~\ref{lagwise}, outside an event of
probability \(O(n^{-1/2})\),
\[
 \Big|\frac1n\sum_{i=1}^n(F_i-v_b)\Big|\le Cn^{-1/4},\qquad
 \Big|\widehat V_{\rm T}-\frac1n\sum_{i=1}^n F_i\Big|\le Cn^{-1/2}.
\]
\end{lemma}
\begin{proof}
The maximal inequality in Lemma~\ref{causmax} gives, for the largest
absolute prefix sum \(M_L\) on an interval of \(L\) observations,
\[
 \Prob(M_L>z)\le C L z^{-p}+C\exp(-c z^2/L).
\]
The same bound holds for \(X_i^{(b)}=\E(X_i\mid
\varepsilon_{i-b+1},\ldots,\varepsilon_i)\), whose lag coefficients
are bounded by those of \(X_i\).

First consider a block of \(b\) moving squares and write its average as
\(G_\ell=b^{-1}\sum_{i=(\ell-1)b+1}^{\ell b}(F_i-v_b)\).
Use the \(b\) successive innovations as a single input. If \(\delta'_{j,q}\)
is the resulting replacement coefficient, factoring the squares and summing
the changes over this input gives, for \(j\ge4\),
\[
 \delta'_{j,q}\le C\sqrt b
             \sum_{(j-3)b\le h\le(j+1)b}\delta_{h,p}.
\]
Indeed, for each lag there are \(O(b^2)\) possible triples consisting of the
square index, its changed summand and the replaced coordinate. The coefficient
is \(O(b^{-3/2})\) per triple. Each lag occurs in at most five of the
displayed intervals, up to endpoints. Hence \(\sum_{j\ge m}\delta'_{j,q}
\le Cm^{-a}\). For the first four coefficients use
\(\|G_\ell\|_q\le C\). With \(N=\lfloor n/b\rfloor\), Lemma~\ref{causmax}
at threshold \(n^{3/4}/b\) bounds the probability for the complete blocks by
\begin{equation}
 C b^{q-1}n^{1-3q/4}+C\exp(-c\sqrt n/b).                         \label{causyoung}
\end{equation}

For larger \(b\), project each \(X_i\) onto its last \(b\) innovations.
The reverse martingale differences used in Lemma~\ref{causmax} give a
window-sum error \(C\sqrt L\,\Delta_{b,p}\) in \(L^p\).
Factoring a square changes its stationary contribution by
\(O(\Delta_{b,p})\) in \(L^q\). Center each projected square at its own expectation. The difference
between the original and the projected centered averages has \(L^q\) norm
at most \(C\Delta_{b,p}\), since centering at most doubles the norm of
their difference. Markov's inequality for the average therefore costs
\(C n^{q/4}\Delta_{b,p}^q\). Form the normalized sums of these centered squares,
using divisor \(b\) also for a last short block. The sums are independent
within each of four residue classes. Each block sum \(V\) is bounded by
\(C+C M_{3b}^2/b\). Thus for \(y\) above a fixed constant,
\[
 \Prob(|V|>y)\le C b^{1-q}y^{-q}+C e^{-cy},\qquad \E V^2\le C .
\]
In each class truncate at \(x=n^{3/4}/b\). Put \(A=b^{1-q}\).
The omitted-event probability is at most \(CN(Ax^{-q}+e^{-cx})\).
The total centering correction is \(O(N(Ax^{1-q}+e^{-c'x}))=o(x)\)
since \(NAx^{-q}=O(n^{1-3q/4})\). Integration of the last tail bound gives
\(\E|V\mathbf1_{\{|V|\le x\}}|^{q+1}\le C(1+Ax)\).
Apply the independent Fuk--Nagaev inequality to the centered, truncated
variables. The resulting bound for the full average, including the
projection error, is
\begin{equation}
 C\bigl(n^{q/4}\Delta_{b,p}^{\,q}
       +n^{1-3q/4}+b^q n^{1-3(q+1)/4}
       +e^{-c\sqrt n/b}\bigr).                                    \label{causold}
\end{equation}
Here \(x^2/N\asymp\sqrt n/b\). The exponential term from removing a large
single \(V\) is smaller.

Let \(B_p=3(p-4)/(4(p-2))\). If \(\beta\le B_p\), \eqref{causyoung}
is \(O(n^{-1/2})\). Otherwise \(\beta a>1/4+1/p\) since
\(B_p(1+1/p)-(1/4+1/p)=(2p^2-11p-4)/(4p(p-2))>0\) for \(p\ge6\).
Now \(\Delta_{b,p}\le C b^{-a}\) and \eqref{causold} is \(O(n^{-1/2})\).

For example, at $p=6$, $a=5/4$, $b\asymp n^{2/5}$, the first
probability estimate \eqref{causyoung} gives a polynomial term
$b^2n^{-5/4}\asymp n^{-9/20}$. The three polynomial terms of
\eqref{causold} are bounded by $C n^{-3/4}$, $C n^{-5/4}$ and
$C n^{-4/5}$, respectively. Bounding the linear sums inside a square
is what permits this bandwidth.

It remains to pass from stationary squares to observed squares. Each missing
end contribution, and also the last incomplete block in \eqref{causyoung},
is bounded by \(C(M_{3b}^2+b)/n\) on the relevant end interval.
Taking \(M_{3b}\le C n^{1/4}\) costs \(O(bn^{-p/4}+e^{-c\sqrt n/b})\).
Abel summation bounds the demeaning error by \(C b M_n^2/n^2\),
since the coefficients of \(\sum_{i=L}^n S_{i,L}\) have total variation
at most \(2L\). Taking \(M_n\le Cn^{3/4}/\sqrt b\) costs
\(O(b^{p/2}n^{1-3p/4}+e^{-c\sqrt n/b})\).
Both costs are \(O(n^{-1/2})\), and both corrections are \(O(n^{-1/2})\).
\end{proof}

\begin{lemma}[Normal approximation under joint replacement of the past]\label{causrow}
For a centered stationary causal row \(W\), let
\(\lambda_{m,r}=\|W_0-W_0^{[m]}\|_r\), where all innovations at times
\(-m,-m-1,\ldots\) are replaced jointly. Suppose that \(r\ge3\),
\(c>1/(2r)\) and
\[
 K_{c,r}(W)=\|W_0\|_r+\sum_{m\ge1}m^c\lambda_{m,r}\le K .
\]
If the long-run variance is bounded below by \(s_-^2>0\), the sum of
\(n\) terms, divided by its own standard deviation, has Kolmogorov error
at most \(C n^{-1/2}\), uniformly in these rows.
\end{lemma}
\begin{proof}
Put \(W_{i,m}=\E(W_i\mid\varepsilon_{i-m+1},\ldots,\varepsilon_i)\) and
\(e_m=\|W_i-W_{i,m}\|_r\). Conditional Jensen gives \(e_m\le\lambda_{m,r}\)
and \(e_m\le2e_j\) for \(j\le m\). Averaging over \(m/2\le j\le m\) yields
\(e_m\le CK m^{-1-c}\). Joint conditioning also gives
\(K_{c,r}(W_{\cdot,m})\le K\).
Split \(W_i-W_{i,m}\) into increments for the radii \(m,2m,4m,\ldots\).
For an increment of radius \(2d\), summation in residue classes of period
\(2d\) bounds its \(N\)-term sum in \(L^r\) by \(C\sqrt{Nd}\,e_d\).
Summing the geometric series gives
\begin{equation}
 \Big\|\sum_{i=1}^{N}(W_i-W_{i,m})\Big\|_r
       \le CK\sqrt N\,m^{-c-1/2}.                                 \label{causlocal}
\end{equation}
To see uniform nondegeneracy of the finite-sample variances, let
\(f_h=\|P_{-h}W_0\|_2\), where \(P_k\) is the martingale difference at
innovation \(k\) in the past filtration. Orthogonality gives
\(\sum_{h\ge j}f_h^2\le e_j^2\). On each dyadic interval \([j,2j)\),
Cauchy--Schwarz bounds \(\sum h^{c+1/2}f_h\) by \(Cj^{c+1}e_j\).
One needs the sum over dyadic intervals here. The pointwise bound
$e_j=O(j^{-1-c})$ alone would give a constant on each of them.
For dyadic $j\ge2$ and $j/2\le l<j$, nested conditioning gives
$e_j\le2e_l\le2\lambda_{l,r}$. Therefore
\[
  j^{c+1}e_j\le C_c\sum_{j/2\le l<j} l^c\lambda_{l,r},
  \qquad
  \sum_{j=2,4,\ldots}j^{c+1}e_j\le C_c K .
\]
The intervals on the right are disjoint. This proves the claimed uniform
summability. The covariance convolution bound now gives
\(\sum_{h\ge1}h^{c+1/2}|\Cov(W_0,W_h)|\le C K^2\), also for \(W_{\cdot,m}\). For either row $V$ put
$s(V)^2=\sum_h\Cov(V_0,V_h)$ and $\zeta=\min(1,c+1/2)$. Counting pairs gives
\[
 \big|N^{-1}\Var S_N(V)-s(V)^2\big|
 \le\sum_h\min(1,|h|/N)|\Cov(V_0,V_h)|
 \le C K^2 N^{-\zeta}.
\]
Thus the variance comparison is uniform in the window length and the row.
Dividing \eqref{causlocal} by \(\sqrt N\) and letting
\(N\to\infty\) shows that the two long-run standard deviations differ by
at most \(CKm^{-c-1/2}\).

Choose \(m=\lfloor n^\eta\rfloor\) with \(\eta<1\) so close to one that
\(\eta(c+1/2)>1/2+1/(2r)\). The finite-window row satisfies Assumption 5.1
of Jirak~\cite[Theorem 5.2]{bernoulli} at moment three. Its uniform moment,
whole-past replacement and variance bounds were just verified. That theorem
gives the claimed rate for the projected row at its own variance. By
\eqref{causlocal} and Markov's inequality, the normalized sums differ by
more than \(n^{-1/2}\) with probability at most
\(C n^{r/2}m^{-r(c+1/2)}=O(n^{-1/2})\). Their standard deviations after
division by \(\sqrt n\) differ by \(O(m^{-c-1/2})\). Bounded Gaussian
density and the Gaussian scale derivative complete the comparison.
\end{proof}

\section{Proof of the minimax lower bound}\label{pr:minimax}

The proof uses the likelihood and two-threshold argument of \cite[proof of Proposition 2.4, Steps 2--4]{clz}. We change the length of the covariance perturbation to fit the fixed exponent $a$. To see how the length is chosen, perturb $L$ successive lag coefficients
by $t/L$. The weighted dependence sum costs order $tL^a$, and the
squared Frobenius norm of the change in the sample covariance is of
order $nt^2/L$. We want the first quantity bounded and the second of
order $t$. Thus we take
\[
   t=L/n,\qquad L^{1+a}\asymp n,\qquad t\asymp n^{-a/(1+a)}.
\]
Only the Gaussian alternative uses $L$. The denominator remains arbitrary.

\begin{lemma}[Two Gaussian alternatives]\label{g:pair}
Take $L=\lfloor n^{1/(1+a)}\rfloor$ and $t=L/n$. Let $P_0$ be standard Gaussian white noise and under $P_1$ put
\[
 X_i=q^{-1}\biggl(\varepsilon_i+\frac tL\sum_{j=1}^L\varepsilon_{i-j}\biggr),
 \qquad q^2=1+t^2/L,
\]
with i.i.d.\ standard Gaussian innovations. Both laws belong to $\mathcal P_{a,p}(M)$. Their long-run standard deviations satisfy $s_0=1$, $s_1=(1+t)/q=1+t+o(t)$. For the laws of their length-$n$ samples, $\chi^2(P_1,P_0)=O(t)$. If $u=n^{-1/2}\1$, $W=u^{\mathsf T}X$, and $R=X-Wu$, then under either law
\begin{equation}
\TV\bigl(\mathcal L_j(W,R),\,N(0,s_j^2)\otimes\mathcal L_j(R)\bigr)\le C t^{3/2}.\label{g:ind}
\end{equation}
\end{lemma}
\begin{proof}
The envelope for positive lags is bounded by $C_p t/L$ through lag $L$ and zero thereafter. Its weighted sum is bounded by $C_p tL^a\le C_p$. The lag-zero variance is one. For $1\le h\le L$ the covariance under $P_1$ equals $q^{-2}\{t/L+(L-h)t^2/L^2\}$. All other positive lags vanish. This gives the asserted $s_j$ and $s_1\ge1$ for large $n$.

Write $\Sigma_1=I_n+H$ for the sample covariance matrix. The row sums of $|H|$ give $\|H\|_{\rm op}\le Ct$, and counting nonzero entries gives
$\|H\|_{\rm F}^2\le Cnt^2/L=Ct$. If $\lambda_i$ are the eigenvalues of $H$, Gaussian integration gives $1+\chi^2=\prod_i(1-\lambda_i^2)^{-1/2}$. Taking logarithms proves the divergence bound. Under $P_0$ the two coordinates in \eqref{g:ind} are independent. Under $P_1$ at most $2L$ rows have row sum different from $s_1^2$, by at most $Ct$. Thus
\[
 \|\Sigma_1u-s_1^2u\|\le Ct\sqrt{2L/n}=O(t^{3/2}).
\]
Use the coordinate $W$ along $u$ and $n-1$ orthonormal coordinates for $R$ in $u^\perp$. In these coordinates the covariance is nonsingular. Replacing $W$ by an independent $N(0,s_1^2)$ affects only its first row and column. The Frobenius change is at most $\sqrt{2}\|\Sigma_1u-s_1^2u\|$. Both covariances have eigenvalues bounded away from zero. After whitening, the same Gaussian product formula gives $\chi^2=O(t^3)$, and hence total variation $O(t^{3/2})$. This proves \eqref{g:ind}.
\end{proof}

\begin{lemma}[Two cdf thresholds determine the scale]\label{g:detect}
Let $P_0,P_1,t,s_0,s_1$ be as in Lemma~\ref{g:pair}. One may augment
both laws by the same independent randomization. For every common positive
measurable function $D$ of the sample and this randomization, put
\begin{equation}
 \epsilon(D)=\max_{\substack{j=0,1\\x=1,2}}
       \big|\E_j\Phi(xD/s_j)-\Phi(x)\big| .                         \label{g:two}
\end{equation}
There are constants $c>0$ and $n_0$ such that $\epsilon(D)\ge ct$ for
every $n\ge n_0$ and every such $D$.
\end{lemma}
\begin{proof}
The test at one gives a mean for $\Phi(D)$. The test at two controls its
variance. We use the strict concavity argument of Cai, Lu and
Zhang~\cite[proof of Proposition 2.4, Step 4, (3.16)--(3.19)]{clz}
and keep the errors in the inequalities. Write $\epsilon=\epsilon(D)$,
$V=\Phi(D)$, $v=\Phi(1)$ and $g(w)=\Phi(2\Phi^{-1}(w))$, with $g(1)=1$.
Since $g'(w)=2\exp[-3(\Phi^{-1}(w))^2/2]$, the graph lies strictly
below its tangent at $v$ away from $v$, and $g''(v)<0$. Taylor's formula
near $v$ and compactness on the remainder of $[1/2,1]$ give a constant $c_0>0$ with
\[
 g(v)+g'(v)(w-v)-g(w)\ge c_0(w-v)^2 .
\]
Under $P_0$ we have $s_0=1$, so $|\E_0 V-v|\le\epsilon$ and
$|\E_0 g(V)-g(v)|\le\epsilon$. Hence $\E_0(V-v)^2\le C\epsilon$.
For $\Lambda=dP_1/dP_0$ the likelihood ratio is the same on the augmented
space. Cauchy--Schwarz and Lemma~\ref{g:pair} yield
\[
 |\E_1V-\E_0V|
    =|\E_0[(\Lambda-1)(V-v)]|
    \le C\sqrt{t\epsilon}.
\]
It suffices to treat $\epsilon\le\epsilon_0$ for a small fixed
$\epsilon_0$, since $t\to0$. On $D\notin[1/2,2]$, $|V-v|$ is bounded
below by a positive constant. Its probability under $P_0$ is at most
$C\epsilon$. Total variation is at most $\tfrac12\sqrt{\E_0(\Lambda-1)^2}
\le C\sqrt t$, so $P_1(1/2\le D\le2)\ge1/2$ for all large $n$.
Because $s_1-1\asymp t$ and $s_1>1$, the mean-value theorem on this
event gives $\Phi(D)-\Phi(D/s_1)\ge c_1t$. The integrand is nonnegative
for every $D>0$. Consequently
\[
 c_2t\le \E_1\{\Phi(D)-\Phi(D/s_1)\}
       \le 2\epsilon+C\sqrt{t\epsilon}.
\]
Dividing by $t$ gives $\epsilon/t\ge c$ for a fixed $c>0$.
\end{proof}

\begin{proof}[Proof of Proposition~\ref{g:minimax}]
Fix a denominator, and let $\delta$ be its worst Kolmogorov error on the
two Gaussian alternatives and all $|\mu|\le1$. If $D_n(Y)=0$, the statistic
is zero. An atom of a law at distance at most $\delta$ from the continuous
normal cdf has mass at most $2\delta$. Replacing zero denominators by one
therefore gives a positive denominator and worst error at most $3\delta$.

For a translation-invariant denominator the error is the same at every
$\mu$, so the supremum defining $\delta$ can be taken at $\mu=0$. Take
$D=D_n(R)$ after this replacement. Lemma~\ref{g:pair} allows $W$ to be
replaced by an independent $N(0,s_j^2)$ in the event $W\le xD$ at
cost $Ct^{3/2}$. Thus $\epsilon(D)\le3\delta+Ct^{3/2}$.

For a general denominator, average its cdf over a mean $U$ uniform on
$[-1,1]$, independent of $X$. Since $X+U\1=R+(U+\bar X)\1$, the cost
of replacing $U+\bar X$ by $U$, conditionally on $X$, is at most
$\min(1,|\bar X|/2)$ in total variation. Its expectation is $O(n^{-1/2})$
under either law, by the bounded covariance operator norms. With
$D=D_n(R+U\1)$, Lemma~\ref{g:pair} can now be applied keeping $U$
independent. At $x=1,2$ this gives
\[
 ct\le\epsilon(D)\le 3\delta+C n^{-1/2}+Ct^{3/2}.
\]
As $t\asymp n^{-a/(1+a)}$ and $a<1$, both remainder terms are $o(t)$.
The asserted lower bound follows uniformly in $D_n$.
\end{proof}

\section{Proofs for Studentized \texorpdfstring{$U$}{U}-statistics}\label{u:proof}

\subsection{The canonical kernel}\label{u:canonical}
The Hoeffding decomposition and the leave-one-out formula determine the two errors. Put
\begin{equation}
 H_n=\frac1{n-1}\sum_{i<j}r_{ij},\qquad
 z_i=\frac1{n-2}\sum_{j\ne i}r_{ij}.
\end{equation}
Collecting the terms in \eqref{u:feasible} gives
\begin{equation}
 \frac{\sqrt n}{2}(U_n-\theta)=\frac{\sum_i g_i+H_n}{\sqrt n},
 \qquad \widehat g=C_n(g+z).
 \label{u:ident}
\end{equation}
The first identity includes the finite-sample bias of $U_n$ about $\theta$.
For a partition of the sample, let $H_{BC}$ denote the part of $H_n$ with
$i\in B$, $j\in C$ and $i<j$. We shall bound the canonical pairs and the
estimated scores under either condition
\begin{equation}
 \Th_{1/2,p}(X)<\infty\qquad\text{or}\qquad\Theta_{1,p}(X)<\infty .
                                                             \label{u:observationlags}
\end{equation}
The additional hypothesis on the true projection in \eqref{u:conditions}
enters when we approximate its Studentized sum.

\begin{lemma}[Weighted sums of canonical pairs]\label{u:pair}
If \eqref{u:observationlags} holds at $p\ge2$ and a deterministic array satisfies $|c_{ij}|\le |v_i w_j|$, then
\begin{equation}
 \Big\|\sum_{i\ne j}c_{ij}r_{ij}\Big\|_p\le C\|v\|_{\ell^2}\|w\|_{\ell^2}.
 \label{u:2form}
\end{equation}
In particular $\|H_n\|_p\le C$, $\sup_i\|z_i\|_p\le C/\sqrt n$, and for any subset $J$ and weights $v$,
\begin{equation}
 z_{i,J}=\frac1{n-2}\sum_{l\in J,\,l\ne i}r_{il},
 \qquad \Big\|\sum_i v_i z_{i,J}\Big\|_p
       \le \frac{C\sqrt{|J|}}n\|v\|_{\ell^2}.
 \label{u:row}
\end{equation}
\end{lemma}

\begin{proof}
For dyadic $m=1,2,4,\ldots$ set $W_{i,m}=(\varepsilon_j:|j-i|<m)$
and $X_{i,m}=\E(X_i\mid W_{i,m})$. In either case of \eqref{u:observationlags},
\begin{equation}
 \sum_{m=2,4,\ldots}m\sup_i\|X_{i,m}-X_{i,m/2}\|_p<\infty .   \label{u:dyadicinput}
\end{equation}
For the envelope use \eqref{r:dyad}, with the first two radii bounded by
$C\|X_0\|_p$. For the individual coefficients, replace the pairs of
innovations at radii $m/2\le r<m$ successively by independent copies.
Averaging these copies gives the smaller conditional expectation, so by
conditional contraction the increment costs at most
$\sum_{m/2\le r<m}\delta_{r,p}(X)$. Each $r\ge1$ occurs just once, with
$m\le2r$. The same argument applies to the scores since
$\delta_{r,p}(g)\le L\delta_{r,p}(X)$.

At each radius we center the kernel against the marginal law of that
window. Integrating out either of two independent windows will then give zero.

Writing $F_m$ for the law of $X_{0,m}$, set
\[
 h_m^\circ(u,v)=h(u,v)-\int h(u,y)\,dF_m(y)-\int h(x,v)\,dF_m(x)
                  +\iint h(x,y)\,dF_m(x)\,dF_m(y).
\]
Put $K^{(m)}_{ij}=h_m^\circ(X_{i,m},X_{j,m})$ and $K_{ij,m}=K^{(m)}_{ij}-K^{(m/2)}_{ij}$, keeping $K^{(1)}_{ij}$ at $m=1$. Each increment integrates to zero in either independent window argument. The Lipschitz inequality bounds its $L^p$ norm by a number $d_m$ for \emph{any coupling} of the two windows with the correct marginals, and
\begin{equation}
 r_{ij}=\sum_m K_{ij,m},\qquad
 \sum_m m\,d_m<\infty .
 \label{u:budget}
\end{equation}
For $m\ge2$ we may take $d_m=CL\|X_{0,m}-X_{0,m/2}\|_p$, with a finite
$d_1$. In each integral couple the independent copies at the two radii
by their nested windows. The Lipschitz bound in the changing argument
then gives the same estimate, regardless of the coupling of the two
observed windows. Equation~\eqref{u:dyadicinput} gives the sum in \eqref{u:budget},
and $L^p$ convergence gives the series identity even for overlapping windows.
Applying \eqref{u:dyadicinput} to the score gives
$g_i=\sum_sG_{i,s}$, with centered increments of norm at most $a_s$ and
$\sum_s s a_s<\infty$.

We give the summation argument at radius $m$. Pairs with $|i-j|\le12m$ cost at most $C m d_m\|v\|_{\ell^2}\|w\|_{\ell^2}$ by summing their shifts and using Cauchy--Schwarz. For the other pairs split the innovation line into intervals of length $m$. Give each interval one of two independent fair colors. Retain center $i$ for the first argument when the five intervals centered on its containing interval all have color one. Use color two for the second argument. Every distant pair is retained with probability $2^{-10}$ since the two sets of five intervals are disjoint. Thus its sum is $2^{10}$ times the color expectation of the retained sum. The two retained families depend on disjoint innovations when the colors are fixed.

In each family take residue classes modulo $2m+1$ to make its windows mutually independent. For one pair of classes, condition first on the second family and apply the martingale square-sum inequality in the first. For fixed $i$, condition instead on the first argument and apply it in the second family. The two inequalities are
\[
 \Big\|\sum_{i,j}c_{ij}K_{ij,m}\Big\|_p^2
 \le C_p\sum_i\Big\|\sum_j c_{ij}K_{ij,m}\Big\|_p^2
 \le C_p^2 d_m^2 \sum_{i,j}c_{ij}^2 .
\]
Conditional centering holds because each argument is integrated against its marginal. The sums here run over the selected classes, with the distant-pair restriction included in the coefficients. Summing the class bounds by Cauchy--Schwarz costs at most $2m+1$. Jensen's inequality for the colors and \eqref{u:budget} prove \eqref{u:2form}.

We will also need the sharper one-row estimate at a single radius. If $|J|=N$, $|c_l|\le1$, then
\begin{equation}
 \Big\|\sum_{l\in J,\,l\ne j}c_l K_{jl,m}\Big\|_p
       \le C_p\sqrt{m N}\,d_m .
 \label{u:singlerow}
\end{equation}
Within $2m$ of $j$ the total cost is $C\min(m,N)d_m$. Outside this range condition on $W_{j,m}$, split $J$ into the same residues and sum centered independent terms. The sum of the square roots of the class sizes is at most $\sqrt{(2m+1)N}$. Finally \eqref{u:row} and the assertions about $H_n$ and $z_i$ follow from \eqref{u:2form} with the indicated index restrictions.
\end{proof}

We record the tail bound for the numerator in \eqref{u:ident}. Write
$S_g=\sum_{i=1}^n g_i$. At data order $p\ge3$, splitting the threshold and
using $\|H_n\|_p\le C_p$ gives, for $t>0$,
\begin{equation}
 \begin{aligned}
 \Prob\bigl(|S_g+H_n|\ge\sqrt n\,t\bigr)
 &\le \Prob\bigl(|S_g|\ge\sqrt n\,t/2\bigr)+C_p n^{-p/2}t^{-p}\\
 &\le C_p\bigl(e^{-c t^2}+n^{1-p/2}t^{-p}\bigr).
 \end{aligned}                                                    \label{u:feasibletail}
\end{equation}
Both assumptions in \eqref{u:observationlags} give $\Theta_{1/2,p}(g)<\infty$,
so \eqref{m:FN} applies in the second line. The first line also allows a
stronger tail estimate for the true scores.

\subsection{The empirical projection in the variance estimate}\label{u:empirical}
For complete windows there is a quick consequence of Lemma~\ref{u:pair}. On a window $B$ of length $m$ the centered score sums have norms
\[
 \Big\|\sum_{i\in B}(g_i-\bar g)\Big\|_p\le C\sqrt m,\qquad
 \Big\|\sum_{i\in B}(z_i-\bar z)\Big\|_p\le C\sqrt{m/n}.
\]
The first is the ordinary weighted-sum bound, and the second is \eqref{u:row}. Multiplying, dividing by $m$, and averaging complete windows gives an $O(n^{-1/2})$ error in $L^{p/2}$ for each Bartlett window and hence for two scales. This also explains why using only $\sup_i\|z_i\|_p$ loses a factor $\sqrt b$. The rectangle requires an estimate for a band of products. We give one that allows both signs and restrictions to parts of the sample. Those restrictions will matter in the distributional comparison.

\begin{lemma}[A band of products with the empirical projection]\label{u:cross}
Let $|A_{ij}|\le C$, with $A_{ij}=0$ for $|i-j|>2b$, $1\le b\le n$. For arbitrary deterministic subsets $I,J,K$ of the sample, put
\[
 V_{IJK}=\frac1n\sum_{j\in J}
       \biggl(\sum_{i\in I}A_{ij}g_i\biggr)z_{j,K}.
\]
If \eqref{u:observationlags} holds at $p\ge2$,
\begin{equation}
 \|V_{IJK}\|_{p/2}\le C(n^{-1/2}+b/n).
 \label{u:band}
\end{equation}
\end{lemma}
\begin{proof}
Expand $g_i$ and $r_{jl}$ by \eqref{u:budget}. Fix radii $s,t$ for $G_{i,s}$ and $K_{jl,t}$, and write $M=\max(s,t)$. Before the divisor $n(n-2)$ the sum has terms $A_{ij}G_{i,s}K_{jl,t}$ with $l\ne j$. We claim its norm is at most
\begin{equation}
 C(n^{3/2}+nb)st\,a_s d_t .
 \label{u:scale3}
\end{equation}
Call two centers close if their distance is at most $12M$. In the first three cases use H\"older with both factors in $L^p$.

\smallskip\noindent\emph{First, $i$ and $j$ are close.}
For fixed $j$, the allowed $i$ and $l$ form a Cartesian product. The $i$-sum has norm at most $C\sqrt{s\min(b,M)}a_s$ by residue classes. The $l$-sum costs $C\sqrt{tn}d_t$ by \eqref{u:singlerow}. Sum over $j$ and use $M\le st$ to obtain \eqref{u:scale3}.

\smallskip\noindent\emph{Second, $i,j$ are distant and $j,l$ are close.}
For fixed $j$ the same two norms are now $C\sqrt{bs}a_s$ and $C\sqrt{Mt}d_t$. Since $b\le n$ and $M\le st$, their product summed over $j$ again satisfies \eqref{u:scale3}.

\smallskip\noindent\emph{Third, both preceding pairs are distant and $i,l$ are close.}
Fix $i$. There are at most $C b$ possible $j$ and $C M$ possible $l$. The single-radius proof of \eqref{u:2form}, with the additional deterministic mask on $(j,l)$, bounds the kernel sum by $Ct\sqrt{bM}d_t$. Now $12M<|i-j|\le 2b$ on every nonzero term. Thus $\sqrt{bM}\le Cb$. Summing over $i$ costs at most $C n b t a_s d_t$.

\smallskip\noindent\emph{Finally, all three pairs are distant.}
Color the intervals of length $M$ independently with three colors. Retain five same-colored intervals around each center as in Lemma~\ref{u:pair}, prescribing a distinct color for each of $i,j,l$. A distant triple has retention probability $3^{-15}$. With the colors fixed the three families are independent. Split the $i$ family into residues modulo $2s+1$, and the $j,l$ families separately modulo $2t+1$. For a fixed triple of residue classes the sum is centered in each of the three independent families. Three successive conditional square-sum estimates give
\[
 C_p a_s d_t\biggl(\sum_{i,j,l}|A_{ij}|^2\biggr)^{1/2}
\]
with the sum over its retained triples. Indeed the $L^p$ norm of an individual product is at most $a_s d_t$ by independence of the first family from the other two. The proof of Lemma~\ref{u:pair} gives the two conditional estimates for $K_{jl,t}$. Summing over the residue triples by Cauchy--Schwarz costs at most $C\sqrt s\,t$, and the unrestricted sum of squares is at most $C n^3$. This proves \eqref{u:scale3} also in $L^p$ for the last case. The four cases exhaust the triples. Summability of $s a_s$ and $t d_t$ proves \eqref{u:band}.
\end{proof}

\begin{lemma}[Effect of estimating the scores]\label{u:change}
Assume \eqref{u:observationlags} at $p\ge2$ and put $q=p/2$. For both windows,
\begin{equation}
 \|\widehat V_A(\widehat g)-\widehat V_A(g)\|_q\le CR_{n,b} .
 \label{u:v-error}
\end{equation}
More precisely, partition the sites into any fixed number of consecutive intervals. Up to a remainder $E_0$ with $\|E_0\|_q\le Cb/n^{3/2}$, the variance difference is a sum of a fixed number of terms $V$. Each uses observations from at most three partition intervals enlarged by $2b$, and $\|V\|_q\le CR_{n,b}$. For either $H_{BC}$ or $V$, let $D$ be a set of at most $n$ innovations
at distance at least $cn$ from every observation used by that term. Then
\begin{equation}
 \|\Delta_D H_{BC}\|_p\le C_c\sqrt{|D|/n},\qquad
 \|\Delta_D V\|_q\le C_c\sqrt{b|D|}\,n^{-3/2}.
 \label{u:far-diff}
\end{equation}
\end{lemma}
\begin{proof}
Both window matrices are symmetric, so \eqref{u:ident} gives
\[
 n\{\widehat V_A(\widehat g)-\widehat V_A(g)\}=2g^\top C_n A C_n z+z^\top C_n A C_n z .
\]
First omit the centering matrices. For the cross term restrict the central site $j$ to one partition interval and the partner in $z_j$ to a second one. The index $i$ lies within $2b$ of the first interval. Lemma~\ref{u:cross} bounds the resulting term. For the quadratic term restrict $j$ and the partners in $z_i,z_j$ to three intervals. There are at most $Cnb$ pairs $(i,j)$, and each product costs $C/n$ in $L^{p/2}$ by \eqref{u:row}. The outer divisor $n$ gives $Cb/n$.

To restore centering use \eqref{center:bilinear} with $(u,v)=(g,z)$ and
$(z,z)$. Since $|d_i|\le Cb$, \eqref{r:linear} and \eqref{u:row} give
\[
 \Big\|\sum_i g_i\Big\|_p\le C\sqrt n,\quad
 \Big\|\sum_i d_i g_i\Big\|_p\le Cb\sqrt n,\qquad
 \Big\|\sum_i z_i\Big\|_p\le C,\quad
 \Big\|\sum_i d_i z_i\Big\|_p\le Cb.
\]
Consequently the centering correction is $O(b/n^{3/2})$ in $L^q$
for the cross product and $O(b/n^2)$ for the product of two score errors.

To check \eqref{u:far-diff}, let $J_0$ be the set of sample sites used by
the term under consideration and put $a_i=\|\Delta_D X_i\|_p$,
$t=|D|$. Summing over these sites gives, in both cases,
\begin{equation}
 \sum_{i\in J_0}a_i\le C_c\sqrt{t/n}.                         \label{lag:scorechange}
\end{equation}
Under the envelope, \eqref{r:groupreplace} gives $a_i\le C_c\sqrt t\,n^{-3/2}$
for each of the at most $n$ sites. Under the individual-lag assumption,
sum over the replaced innovations first. Each distance from a fixed
innovation occurs at most twice, whence
\[
 \sum_{i\in J_0}a_i\le 4t\sum_{r\ge cn}\delta_{r,p}(X)
       \le C_c t/n\le C_c\sqrt{t/n} .
\]
Write $A_D=\sum_{i\in J_0}a_i$. A site occurs in at most $n$ pairs in
$H_{BC}$, whose divisor is $n-1$, giving $\|\Delta_D H_{BC}\|_p\le C A_D$.
For $G_j=\sum_{i\in I}A_{ij}g_i$ the weighted-sum bound gives
$\|G_j\|_p\le C\sqrt b$. The Lipschitz bounds give
\[
 \|\Delta_D z_{j,K}\|_p\le C(a_j+A_D/n),\qquad
 \|\Delta_D G_j\|_p\le C\sum_{i\in I:\,|i-j|\le2b}a_i .
\]
In the cross product $n^{-1}\sum_{j\in J}G_j z_{j,K}$ each $i$ is
counted $O(b)$ times. Using $\|z_{j,K}\|_p\le C/\sqrt n$ in the term
with $\Delta_D G_j$, the change in $L^q$ is at most
$C n^{-1}(b/\sqrt n+\sqrt b)A_D$. A product of two score errors costs
at most $Cb A_D/n^{3/2}$ by the same count. Since $b\le n$,
\eqref{lag:scorechange} now gives \eqref{u:far-diff}.
\end{proof}

\subsection{From the true projection to the observed statistic}\label{u:distribution}

We start with the true scores. Since $g$ is Lipschitz, it inherits the
half-power bound on $X$ in Theorem~\ref{u:main}. On
$|x|\le K\sqrt{\log(en)}$ put $y=1+|x|$. The cell size $k$ in the proof
for true scores depends on the window and the bandwidth. The choices below
all give, with $e=\sqrt{k/n}$ and a fixed $D_0$,
\begin{equation}
 cR_{n,b}\le e\le C R_{n,b}y^{D_0},\qquad R_{n,b}=n^{-1/2}+b/n .    \label{u:cells}
\end{equation}
For the original short bandwidths of case~\ref{u:shortcase} and the clipped
short-bandwidth bounds in Corollary~\ref{u:logthree}, use $k=1$ as in
Theorem~\ref{r:wn}, Corollary~\ref{r:cubic} and Lemma~\ref{w:short}.
Use $k=\lceil y^4\rceil$ for \eqref{r:halfshort}, case~\ref{u:sqrtcase},
and the square-root bandwidth assertions of Corollary~\ref{u:logthree}. At the balanced bandwidth
$b\asymp n^{1/(1+a)}$, the choices are
\[
 \begin{array}{ll}
 k=\lceil y^2 b^2/n\rceil                      & \text{rectangle},\quad p>3,\\
 k=\lceil(y\Lambda)^4 b^2/n\rceil               & \text{two scales},\quad p>3,\\
 k\asymp 1+y^4b^2/n                             & \text{either window},\quad p=3,\ a=1/2 .
 \end{array}
\]
Here $1\le\Lambda\le C y^D$ for a fixed $D$. These are the cells in
Lemmas~\ref{r:recttransfer} and~\ref{r:thirdtransfer} and
Theorem~\ref{t:balanced}. They give \eqref{u:cells} since
$\sqrt{\lceil t\rceil}\asymp 1+\sqrt t$ for $t>0$.

Write $U_J$ for the independent projections on disjoint blocks of cells,
$W_0=e\sum_J U_J$ and $t_x=xq_x$, with $q_x$ bounded above and away from
zero. We use the square-root expansions of Section~\ref{r:lin} and
Sections~\ref{check:twoabove}--\ref{check:twoexact} before taking signs.
Outside the exceptional events in the corresponding proof they give
\begin{equation}
 \big|S_g/\sqrt n-x\sqrt{\widehat V_A(g)\vee d_n^2}
                   -(W_0-t_x)\big|\le \sum_{j=1}^m w_j .           \label{u:signed}
\end{equation}
There are a fixed number of widths. The bounds for their crossings,
including any fixed multiple of a width, and for the exceptions have the
weight of the corresponding true-score result.
Section~\ref{pr:rectthird} gives the cubic weight under the logarithmic
or polynomial tail conditions. Under \eqref{r:sixsums},
Section~\ref{r:boundedproof} gives every fixed power on this range.

For case~\ref{u:sqrtcase} and \eqref{r:halfshort}, the expansion
\eqref{m:splitroot} in Section~\ref{lag:mixed} bounds the error in
the signed margin by $e|V_*|+Cy(|R|+P^2)$ before subtracting the block
remainders. This gives \eqref{u:signed} with $t_x=x\sqrt\mu$ and
the widths in \eqref{m:widths}. In case~\ref{u:sqrtcase} use
\eqref{lag:mixedexcept} at $u=v_0$ for omitted terms and
\eqref{m:smallraw} for retained terms. The exceptions in \eqref{m:exceptions}
then cost $O(n^{-1/2-\delta})$ for some $\delta>0$.
Equations~\eqref{lag:child} and~\eqref{lag:edgeloss} include equality
in \eqref{lag:momentpower}. For \eqref{r:halfshort} the last paragraph of
Section~\ref{lag:mixed} gives the same comparison. It remains to estimate
the widths introduced by $\widehat g$.

Use 21 consecutive blocks, each of length comparable to the sample size,
and include the incomplete last cell in the last interval of observation sites.
The cited proofs work with 21 blocks because they sum a fixed number of
errors and require a test block at distance at least $cn$ from the
indicated observation sites. If $|x|\ge1$, a crossing
with width at most a sufficiently small multiple of $|x|$ forces
$\mathcal A_J=\{|U_J|\ge c|x|/e\}$ for some $J$. The projected-block
tail has a Gaussian term $Ce^{-c'x^2}$ and a term bounded by a negative
power of $n$ times a fixed power of $y$ on the central range. Thus
\begin{equation}
 y^t\Prob(\mathcal A_J)^\beta\le C_{K,t,\beta}
 \qquad(t,\beta>0).                                                 \label{u:event}
\end{equation}
For $|x|<1$ take $\mathcal A_J=\Omega$. For a different test block $I$,
$\mathcal A_J$ and the center $z=t_x/e-\sum_{B\ne I}U_B$ are exterior
to $I$. Apply Lemma~\ref{m:ordinary} with $|I|\asymp e^{-2}$ cells.
In particular, for an exterior width $w$ in the units of $W_0$,
\begin{equation}
 \Prob(\mathcal A_J,\,|U_I-z|\le w/e)
 \le Ce\Prob(\mathcal A_J)+C\E[\mathbf1_{\mathcal A_J}w].           \label{u:external}
\end{equation}
For a width depending on $I$ we use \eqref{m:randomtest}, resampling
one cell at a time.

\begin{lemma}[The three errors from estimating the projection]\label{u:widthlemma}
Assume \eqref{u:observationlags} at order three and use the cells in
\eqref{u:cells}. Write $y=1+|x|$ with $|x|\le K\sqrt{\log(en)}$.
For each term from the partition in Lemma~\ref{u:change}, let $w$ be one of
\begin{equation}
 |H_{BC}|/\sqrt n,\qquad y|V|,\qquad y|E_0|.                     \label{u:widths}
\end{equation}
Take a complete test block $I$ of $m\asymp e^{-2}$ cells satisfying
\eqref{m:randomtest}. For $H_{BC}$ and $V$ take its original sites at
distance at least $cn$ from the observations in the term. If $z$ and the
event $\mathcal A$ are exterior to $I$, put $\pi=\Prob(\mathcal A)$.
Then, also for any fixed multiple of $w$,
\begin{equation}
 \Prob(\mathcal A,\ |U_I-z|\le w/e)
 \le C_K\bigl(e\sqrt\pi+yR_{n,b}\pi^{1/3}+y^{3/2}n^{-9/16}\bigr).
                                                            \label{u:widthcost}
\end{equation}
\end{lemma}
\begin{proof}
For $E_0$, the probability of $|E_0|>R_{n,b}$ is $O(n^{-3/4})$ by
Lemma~\ref{u:change} and $R_{n,b}\ge b/n$. The remaining width is
at most $yR_{n,b}$, so \eqref{u:external} applies. For the canonical
term the interval width in cell units is $W=|H_{BC}|/(e\sqrt n)$.
Lemma~\ref{u:pair} gives $\|W\|_2\le C$. By \eqref{u:far-diff},
resampling one cell of $k$ sites changes it in $L^2$ by at most
$C\sqrt{k/n}/(e\sqrt n)\le Ce$. Equation~\eqref{m:randomtest}
therefore costs $Ce\sqrt\pi$.

For the variance term, replace all innovations in $I$ by independent copies
to obtain $V'$. Its law is that of $V$ and it is exterior to $I$ when the
copies are adjoined. By \eqref{u:external} and H\"older's inequality, the
width $2y|V'|$ costs at most $C(e\pi+yR_{n,b}\pi^{1/3})$.
For the difference put $W=(y/e)|V-V'|$. Resample the whole block and
then, with $V'$ fixed, one cell $C_l$ in it. Equation~\eqref{u:far-diff}
gives
\begin{equation}
 \|W\|_{3/2}+e^{-1}\max_l\|\Delta_{C_l}W\|_{3/2}
 \le C y\frac{\sqrt b}{ne}\le C y n^{-1/4}.                    \label{u:capinput}
\end{equation}
For the last inequality use $ne\gtrsim\sqrt n+b\ge 2n^{1/4}\sqrt b$.
Apply Lemma~\ref{width:third} to $2W$ with $L=\sqrt n$ and $M=Cy$.
Since $m\lesssim n$ and $y^{3/4}n^{-1/32}$ is bounded on this range,
the cost is $C_K(e\sqrt\pi+y^{3/2}n^{-9/16})$. At least one of the
widths $2y|V'|$ and $2eW$ covers a crossing with width $y|V|$.
This proves \eqref{u:widthcost}.
\end{proof}

\begin{proof}[Proof of Theorem~\ref{u:main} and Corollary~\ref{u:logthree}]
Fix a floor $d\in(0,\sigma_g)$. On a disagreement between the true and
estimated statistics at $x$, the Lipschitz bound for $v\mapsto\sqrt{v\vee d^2}$
gives
\[
 \bigg|\frac{S_g}{\sqrt n}-x\sqrt{\widehat V_A(g)\vee d^2}\bigg|
 \le \frac{|H_n|}{\sqrt n}+
      \frac{|x|}{2d}\,\big|\widehat V_A(\widehat g)-\widehat V_A(g)\big| .
\]
Together with the signed comparison \eqref{u:signed}, this bounds
$|W_0-t_x|$ by a fixed multiple of an original width or one of
\eqref{u:widths}. For $|x|\ge1$, an added width exceeding a small fixed
multiple of $|x|$ costs $O(n^{-3/2}+R_{n,b}^{3/2})$ by Lemmas~\ref{u:pair}
and~\ref{u:change}. Since $R_{n,b}=O(n^{-1/3})$ here, this cost is
$O_{K,s}(R_{n,b}y^{-s})$ for each fixed $s$. On every remaining crossing
with an added width, some event $\mathcal A_J$ in \eqref{u:event} occurs.
The 21 blocks leave a choice of $I\ne J$ separated by a full block from
each of the at most three source intervals, even after enlargement by
$2b=o(n)$. Equations~\eqref{u:cells}, \eqref{u:event} and~\eqref{u:widthcost}
now give $O_{K,s}(R_{n,b}y^{-s})$ for the added widths. In particular
$\sqrt n\,y^{s+3/2}n^{-9/16}$ stays bounded. The weight available for
the true scores therefore carries over on this central range.

We spell out the square-root bandwidth assertion of
Corollary~\ref{u:logthree}. For scores satisfying \eqref{r:sixsums},
use the signed expansion of Section~\ref{r:boundedproof}. It has
$k=\lceil y^4\rceil$, costs $C_{t,K}h y^{-t}$ on the central range for
each fixed $t$, and gives
$\Prob(\widehat V_A(g)<c^2)=O(n^{-3/4})$ for each fixed $0<c<\sigma_g$.
For either condition on the observations, Lemma~\ref{u:widthlemma}
bounds the three added widths with only three moments. By \eqref{u:v-error}
the empirical small-variance probability is also $O(n^{-3/4})$ (apply the
true-score bound at a fixed level strictly between $c^2$ and $\sigma_g^2$).

For the other square-root bandwidth assertion, at score order $v>3$,
use the signed comparison in Appendix~\ref{lag:proof}. That proof
includes the averaging error when only individual lags are assumed.
It gives the same central crossing bounds and a small-variance
probability $O(hn^{-\eta})$ for some $\eta>0$. The three added
widths still use only order three for $X$.

For the tails, take the first line of \eqref{u:feasibletail}. Under
\eqref{r:sixsums}, insert \eqref{r:sixordinary} for $S_g$. Under the
separate score condition at $v>3$, \eqref{m:FN} gives
$C\{e^{-ct^2}+n^{1-v/2}t^{-v}\}$ for that term. In either case the
canonical term uses only the stated data moment (order three under the
separate score condition). A fixed floor gives the asserted weights. For $d_n=\ell_n^{-A}$, use the empirical
small-variance probability up to $K'\sqrt{\ell_n}/d_n$. Beyond this
threshold the factor $n^{-p/2}d_n^{-p}$ is $O(h)$, and the score term
is bounded as in Section~\ref{r:boundedproof}. For the marginal
$q>3$ case in \eqref{r:thirdpoly}, use the fixed-floor comparison and
the improved small-variance and numerator bounds at the end of that
section, taking $p=3$ for $H_n$. Finally
Lemma~\ref{check:scalebias} gives the stated bias criterion.

For the logarithmic floor in Theorem~\ref{u:main}, use a fixed $c>0$ with $2c<\sigma_g$ on the central range. The small-variance estimates for the true scores give
\[
 \Prob(\widehat V_A(g)<4c^2)=O(R_{n,b} n^{-\delta})
\]
for some $\delta>0$. In case~\ref{u:sqrtcase} and in the range \eqref{r:halfshort} this
follows from the small-variance bounds of Section~\ref{lag:mixed} at $u>3$. For the other cases use Sections~\ref{r:centralsec} and~\ref{w:shortproof}, Lemmas~\ref{r:recttransfer},
\ref{r:thirdtransfer} and~\ref{t:denprob}. By \eqref{u:v-error} the probability that the empirical estimate differs from it by more than $c^2$ is $O(R_{n,b}^{3/2})$. Outside these two events both square roots agree with their versions floored at $c$ for all large $n$. Thus the central proof with fixed $c$ applies. The exceptional probabilities absorb all fixed powers of $\log(en)$ on the central range.

Apply Lemma~\ref{journal:floor-tail} to \eqref{u:feasibletail} with
$Z_n=(S_g+H_n)/\sqrt n$. This suffices for a fixed floor. For a logarithmic
floor the preceding comparison gives
$\Prob(\widehat V_A(\widehat g)<c^2)=O(R_{n,b} n^{-\delta}+R_{n,b}^{3/2})$.
Throughout the theorem $n^{-1/2}\le R_{n,b}\le Cn^{-1/3}$.
Hence $R_{n,b}^{3/2}\le CR_{n,b}\,n^{-1/6}$. For $p>3$ we have
$n^{1-p/2}d_n^{-p}=O(n^{-1/2})$. At $p=3$ with this floor the
bandwidth gives $R_{n,b}\asymp n^{-1/3}$, and
$n^{-1/2}d_n^{-3}=O(R_{n,b})$. These are the two conditions of the lemma.
The logarithmic marginal-tail assumption in Corollary~\ref{u:logthree}
is stated with a fixed floor.

Finally, apply Lemma~\ref{check:scalebias} with $\sigma=\sigma_g$ and $v=v_b$.
It gives both directions of the bias criterion. In case~\ref{u:threecase},
\eqref{r:gammasum} applied to $g_i$ gives $|\sigma_g^2-v_b|\le C b^{-1/2}=O(n^{-1/3})$
for either window.

\end{proof}

\begin{proof}[Proof of Corollary~\ref{u:tails}]
At $b\asymp\sqrt n$, \eqref{r:gammasum} gives
$|\sigma_g^2-v_b|\le Cb^{-1/2}=O(n^{-1/4})$. Apply Lemma~\ref{m:tailscale}
with $\beta=1/4$ to \eqref{u:be}, or to \eqref{u:logroot} at $p=3$
under the bounded-projection hypothesis. The inequality $c^2>1/2$ absorbs the logarithmic
factor. In case~\ref{u:sqrtcase} the covariance convolution gives
$\sum_j |j|^\alpha|\Cov(g_0,g_j)|<\infty$ from $\Theta_{\alpha,v_0}(g)<\infty$.
Thus take $a=\alpha$ when $\alpha<1$. With $\Theta_{a,2}(g)<\infty$
it gives the same sum at the indicated $a$.
Thus $|\sigma_g^2-v_b|=O(n^{-a/2})$, and the same lemma applies with
$\beta=a/2$. For an arbitrary bandwidth, use \eqref{u:ident} and
Lemma~\ref{m:fixedfloortail} with $S_n=\sum_i g_i$ and with the
remainder $H_n$ from Lemma~\ref{u:pair}, which has bounded $L^3$ norm.
\end{proof}

\part*{Appendices}
\addcontentsline{toc}{part}{Appendices}

\appendix
\section{Normal approximation on an interval}\label{m:appordinary}\label{r:referenceguide}
The following estimates are used several times. The page numbers lead to
their statements and proofs.
\begin{center}
\small
\begin{tabular*}{.94\linewidth}{@{\extracolsep{\fill}}lrr@{}}
\toprule
Estimate & Result & Page\\ \midrule
Normal approximation and random intervals & \ref{m:ordinary}, \ref{width:third} & \pageref{m:ordinary}\\
Weighted sums and block replacement & \ref{r:projection} & \pageref{r:projection}\\
Deviation inequality for a sum & \ref{r:fninput} & \pageref{r:fninput}\\
Moments of a band of lag products & \ref{r:bandlemma} & \pageref{r:bandlemma}\\
Moments after clipping & \ref{r:cubictrunc} & \pageref{r:cubictrunc}\\
Nonuniform bound for ordinary sums & \ref{r:centrallemma} & \pageref{r:centrallemma}\\
Five-block recursion for the logarithmic range & \ref{r:exitweight} & \pageref{r:exitweight}\\
Gaussian lag windows at $x=1$ & \ref{r:gaussone} & \pageref{r:gaussone}\\
Normal approximation at longer bandwidths & \ref{r:widecal} & \pageref{r:widecal}\\
Bias for alternating covariances & \ref{t:alternating} & \pageref{t:alternating}\\
Weighted Gaussian comparison for lag windows & \ref{t:singlebartlett} & \pageref{t:singlebartlett}\\
Gaussian lower bound at one after estimating the mean & \ref{t:harmoniclower} & \pageref{t:harmoniclower}\\
Comparison of population biases & \ref{t:dyadiccomparison} & \pageref{t:dyadiccomparison}\\
Construction with prescribed Bartlett bias & \ref{t:prescribebias} & \pageref{t:prescribebias}\\
Complete and rectangular windows at short bandwidths & \ref{w:short} & \pageref{w:short}\\
Disjoint and overlapping lag products & \ref{w:separated} & \pageref{w:separated}\\
Canonical pairs and estimated scores & \ref{u:pair}, \ref{u:change} & \pageref{u:canonical}\\
Gini kernel on three points & \ref{u:ginisharp} & \pageref{u:ginisharp}\\
Maximal inequality with deterministic weights & \ref{causmax} & \pageref{causmax}\\
\bottomrule
\end{tabular*}
\end{center}

An interval of the cell row can meet an end of the sample or a block
boundary. Its law can therefore depend on its position. The next lemma
gives estimates uniform in that position, with a single Gaussian scale
$s_0$ for all intervals. Appendix~\ref{r:ordinarysec} uses these estimates
when the threshold grows with the sample size.

\begin{lemma}[Projections, tails and interval concentration]\label{m:ordinary}
Let $H_i$ be centered functions of independent innovations, $q\ge3$,
with $\Theta_{1/2,q}(H)\le T$ in the row notation of \eqref{normdef}.
Write $S_B(H)=\sum_{i\in B}H_i$, $m=|B|$, $U_B=\E(S_B(H)\mid\F_B)$ and $\Delta_l$ for replacement of innovation $l$. The following bounds hold uniformly in the position of $B$.
\begin{enumerate}
\item There is a nonnegative majorant $d_l$ for $\|\Delta_s H_i\|_q$ at offset $l=i-s$, with $\sum_l(1+|l|)^{1/2}d_l\le C T$. For finite deterministic weights,
\[
 \Big\|\sum_i c_i H_i\Big\|_q\le C_q\|d\|_1\|c\|_2,\qquad
 |\Cov(H_i,H_k)|\le C\sum_l d_{i-l}d_{k-l}.
\]
The same statements in this part hold with exponent $a\ge0$ in the assumption and the sum. Projection of any $L^q$ function onto a set of independent innovations, after centering, costs at most $C_q$ times the square sum norm of its one-site changes within that set. Averaging out, or independently replacing, a set of coordinates costs the corresponding bound for the erased set.
\item The boundary has norm $\|S_B(H)-U_B\|_q\le CT$. If $l$ lies at distance at least $d\ge1$ outside $B$, its one-site change costs at most $C T/\sqrt d$. The unnormalized tail bound is
\begin{equation}
 \Prob(|S_B(H)|\ge z)\le C_q\{m z^{-q}+\exp(-c z^2/m)\},
 \qquad z>0.                                                     \label{m:FN}
\end{equation}
Its constants may depend on $T$.
\item Assume also that a single $s_0\in[c_0,C_0]$, $c_0>0$, satisfies
the variance bound
\begin{equation}
 \big|\Var S_D(H)-s_0^2|D|\big|\le A\sqrt{|D|}                     \label{r:intervalscale}
\end{equation}
on every subinterval $D$ under consideration. Then
\[
 \sup_z|\Prob(S_B(H)\le s_0\sqrt m\,z)-\Phi(z)|\le C m^{-1/2}.
\]
For an exterior event $\mathcal A$ and an exterior center $t$, the following concentration bounds apply to $U_B$. Here exterior means measurable with respect to the innovations off $B$, allowing independent auxiliary variables. If $D\ge0$ is in $L^2$, then
\begin{equation}
 \Prob(\mathcal A,\ |U_B-t|\le D)\le
 C\Prob(\mathcal A)^{1/2}
 \Bigl\{\frac{1+\|D\|_2}{\sqrt m}+
          \frac1m\sum_{l\in B}\|\Delta_lD\|_2\Bigr\}.            \label{m:randomtest}
\end{equation}
For $\mathcal A=\Omega$, the last sum in \eqref{m:randomtest} can be
replaced by $\sum_{l\in B}\E|\Delta_lD|$. If $D$ too is exterior, only its first moment is needed and the bound is
\begin{equation}
 \Prob(\mathcal A,\,|U_B-t|\le D)
 \le Cm^{-1/2}\{\Prob(\mathcal A)+\E(\1_{\mathcal A}D)\}.            \label{r:concext}
\end{equation}
\end{enumerate}
\end{lemma}
\begin{proof}
\emph{Projection and finite windows.}
A single replacement is bounded by twice the paired replacement by conditioning and independent resampling. For a function $Z$ of independent innovations and $q\ge2$, revealing the coordinates in $D$ gives, by the martingale square-sum inequality,
\[
 \|\E(Z\mid\F_D)-\E Z\|_q+
 \|Z-\E(Z\mid\F_{D^c})\|_q
 \le C_q\Bigl(\sum_{i\in D}\|\Delta_i Z\|_q^2\Bigr)^{1/2}.
\]
For the second term first condition on the exterior. Resampling all of
$D$ costs at most twice the same bound. The weighted-sum estimate is
\eqref{r:linear} with $d_0=2\sup_i\|H_i\|_q$ and
$d_{\pm j}=2\delta_{j,q}(H)$. Orthogonality of the innovation martingale
differences gives the stated covariance bound.

Apply the projection inequality to the innovations outside $B$.
For a fixed offset $h$, at most $m\wedge |h|$ exterior sites $l$ satisfy
$l+h\in B$. The triangle inequality in $\ell^2(B^c)$ gives
\[
 \|S_B-U_B\|_q
 \le C_q\biggl(\sum_{l\notin B}
            \biggl(\sum_{i\in B}d_{i-l}\biggr)^2\biggr)^{1/2}
 \le C_q\sum_h\sqrt{m\wedge |h|}\,d_h\le C_q T .
\]
For a single exterior site at distance $d$, the replacement costs at
most $\sum_{|h|\ge d}d_h\le CT/\sqrt d$.
Under the stronger envelope hypothesis, \eqref{r:boundary} also bounds
the sum of the individual boundary norms.

\emph{Sum at each radius before estimating its contribution.}
Put $H_{i,j}=\E(H_i\mid\F_{[i-j+1,i+j-1]})$, $D_{i,1}=H_{i,2}$ and
$D_{i,j}=H_{i,2j}-H_{i,j}$ for $j=2,4,8,\ldots$. Then
$H_i=\sum_j D_{i,j}$ in $L^q$ by martingale convergence.
We estimate these increments under the individual lag assumption. Each $D_{i,j}$ is measurable on
$[i-2j+1,i+2j-1]$. Put $c_1=\sup_i\|H_i\|_q+\delta_{1,q}(H)$ and
$c_j=\sum_{j\le l<2j}\delta_{l,q}(H)$ for $j=2,4,\ldots$. For any
finite deterministic weights $w_i$,
\begin{equation}
 \biggl\|\sum_i w_iD_{i,j}\biggr\|_q\le C_q c_j\|w\|_2,\qquad
 \sum_{j\ {\rm dyadic}}\sqrt j\,c_j\le C T .                 \label{ordinary:shell}
\end{equation}
Indeed, enlarge the conditioning window one endpoint at a time. At each
fixed offset the increments from the right endpoints, taken in order of
$i$, are forward martingale differences. Those from the left endpoints
are reverse martingale differences. Their individual norms are at most
$2\delta_{l,q}(H)$ by conditional Jensen. The martingale inequality gives
the factor $\|w\|_2$ before we add the offsets. At $j=1$ the windows in
each of three residue classes are disjoint. This proves
\eqref{ordinary:shell}, including the first scale. This use of endpoint
projections is also the weighted-sum argument of
Cai, Lu and Zhang~\cite[Lemma 4.1]{clz}.

At radius $j$, partition $B$ into consecutive intervals $C$ of length
$j$, shortening the last one if necessary. Write
$Y_{C,j}=\sum_{i\in C}D_{i,j}$. By \eqref{ordinary:shell},
$\|Y_{C,j}\|_q\le C_q\sqrt{|C|}\,c_j$. Cells in each of six residue
classes have disjoint innovation windows. Since $c_j\le CT/\sqrt j$,
\[
 \sum_C \|Y_{C,j}\|_2^2\le C m/j,\qquad
 \sum_C \|Y_{C,j}\|_q^q\le C m j^{q/2-1}c_j^q\le C m/j .
\]
Apply the independent Fuk--Nagaev inequality in each class, as in
\cite[(A.5)--(A.7)]{jirak}. Assign the fraction
$(1-2^{-1/(2q)})j^{-1/(2q)}$ of the threshold $z$ to radius $j$.
The polynomial estimates sum to at most
$C m z^{-q}\sum_{j\ {\rm dyadic}}j^{-1/2}$. For $z\ge\sqrt m$ the
exponential estimates sum to $C\exp(-c z^2/m)$, since their exponents
grow as $j^{1-1/q}z^2/m$. For $z<\sqrt m$ enlarge the constant. This
proves \eqref{m:FN}.

\emph{Normal approximation in Wasserstein distance.}
Write $S=\sum_{j\le m}\sum_C Y_{C,j}$ and $v=s_0\sqrt m$. The omitted
part of $S_B$ has $q$-norm at most
$C\sqrt m\sum_{j>m}c_j\le CT$, so $|\Var S-v^2|\le C\sqrt m$ by
\eqref{r:intervalscale} and the weighted-sum estimate. Index a retained
cell by $\alpha=(C,j)$ and denote its innovation window by
$W_\alpha=[\min C-2j+1,\max C+2j-1]$. For any nonempty interval $J$,
let $T_{J,t}$ be the sum of those $Y_\alpha$ with scale at most $t$
and $W_\alpha\cap J\ne\varnothing$. At a single scale the contributing
sites occupy at most $|J|+6j$ places. Applying \eqref{ordinary:shell}
to all these sites together gives
\begin{equation}
 \|T_{J,t}\|_q\le C\sum_j c_j\sqrt{|J|+6j}\le CT\sqrt{|J|},
 \qquad S-T_{J,\infty}\ \text{is measurable outside }J .
                                                              \label{m:windowrow}
\end{equation}

For a unit Lipschitz test, the solution of the Gaussian Stein equation
at variance $v^2$ satisfies $\|f'\|_\infty\le C/v$ and
$\operatorname{Lip}(f')\le C/v^2$. Follow
\cite[(6.11)--(6.20)]{jirak}, with the cell sums $Y_\alpha$ in place
of individual increments. In $\E[Y_\alpha f(S)]$ subtract
$f(S-T_{W_\alpha,\infty})$ by independence. Taylor's formula at $S$
and \eqref{m:windowrow} bound the remainder by
$Cj\|Y_\alpha\|_3\operatorname{Lip}(f')$. To bound the linear term,
group each pair of intersecting windows at the larger of its two scales.
This gives the identity
\[
 \sum_\alpha Y_\alpha T_{W_\alpha,\infty}
   =\sum_{\alpha=(C,j)}Y_\alpha
          \bigl(T_{W_\alpha,j}+T_{W_\alpha,j/2}\bigr).
\]
Unequal scales occur in both orders. At equal scales the first sum
inside the parentheses supplies exactly the ordered pairs. Each product
on the right has $3/2$-norm at most $C\sqrt j\,\|Y_\alpha\|_3$ and
depends on an interval $J_\alpha$ of length at most $15j$. In its
covariance with $f'(S)$ subtract $f'(S-T_{J_\alpha,\infty})$ by
independence. By \eqref{m:windowrow} this costs at most
$Cj\|Y_\alpha\|_3\operatorname{Lip}(f')$. The means of all the
products sum to $\Var S$ since disjoint windows are independent.

There are at most $2m/j$ cells at each retained scale. Their total
contribution to the Stein estimate is therefore controlled by
\[
 \sum_{j\le m}\sum_C j\|Y_{C,j}\|_3
 \le C\sum_{j\le m}(m/j)\,j\sqrt j\,c_j
 \le C m T .
\]
Taking the supremum over unit Lipschitz tests therefore gives
$\mathrm W_1(S,N(0,v^2))\le C|\Var S-v^2|/v+C m/v^2\le C$.
Adding back the omitted scales,
and then using $\|S_B-U_B\|_3\le C$, gives the same Wasserstein bound
for $S_B$ and $U_B$. The boundary estimate and \eqref{r:intervalscale}
also give $\Var U_B\ge c m$ for all large $m$.

\emph{Concentration for the projected block.}
We give the finite-row details of the coordinate-exchange argument in \cite[Lemma 7.1]{jirak} directly on $B$. Use the bounded odd cutoff $\psi$ of that proof, equal to $t$ on $|t|\le K$ and zero on $|t|\ge2K$, with $t\psi(t)$ nonnegative, bounded and Lipschitz. For $i\in B$, let $h_i=\E_i'\psi(\Delta_iU_B)$ and $a_i'=\E_i'[(\Delta_iU_B)\psi(\Delta_iU_B)]$, where $\E_i'$ integrates the independent replacement. The exchange identity (7.12) for a function of independent block coordinates gives \eqref{m:randomtest} once
\begin{equation}
 \Big\|\sum_{i\in B}h_i\Big\|_2\le C\sqrt m,\qquad
 \Prob\Big(\sum_{i\in B}a_i'<c m\Big)\le C m^{-1/2}.          \label{m:rowenergy}
\end{equation}
For the first inequality, averaging $h_i$ in coordinate $i$ gives
zero by antisymmetry. Double conditioning gives
$|\E h_i h_l|\le C\|\Delta_i\Delta_lU_B\|_2^2$ for $i\ne l$.
For each summand $H_k$ the double replacement costs at most twice the
smaller one-site change. Bound it by the change at the larger of the
distances $|k-i|,|k-l|$. This distance is at least $|i-l|/2$ and has
multiplicity at most four as $k$ varies. Consequently
\[
 \|\Delta_i\Delta_l U_B\|_2\le C\sum_{s\ge |i-l|/2}\delta_{s,3}(H),
 \qquad
 \sum_{d\ge1}\biggl(\sum_{s\ge d/2}\delta_{s,3}(H)\biggr)^2
 \le 2\biggl(\sum_{s\ge1}\sqrt s\,\delta_{s,3}(H)\biggr)^2 .
\]
The last inequality counts $d\le 2\min(s,t)$ and uses
$\min(s,t)\le\sqrt{st}$. Summing the covariances gives the first
bound in \eqref{m:rowenergy}, as in \cite[(7.13)--(7.17)]{jirak}.

For the second, $\sup_i\|\Delta_i U_B\|_3\le C$ and Efron--Stein give
$\sum_i \E a_i'\ge2\Var U_B-Cm/K\ge4cm$ by choosing $K$ large and then
$c>0$ small. To control the deviation take a dyadic $h\asymp m^{2/3}$
and $R=\lceil\sqrt h\rceil$. In $\Delta_i U_B$ keep the sites
$k\in B$ with $|k-i|\le R$ and truncate each $H_k$ to its scales $j<h$,
retaining the outer projection on $\F_B$. Let $\widetilde a_i$ be the
corresponding version of $a_i'$. Omitting the distant sites costs
$C\sum_{l>R}\delta_{l,3}(H)\le C R^{-1/2}$ in $L^3$. For the nearby
sites, take their sum before bounding the omitted scales. Equation
\eqref{ordinary:shell} and the fact that replacement costs at most
twice the norm give
\[
 \|a_i'-\widetilde a_i\|_3
 \le C\biggl(R^{-1/2}+\sqrt{2R+1}\sum_{j\ge h}c_j\biggr)
 \le C\bigl(R^{-1/2}+\sqrt{R/h}\bigr)\le C h^{-1/4}.
\]
Here $u\mapsto u\psi(u)$ is Lipschitz for the chosen $K$. Thus Markov's
inequality at order three bounds the probability of a discrepancy
larger than $cm$ in the sum by $C h^{-3/4}$.

The variables $\widetilde a_i$ are bounded because $u\psi(u)$ is
bounded. Each depends only on the innovations within $h+R$ of $i$.
Split their centered sum into residue classes modulo $2(h+R)+1$.
Within each class the variables are independent, so its fourth norm
is $O(\sqrt{1+m/h})$. Adding the classes gives
\[
 \biggl\|\sum_{i\in B}(\widetilde a_i-\E\widetilde a_i)\biggr\|_4
       \le C\sqrt{mh}.
\]
The fourth moment here is taken only for bounded variables. Together
with $|\sum_i\E(a_i'-\widetilde a_i)|\le Cmh^{-1/4}$, this gives
\[
 \Prob\biggl(\sum_{i\in B}a_i'<cm\biggr)
       \le C\bigl(h^{-3/4}+(h/m)^2\bigr)\le C m^{-1/2}.
\]
This proves \eqref{m:rowenergy}.
In (7.12), the remaining width term is bounded by $m^{-1}\Prob(\mathcal A)^{1/2}\sum_{i\in B}\|\Delta_iD\|_2$ by Cauchy--Schwarz. For $\mathcal A=\Omega$ the width term in (7.12) is
$C m^{-1}\sum_{i\in B}\E|\Delta_i D|$, which also proves the first-moment
version used in Appendix~\ref{r:thirdapp}. This proves \eqref{m:randomtest}.
For an exterior $D$, apply its deterministic-width version conditionally on the exterior and integrate.

\emph{Uniform cdf bound.}
Split $B$ into four consecutive intervals of comparable lengths. Their projections on their respective innovation sets are independent. If replacing their sums by these projections changes a cdf event, the sum of the projections is within four times a single boundary residual of the threshold.

Reserve a different interval separated from that residual by a full interval. In \eqref{m:randomtest} its width has bounded second norm, and each resampling cost is $O(m^{-1/2})$ by the remote boundary bound. The cdf error of this first replacement is thus $O(m^{-1/2})$. In each half of $B$ the two independent projections have total $W_1$ distance $O(1)$ from the sum of their independent normal comparisons.

Write $F_i$ and $G_i$ for the cdfs of the two projected half sums
and their respective Gaussian comparisons, $i=1,2$. On the line
$\int |F_i-G_i|=W_1(F_i,G_i)\le C$. Also
$L_i=\sup_xG_i'(x)\le C/\sqrt m$. Mattner's convolution inequality
\cite[Theorem 3.2]{mattner}, in the form of
\cite[Lemma A.2, (A.8)]{jirak}, gives
\[
 \|F_1*F_2-G_1*G_2\|_\infty
 \le \bigl(\sqrt{L_2 W_1(F_1,G_1)}+\sqrt{L_1 W_1(F_2,G_2)}\bigr)^2
 \le C m^{-1/2}.
\]
Here convolution denotes the cdf of a sum of independent variables. The Gaussian sum has variance exactly $s_0^2 m$ because all four blocks use the same $s_0$. This completes the proof on the finite row.
\end{proof}

A product of two variables in $L^3$ can give an interval width with only a
$3/2$ moment. We truncate the width before applying \eqref{m:randomtest}.
The following estimate will be used for both lag windows and for estimated
projections.

\begin{lemma}[An interval with a random $L^{3/2}$ width]\label{width:third}
Let $B$ be an interval of $m$ innovations, and suppose that $U_B$ satisfies
\eqref{m:randomtest}. Let $t$ and $\mathcal A$ be exterior to $B$.
Suppose $W\ge0$, $L\ge1$, $m\le C_0L^2$, and
\begin{equation}
 \|W\|_{3/2}+\sqrt m\,\max_{i\in B}\|\Delta_i W\|_{3/2}
          \le M L^{-1/2}.                                      \label{width:input}
\end{equation}
Then
\begin{equation}
 \Prob(\mathcal A,\ |U_B-t|\le W)
 \le \frac{C\Prob(\mathcal A)^{1/2}}{\sqrt m}
          \bigl(1+M^{3/4}L^{-1/16}\bigr)+M^{3/2}L^{-9/8} .       \label{width:test}
\end{equation}
Here $C$ depends only on $C_0$ and the constant in \eqref{m:randomtest}.
\end{lemma}
\begin{proof}
Put $T=L^{1/4}$ and $W_T=W\wedge T$. Markov's inequality gives
$\Prob(W>T)\le M^{3/2}L^{-9/8}$. For $v\ge0$ use
$(v\wedge T)^2\le T^{1/2}v^{3/2}$. The same inequality applies to a
replacement, since $|\Delta_i W_T|\le |\Delta_i W|\wedge T$. Hence
\[
 \|W_T\|_2\le M^{3/4}L^{-5/16},\qquad
 \sqrt m\,\max_{i\in B}\|\Delta_i W_T\|_2
 \le M^{3/4}L^{-5/16}m^{1/8}\le C M^{3/4}L^{-1/16}.
\]
Insert these bounds in \eqref{m:randomtest} and add $\Prob(W>T)$.
\end{proof}

\section{Stationary sums and projections}\label{r:inputs}

Write $S_J(Z)=\sum_{k\in J}Z_k$ and $\F_J=\sigma(\varepsilon_i:i\in J)$.
The innovations are i.i.d. For a function $F$ of these innovations, $\Delta_iF=F-F^{(i)}$ means that just $\varepsilon_i$ is replaced by an independent copy. In this appendix $\eta_{j,r}$ and $\Th_{a,r}$ refer to $Z$ as in \eqref{normdef}. We give the estimates for one row at a time because the row $Y_k(x)$ in~\eqref{r:newrow} changes with $n$ and $x$.

\paragraph{Where to find the ordinary-sum estimates.}
Equation (2.1) of \cite{jirak} defines the dependence sum, and (5.3) gives its single-site consequence. The uniform cdf estimate is Theorem~2.2, (2.3). The weighted estimate in Theorem~2.3, (2.4), requires $p>3$. Lemma~5.2, (5.11)--(5.12), controls the weighted covariance series and the variance of a sum. For the separation of products in Appendix~\ref{r:thirdapp} we use the dyadic interval bounds in Lemma~6.1 and its proof, (6.2), (6.4)--(6.7). The random-width estimates are (7.3)--(7.4) of Lemma~7.1. The tail inequality is (A.1) of Lemma~A.1 and is available for $p>2$.

\subsection{The cost of replacing innovations}

\begin{lemma}[Weighted sums and replacement of a block]\label{r:projection}
Let $r>1$ and $t=\min(r,2)$. Suppose $Z_k$ are centered, $\sup_k\|Z_k\|_r<\infty$, and $\|\Delta_i Z_k\|_r\le d_{k-i}$ for a summable deterministic sequence $d\ge0$. Every finitely supported sequence of real weights $c_k$ satisfies
\begin{equation}
 \Big\|\sum_k c_k Z_k\Big\|_r
 \le C_r\|d\|_{\ell^1}\Big(\sum_k |c_k|^t\Big)^{1/t}.             \label{r:linear}
\end{equation}
For the dependence norm in \eqref{normdef} one can take $d_0=2\|Z_0\|_r$ and $d_{\pm j}=2\delta_{j,r}$ for $j\ge1$ in a stationary row. A projection of each $Z_k$ onto any deterministic set of innovation coordinates has the same majorant. If $r\ge2$ and $F^{(B)}$ resamples an entire finite set $B$, then
\begin{equation}
 \|F-F^{(B)}\|_r
 \le 2\sqrt{r-1}\Big(\sum_{i\in B}\|\Delta_i F\|_r^2\Big)^{1/2},
 \qquad F\in L^r.                                                  \label{r:groupreplace}
\end{equation}
\end{lemma}
\begin{proof}
Reveal innovations in time order and write $P_iF=\E(F\mid\F_{(-\infty,i]})-\E(F\mid\F_{(-\infty,i-1]})$. Integrating out the new copy gives $P_iF=\E(\Delta_iF\mid\F_{(-\infty,i]})$. For $F=\sum c_kZ_k$ this bounds $\|P_iF\|_r$ by $\sum_k|c_k|d_{k-i}$. The martingale difference bound is $\|\sum_iP_iF\|_r\le C_r(\sum_i\|P_iF\|_r^t)^{1/t}$. For $r\ge2$ its squared form with constant $r-1$ is proved in~\cite[proof of Lemma~5.1]{jirak}. For $1<r\le2$, apply
\[
 |a+h|^r\le |a|^r+r\,\operatorname{sgn}(a)|a|^{r-1}h+C_r|h|^r
\]
at successive martingale differences. Conditional centering kills the linear term. Convolution with $d$ on $\ell^t$ now proves~\eqref{r:linear}. A finite-window approximation justifies passing to the two-sided infinite filtration.

The passage from paired to single replacements is Lemma~5.1 of~\cite{jirak}. For coordinate projections the bound follows by conditional Jensen, integrating out the omitted coordinates with the same innovations in the two copies. For~\eqref{r:groupreplace}, condition on all coordinates outside $B$ and reveal the sites of $B$ in order. The increments have $L^r$ norms at most $\|\Delta_iF\|_r$. The martingale inequality controls $F-\E(F\mid\F_{B^c})$. The resampled copy has the same bound about that conditional mean, giving the factor two.
\end{proof}

\begin{lemma}[Dyadic windows and an interval boundary]\label{r:windows}
Suppose $r\ge2$ and $T=\Th_{1/2,r}<\infty$. Write $Z_{k,m}=\E(Z_k\mid\F_{[k-m+1,k+m-1]})$. With $D_{k,1}=Z_{k,2}$ and $D_{k,j}=Z_{k,2j}-Z_{k,j}$ for $j=2,4,8,\ldots$, one has $Z_k=\sum_jD_{k,j}$ in $L^r$ and
\begin{equation}
 \sum_{j=1,2,4,\ldots}j\,\sup_k\|D_{k,j}\|_r\le C_r T.             \label{r:dyad}
\end{equation}
For a finite interval $J$, let $U_J=\E(S_J(Z)\mid\F_J)$ and $R_J=S_J(Z)-U_J$. Then
\begin{align}
 \|R_J\|_r&\le\sum_{k\in J}\|Z_k-\E(Z_k\mid\F_J)\|_r\le C_r T,   \label{r:boundary}\\
 \|\Delta_i R_J\|_r&\le 2\sum_{h\ge d}\eta_{h,r}
                   \le 2d^{-1/2}T,\qquad d=\operatorname{dist}(i,J)\ge1.
                                                                         \label{r:remote}
\end{align}
The first two estimates also hold for a partial dyadic expansion.
The same bounds apply to a nonstationary row when its marginal $r$-norm
is bounded uniformly in position in the definition of $T$.
\end{lemma}
\begin{proof}
Lemmas 5.1 and 6.1 of~\cite{jirak} give the window approximation and~\eqref{r:dyad}. At scale $j\ge2$, revealing pairs of sites gives $\sup_k\|D_{k,j}\|_r\le C_r\sqrt j\,\eta_{j,r}$. To sum $j^{3/2}\eta_{j,r}$, charge it to $\sum_{j/2\le h<j}\sqrt h\,\eta_{h,r}$. These intervals are disjoint. A window contained in $J$ survives conditioning on $\F_J$ unchanged.

At most $4j$ centers in $J$ have windows meeting the outside, each costing at most $2\sup_k\|D_{k,j}\|_r$. This proves the sum of norms in~\eqref{r:boundary}. For $i\notin J$, $\Delta_i U_J=0$. Each distance from $i$ to a site in $J$ occurs at most once, so Lemma~\ref{r:projection} gives~\eqref{r:remote}.
\end{proof}

\subsection{Normal approximation, tails and concentration}

\begin{lemma}[Gaussian scales and the standard normal criterion]\label{check:scalebias}
Let $\sigma>0$, $s=\sqrt v/\sigma$, $\Delta=\sigma^2-v$, and $G(x)=\Phi(sx)$.
As $v\to\sigma^2$,
\begin{align}
 |G(x)-\Phi(x)|
 &\le |s-1|\,|x|\phi\bigl(\min(1,s)|x|\bigr)
 \le C_\sigma|\Delta|\,|x|e^{-c x^2},\nonumber\\
 G(1)-\Phi(1)&=-\frac{\phi(1)}{2\sigma^2}\Delta+O_\sigma(\Delta^2).
                                                                    \label{r:piv-bias}
\end{align}
Consequently, if $D_p(F_n,G)\le C R$ and $R\to0$, then
$D_p(F_n,\Phi)=O(R)$ if and only if $|\Delta|=O(R)$ for every fixed
$p\ge0$. For $s\ne1$, the exact uniform distance is
\[
 D_0(G,\Phi)=|\Phi(sx_s)-\Phi(x_s)|
 =\frac{\phi(1)}{2\sigma^2}|\Delta|+O_\sigma(\Delta^2),\qquad
 x_s=\bigl\{2\log(s)/(s^2-1)\bigr\}^{1/2}.
\]
The distance is zero at $s=1$.
\end{lemma}
\begin{proof}
Integrate the normal density between $x$ and $sx$ and use
$s-1=-\Delta/[\sigma^2(1+s)]$. Taylor expansion at $x=1$ gives the
second line of \eqref{r:piv-bias}. Multiplication by $(1+|x|)^p$ in
the first line gives sufficiency. Evaluating at one gives necessity.
On the positive half-line the unique interior extremum solves
$s\phi(sx)=\phi(x)$, giving $x_s=1+O(|s-1|)$. Evaluating there gives
the stated distance.
\end{proof}

\begin{lemma}[Covariance tails and variance of a sum]\label{r:variances}
Let $Z$ be stationary and centered and $\Theta_{a,2}<\infty$, $a\ge0$. Write $\gamma_h(Z)=\Cov(Z_0,Z_h)$ and $\sigma_Z^2=\sum_h\gamma_h(Z)$. For each finite interval $J$ of $N$ consecutive integers,
\begin{align}
 \sum_h(1+|h|)^a|\gamma_h(Z)|&\le C_a\Theta_{0,2}\Theta_{a,2},  \label{r:gammasum}\\
 N\sigma_Z^2-\Var S_J(Z)&=\sum_h(N\wedge|h|)\gamma_h(Z).          \label{r:varidentity}
\end{align}
At $a=1/2$ this gives $|\Var S_J(Z)/N-\sigma_Z^2|\le C\Theta_{1/2,2}^2/\sqrt N$.
\end{lemma}
\begin{proof}
This is the variance estimate of~\cite[Lemma~5.2]{jirak}. Orthogonality of $P_i$ gives $|\gamma_h(Z)|\le\sum_i d_{-i}d_{h-i}$ with $d$ from Lemma~\ref{r:projection}. In this convolution use $(1+|h|)^a\le C_a[(1+|i|)^a+(1+|h-i|)^a]$ and sum. There are $(N-|h|)_+$ pairs of sites with difference $h$ in $J$. Subtracting their contribution from $N\sigma_Z^2$ gives~\eqref{r:varidentity}. At $a=1/2$ use $N\wedge|h|\le \sqrt{N|h|}$.
\end{proof}

\begin{lemma}[Uniform Berry--Esseen bound for a sum]\label{r:uniforminput}
Let $Z$ be a centered stationary row with $\Theta_{1/2,3}\le T$ and $0<s_0\le \sigma_Z\le s_1$. For every consecutive interval of $N\ge1$ sites,
\[
 \sup_z\big|\Prob(S_J(Z)\le \sigma_Z\sqrt N\,z)-\Phi(z)\big|
 \le C(T,s_0,s_1)N^{-1/2}.
\]
For sufficiently large $N$ one may replace $\sigma_Z\sqrt N$ by $\sqrt{\Var S_J(Z)}$, with the same order uniformly over these rows.
\end{lemma}
\noindent Apply Lemmas~\ref{m:ordinary} and~\ref{r:variances}.
Jirak's Theorem~2.2, equation (2.3) in~\cite{jirak}, uses the lag envelope.
For the finite-sample scale, $\sqrt{\Var S_J(Z)}/(\sigma_Z\sqrt N)=1+O(N^{-1/2})$.
The mean-value theorem bounds the change in $\Phi(z)$ by $C N^{-1/2}|z|e^{-c z^2}$.

\begin{lemma}[Two-sided Fuk--Nagaev bound]\label{r:fninput}
Suppose $Z$ is a centered stationary row, $r>2$, and $\Theta_{1/2,r}\le T$. For every consecutive interval of length $N$ and every $y>0$,
\begin{equation}
 \Prob(|S_J(Z)|\ge y)\le C N y^{-r}+C\exp(-c y^2/N).              \label{r:FNinputeq}
\end{equation}
Both constants depend only on $r,T$. The long-run variance may vanish.
\end{lemma}
\noindent The proof of \eqref{m:FN} uses the martingale square-sum
inequality at order $r$ and the independent Fuk--Nagaev inequality,
both available for $r>2$. With the lag envelope this is
\cite[Lemma~A.1]{jirak}. At $y=\sqrt N\,z$ the polynomial term is
$CN^{1-r/2}z^{-r}$. At $y=tN$ it is $Ct^{-r}N^{1-r}$. The first
controls the numerator and the second controls a fixed error of the variance estimate.

\begin{lemma}[Gaussian scales at a growing threshold]\label{m:tailscale}
Let $p>0$, $0<\beta<1/2$, $s_n>0$ and $\delta_n=1-s_n^2$ with
$|\delta_n|\le M n^{-\beta}$. If $r_n\to\infty$ and $r_n=O(\sqrt{\log n})$,
then
\[
 \sup_{|x|\ge r_n}(1+|x|)^p|\Phi(s_n x)-\Phi(x)|
 =\bigl(1+o(1)\bigr)\frac{|\delta_n|}{2\sqrt{2\pi}}\,
                      r_n^{p+1}e^{-r_n^2/2}.
\]
The remainder is uniform in $|\delta_n|\le M n^{-\beta}$.
\end{lemma}
\begin{proof}
By symmetry take $x>0$. Put $m_n=\min(1,s_n)$. Integration of the
normal density between $x$ and $s_n x$ gives
\[
 |\Phi(s_nx)-\Phi(x)|\le |s_n-1|x\,\phi(m_n x),\qquad
 |s_n-1|=\frac{|\delta_n|}{1+s_n}.
\]
For $x\ge r_n$ the logarithmic derivative of
$x(1+x)^p\phi(m_nx)$ is $1/x+p/(1+x)-m_n^2x<0$ for large $n$.
Thus this upper bound, after weighting, is largest at $r_n$.
At $x=r_n$, every intermediate density is
$\phi(r_n)\bigl(1+o(1)\bigr)$, since $|\delta_n|r_n^2=o(1)$.
Evaluating the integral at $r_n$ gives the matching lower bound. If
$s_n=1$ both sides vanish.
\end{proof}

To see the effect on a cdf $F_n$, suppose that
$\sup_x(1+|x|)^p|F_n(x)-\Phi(s_nx)|\le Cn^{-1/2}$. The two suprema
over $|x|\ge r_n$, comparing respectively $F_n$ and $\Phi(s_n\,\cdot)$
with $\Phi$, differ by at most $Cn^{-1/2}$. If
$r_n^2=(1-2\beta)\log n+\lambda\log\log n$, the weighted difference
of the Gaussian cdfs, multiplied by $\sqrt n$, has order
\[
 n^\beta|\delta_n|\,(\log n)^{(p+1-\lambda)/2}.
\]
Hence $\lambda=p+1$ suffices. If $|\delta_n|\asymp n^{-\beta}$,
every smaller coefficient fails. At the uncorrected threshold
$r_n=\sqrt{(1-2\beta)\log n}$, the exact condition for a given sequence
is $|\delta_n|=O\bigl(n^{-\beta}(\log n)^{-(p+1)/2}\bigr)$.
In Corollary~\ref{m:outerpivot} we take
$\delta_n=\Delta_b/\sigma^2$ and $\beta=a/2$.

Even a single process can fail at $r_n=\sqrt{(1-a)\log n}$.
Let $X_i=\sum_{j\ge0}\psi_j\varepsilon_{i-j}$ with independent standard
Gaussian innovations, $\psi_0=1$, and
\[
 \psi_j=(1+j)^{-1-a}\{\log(e+j)\}^{-t},\qquad
 1<t<(p+1)/2,\quad j\ge1 .
\]
The coefficients decrease and $\sum_j j^a\psi_j<\infty$, so
$\Th_{a,p}<\infty$. Since $\psi_h\le\gamma_h\le\psi_h\sum_j\psi_j$
for $h\ge1$, summation gives $B_b\asymp b^{-a}(\log b)^{-t}$. The
average of $B_b,\ldots,B_{2b-1}$ has the same order. At
$b\asymp\sqrt n$, the weighted difference of the Gaussian cdfs at
$r_n$, multiplied by $\sqrt n$, grows as $(\log n)^{(p+1)/2-t}$.
The comparison with $G_b$ used in the proof of Corollary~\ref{m:outerpivot}
applies to this process, so its weighted standard normal error also
exceeds the root-$n$ order at the uncorrected threshold.

\begin{lemma}[A tail bound using a fixed floor]\label{m:fixedfloortail}
Let $X$ be stationary and centered, with $\Theta_{1/2,p}(X)<\infty$,
$p\ge3$ and $\sigma^2>0$. Suppose $D_n\ge d$ with $0<d<\sigma$ and let $\|H_n\|_p\le C$. For
$F_n(x)=\Prob((S_n+H_n)/(\sqrt n D_n)\le x)$,
\[
 \sup_{|x|\ge c\sqrt{\log n}}(1+|x|)^p|F_n(x)-\Phi(x)|
       \le C_{c,d} n^{-1/2},\qquad c>\sigma/d .
\]
\end{lemma}
\begin{proof}
Choose $\epsilon>0$ so that $k=(1-\epsilon)d/\sigma$ satisfies $kc>1$.
For $z=|x|>0$, a tail of the ratio forces the corresponding one-sided
tail of $S_n/(\sigma\sqrt n)$ beyond $kz$, or $|H_n|\ge\epsilon d\sqrt n\,z$.
Apply the whole-line bound of Theorem~\ref{r:centrallemma} to $S_n$,
taking a left limit for a weak upper-tail inequality when needed.
Markov's inequality for the last event yields
\[
 |F_n(x)-\Phi(x)|
 \le 1-\Phi(z)+1-\Phi(kz)+C n^{-1/2}(1+kz)^{-p}+C n^{-p/2}z^{-p}.
\]
On $z\ge c\sqrt{\log n}$ the larger weighted Gaussian tail is at most
$C(\log n)^{(p-1)/2}n^{-k^2c^2/2}=O(n^{-1/2})$ by the Gaussian tail inequality.
\end{proof}

\begin{lemma}[From a central interval to the whole line]\label{journal:floor-tail}
Let $T=Z_n/\sqrt{V_n\vee d_n^2}$ and $G_n(x)=\Phi(s_nx)$, where
$0<s_-\le s_n\le s_+<\infty$ and $d_n>0$. Suppose, for some $p\ge3$,
\[
 \Prob(|Z_n|\ge t)\le C\bigl(a_n t^{-p}+e^{-ct^2}\bigr),\qquad
 a_n=n^{1-p/2},\quad t>0 .
\]
Fix $s>0$ and $R_n\ge n^{-1/2}$. Suppose that for each fixed $K$,
\[
 |\Prob(T\le x)-G_n(x)|\le C_K R_n(1+|x|)^{-s},\qquad
 |x|\le K\sqrt{\ell_n},\quad \ell_n=\log(en).
\]
Let $\pi_n$ bound the probability that the denominator is below a fixed
$c_0>0$. Put $y=1+|x|$ and $d_*=\min(1,d_n)$. For every $x$,
\begin{equation}
 |\Prob(T\le x)-G_n(x)|\le C\bigl(R_n y^{-s}+a_n y^{-p}+\pi_n\bigr).
                                                        \label{floor:exception}
\end{equation}
If $d_*^{-1}=O(n^D)$ for a fixed $D$, then for each $0<r\le p$,
\begin{equation}
 |\Prob(T\le x)-G_n(x)|\le
 C\frac{R_n+\pi_n d_*^{-s}\ell_n^{s/2}}{y^s}
 +C\frac{a_n d_*^{-r}}{y^r}.                            \label{floor:weighted}
\end{equation}
For a fixed floor $d_n=d>0$ one may take $c_0=d$ and $\pi_n=0$.
\end{lemma}
\begin{proof}
Write $z=|x|$ and $L=K\sqrt{\ell_n}$. For $z>L$, compare the two tails
on the side of $x$. If the denominator is at least $c_0$, the tail event
for $T$ requires $|Z_n|\ge c_0 z$. The Gaussian tail and the exponential
term in the numerator bound are $O(R_n y^{-s})$ for large enough $K$.
This gives \eqref{floor:exception}.

On $L<z\le L/d_*$ the exceptional probability, multiplied by $y^s$, is
at most $C\pi_n d_*^{-s}\ell_n^{s/2}$. On $z>L/d_*$ the floor itself
forces $|Z_n|\ge d_*z$. Put $w=d_*z>L$. Then $w^{-p}\le w^{-r}$ and
\[
 y^s e^{-cw^2}\le C_s d_*^{-s}e^{-cL^2/2}=O(n^{-1/2})
\]
by increasing $K$ in terms of $s,D,c$. Together with the central bound
these estimates give \eqref{floor:weighted}.
\end{proof}

\section{Estimates for the lag-window denominator}\label{r:local}

In this appendix $p\ge2$ and $\Th_{1/2,p}(X)<\infty$. Write $C_k=X_k$ or $C_k=f(X_k)-\E f(X_k)$ for a $1$-Lipschitz function $f$. After centering, $\|C_k\|_p\le 2\|X_k\|_p$ and each replacement costs at most the corresponding replacement of $X_k$. Put
\[
 H_k=C_k\sum_{|h|\le b}C_{k-h},\qquad v=\E H_k,\qquad
 H_k^\circ=b^{-1}\sum_{a=0}^{b-1}H_{k+a}.
\]
There are two lengths in the estimates below. On an interval of length $b$ the whole quadratic sum costs $O(b)$ in $L^{p/2}$. On an interval of length $n$, fluctuations come from about $n/b$ such blocks. Keeping the two scales separate is what gives $\Var(\sum_{k=1}^n H_k)=O(nb)$ when $p\ge4$.

\begin{lemma}[Subtracting the sample mean]\label{center:lemma}
Let $A$ be symmetric, $d=A\mathbf1$ and $\bar d=n^{-1}\sum_i d_i$.
For vectors $u,v$ with sample means $\bar u,\bar v$,
\begin{equation}
 \frac{u^{\mathsf T}(C_n A C_n-A)v}{n}
 =\bar d\,\bar u\bar v-\frac{\bar u}{n}\sum_i d_i v_i
                       -\frac{\bar v}{n}\sum_i d_i u_i .          \label{center:bilinear}
\end{equation}
When $u=v=X$, the correction in \eqref{center:bilinear} equals
$\sum_{B,C} E_{BC}$ for any partition of the sample, where
\begin{equation}
 E_{BC}=\frac{S_B(X)}{n^2}\sum_{i\in C}(\bar d-2d_i)X_i .       \label{m:meancor}
\end{equation}
Suppose $\max_i|d_i|\le C_0 b$ and $\|\sum_i a_iX_i\|_p\le M\|a\|_2$
for deterministic weights, $p\ge2$. Then $\|E_{BC}\|_{p/2}\le C M^2 b/n$.
If replacing the innovations in $D$ changes each sum supported on $B\cup C$
with $|a_i|\le1$ by at most $\lambda$ in $L^p$, then
\begin{equation}
 \|\Delta_D E_{BC}\|_{p/2}\le C M b\lambda/n^{3/2}.            \label{center:replace}
\end{equation}
The constants depend only on $C_0$.
\end{lemma}
\begin{proof}
Expand $(u-\bar u\mathbf1)^{\mathsf T}A(v-\bar v\mathbf1)$ to get
\eqref{center:bilinear}. For $u=v=X$, partition both sums in
$n^{-2}S_n\sum_i(\bar d-2d_i)X_i$ to get \eqref{m:meancor}.
The two factors in $n^2 E_{BC}$ have $L^p$ norms at most $M\sqrt n$
and $3C_0 M b\sqrt n$. Their changes have norms at most $\lambda$ and
$3C_0 b\lambda$. H\"older's inequality, first for the product and then
for its difference, gives the two bounds.
\end{proof}

\subsection{Quadratic sums on short and long intervals}

\begin{lemma}[A band of products on an interval]\label{r:bandlemma}
Let $J_1,J_2$ be subsets of a common integer interval of length $m$.
Each of $V$ and $W$ may be $X$, $C$, a common-radius window projection
of either, or a partial dyadic expansion as in Lemma~\ref{r:windows}.
For deterministic $|\alpha_s|\le1$,
\begin{equation}
 \Big\|\sum_{\substack{s\in J_1,\ t\in J_2\\|s-t|\le b}}
                  \alpha_s V_sW_t\Big\|_{p/2}\le C m .              \label{r:band}
\end{equation}
If $J_1,J_2\subset I$, the same estimate holds with
$\mathbf1_{\{|s-t|\le b\}}$ replaced by the entries of the matrix
$A$ defined by $\widehat V_{\rm T}=n^{-1}\sum_{s,t\in I}A_{st}Z_sZ_t$
in \eqref{defT}. The constant is uniform in the radii, $b$ and $m$.
\end{lemma}
\begin{proof}
Absorb $\alpha_s$ in $V_s$. This preserves the weighted sum and boundary
bounds \eqref{r:linear} and \eqref{r:boundary}. For a window projection
the latter follows by conditioning the original boundary difference on
the window, since coordinate projections of independent innovations commute.

For $b\ge m$ the rectangular sum factors, and each factor has $p$-norm
at most $C\sqrt m$ by \eqref{r:linear}. Otherwise partition the containing
interval into blocks of length $b$, shortening the last. Only equal or
adjacent blocks contribute. Each diagonal block costs $O(b)$ by the
same factorization.

For two adjacent blocks project each variable onto the innovations of
its own block. Each site has at most $b$ partners in the other block, so
H\"older's inequality and \eqref{r:boundary} give an $O(b)$ error. Let
$d_s$ be the sum of the projected partners of site $s$ in the second
block. Applying \eqref{r:linear} with the indicators of these sites as
weights gives $\|d_s\|_p\le C\sqrt b$. Conditional on the second block, the first keeps its
law and the $d_s$ are fixed. Its weighted sum has conditional $p$-norm
at most $C(\sum_s d_s^2)^{1/2}$, whose $p$-norm is $O(b)$. Summing
over the $O(m/b)$ relevant block pairs proves \eqref{r:band}.

For a complete window $W'$ of length $L=b$ or $2b$, the double sum
factors and costs at most $C\sqrt{|W'\cap J_1|\,|W'\cap J_2|}$.
Each index occurs in at most $L$ windows. Cauchy--Schwarz therefore bounds
the sum of these costs by $CL\sqrt{|J_1||J_2|}$. Division by $L$ gives
$Cm$ at each of the two bandwidths, including at the sample ends.
\end{proof}

\begin{lemma}[Replacement of a block of lag products]\label{r:lagblocks}
Put $q=p/2$, $B_l=\{(l-1)b+1,\ldots,lb\}$, and $V_l=b^{-1}\sum_{k\in B_l}(H_k-v)$. Regard $(\varepsilon_i)_{i\in B_l}$ as one innovation. Then $\|V_l\|_q\le C$ and its single-block replacement cost at distance $j\ge4$ is at most
\[
 Cb^{3/2}\eta_{\lfloor bj/4\rfloor,p}(X).
\]
The decreasing envelope of the paired block replacements satisfies $\Th_{1/2,q}(V)\le C$ uniformly in $b$.
\end{lemma}
\begin{proof}
All partners of $k\in B_l$ lie in the interval obtained by enlarging $B_l$ by $b$ sites on either side. Lemma~\ref{r:bandlemma} on that interval bounds the uncentered block sum by $Cb$ in $L^q$, and centering costs at most a factor two. All factors are at distance at least $bj/4$ from a resampled block $j\ge4$ blocks away.

For one factor $C_k$,~\eqref{r:groupreplace} gives a cost at most $C\sqrt b\,\eta_{\lfloor bj/4\rfloor,p}$. Expand the difference of the two products and apply H\"older in $L^p$ to each factor. There are $O(b^2)$ products with coefficient $1/b$, giving the stated bound.

Two successive replacements handle a pair. For $1\le j<4$, the cost is at most $2\|V_l\|_q$ for any replacement, including a pair. The displayed majorant is decreasing at $j\ge4$. For $b\ge8$, the intervals $[bj/4-b/8,bj/4]$ contain at least $c b$ integers $k\asymp bj$, are disjoint, and satisfy $\eta_{k,p}\ge\eta_{\lfloor bj/4\rfloor,p}$. Therefore
\[
 b^{3/2}\sum_{j\ge4}\sqrt j\,\eta_{\lfloor bj/4\rfloor,p}
 \le C\sum_{k\ge1}\sqrt k\,\eta_{k,p}.
\]
For $1\le b<8$ the map $j\mapsto\lfloor bj/4\rfloor$ has bounded multiplicity and gives the same conclusion.
\end{proof}

\begin{lemma}[Mixed covariance and variance of the lag sum]\label{r:cov}
If $p\ge3$ and $1\le b<n$, then for $0\le a<b$,
\begin{equation}
 \Big|\Cov\Big(S_n,\sum_{k=1}^n H_{k+a}\Big)\Big|\le Cn.           \label{r:mixed}
\end{equation}
If $p\ge4$, for every interval $J$ of length $m\ge b$,
\begin{equation}
 \Var\Big(\sum_{k\in J}H_k\Big)\le Cmb .                           \label{r:var4}
\end{equation}
Both conclusions hold for $H_k^\circ$ in place of $H_k$ (with $a=0$ in the first).
\end{lemma}
\begin{proof}
For~\eqref{r:mixed}, expand $\E[X_u C_s C_t]$ with $u\in[1,n]$, $s\in[1+a,n+a]$, and $|t-s|\le b$. Telescope the product of its three dyadic window projections, increasing the scale of one factor at a time. At each scale $j$ this leaves one increment $D_{z,j}$ and two centered window projections through this or the preceding scale. The initial scale starts with the zero projection. If the windows split into two disjoint groups, one group is a centered singleton and the expectation vanishes. Thus each remaining center may be restricted to $[z-8j,z+8j]$.

When $z=u$, the other two variables give a band on an interval of length $O(j)$. Lemma~\ref{r:bandlemma} bounds its $L^{3/2}$ norm by $Cj$. When $z=s$ or $z=t$, the lag restriction only limits the other member of the pair $(s,t)$. We obtain two interval sums, each bounded by $C\sqrt j$ in $L^3$ by~\eqref{r:linear}.

In all cases the total contribution for this $z,j$ is at most $Cj\|D_{z,j}\|_3$. There are $O(n)$ possible $z$, uniformly in the translate. Sum~\eqref{r:dyad} to conclude. The telescope can first be stopped at a finite scale, then continued by $L^3$ convergence of each factor.

For~\eqref{r:var4}, apply Lemma~\ref{r:lagblocks} at $p=4$ and then~\eqref{r:linear} at $r=2$ to the independent block innovations. For $N$ complete blocks the result is $\|\sum_l V_l\|_2\le C\sqrt N$. Their contribution to the original lag sum is $b\sum_l V_l$. Each incomplete endpoint block costs $Cb$ by~\eqref{r:band}. Since $m\ge b$, the squared bound is $Cmb$. Average the translates in~\eqref{r:mixed} and apply the $L^2$ triangle inequality to the translates in~\eqref{r:var4} to obtain the assertions for $H^\circ$.
\end{proof}

\subsection{Sliding averages, clipping and sample endpoints}

\begin{lemma}[Dependence of the sliding average]\label{r:averages}
Let $3\le u\le6$, $\Th_{1/2,u}(X)<\infty$, and take $C_k=[X_k]_{-M}^M-\E[X_k]_{-M}^M$ with $M\ge1$. For $3\le r\le u$ put $h=u/r-1\in[0,1]$. Then
\begin{equation}
 \Th_{1/2,r}(H^\circ-v)\le C M^{1-h}b^{(3-h)/2}.                  \label{r:rowsensitivity}
\end{equation}
\end{lemma}
\begin{proof}
Take $e_0=2\|X_0\|_u$, $e_j=2\eta_{j,u}(X)$ for $j\ge1$, and increase $e_0$ if needed. By Lemma~\ref{r:projection} an interval sum of at most $2b+1$ of the $C_t$ costs $C\sqrt b$ in $L^u$ and at most $CbM$ in $L^\infty$. Interpolation gives its $L^{u/h}$ norm at most $C K_b$, where
\[
 K_b=(\sqrt b)^h(bM)^{1-h}=b^{1-h/2}M^{1-h}.
\]
Here $h=0$ means $L^\infty$. Write the difference of a product as $(\Delta_i C_s)C_t+C_s^{(i)}\Delta_i C_t$. Once the changed site is fixed, its partners in the double sum defining $H_k^\circ$ form an interval. The resampled sequence has the same joint law. By H\"older, $1/r=1/u+h/u$, and hence
\[
 \|\Delta_i H_k^\circ\|_r
 \le \frac{C K_b}{b}\sum_{|t-k|\le 2b}e_{|t-i|}
 \le \begin{cases}
 C K_b/b,& |i-k|\le4b,\\
 C K_b\,\eta_{\lfloor|i-k|/2\rfloor,u},& |i-k|>4b.
 \end{cases}
\]
Monotonicity gives $j^{3/2}\eta_{j,u}\le C\Th_{1/2,u}$ by summing $\sqrt l\,\eta_{l,u}$ over $j/2\le l\le j$. Thus the far bound beginning at $4b$ is also $O(K_b/b)$. After taking the decreasing envelope, the near contribution is at most $C(K_b/b)\sum_{j\le4b}\sqrt j\le C K_b\sqrt b$ and the far contribution is $O(K_b)$. Two single replacements control a pair. Also $\|H_k^\circ-v\|_r\le C K_b$ by the same interval estimate. This proves~\eqref{r:rowsensitivity}.
\end{proof}

\begin{lemma}[Variance with only three to four moments]\label{r:lowvariance}
Let $3\le u\le4$, $\Th_{1/2,u}(X)<\infty$, and write $q=2u/(u-2)$. If $C_0\in L^q$, then for every interval $J$,
\[
 \Var\Big(\sum_{k\in J}H_k^\circ\Big)\le C |J|\, b^2\|C_0\|_q^2 .
\]
For clipping at $M$ this is at most $C |J| b^2 M^{4-u}$. At $u=3$ the first bound retains the actual sixth moment of the clipped variable.
\end{lemma}
\begin{proof}
Take $\Delta_i C_k$ in $L^u$ and the other factor in $L^q$, since $1/u+1/q=1/2$. Expanding both changed factors,
\[
 \|\Delta_i H_k\|_2
 \le C\|C_0\|_q\Bigl((2b+1)e_{|i-k|}
                         +\sum_{|h|\le b} e_{|i-k+h|}\Bigr).
\]
This majorant has sum over $i$ at most $C b\|C_0\|_q$. Apply~\eqref{r:linear} to $H_k-v$, average the $b$ translates, and square. For clipped $C$, interpolation yields $\|C_0\|_q\le C M^{1-u/q}=C M^{(4-u)/2}$. Section~\ref{pr:rectthird} obtains an additional logarithmic factor by estimating $\|C_0\|_6$ directly.
\end{proof}

\begin{lemma}[Sample endpoints and demeaning]\label{r:edgelemma}
Let $I=[1,n]\cap\Z$, $1\le b<n$, and let $Q$ be~\eqref{defR} computed from $C$. Define $E_n=Q-n^{-1}\sum_{k\in I}H_k^\circ$. Then
\[
 \|E_n\|_{p/2}\le C b/n .
\]
The same estimate holds with $H$ in place of $H^\circ$. Suppose also $p\ge4$, $b=o(n)$ and $\operatorname{dist}(i,\{1,n\})\ge c n$ with $i\in I$. For $L\ge1$ and large $n$,
\begin{align}
 \|\sqrt n L |E_n|\|_2&\le C L b/\sqrt n,\nonumber\\
 \|\Delta_i(\sqrt n L |E_n|)\|_2
 &\le C_c\Bigl(\frac{Lb^2}{\sqrt n}\eta_{\lfloor cn/2\rfloor,4}(X)
                      +\frac{L b}{n}\Bigr).                       \label{r:edgewidth}
\end{align}
In particular, $Lb=O(\sqrt n)$ makes these bounds $O(1)$ and $O(n^{-1/2})$, respectively.
\end{lemma}
\begin{proof}
Compare the uncentered sample quadratic form with $\sum_{k\in I}H_k/n$. The two missing bands cross the ends of the sample. Each lies in an interval of length $O(b)$ and costs $O(b)$ in $L^{p/2}$ by Lemma~\ref{r:bandlemma} before division by $n$. Moving to the sliding average exchanges a prefix for a suffix, each shorter than $b$, as in Section~\ref{r:lin}. The same band estimate applies to each of them. These endpoint sums have altogether $O(b^2)$ absolute coefficient weight before division by $n$.

For the rectangular band its row sums satisfy $|d_i|\le2b+1$, so
Lemma~\ref{center:lemma} and \eqref{r:linear} bound demeaning by $Cb/n$.

For the second assertion, all sites in the endpoint products are at distance at least $cn/2$ from $i$ for large $n$. Each product has $L^2$ replacement cost at most $C\eta_{\lfloor cn/2\rfloor,4}$. For demeaning, $\sum_t\|\Delta_i C_t\|_4=O(1)$ for each fixed $i$,
so \eqref{center:replace} gives $O(b/n^{3/2})$. Multiplication by $\sqrt n L$ and $||a|-|a'||\le|a-a'|$ give~\eqref{r:edgewidth}. Finally $\eta_{\lfloor cn/2\rfloor,4}=O(n^{-3/2})$ by monotonicity of the envelope.
\end{proof}

\begin{lemma}[A fixed deviation of the variance estimate]\label{r:denominatorlemma}
Let $p>2$ and $\Th_{1/2,p}(X)<\infty$. For the untruncated, demeaned estimate in~\eqref{defR}, all integers $1\le b<n$ and fixed $t>0$,
\begin{equation}
 \Prob(|\widehat Q-q_b|>t)\le C_{t,p}(b/n)^{p/2-1}.                \label{r:denfn}
\end{equation}
The constant may depend on the dependence norm. The estimate applies for every sign of $q_b$.
\end{lemma}
\begin{proof}
Put $q=p/2$, $m=\lfloor n/b\rfloor$, and use $C_k=X_k$ in Lemma~\ref{r:lagblocks}, so $v=q_b$. The contribution of the complete blocks to $\widehat Q-q_b$ is $(b/n)\sum_{l=1}^m V_l$. The incomplete block has $L^q$ norm $O(b/n)$ by~\eqref{r:band} after centering and division by $n$. Lemma~\ref{r:edgelemma} gives the same bound for all sample-end and demeaning terms. Markov's inequality controls their sum at threshold $t/2$ by $C_t(b/n)^q$.

It remains to bound $\Prob(|\sum_l V_l|>tm/2)$. The dependence norm of this sequence of blocks is bounded uniformly in $b$ by Lemma~\ref{r:lagblocks}. If $q>2$, Lemma~\ref{r:fninput} gives $C_{t,q}(m^{1-q}+e^{-c_t m})\le C'_{t,q}m^{1-q}$. If $1<q\le2$, Lemma~\ref{r:projection} gives $\|\sum_l V_l\|_q^q\le C m$, so Markov gives $Cm/(tm/2)^q$. Since $m\asymp n/b$, both bounds have order $(b/n)^{q-1}$.
\end{proof}

\begin{lemma}[Third moment of a centered sum of lag products]\label{r:lagthird}
Suppose $\Th_{1/2,6}(X)<\infty$ and take $C=X$. Put $P_i=H_i^\circ-q_b$.
For every $b\ge1$ and every interval $J$ of length $m\ge1$,
\begin{equation}
 \|P_i\|_3\le C,\qquad
 \Bigl\|\sum_{i\in J}P_i\Bigr\|_3\le C\sqrt{mb},\qquad
 \Th_{1/2,3}(P)\le Cb .                                            \label{r:pivpert}
\end{equation}
The constant depends only on the dependence norm of $X$.
\end{lemma}
\begin{proof}
All factors in $bH_i^\circ$ lie in an interval of length $3b$. Lemma~\ref{r:bandlemma} at $p=6$ bounds its $L^3$ norm by $Cb$, and centering costs at most a factor two. This proves $\|P_i\|_3\le C$. For $m<b$ it also gives $\|\sum_{i\in J}P_i\|_3\le Cm\le C\sqrt{mb}$.

For $m\ge b$ first sum $H_i-q_b$ without averaging. Lemma~\ref{r:lagblocks} at $p=6$ gives a bounded dependence norm for the normalized sums on complete blocks of length $b$. With $l$ complete blocks, Lemma~\ref{r:projection} bounds their normalized sum by $C\sqrt l$ in $L^3$. Restore the factor $b$. Each of at most two incomplete blocks costs $Cb$ by~\eqref{r:band}. Since $l\le m/b$, the result is $C(b\sqrt{m/b}+b)\le C'\sqrt{mb}$. Apply this bound to every translate of $J$ and average to obtain it for the $P_i$.

For the dependence norm, expand the difference of the two lag factors as in Lemma~\ref{r:averages}, putting both factors in $L^6$. The partner interval now costs $C\sqrt b$ by~\eqref{r:linear}. The single-site replacement bound is $C/\sqrt b$ at every distance and $C\sqrt b\,\eta_{\lfloor j/2\rfloor,6}$ at distances $j>4b$. Summing the decreasing envelope with weight $\sqrt j$ gives $O(b)$ on $j\le4b$ and $O(\sqrt b)$ beyond. Two successive replacements handle a pair. This proves the final bound for arbitrary $b$.
\end{proof}

\subsection{Disjoint and overlapping innovation windows}

\begin{lemma}[Separating lag products for either window]\label{w:separated}
Let $3\le u\le4$, $r=u/2$ and $\Th_{1/2,u}<\infty$.
Let $H_i$ denote either the untruncated rectangular sliding average
$H_i^\circ$ of Section~\ref{r:lin}, or the untruncated two-scale summand
$U_i$ of \eqref{t:row}. Write $v_b=\E H_i$. There is a decomposition
$H_i-v_b=F_i+N_i$ into centered variables such that $F_i$ uses only
innovations in $[i-3b,i+3b]$ and, for $m=|J|$,
\begin{align}
 \|F_i\|_u&\le C,\qquad
 \Big\|\sum_{i\in J}F_i\Big\|_u\le C\sqrt{mb},                    \label{r:third-far}\\
 \Big\|\sum_{i\in J}N_i\Big\|_r&\le C m^{1/r}\qquad(m\ge b).     \label{r:third-near}
\end{align}
The half-power dependence sum of $F$, with $\sup_i\|F_i\|_u$ as its
moment term, is at most $Cb$. For $k\le b$, the corresponding sum for
normalized cells $k^{-1/2}\sum_{i\in C}F_i$ and for their prefixes is
at most $Cb/\sqrt k$.
\end{lemma}
\begin{proof}
Use the projections $V^+_{s,j}=\E(X_s\mid\F_{[s-2j+1,s+2j-1]})$,
$V^-_{s,j}=V^+_{s,j/2}$ at dyadic $j\ge2$, and $V^-_{s,1}=0$.
Write $D_{s,j}=V^+_{s,j}-V^-_{s,j}$. Telescoping in $L^r$ gives
\[
 X_sX_t=\sum_j A_{stj},\qquad A_{stj}=D_{s,j}V^+_{t,j}+V^-_{s,j}D_{t,j}.
\]
In each summand of $H_i$ retain only the scales with $8j<|s-t|$.
Thus, for the rectangle and a single square of length $L$, respectively,
\begin{equation}
 F_i^{\rm R}=\frac1b\sum_{s=i}^{i+b-1}\sum_{|t-s|\le b}
                   \sum_{8j<|s-t|} A_{stj},\qquad
 F_{i,L}=\frac1L\sum_{s,t=i-L+1}^{i}\sum_{8j<|s-t|} A_{stj}.
                                                                    \label{r:third-decomp}
\end{equation}
For two scales take $F_i=2F_{i,2b}-F_{i,b}$. In either formula each
retained product has independent centered factors. The largest radius
is at most $b/2$, giving the stated support.

To bound the retained terms, fix the replaced innovation $v$. With $d$
from Lemma~\ref{r:projection}, each projected observation at $z$ changes
by at most $d_{z-v}$ in $L^u$. An increment changes by at most
\[
 e_j(z-v),\qquad
 e_j(w)=C\min\{(1+|w|)^{-3/2},j^{-1}\}\mathbf1_{\{|w|\le2j\}},
 \qquad \|e_j\|_1\le Cj^{-1/3}.
\]
Indeed \eqref{r:dyad} and its one-scale bound give
$\|D_{z,j}\|_u\le C\sqrt j\,\eta_{j,u}\le C/j$ for $j\ge2$.
The one-site bound follows by conditional Jensen. Split the sum of
$e_j$ at $|w|=j^{2/3}$.

In both formulas in \eqref{r:third-decomp}, the partners of a changed
factor form at most two intervals of total length $O(b)$, also when the
two sites exchange roles. If the changed factor is an increment, its
projected partners have sum of $L^u$ norm $O(\sqrt b)$ by \eqref{r:linear}.
If it is a projection, its partners are increments, whose sum has norm
at most $C\sqrt b\,\|e_j\|_1$ by the same inequality. The partner windows
are disjoint from the changed factor, including the replacing innovation.
Taking products of the norms, then summing over the changed center, gives
\begin{equation}
 \|\Delta_v F_i\|_u\le Cb^{-1/2}\mathbf1_{\{|v-i|\le3b\}}
                 \sum_{|z-i|\le2b}g(z-v),\qquad
 g=\sum_j e_j+d\sum_j\|e_j\|_1\in\ell^1(\Z).                      \label{r:third-influence}
\end{equation}
The indicator comes from the support of $F_i$ in
\eqref{r:third-decomp}. The sum is at most $\|g\|_1$.
Thus the one-site changes have a majorant of height $C/\sqrt b$ on
$O(b)$ sites, with $\ell^2$ norm $O(1)$ and $\ell^1$ norm $O(\sqrt b)$.
Lemma~\ref{r:projection} gives \eqref{r:third-far}, and summing the
decreasing envelope with weight $\sqrt l$ costs $Cb$. Resampling a
cell changes a normalized cell sum by at most $Ck/\sqrt b$ by
\eqref{r:groupreplace}. Only $O(b/k)$ cell distances contribute.
Their weighted sum is $O((k/\sqrt b)(b/k)^{3/2})=O(b/\sqrt k)$,
and the cell or prefix itself has norm at most $C\sqrt k$.

For the remaining products, fix the offset of $s$ from $i$ and sum over
$i\in J$. In the rectangle $s=i+d$, $0\le d<b$, and $|t-s|\le b$.
In a square $s=i-d$, $0\le d<L$, and $d-L+1\le t-s\le d$.
At scale $j$ restrict also to $|s-t|\le8j$. For either orientation
of the increment, the possible partners of a fixed center form an
interval of length $O(\min(j,b))$, including the restriction on $s$.
All centers lie in an interval of length $O(m)$ since $m\ge b$.
Hölder's inequality and \eqref{r:linear} bound the centered product at
one center by $C\sqrt{\min(j,b)}\,\delta_j$ in $L^r$, where
$\delta_j=\sup_z\|D_{z,j}\|_u$.

For $j\le m$ group centers into blocks of length $j$. Their innovations
lie within $10j$ of a center, so the blocks in each of a fixed number
of residue classes are independent. The centered-sum inequality at
$r\le2$ bounds the contribution at this scale by
\[
 C(m/j)^{1/r} j^{3/2}\delta_j
 \le C m^{1/r}j\delta_j.
\]
For $j>m$, summing centers directly gives
$Cm\sqrt b\,\delta_j\le C m^{1/r}j\delta_j$.
Now sum \eqref{r:dyad} over $j$ and average over the offsets $d$.
The same estimate holds for the difference of the two squares.
\end{proof}

\section{Nonuniform normal approximation for ordinary sums}\label{r:ordinarysec}

When a sum has only $r=3+\varepsilon$ moments, we may still need a
weight of much higher order at a threshold of size $\sqrt{\log m}$.
The first assertion below allows any fixed power there. Its proof uses
the individual lag coefficients in Lemma~\ref{m:ordinary}.
Jirak's Theorem~2.3 gives the global weight of order $r$ for $r>3$
under the lag envelope $\Th_{1/2,r}<\infty$~\cite{jirak}.
For independent sums the cubic bound
goes back to Nagaev~\cite{nagaev}. For estimates that distinguish
moderate and large deviations under independence, see
Michel~\cite{michel} and Rychlik~\cite[Theorems 1 and 2]{rychlik}.
We use the method of compositions of
Ul'yanov~\cite{ulyanov} and Senatov~\cite[(6)--(9)]{senatov} in the
five-block form of \cite[Section 9]{jirak}. At the third moment the
block coefficients sum to one. What matters then is how far the
standardized threshold moves at each step.

\begin{theorem}[Nonuniform Berry--Esseen bound for ordinary sums]\label{r:centrallemma}
Let $X_i$ be centered functions of independent innovations and $r\ge3$.
Assume the individual lag condition
\[
 \Theta_{1/2,r}(X)=\sup_i\|X_i\|_r+\sum_{l\ge1}\sqrt l\,\delta_{l,r}(X)\le T .
\]
Assume $|\Var S_J-|J|\sigma_0^2|\le A\sqrt{|J|}$ on every subinterval
$J$, for one $\sigma_0\in[c_0,C_0]$, $c_0>0$. For an interval $I$ of length $m$ write
\[
 \Delta_I(z)=\Prob(S_I\le \sigma_0\sqrt m\,z)-\Phi(z).
\]
If $r>3$, then for every fixed $s,K>0$,
\[
 |\Delta_I(z)|\le \frac{C_{r,s,K}}{\sqrt m\,(1+|z|^s)},
 \qquad |z|\le K\sqrt{\log(em)} .
\]
For every $r\ge3$, including $r=3$, one has
\[
 |\Delta_I(z)|\le \frac{C_r}{\sqrt m\,(1+|z|^r)},
 \qquad z\in\R .
\]
The constants are uniform in the position of $I$. One may use the exact
standard deviation for large $m$. For a stationary process with
$\Theta_{1/2,r}\le T$ and long-run standard deviation
$\sigma\in[c_0,C_0]$, the interval variance condition holds with
$\sigma_0=\sigma$.
\end{theorem}

The proof uses the third moment to pass from five shorter sums to their
sum. The moment of order $r>3$ enters only when the new threshold leaves
the logarithmic range. We state this step separately, since the sums of
cells in Appendix~\ref{cubic3:appendix} have a smaller coefficient in
their cubic tail.

\begin{lemma}[From shorter intervals to the logarithmic range]\label{r:exitweight}
Assume the moment, dependence and interval variance hypotheses of
Theorem~\ref{r:centrallemma} at order three. Fix $t>3$, $K_0\ge1$ and
put $L_m=K_0\sqrt{\log(em)}$. Suppose that for one $\lambda\in[0,1]$
and $H_0<\infty$, every subinterval $I$ of the row of length $m\le M$
satisfies
\begin{equation}
 \sqrt m\,|\Delta_I(z)|\le H_0\bigl(|z|^{-t}+\lambda |z|^{-3}\bigr),
 \qquad L_m\le |z|\le 8L_m .                                    \label{r:exitband}
\end{equation}
Then for every such $I$,
\[
 \sqrt m\,|\Delta_I(z)|
 \le C\bigl((1+|z|)^{-t}+\lambda(1+|z|)^{-3}\bigr),
 \qquad |z|\le L_m .
\]
The constant depends only on $t,K_0,H_0$ and the common moment,
dependence and variance bounds. In particular it is uniform in
$M,\lambda$ and the position of $I$. In applications with a single
weight we take $\lambda=0$.
\end{lemma}
\begin{proof}
\emph{1. Make five blocks independent.}
It suffices to consider $1\le |z|\le L_m$ and large $m$. Split $I$ into
five consecutive blocks of lengths differing by at most one. For each
block $B$, keep its innovations and replace all exterior innovations
by a fresh copy, independent across blocks. Denote the resulting sums
by $S'_B$ and put $U_B=\E(S_B\mid\F_B)$.
Both $S_B-U_B$ and $S'_B-U_B$ have bounded third norm by
Lemma~\ref{m:ordinary}. Write $R_B$ for either choice and
$y=\sigma_0\sqrt m\,z$. If adding these residuals to $\sum_B U_B$
changes the side of $y$, then
\[
 \biggl|\sum_J U_J-y\biggr|\le 5\max_B |R_B|.
\]
The event $5\max_B|R_B|>|y|/2$ costs $C m^{-3/2}|z|^{-3}$.
On the remaining crossing event, $|U_J|\ge |y|/10$ for some $J$.
By \eqref{m:FN} and the boundary estimate in Lemma~\ref{m:ordinary},
\[
 P_J:=\Prob(|U_J|\ge |y|/10)
 \le C\bigl(m^{-1/2}|z|^{-3}+e^{-c z^2}\bigr).
\]
On this logarithmic range $P_J^{1/2}\le C_{t,K_0}|z|^{-t}$.
For each residual $R_B$ choose a block $B_0\ne J$ separated from $B$
by a full block. The event just tested and the center
$y-\sum_{L\ne B_0}U_L$ are exterior to $B_0$. The width $5|R_B|$ has
bounded second norm. Resampling one innovation in $B_0$ changes it by
at most $C m^{-1/2}$ in that norm for the original residual and by
zero for the copied one. Applying \eqref{m:randomtest} and adding the
finitely many pairs gives
\begin{equation}
 \biggl|\Prob(S_I\le y)-\Prob\biggl(\sum_B S'_B\le y\biggr)\biggr|
 \le C_{t,K_0}m^{-1/2}|z|^{-t}.                                \label{r:blockcompare}
\end{equation}

\emph{2. Replace one independent block at a time.}
The normal replacement for a block $B$ of length $N$ has variance
$N\sigma_0^2$. If $H_B$ is the sum of the other four terms at this
replacement, conditioning on $H_B$ leaves the error $\Delta_B(z_B)$,
where
\[
 z_B=\sqrt{m/N}\,z(1-H_B/y).
\]
Fix $0<\delta\le1/4$ and let $E_B=\{|H_B|\le\delta|y|\}$.
By \eqref{m:FN} and the Gaussian tail,
$\Prob(E_B^c)\le C_\delta(m^{-1/2}|z|^{-3}+e^{-c_\delta z^2})$.
On $E_B^c$ use the uniform cdf estimate of Lemma~\ref{m:ordinary}
for the replaced block. With \eqref{r:blockcompare} this gives
\begin{equation}
 \sqrt m\,|\Delta_I(z)|\le C_{t,K_0,\delta}|z|^{-t}
       +\sqrt m\sum_B \E\bigl[\1_{E_B}|\Delta_B(z_B)|\bigr].
                                                               \label{ordinary:comparison}
\end{equation}
For large $m$ the block lengths lie between $m/6$ and $m/4$.
On $E_B$ we consequently have
\[
 \tfrac32|z|\le |z_B|\le (1+\delta)\sqrt{m/N}\,L_m\le8L_N .
\]
Thus \eqref{r:exitband} covers every threshold that crosses $L_N$.

\emph{3. Keep the two powers through the induction.}
For the term with exponent $t$, the sum of the multipliers in
\eqref{ordinary:comparison} is at most
\[
 (1-\delta)^{-t}\sum_B (N/m)^{(t-1)/2}
 \ \longrightarrow\ (1-\delta)^{-t}5^{(3-t)/2}.
\]
Choose $\delta$ small enough to bound this sum by some $q<1$ for
all large $m$. For the cubic term the multiplier for $B$ is exactly
$(N/m)|1-H_B/y|^{-3}$ on $E_B$. Since $\E|H_B|\le C\sqrt m$ and
$|1-u|^{-3}\le1+C|u|$ for $|u|\le1/4$, we have
\[
 \E\bigl[\1_{E_B}|1-H_B/y|^{-3}\bigr]\le 1+C/|z|.
\]
The fractions $N/m$ sum to one. To absorb the factor $1+C/|z|$
at each step, multiply the cubic term by $e^{D/|z|}$. Since
$|z_B|\ge3|z|/2$, taking $D\ge3C$ gives
\[
 (1+C/|z|)\exp\bigl(2D/(3|z|)\bigr)\le \exp(D/|z|).
\]
Induct on $m$ with the bound
\[
 \sqrt m\,|\Delta_I(z)|
 \le A_t|z|^{-t}+A_3\lambda e^{D/|z|}|z|^{-3},
 \qquad 1\le |z|\le8L_m.
\]
Take $A_t,A_3\ge H_0$, so \eqref{r:exitband} covers $|z|\ge L_m$
in this band. Bounded lengths are covered by increasing $A_t$.
In \eqref{ordinary:comparison} the first coefficient is at most
$C_{t,K_0,\delta}+q A_t\le A_t$ for $A_t$ large. The cubic coefficient
is at most $A_3$ after the exponential factor just proved.
Since $e^{D/|z|}\le e^D$ for $|z|\ge1$, this proves the estimate
there. The uniform cdf bound covers $|z|<1$.
\end{proof}

\begin{proof}[Proof of Theorem~\ref{r:centrallemma}]
Choose $t\ge\max(4,s,r)$ when $r>3$ and take $t=4$, $K=1$ when $r=3$.
For $|z|\ge L_m$, \eqref{m:FN} and the Gaussian tail give
\[
 |\Delta_I(z)|\le C\bigl(m^{1-r/2}|z|^{-r}+e^{-c z^2}\bigr).
\]
Choose $K_0\ge\max(K,1)$ large enough that
$\sqrt m\,e^{-c z^2}\le C|z|^{-t}$ there. If $r>3$, on
$L_m\le |z|\le8L_m$ the ratio of the polynomial term to the desired
error is bounded by
\[
 \frac{m^{1-r/2}|z|^{-r}}{m^{-1/2}|z|^{-t}}
 \le C_{K_0,r,t}\,m^{-(r-3)/2}\bigl(\log(em)\bigr)^{(t-r)/2}.
\]
Every $r>3$ makes this bounded for every fixed $t$. Apply
Lemma~\ref{r:exitweight} with $\lambda=0$. This gives the prescribed
power $s$ up to $K\sqrt{\log(em)}$, and the power $r$ up to $L_m$.
Beyond $L_m$ the tail estimate itself gives the power $r$.
When $r=3$ the polynomial term is already $m^{-1/2}|z|^{-3}$.
Take $\lambda=1$ in the lemma. The resulting bound is cubic on the
central range and the same tail estimate covers its complement.

Finally \eqref{r:intervalscale} gives
$\sqrt{\Var S_I}/(\sigma_0\sqrt m)=1+O(m^{-1/2})$. Passing to the
exact scale costs $O(m^{-1/2}|z|e^{-c z^2})$ by the mean-value theorem.
For the central bound one may enlarge $K$ by a fixed factor.
Lemma~\ref{r:variances} gives \eqref{r:intervalscale} in the stationary case.
\end{proof}

A sparse linear process illustrates the distinction between the two
lag conditions. Let the innovations be centered i.i.d.\ variables of
positive variance and finite third absolute moment, and put
\[
 X_i=\varepsilon_i+\sum_{k\ge1}2^{-k/2}k^{-2}\varepsilon_{i-2^k}.
\]
The long-run variance is positive. The positive-lag coefficients vanish
off the powers of two, and $\delta_{2^k,3}$ equals
$\|\varepsilon_0-\varepsilon'_0\|_3\,2^{-k/2}k^{-2}$.
Thus $\Theta_{1/2,3}<\infty$ by $\sum_k k^{-2}<\infty$.
On $2^{k-1}<l\le2^k$ the lag envelope is at least $\delta_{2^k,3}$,
so this interval contributes at least $c\,2^k/k^2$ to
$\Th_{1/2,3}$. Theorem~\ref{r:centrallemma} gives the cubic bound for
this process.

The exponent $1/2$ is sharp for this class. For each $0\le a<1/2$,
choose $a<b<1/2$. Jirak's Proposition~3.2~\cite{jirak} gives a
stationary process with $\Th_{a,3}<\infty$ and Kolmogorov error of order
at least $n^{-b}$ for every Gaussian scale. Since
$\Theta_{a,3}\le\Th_{a,3}$, the same example applies to the individual
coefficients.

\begin{proposition}[Sharpness of the weight at three moments]\label{ordinary:third-window}
There are centered i.i.d.\ variables with $\E|X_1|^3<\infty$ and
$\sigma^2=\Var X_1>0$, integers $n_k\to\infty$, and thresholds
$x_k\to\infty$ with $x_k=o(\sqrt{\log n_k})$, such that for every $s>3$,
\[
 \sqrt{n_k}\,x_k^s
 \big|\Prob(S_{n_k}\le \sigma\sqrt{n_k}\,x_k)-\Phi(x_k)\big|
 \longrightarrow\infty .
\]
\end{proposition}
\begin{proof}
Take $X_i=A_i Z_i$, where the $Z_i$ are independent standard normals
and the $A_i$ are independent copies of a positive variable $A$,
independent of the normals. A rare large $A_i$ will make a Gaussian
sum cross the threshold with probability bounded away from zero.
Starting with $a_0=1$, choose
\[
 x_k=2a_{k-1},\qquad n_k=\lceil\exp(k^2x_k^2)\rceil,\qquad
 a_k=\sqrt{n_k}\,x_k,\qquad \pi_k=\frac{1}{k^2a_k^3}.
\]
Give $A$ mass $\pi_k$ at $a_k$ and put the remaining mass at one.
Then $a_k\ge2a_{k-1}$, $1\le\sigma^2=\E A^2<2$, and
$\E A^3\le1+\sum_k k^{-2}<\infty$. For every $\varepsilon>0$ the
sum $\sum_k\pi_k a_k^{3+\varepsilon}=\sum_k a_k^\varepsilon/k^2$
diverges. All positive-lag replacement coefficients vanish. Also $x_k\ge2^k$ and
$x_k/\sqrt{\log n_k}\le1/k$.

Fix $n=n_k$. Write $\overline\Phi=1-\Phi$ and
$V_n=n^{-1}\sum_{i=1}^n A_i^2$. Conditional on the scales, the
probability of exceeding $\sigma\sqrt n\,x_k$ is
$g(V_n)$ with $g(v)=\overline\Phi(\sigma x_k/\sqrt v)$.
Let $E_k$ be the event that at least one $A_i\ge a_k$.
Since $\pi_k\le\Prob(A\ge a_k)\le C\pi_k$ and $n\pi_k\to0$,
$\Prob(E_k)\asymp n\pi_k$. On $E_k$ we have $V_n\ge x_k^2$,
so $g(V_n)\ge\overline\Phi(\sigma)$.

We also need the contribution of the samples without a large scale.
On $E_k^c$, $1\le V_n\le a_{k-1}^2$. The sign of $g''(v)$ is
the sign of $\sigma^2x_k^2-3v$, so $g$ is convex throughout that
interval. Jensen's inequality gives $\E[g(V_n)\mid E_k^c]\ge g(v_k)$,
where $v_k=\E[A^2\mid A<a_k]$. Splitting $\E A^2$ at $a_k$ and using
$a_{j+1}\ge2a_j$ gives
\[
 0\le\sigma^2-v_k=\sum_{j\ge k}\pi_j(a_j^2-v_k)
 \le\sum_{j\ge k}\frac1{j^2a_j}\le\frac{C}{k^2a_k}.
\]
Since $g'(v)\le C x_k e^{-x_k^2/2}$ on $[v_k,\sigma^2]$, it follows that
\[
 0\le\overline\Phi(x_k)-g(v_k)
 \le C\,n\pi_k\,x_k^3e^{-x_k^2/2}=o(n\pi_k).
\]
Now $g(v_k)\to0$, while the conditional tail on $E_k$ is bounded below
by the fixed number $\overline\Phi(\sigma)$. Combining the two events yields
\[
 \Prob(S_n>\sigma\sqrt n\,x_k)-\overline\Phi(x_k)
 \ge c\,n\pi_k=\frac{c}{k^2\sqrt n\,x_k^3}.
\]
Multiplication by $\sqrt n\,x_k^s$ proves the assertion simultaneously
for every $s>3$.
\end{proof}

\section{Facts used in the lower bounds}\label{r:lowerinputs}

\begin{lemma}[Gaussian quadratic forms and an independent numerator]\label{r:gaussianform}
If $G$ is a vector of independent standard normals, $K$ is real symmetric, and $Q=G^T K G$, then
\begin{align*}
 \E Q&=\operatorname{tr}K,\qquad
 \Var Q=2\operatorname{tr}(K^2),\\
 \E(Q-\E Q)^4&=12\{\operatorname{tr}(K^2)\}^2+48\operatorname{tr}(K^4).
\end{align*}
For any deterministic unit vector $e$, $e^TG$ is independent of $(I-ee^T)G$.

Suppose $Z\sim N(0,1)$ is independent of $Q$, with $\E Q=1+O(h)$
and $\Var Q=O(h)$ as $h\to0$. Let $D>0$ agree with $\sqrt Q$ on
$\{Q\ge c^2\}$ for some fixed $0<c<1$. Then for each fixed $x$,
\begin{equation}
 \Prob(Z/D\le x)-\Phi(x)
 =\frac{x\phi(x)}2
    \biggl(\E Q-1-\frac{1+x^2}{4}\Var Q\biggr)+O_{x,c}(h^{3/2}).
                                                              \label{r:iid-taylor}
\end{equation}
\end{lemma}
\begin{proof}
In an eigenbasis of $K$, $Q-\E Q=\sum_j\lambda_j(G_j^2-1)$. The variable $G_j^2-1$ has second and fourth moments $2$ and $60$. In expanding the fourth power only single fourth powers and products of two squares survive, giving the identity. Orthogonal projections onto complementary subspaces of a standard Gaussian vector are independent.

For \eqref{r:iid-taylor}, put $g_x(u)=\Phi(x\sqrt u)$. Independence gives
this conditional cdf on $|Q-1|\le(1-c^2)/2$. The fourth-moment formula
gives $\E|Q-1|^4=O(h^2)$, so the omitted cdf contribution and that
of the quadratic Taylor polynomial on the complement are both $O(h^2)$.
On the indicated interval the cubic remainder has expectation $O_x(h^{3/2})$.
Now use
\[
 g_x'(1)=x\phi(x)/2,\qquad
 g_x''(1)=-x(1+x^2)\phi(x)/4,\qquad
 \E(Q-1)^2=\Var Q+O(h^2).
\]
\end{proof}

\begin{lemma}[A distribution function at zero]\label{r:zeroinversion}
Let $Y$ have characteristic function $\varphi$, $\E|Y|<\infty$ and $\Prob(Y=0)=0$. If $\int_0^\infty |\Im\varphi(t)|\,dt/t<\infty$, then
\[
 \Prob(Y\le0)-\tfrac12=-\frac1\pi\int_0^\infty\frac{\Im\varphi(t)}{t}\,dt .
\]
\end{lemma}
\begin{proof}
For $\epsilon>0$, $\int_0^\infty e^{-\epsilon t}\sin(ty)\,dt/t=\arctan(y/\epsilon)$, as follows by differentiation in $y$. Take the expectation at $y=Y$. The first moment justifies Fubini near zero and the exponential factor justifies it at infinity. Now let $\epsilon\downarrow0$. The left integral converges by the stated integrability and the arctangent converges boundedly to $(\pi/2)\operatorname{sgn}Y$. Rearrangement gives the sign in the formula.
\end{proof}

\begin{lemma}[Median of a Gaussian-smoothed Pareto sum]\label{r:paretomedian}
Let $2<\rho<3$, let $Y$ have density $\rho y^{-1-\rho}$ for $y\ge1$, and let $G$ be an independent standard normal. Put $X=G+Y-\E Y$, $s^2=\Var X$. For the sum of $n$ independent copies of $X$,
\[
 n^{\rho/2-1}\{\Prob(S_n\le0)-\tfrac12\}\longrightarrow c_\rho>0 .
\]
\end{lemma}
\begin{proof}
Write $\varphi(t)=\E e^{itX}$. Since $\E X=0$ and $\E X^2=s^2$, $\Re\varphi(t)=1-s^2t^2/2+o(t^2)$. The Pareto part supplies the leading imaginary term. Substituting $u=ty$ gives
\[
 \E[\sin(tY)-tY]=\rho t^\rho\int_t^\infty(\sin u-u)u^{-1-\rho}\,du
       \sim d_\rho t^\rho,\qquad
 d_\rho=\rho\int_0^\infty(\sin u-u)u^{-1-\rho}\,du<0 .
\]
The integrand is integrable at zero since $\rho<3$ and at infinity since $\rho>2$. Centering cancels the linear term in the imaginary part and changes the remainder by $O(t^3)$. The independent Gaussian multiplies the characteristic function by $e^{-t^2/2}$. Consequently $\Im\varphi(t)\sim d_\rho t^\rho$ as $t\downarrow0$ and $|\Im\varphi(t)|\le C|t|^\rho$ for all $t$.

At fixed $t>0$, $|\varphi(t/\sqrt n)|^n\to e^{-s^2t^2/2}$ and $n\arg\varphi(t/\sqrt n)\sim d_\rho n^{1-\rho/2}t^\rho\to0$. Thus $n^{\rho/2-1}\Im[\varphi(t/\sqrt n)^n]\to d_\rho t^\rho e^{-s^2t^2/2}$. For domination, $|\Im(z^n)|\le n|\Im z|\,|z|^{n-1}$ and $|\varphi(u)|\le e^{-u^2/2}$ bound the scaled imaginary part by $C t^\rho e^{-t^2/4}$ for $n\ge2$. The Gaussian convolution has no atom at zero. Lemma~\ref{r:zeroinversion} and dominated convergence now give
\[
 c_\rho=-\frac{d_\rho}{\pi}\int_0^\infty t^{\rho-1}e^{-s^2t^2/2}\,dt>0 .
\]
\end{proof}

\begin{lemma}[The median below the dependence exponent one half]\label{r:medianinput}
For each $0<\beta<1/2$ there is a centered stationary causal process with $\sigma^2=1$ and $\Th_{a,r}<\infty$ for all $0\le a<\beta$ and all finite $r\ge1$, for which
\[
 c_\beta n^{-\beta}\le \Prob(S_n\le0)-\tfrac12\le C_\beta n^{-\beta}
 \qquad(n\ \text{sufficiently large}).
\]
\end{lemma}
\noindent This is the evaluation at zero in Jirak's Gaussian perturbation example~\cite[Proposition~3.2 and (10.9)--(10.10)]{jirak}. Its distribution-function expansion gives
$\Prob(S_n\le0)-1/2=A_{2,n}\phi(0)+O(n^{-2\beta})$ with $A_{2,n}\asymp n^{-\beta}$ and $A_{2,n}>0$. A supremum over thresholds could attain its lower bound at a point where the denominator changes the event. At zero, the identity $\{S_n/D_n\le0\}=\{S_n\le0\}$ holds for every $D_n>0$.

\begin{lemma}[Gaussian lag windows at one]\label{r:gaussone}
Let $X_1,\ldots,X_n$ come from a centered stationary Gaussian sequence
with $\sum_h|\gamma_h|\le M$. Let $Q$ be the rectangular estimate,
the two-scale estimate, a complete Bartlett window $\widehat B_b$, or
the Bartlett sum over all pairs with weights $k_b$. Let $v_b$ be the
same lag window applied to the true covariances, and put
$\tau_n^2=\Var S_n/n$. For $1\le b<n$
and $2b\le n$ when two scales are used,
\[
 |\E Q-v_b|+\Var Q\le C b/n,\qquad \E(Q-\E Q)^4\le C(b/n)^2 .
\]
Suppose also $\lambda\le\tau_n^2,v_b\le\Lambda$ for some
$0<\lambda<\Lambda$. Let $T=S_n/(\sqrt n D_n)$ with $D_n>0$ and
$D_n=\sqrt Q$ on $\{Q\ge\lambda/2\}$. For $b/n$ sufficiently small,
\[
 \big|\Prob(T\le1)-\Phi(\sqrt{\E Q}/\tau_n)\big|\le C b/n .
\]
The constants are uniform in the window, $n,b$ and the law under the stated bounds.
\end{lemma}
\begin{proof}
Write $\Gamma$ for the covariance matrix.
In each case $Q=X^TC_n A C_n X/n$ with $A$ symmetric, its entries bounded by a
common constant and zero beyond lag $2b$. Hence
$\|A\|_{\rm op}\le Cb$ and $\|A\|_{\rm F}^2\le Cnb$.

Before demeaning, the expected rectangular or all-pairs Bartlett estimate
differs from $v_b$ by at most $Mb/n$, by counting the $n-|h|$ observed
pairs at lag $h$. For a complete window of length $L$ the expectation
is $(n-L+1)v_{{\rm B},L}/n$ with $v_{{\rm B},L}=L^{-1}\E S_L^2\le M$.
Taking the difference of the two scales gives the same $O(b/n)$ estimate.
Since $I_n-C_n$ has rank one, $|\tr((C_n A C_n-A)\Gamma)|\le
3\|A\|_{\rm op}\|\Gamma\|_{\rm op}$, and $\|\Gamma\|_{\rm op}\le M$.
This proves the mean estimate. Write $X=\Gamma^{1/2}G$ for $G\sim N(0,I_n)$.
Then $Q=G^TKG$ with
\[
 K=\Gamma^{1/2}C_n A C_n\Gamma^{1/2}/n,\qquad
 \|K\|_{\rm op}\le Cb/n,\qquad \|K\|_{\rm F}^2\le Cb/n .
\]
The variance and fourth-moment bounds follow from Lemma~\ref{r:gaussianform}.

Separate the one Gaussian coordinate determining the numerator. Put
$e=\Gamma^{1/2}\boldsymbol1/(\sqrt n\,\tau_n)$, $Z=e^TG$ and $G_\perp=G-eZ$.
Then $S_n/\sqrt n=\tau_n Z$, $Z\sim N(0,1)$, and
\[
 Q=D+2VZ+uZ^2,\qquad
 D=G_\perp^TKG_\perp,\quad V=e^TKG_\perp,\quad u=e^TKe .
\]
The pair $(D,V)$ is independent of $Z$. We have
$|u|\le C b/n$, $\E V^2\le C(b/n)^2$, and
$\mu:=\E D=\E Q-u$. Lemma~\ref{r:gaussianform}, applied also to
$(I-ee^T)K(I-ee^T)$, gives $\Var D+\Var Q\le Cb/n$.

For small enough $b/n$, $3\lambda/4\le\mu,\E Q\le2\Lambda$.
Let $A_0=\{\lambda/4\le D\le2\Lambda+1,\ |V|\le1\}$. Chebyshev gives
$\Prob(A_0^c)+\Prob(Q<\lambda/2)\le Cb/n$. On $A_0$ and
$Q\ge\lambda/2$, all $Z\le0$ satisfy the cdf event. For $Z>0$ we may square it, obtaining $(\tau_n^2-u)Z^2-2VZ-D\le0$. Its positive root is
\[
 r(D,V)=\frac{V+\sqrt{V^2+(\tau_n^2-u)D}}{\tau_n^2-u}.
\]
Thus $|\Prob(T\le1)-\E[\1_{A_0}\Phi(r(D,V))]|\le Cb/n$.
On the indicated rectangle the root has bounded derivatives in $V,u$, so
$|r(D,V)-\sqrt D/\tau_n|\le C(|V|+|u|)$. Its expected cost is $O(b/n)$.
Finally $g(d)=\Phi(\sqrt d/\tau_n)$ has bounded first two derivatives on that same $d$ interval. In the Taylor expansion about $\mu$ the linear term satisfies
\[
 |\E[\1_{A_0}(D-\mu)]|
 =|\E[\1_{A_0^c}(D-\mu)]|
 \le (\Var D)^{1/2}\Prob(A_0^c)^{1/2}\le Cb/n .
\]
The quadratic remainder costs $C\Var D$, and the loss of the constant term costs $C\Prob(A_0^c)$. Hence the cdf equals $g(\mu)+O(b/n)$. Since $|\mu-\E Q|=|u|\le Cb/n$, this gives the assertion.
\end{proof}

\section{Estimates at the bandwidth boundary}\label{r:pivapp}

\begin{lemma}[Fixed thresholds and a uniform bound near the boundary]\label{r:pivendpoint}
Suppose $\Th_{1/2,p}(X)<\infty$, $p>3$, and $\sigma^2>0$. Use $u,\kappa_p$ from Theorem~\ref{r:wn}, put $\ell_n=\log(en)$, and suppose $b\to\infty$. For the raw statistic and either floor the following two calibrated bounds hold.
\begin{align*}
 b=O(n^{\kappa_p})\quad &\Longrightarrow\quad
 \sup_{|x|\le M_0}|F_{n,b}(x)-G_b(x)|\le C_{M_0} n^{-1/2}
 \quad (M_0<\infty\ \text{fixed}),\\
 b=O\big(n^{\kappa_p}\ell_n^{-3/(12-u)}\big)\quad &\Longrightarrow\quad
 \sup_{x\in\R}|F_{n,b}(x)-G_b(x)|\le C n^{-1/2},
\end{align*}
where $F_{n,b}$ denotes the cdf of the statistic in question.
\end{lemma}
\begin{proof}
In the uniform proof in Section~\ref{r:centralsec} take $r=3$ and clip at $M=n^{3/(2u)}$. The bound for the dependence norm of $H^\circ-v$ is $C A_M$, with $A_M=M^{(6-u)/3}b^{(12-u)/6}$. At $b=n^{\kappa_p}$ the power of $n$ in $A_M$ is exactly one half, since
\[
 \frac{6-u}{2u}+\kappa_p\frac{12-u}{6}=\frac12 .
\]
If $|x|\le L=\max(1,M_0)$, this still gives $L A_M/\sqrt n=O(1)$. If $L=K\sqrt{\ell_n}$, the factor $\ell_n^{-3/(12-u)}$ in $b$ contributes $\ell_n^{-1/2}$ in $A_M$ and again gives $L A_M/\sqrt n=O(1)$. Hence the linearized row has bounded third-moment dependence norm in either case.

Here are the other estimates needed to use that row. The clipping exception is $n\Prob(|X_0|>M)=O(n^{-1/2})$. The bias $|v-q_b|\le C b M^{2-u}$ is $O(n^{-1/2})$ since $\kappa_p\le (u-3)/u$. For $3<u<4$, the two strict inequalities
\[
 \kappa_p<(u-3)/u,\qquad \kappa_p<1/2-1/u
\]
give $LD/\sqrt n=O(1)$ and $(Lb/\sqrt n)^{u/2}=O(n^{-1/2})$ in~\eqref{r:powers}, even for $L=K\sqrt{\ell_n}$. For $4\le u<6$, $D=b$ and $\kappa_p<1/2$. For $u=6$, $D=A_M=b$ and the estimates reduce to $Lb/\sqrt n=O(1)$, just checked. Formula~\eqref{r:vary} and the interval variance bound~\eqref{r:Hbounds} give a positive lower bound for the long-run variance of the row in both ranges.

Consequently the exceptional probability $e_n$ of Section~\ref{r:centralsec} is $O(n^{-1/2})$. Use $F_j=\Omega$ throughout the concentration argument there. The additional cost of changing to a floor is $O((b/n)^{p/2-1})=O(n^{-1/2})$ by Lemma~\ref{r:denominatorlemma} and the strict inequality \eqref{r:raremargin}. This proves the claimed bound on $[-L,L]$. In the second case choose $K$ so that both tails of $G_b$ at $\pm L$ are $O(n^{-1/2})$. Monotonicity of the two distribution functions extends the estimate to $\R$.
\end{proof}

\begin{lemma}[The polynomial weight at six or more moments]\label{r:pivweighted}
Suppose $\Th_{1/2,p}(X)<\infty$, $p\ge6$, $\sigma^2>0$, $b\to\infty$ and $b=O(\sqrt{n/\ell_n})$. Then the calibrated nonuniform bounds~\eqref{r:floorp}, \eqref{r:rawsharp} and~\eqref{r:floortwo} hold on the whole line.
\end{lemma}
\begin{proof}
Apply Lemma~\ref{r:widecal}. Its first term is $n^{-1/2}+b/n$.
For $b=O(\sqrt{n/\ell_n})$ this is $O(n^{-1/2})$, and the other
terms in its three bounds are the ones in the assertion.
\end{proof}

\begin{lemma}[A necessary bandwidth at dependence exponent one]\label{r:pivnecessary}
Let $1\le b_n<n$ be integers with $b_n\to\infty$ and $\liminf_n b_n/\sqrt n=0$. There is a stationary Gaussian linear process with $\Th_{1,p}<\infty$ for every finite $p\ge1$, $\sigma^2>0$, and a subsequence on which
\[
 \sqrt n\,|\Prob(T_{n,b_n}\le1)-\Phi(1)|\longrightarrow\infty.
\]
The same conclusion holds for either floor.
\end{lemma}
\begin{proof}
Choose $n_j$ so that $m_j=b_{n_j}$ increases and $\sqrt{n_j}/m_j\ge j^3$. Take i.i.d.\ standard normals $\varepsilon_t$ and put $X_t=\sum_{h\ge0}a_h\varepsilon_{t-h}$, where
\[
 a_0=1,\qquad
 a_h=\sum_{j\ge1}\frac{\mathbf1_{\{1\le h\le2m_j\}}}{j^2m_j^2}
 \quad(h\ge1).
\]
The coefficients for $h\ge1$ are nonnegative and decreasing. A lag-$h$ replacement costs $C_p a_h$, and
\[
 \sum_{h\ge1}h a_h=
 \sum_{j\ge1}\frac{\sum_{h\le2m_j,\ h\ge1}h}{j^2m_j^2}
 \le C\sum_{j\ge1} j^{-2}<\infty .
\]
Thus the process has all the asserted dependence norms, and $\sigma^2=(\sum_h a_h)^2>0$. Positivity gives $\gamma_h=\sum_{r\ge0}a_ra_{r+h}\ge a_h$ for $h\ge1$. In particular
\[
 B_{m_j}\ge2\sum_{m_j<h\le2m_j}a_h\ge\frac{2}{j^2m_j},
 \qquad \sqrt{n_j}\,B_{m_j}\ge2j.
\]
On this subsequence $b_{n_j}\le\sqrt{n_j}$, so Theorem~\ref{m:main} applies since $\Th_{1,3}<\infty$ and bounds the calibrated error at one by $O(n_j^{-1/2})$. The second line of~\eqref{r:piv-bias} gives the claim, since $B_{m_j}\to0$.
\end{proof}

\section{Normal approximation with longer bandwidths}\label{r:midapp}

\begin{lemma}[Dependence after grouping consecutive sites]\label{r:regroup}
Assume $\Th_{1/2,p}(X)<\infty$ with $p\ge6$. Use the untruncated $H_i^\circ$ of Section~\ref{r:local}, let $v=q_b$ and put $P_i=H_i^\circ-v$. For $1\le k\le b$, divide the line into cells $C_j=\{(j-1)k+1,\ldots,jk\}$. Define
\[
 \bar X_j=k^{-1/2}\sum_{i\in C_j}X_i,\qquad
 \bar P_j=k^{-1/2}\sum_{i\in C_j}P_i.
\]
The bar in this appendix denotes a sum divided by $\sqrt k$. Regard the innovations in each cell as one innovation. Uniformly in $k,b$,
\begin{equation}
 \Th_{1/2,3}(\bar X)\le C,\qquad
 \Th_{1/2,3}(\bar P)\le C b/\sqrt k .                              \label{r:block-cost}
\end{equation}
Both estimates also hold when the sums in every cell end after its first $r$ sites, for any $0\le r\le k$, with the same divisor $\sqrt k$.
\end{lemma}
\begin{proof}
For $\bar X$, the moment bound is $O(1)$ by Lemma~\ref{r:projection}. Resampling a cell $j\ge4$ cells away changes one $X_i$ by at most $C\sqrt k\,\eta_{\lfloor kj/4\rfloor,3}$ in $L^3$, by~\eqref{r:groupreplace}. Summing the $k$ terms and dividing by $\sqrt k$ gives $Ck\eta_{\lfloor kj/4\rfloor,3}$. Its weighted sum over $j\ge4$ is bounded, as in the final display of Lemma~\ref{r:lagblocks}, applied with block length $k$. A bounded number of nearer cells cost $O(1)$ each.

For $\bar P$, fix the innovation $s$ being replaced. Take
$d_0=2\|X_0\|_6$ and $d_{\pm j}=2\eta_{j,6}$ for $j\ge1$.
In $bP_i$, the ordered pair $(u,t)$ has $i\le u<i+b$ and $|t-u|\le b$.
Expand each difference as $(\Delta_s X_u)X_t+X_u^{(s)}\Delta_s X_t$.
For a fixed $u$, its partners $t$ form an interval of at most $2b+1$ sites.
For a fixed $t$, its partners $u$ form an interval of at most $b$ sites.
The sum over either interval has $L^6$ norm at most $C\sqrt b$
by~\eqref{r:linear}, also for the resampled sequence. H\"older, followed by division by $b$, gives
\begin{equation}
 \|\Delta_sP_i\|_3
 \le \frac{C}{\sqrt b}\sum_{|t-i|\le2b}d_{t-s}
 \le \frac{C}{\sqrt b}\|d\|_{\ell^1}.                              \label{r:wide-single}
\end{equation}
When $|s-i|>4b$, every $t$ in the sum satisfies $|s-t|\ge |s-i|/2$.
This gives the second bound $C\sqrt b\,\eta_{\lfloor|s-i|/2\rfloor,6}$.
For a replacement of an entire cell,~\eqref{r:groupreplace} costs at most $\sqrt k$ times the largest single-site bound, up to a constant. Summing over the observed cell and dividing by $\sqrt k$ costs at most another $\sqrt k$. At cell distance $j$ the resulting bounds are
\[
 \frac{Ck}{\sqrt b}\quad\text{for all }j,\qquad
 Ck\sqrt b\,\eta_{\lfloor kj/4\rfloor,6}
                       \quad\text{for }j>8b/k+4 .
\]
The same bounds, up to a factor two, apply to paired replacements. Put $J_0=\lceil 8b/k\rceil+4$. The weighted sum of the decreasing envelope is bounded by
\[
 \frac{Ck}{\sqrt b}\sum_{j\le J_0}\sqrt j
 +Ck\sqrt b\sum_{j>J_0}\sqrt j\,\eta_{\lfloor kj/4\rfloor,6}
 \le \frac{Cb}{\sqrt k}
     +C\sqrt{b/k}\sum_{h\ge1}\sqrt h\,\eta_{h,6}.
\]
For the first sum use $J_0\lesssim b/k$. For the second, charge each
$\sqrt j\,\eta_{\lfloor kj/4\rfloor,6}$ to the integers in
$[kj/4-k/8,kj/4]$ as in Lemma~\ref{r:lagblocks}. These intervals are disjoint. For $k<8$ use the bounded multiplicity of $j\mapsto\lfloor kj/4\rfloor$.
Finally, $\|P_i\|_3\le C$ by~\eqref{r:band} on an interval of length $3b$, so
$\|\bar P_j\|_3\le C\sqrt k\le Cb/\sqrt k$. Keeping a prefix shortens the outer sum over the observed sites. All the upper bounds remain valid.
\end{proof}

\begin{lemma}[Calibrated cdf error for longer bandwidths]\label{r:widecal}
Under the assumptions of Theorem~\ref{r:wide-pivotal}, fix $K,s>0$. For $|x|\le K\sqrt{\log(en)}$ both the raw statistic and either floored statistic satisfy
\begin{equation}
 |F_{n,b}(x)-G_b(x)|\le C_{K,s}(n^{-1/2}+b/n)(1+|x|)^{-s}.        \label{r:coarse-central}
\end{equation}
On the whole line~\eqref{r:floorp}, \eqref{r:rawsharp} and~\eqref{r:floortwo} hold with the factor $n^{-1/2}$ in their first terms replaced by $n^{-1/2}+b/n$.
\end{lemma}
\begin{proof}
\emph{1. Choose the cells at the threshold being tested.}
Put $u_x=1+|x|$, $k=\lceil u_x^2 b^2/n\rceil$, $N=\lfloor n/k\rfloor$, $n_0=Nk$, and $e_x=\sqrt{k/n}$. For large $n$, $1\le k\le b$, since $u_x^2 b/n=o(1)$ and $b\to\infty$. Uniformly in the central range,
\begin{equation}
 e_x\asymp N^{-1/2},\qquad u_x b/n\le e_x\le n^{-1/2}+u_x b/n,
 \qquad \log(eN)\asymp_\epsilon\log(en).                           \label{r:cell-scale}
\end{equation}
For the logarithms use $N\gtrsim\min(n,n^{2\epsilon}/\log(en))$. The constant in this comparison may also depend on $K$ and on the bandwidth bound.

The grouped linearized row is $Z_j=\bar X_j-x\bar P_j/(2\sqrt{nv})$, with $v=q_b$. Each $Z_j$ is a function of the two-sided sequence of i.i.d.\ innovation cells. Stationarity follows because $P_i$ uses the same translated window of the observed $X$ at every $i$. Lemma~\ref{r:regroup} gives $\Th_{1/2,3}(Z)\le C(1+|x|b/\sqrt{nk})\le C'$. To check its long-run variance, compare $m$ groups with the same $km$ original observations. By~\eqref{r:pivpert},
\[
 m^{-1/2}\Big\|\sum_{j=1}^m(Z_j-\bar X_j)\Big\|_2
 \le \frac{C|x|}{\sqrt{nkm}}\Big\|\sum_{i=1}^{km}P_i\Big\|_2
 \le C|x|\sqrt{b/n}.
\]
The variance per site of each partial sum has a limit by Lemma~\ref{r:variances}. The triangle inequality and then $m\to\infty$ give $|\sigma_Z-\sigma|\le C|x|\sqrt{b/n}=o(1)$ uniformly here. In particular all these rows satisfy the same variance and dependence bounds in Lemmas~\ref{r:uniforminput} and~\ref{m:ordinary}.

\emph{2. Approximate the sum over complete cells.}
Write $W_c=e_x\sum_{j=1}^N Z_j$, $s_c^2=\Var W_c$, and $t_x=x\sqrt v$. Fix $t>\max(3,s+1)$. A third-moment normal approximation alone gives no weight of order $t$ in the tails. To use Lemma~\ref{r:exitweight}, keep $n,b,x,k$ fixed and vary only the length $m$ of an interval $J$ of complete cells. Its $km$ original observations still have $p$ moments. Apply~\eqref{r:FNinputeq} to their sum and Markov's inequality with~\eqref{r:pivpert} to the sum of their lag products. For any fixed $c_0>0$ this gives
\begin{equation}
 \Prob\Bigl(\Bigl|\sum_{j\in J} Z_j\Bigr|\ge c_0\sqrt m\,z\Bigr)
 \le C(km)^{1-p/2}z^{-p}+Ce^{-c z^2}
                       +C|x|^3(b/n)^{3/2}z^{-3},\quad z>0.        \label{r:wide-child}
\end{equation}
Choose $c_0$ smaller than the common lower bound for $\sigma_Z$.
Put $L_m=K_0\sqrt{\log(em)}$ and take $L_m\le z\le8L_m$.
Multiply~\eqref{r:wide-child} by $\sqrt m\,z^t$. The first term is at most
$C m^{(3-p)/2}\{\log(em)\}^{(t-p)_+/2}$, uniformly bounded.
The exponential term, including the comparison Gaussian's tail, is bounded for $K_0$ large enough.
For the third term use $\sqrt m\le\sqrt N\le1/e_x\le n/(u_x b)$ to get
\[
 C\,u_x^2\sqrt{b/n}\,\{\log(en)\}^{(t-3)/2}
 \le C_{K,t}\,n^{-\epsilon/2}\{\log(en)\}^{(t-1)/2}.
\]
This proves~\eqref{r:exitband} for every $m\le N$ for the current row. The threshold for $W_c$ in long-run standard deviation units is $z_x=t_x/(e_x\sqrt N\,\sigma_Z)$. Since $e_x^2N=n_0/n\to1$ and $v\to\sigma^2>0$, $|z_x|\asymp |x|$. Increase $K_0$ if necessary so that~\eqref{r:cell-scale} gives $|z_x|\le L_N$ for the whole central range. Lemma~\ref{r:exitweight} now applies at $m=N$. By Lemma~\ref{r:variances}, $s_c/(e_x\sqrt N\,\sigma_Z)=1+O(N^{-1/2})$. Comparing the two Gaussian scales costs $O(e_x|z_x|e^{-c z_x^2})$. Thus
\[
 |\Prob(W_c\le t_x)-\Phi(t_x/s_c)|\le C_{K,t}e_x u_x^{-t}.
\]
It remains to identify the finite-sample scale. Write $B_0=\sum_{i=1}^{n_0}P_i$. Expanding the variance \emph{with the original divisor $n$} gives
\begin{equation}
 s_c^2=\frac{\Var S_{n_0}}{n}
      -\frac{x}{n^{3/2}\sqrt v}\Cov(S_{n_0},B_0)
      +\frac{x^2}{4n^2v}\Var B_0.                                  \label{r:wide-variance}
\end{equation}
For large $n$, $n_0\ge b$. Lemma~\ref{r:cov} bounds the mixed covariance by $Cn_0$ and the last variance by $Cn_0 b$. Lemma~\ref{r:variances} gives $\Var S_{n_0}=n_0\sigma^2+O(\sqrt{n_0})$. As $0\le n-n_0<k$, we get
\[
 |s_c^2-\sigma^2|
 \le C\big(u_x n^{-1/2}+x^2 b/n+k/n\big).
\]
The right side tends uniformly to zero here. The mean-value theorem bounds $|\Phi(t_x/s_c)-\Phi(t_x/\sigma)|$ by this right side times $C|x|e^{-c x^2}$. Since $e_x\le u_x h_n$ and $k/n=e_x^2\le u_x^2 h_n$ for large $n$, the total error against $G_b(x)$ is $O_{K,s}(h_nu_x^{-s})$.

\emph{3. Estimate the probability that a remainder changes the decision.}
There are $r=n-n_0$ observations outside the complete cells. Set
\[
 V_*=k^{-1/2}\sum_{n_0<i\le n}Y_i(x),
 \qquad n^{-1/2}\sum_{i=1}^nY_i(x)=W_c+e_x V_* .
\]
The prefix bound in Lemma~\ref{r:regroup} gives $\|V_*\|_3\le C$ uniformly in $0\le r<k$, including $r=0$. Choose $0<c<\sigma$ such that $d_n<c$ eventually when a floor is used. On $\widehat Q\ge c^2$ both statistics test the sign in~\eqref{r:wide-exact}. Hence, if their decision at $x$ differs from $W_c\le t_x$, then
\begin{equation}
 |W_c-t_x|\le e_x|V_*|+C u_x\{|E_n|+(\widehat Q-v)^2\}.           \label{r:wide-cross}
\end{equation}
This follows by subtracting the two sides being tested. It also covers atoms at the threshold.

The width in~\eqref{r:wide-cross} depends on the numerator. To estimate its probability, reserve an interval of innovations on which the projected sum can be tested for concentration. Divide the complete cells into seven intervals with endpoints $\lfloor jN/7\rfloor$, $0\le j\le7$. For such an interval $J$, let $J^*$ be its original sites and $\mathcal G_J=\F_{J^*}$. Define
\[
 U_J=\E\Big(\sum_{j\in J} Z_j\,\Big|\,\mathcal G_J\Big),\quad
 R_J=\sum_{j\in J} Z_j-U_J,\quad
 A_J=\E\Big(\sum_{i\in J^*}P_i\,\Big|\,\mathcal G_J\Big).
\]
The projected sums $U_J$ are independent. Lemma~\ref{r:windows} in cell units gives $\|R_J\|_3\le C$, and~\eqref{r:pivpert} gives $\|A_J\|_3\le C\sqrt{nb}$. In the lag sum over all $n$ sites write
\[
 \sum_{i=1}^nP_i=\sum_J A_J+R_H,\qquad \|R_H\|_3\le Cb.
\]
Indeed $\Th_{1/2,3}(P)\le Cb$ by~\eqref{r:pivpert}, so Lemma~\ref{r:windows} at the original sites bounds each discarded boundary by $Cb$ in $L^3$. The terminal $r$ sites contribute at most $Ck\le Cb$ since $\|P_i\|_3\le C$.

Set $D_J=u_x A_J^2/n^2$. Outside $|E_n|>1$ and $|R_H|>n\sqrt{e_x/u_x}$, the decomposition $\widehat Q-v=E_n+n^{-1}(\sum_J A_J+R_H)$ gives
\[
 u_x\{|E_n|+(\widehat Q-v)^2\}
       \le C\big(e_x+u_x|E_n|+\sum_J D_J\big).
\]
For the first exception $\Prob(|E_n|>1)\le C(b/n)^3$. For the second,
\[
 \Prob(|R_H|>n\sqrt{e_x/u_x})
 \le C(b/n)^3(u_x/e_x)^{3/2}\le C(b/n)^{3/2}.
\]
Also $\Prob(\widehat Q<c^2)\le C(b/n)^{p/2-1}$ by Lemma~\ref{r:denominatorlemma}, since $v\to\sigma^2>c^2$.

Let $W_0=e_x\sum_J U_J$. Since $W_c-W_0=e_x\sum_J R_J$, a crossing in~\eqref{r:wide-cross}, outside the discarded events, implies
\begin{equation}
 |W_0-t_x|\le C d\quad\text{for at least one of}\quad
 d=e_x,\ D_J,\ e_x|R_J|,\ e_x|V_*|,\ u_x|E_n|.                   \label{r:wide-widths}
\end{equation}
The constant covers the fixed number of summands. In particular $V_*$ contributes to the width even though the variance in~\eqref{r:wide-variance} uses only the $n_0$ complete sites.

If $|x|\ge1$, widths larger than a sufficiently small multiple of $|x|$ have total probability
\[
 O\big((b/n)^{3/2}+(n^{-1/2}+b/n)^3\big).
\]
Here $\|D_J\|_{3/2}\le C u_x b/n$, $\|E_n\|_3\le Cb/n$ and $\|R_J\|_3+\|V_*\|_3\le C$, while $e_x/|x|\le2h_n$. Since $h_n\ge b/n$ and $b/n=O(n^{-\epsilon})$, each discarded probability is $O_{K,s'}(h_n u_x^{-s'})$ for every fixed $s'>0$. For instance $(b/n)^{3/2}/h_n\le (b/n)^{1/2}$ absorbs every power of $\log(en)$.

For the remaining widths~\eqref{r:wide-widths} implies $|W_0|\ge|t_x|/2$. Consequently $F_j=\{|U_j|\ge c'|x|/e_x\}$ occurs for at least one of the seven intervals. By Lemma~\ref{r:fninput} at order three for $\sum_{l\in j}Z_l$, and by $\|R_j\|_3\le C$,
\[
 \Prob(F_j)\le C\big(N^{-1/2}|x|^{-3}+e^{-c_2 x^2}
                                   +N^{-3/2}|x|^{-3}\big) .
\]
By~\eqref{r:cell-scale}, $N$ grows at least as a positive power of $n$ up to a logarithm. Thus $u_x^{s'}\Prob(F_j)^\eta\le C_{K,s',\eta}$ for every fixed $s',\eta>0$. This recovers the central weight as long as $F_j$ is retained in the concentration bound. For $|x|<1$ use $F_j=\Omega$.

Choose another interval $I$ for concentration. After division by $e_x$, the center $t_x/e_x-\sum_{J\ne I}U_J$ and the event $F_j$ depend only on innovations outside $I$. If $d=D_J$, take $I$ distinct from $j,J$, so that $D_J$ is exterior as well. Conditional on the exterior, Lemma~\ref{m:ordinary} gives an interval probability at most $C(1+D_J/e_x)/\sqrt{|I|}$. Since $|I|\asymp N$ and $N^{-1/2}\asymp e_x$, integration and H\"older yield
\[
 \Prob(F_j,\ |W_0-t_x|\le C D_J)
 \le C e_x\Prob(F_j)+C\|D_J\|_{3/2}\Prob(F_j)^{1/3}.
\]
The deterministic width costs $C e_x\Prob(F_j)$. For the other three widths let $D=d/e_x$ and use~\eqref{m:randomtest}. Each has $\|D\|_2\le C$, using $u_x b/(ne_x)\le1$ for $E_n$. It remains to estimate what changing \emph{one innovation cell} in $I$ does to $D$.

For $D=|R_J|$ choose $I\ne j$ separated from $J$ by a full interval. Formula~\eqref{r:remote} in cell units gives $\|\Delta_{C_l}D\|_2\le C N^{-1/2}$ for $l\in I$. For $D=|V_*|$ take $I$ among the first three intervals and distinct from $j$. The row formed by taking the same prefix of length $r$ in every cell has bounded dependence norm by Lemma~\ref{r:regroup}. Its decreasing envelope at distance $d$ is at most $Cd^{-3/2}$, by summing $\sqrt h\,\eta_{h,3}$ over $d/2\le h\le d$. Here $d\gtrsim N$, so this costs $O(N^{-3/2})$.

For $D=u_x|E_n|/e_x$ take $I$ among the third, fourth and fifth intervals and distinct from $j$. Its sites are at distance at least a constant times $n$ from both sample ends. If $\Delta_{C_l}$ replaces a cell in $I$, Lemma~\ref{r:edgelemma} and~\eqref{r:groupreplace} give
\[
 \|\Delta_{C_l}(u_x|E_n|/e_x)\|_2
 \le C\frac{u_x\sqrt k}{e_x}
       \Bigl(\frac{b^2}{n^{5/2}}+\frac{b}{n^{3/2}}\Bigr)
 \le C u_x b/n\le C e_x .
\]
Thus $(1+\|D\|_2)/\sqrt{|I|}+|I|^{-1}\sum_{l\in I}\|\Delta_{C_l}D\|_2\le C e_x$ in each case. Formula~\eqref{m:randomtest} bounds the corresponding probability by $C e_x\Prob(F_j)^{1/2}$. In the preceding exterior-width estimate $\|D_J\|_{3/2}\le C u_x b/n\le C e_x$. Sum over the seven intervals and use $s'=s+1$ and $e_x\le u_xh_n$. The resulting crossing probability is $O_{K,s}(h_nu_x^{-s})$. Together with the complete-group approximation this proves~\eqref{r:coarse-central}.

\emph{4. Pass from central thresholds to the whole line.}
Take $L=K\sqrt{\log(en)}$ with $K$ large enough for the Gaussian tails in Section~\ref{r:tails}. At $|x|>L$ use~\eqref{r:numtail} for the original numerator. With a fixed floor $d$, evaluate it at $d|x|$. With the raw denominator evaluate it at $c|x|$, now taking $c<\min(1,\sigma)$ so the completion on $\widehat Q\le0$ is included. This leaves precisely the residual event in~\eqref{r:rawsharp}.

For $d_n=\ell_n^{-A}$ and $L<|x|\le L/d_n$, use $c|x|$ on $\widehat Q\ge c^2$. The remaining contribution after multiplication by $w_s$ is at most
\[
 C\ell_n^{s(A+1/2)}(b/n)^{p/2-1}\le C b/n ,
\]
since $p/2-2>0$ and $b/n=O(n^{-\epsilon})$. For $|x|>L/d_n$ use $d_n|x|$. The exponential term times $w_s(x)$ is bounded by $C_s d_n^{-s}\exp(-c_1L^2/2)\le C_s n^{-1/2}$ on increasing $K$. The polynomial term is $C n^{1-p/2}d_n^{-p}|x|^{-p}$ with $n^{1-p/2}d_n^{-p}\le Cn^{-1/2}$. These bounds give~\eqref{r:floortwo}, then~\eqref{r:floorp}, with $h_n$ in place of $n^{-1/2}$ in their first terms.
\end{proof}

\begin{lemma}[Gaussian lower bounds for the choice of bandwidth]\label{r:midlower}
Fix $1/2\le a<1$ and any finite $p\ge1$. There is a class of stationary Gaussian processes with uniformly bounded $\Th_{a,p}$ and long-run standard deviations in $[1,2]$ such that, for every deterministic $b=b_n\to\infty$ with $b=o(n)$ and all sufficiently large $n$,
\[
 \sup_{X\ \mathrm{in\ the\ class}}|\Prob(T_{n,b}\le1)-\Phi(1)|
 \ge c_a\{b/n+b^{-a}\}.
\]
The same holds for any fixed $0<d<1$ or the logarithmic floors in Theorem~\ref{r:wn}. Moreover, for every such bandwidth and every $r>a/(1+a)$, there is a \emph{single} process in the class for which the error at one is not $O(n^{-r})$.
\end{lemma}
\begin{proof}
Fix $\theta=1/4$. Form a class from independent standard normals and two families of causal linear processes driven by i.i.d.\ standard normals. For the first family include, for every integer $m\ge1$, the coefficients
\[
 a_0=1,\qquad a_j=c_m\1_{\{1\le j\le2m\}},\qquad
 c_m=\theta m^{-1-a}.
\]
For the second family take $a_0=1$ and
$a_j=\theta(\beta-a)(1+j)^{-1-\beta}$ for $j\ge1$, one sequence for each $a<\beta<1$. Both families satisfy $\sum_{j\ge1}j^a a_j\le C_a$ and $1\le\sum_{j\ge0}a_j\le2$. To bound the weighted sum for this second family, use
$(\beta-a)\sum_{j\ge1}j^{-1-(\beta-a)}\le (\beta-a)+1$.
Since the positive-lag coefficients decrease, $\eta_{j,p}=\|\varepsilon_0-\varepsilon'_0\|_p a_j$ for $j\ge1$. The variance is $\sigma^2=(\sum_j a_j)^2$, and all covariances are nonnegative. This proves the claimed uniform class bounds.

For the i.i.d.\ member~\eqref{r:iidexp} gives the absolute error
$(2\phi(1)+o(1))b/n$. To test the bias at the same $n,b$, select the member $m=b$ of the first family. Its covariance is exactly
\[
 \gamma_h=c_b+(2b-h)c_b^2\quad(1\le h\le2b),\qquad
 \gamma_h=0\quad(h>2b).
\]
The first term comes from the coefficient at zero and the second from the overlap of the two constant parts. Thus
\begin{align}
 B_b&=2bc_b+b(b-1)c_b^2
     =2\theta b^{-a}+\theta^2(1-1/b)b^{-2a},\nonumber\\
 \sigma^2-\tau_n^2&=\frac{2}{n}\sum_{h=1}^{2b}h\gamma_h
                    =O(b^{1-a}/n),\qquad n>2b.                    \label{r:wide-ma-bias}
\end{align}
Here $q_b,\tau_n^2$ stay in a compact subinterval of $(0,\infty)$ uniformly and $\sum_h|\gamma_h|\le4$. Lemma~\ref{r:gaussone} and a Taylor expansion of $\Phi$ about $1$ give
\[
 \Prob(T_{n,b}\le1)-\Phi(1)
 =-\frac{\phi(1)}{2\sigma^2}B_b+O\big(b^{-2a}+b/n\big).
\]
Choose a sufficiently small fixed $\delta>0$. If $b/n\le\delta b^{-a}$ then $b^{-2a}=o(b^{-a})$ and the last display has absolute value at least $c b^{-a}$. If $b/n>\delta b^{-a}$, the i.i.d.\ member gives at least $c'(b/n+b^{-a})$ for large $n$. The Gaussian class has uniformly bounded $\Th_{a,6}$, so Lemma~\ref{r:denominatorlemma} at moment order six bounds the effect of an admissible floor by $O((b/n)^2)=o(b/n)$, since $q_b\ge1$. Selecting $m=b_n$ is legitimate here because the supremum is taken separately for each $n$.

For the assertion about fixed laws, suppose one bandwidth gives $O(n^{-r})$ for all laws at some $a/(1+a)<r<1$. The i.i.d.\ calculation would force $b=O(n^{1-r})$. Choose
\[
 a<\beta<\min\{1,r/(1-r)\}
\]
and use that member of the second family for \emph{all} $n$. Its nonnegative coefficients give $a_h\le\gamma_h=\sum_{j\ge0}a_j a_{j+h}\le a_h\sum_{j\ge0}a_j$ for $h\ge1$. Therefore $B_b\asymp_\beta b^{-\beta}$, while~\eqref{r:varidentity} gives $|\tau_n^2-\sigma^2|=O_\beta(n^{-\beta})$. Since $(1-r)\beta<r$ and $b=o(n)$,
\[
 b^{-\beta}\gg n^{-r},\qquad n^{-\beta}=o(b^{-\beta}),\qquad b/n=O(n^{-r}).
\]
Lemma~\ref{r:gaussone} now shows that the cdf error has order $b^{-\beta}$, a contradiction. A bound for $r\ge1$ would imply one for an exponent strictly between $a/(1+a)$ and $1$, so those exponents are excluded as well.
\end{proof}

\section{Clipping interval sums at the pivotal bandwidth}\label{r:rectapp}

Write $\kappa=1/(1+a)$, $\rho=1-\kappa$, $b\asymp n^\kappa$ and $h=b/n\asymp b^{-a}\asymp n^{-\rho}$. In particular $n^{-1/2}\lesssim h$. The first lemma applies to arbitrary interval lengths and clipping heights. We choose the bandwidth and the exponent $a$ separately in the rectangular application. All bounds below are uniform in translations of the intervals.

\begin{lemma}[The partner of a changed interval sum]\label{r:rectpartner}
Suppose $3<u\le4$, $\Th_{1/2,u}<\infty$, and put $q=3u/(u-3)$.
Let $H\ge1$ and let $A,B$ be finite integer intervals with $1\le |B|\le m$. Write $S_B^\diamond$ for $S_B$ or its value after replacing innovation $s$. There is a nonnegative sequence $g\in\ell^1(\Z)$, independent of $A,B,H$, such that
\begin{equation}
 \big\|\big(\Delta_s[S_A]_H\big)[S_B^\diamond]_H\big\|_3
 \le C\big(\sqrt m+H^{1-u/q}\big)\sum_{t\in A}g(t-s).
                                                                    \label{r:window-partner}
\end{equation}
The intervals may overlap or coincide.
\end{lemma}
\begin{proof}
For later use, integrate the Fuk--Nagaev estimate~\eqref{r:FNinputeq} up to $H$. For an interval $E$ of length $l\ge1$ and $q>u$,
\begin{equation}
 \|[S_E]_H\|_q\le C\{\sqrt l+l^{1/q}H^{1-u/q}\}.
                                                                    \label{r:local-clip-moment}
\end{equation}
Indeed, the integral of $qz^{q-1}\Prob(|S_E|>z)$ has a Gaussian contribution $O(l^{q/2})$ and a polynomial contribution $O(lH^{q-u})$.

Write $X_t=\sum_j D_{t,j}$ as in Lemma~\ref{r:windows}, with $j=1,2,4,\ldots$. The increment at scale $j$ uses only innovations in $I_{t,j}=[t-2j,t+2j]\cap\Z$. The dependence condition gives $\eta_{j,u}\le Cj^{-3/2}$ by summing $\sqrt l\,\eta_{l,u}$ over $j/2\le l\le j$. Thus $\|D_{t,j}\|_u\le C\sqrt j\,\eta_{j,u}\le C/j$ for $j\ge2$, and the first increment is bounded in $L^u$. Coordinate projection also preserves the single-site majorant of Lemma~\ref{r:projection}. It follows that
\[
 \|\Delta_sD_{t,j}\|_u\le e_j(t-s),\qquad
 e_j(w)=C\min\{(1+|w|)^{-3/2},\,j^{-1}\}\,\mathbf1_{\{|w|\le2j\}} .
\]
Splitting the sum over $w$ at $|w|=j^{2/3}$ gives $\|e_j\|_{\ell^1}\le Cj^{-1/3}$. Consequently
\begin{equation}
 g(w)=\sum_{j=1,2,4,\ldots}j^{1/q}e_j(w),\qquad
 \|g\|_{\ell^1}\le C\sum_{j=1,2,4,\ldots}j^{1/q-1/3}<\infty .
                                                                    \label{r:partner-kernel}
\end{equation}

Fix $t,j$ and put $I=I_{t,j}$, $U=\Delta_sD_{t,j}$. We may take $s\in I$, since otherwise $U=0$. The part of $B$ outside $I$ consists of at most two intervals $E$. Define $V$ as the sum of $\E(S_E\mid\F_E)$ over these intervals. Then $V$ is independent of $U$, $\|V\|_3\le C\sqrt m$, and
\[
 S_B^\diamond=V+S_{B\cap I}^\diamond+R,\qquad \|R\|_u\le C.
\]
For the last bound apply~\eqref{r:boundary} to each exterior interval. The projection $V$ is the same function of its exterior innovations after resampling $s$, and the resampled sequence has the original law. Hence the bound applies to either choice of $S_B^\diamond$.

The inequality $\min(H,|v+w|)\le |v|+\min(H,|w|)$ allows us to keep $V$ as an independent factor. For the other two terms use~\eqref{r:local-clip-moment} on $B\cap I$ and $\|\min(H,|R|)\|_q\le H^{1-u/q}\|R\|_u^{u/q}$. Since $|B\cap I|\le\min(m,4j+1)$, H\"older's inequality now yields
\[
 \|U[S_B^\diamond]_H\|_3
 \le \|U\|_3\|V\|_3+
 C\|U\|_u\big(\sqrt m+j^{1/q}H^{1-u/q}\big)
 \le C e_j(t-s)\big(\sqrt m+j^{1/q}H^{1-u/q}\big).
\]
Finally $|\Delta_s[S_A]_H|\le|\Delta_s S_A|$. Sum the last estimate over $t\in A$ and all dyadic $j$ and use~\eqref{r:partner-kernel}. Finite window expansions pass to the limit in $L^u$ with a partner bounded by $H$.
\end{proof}

For the rectangular approximation, assume $\Th_{1/2,p}<\infty$ and $p>p_*(a)$.
Put $u=\min(p,4)$, $r=u/2$ and choose $q,\theta$ as in~\eqref{r:few-cut}.
The signed covariance tail enters when we pass from $G_b$ to $\Phi$ in Theorem~\ref{r:fewmom}.

\begin{lemma}[A stationary approximation to the sliding lag average]\label{r:rectscore}
Let $H=b^\theta$ and keep the original $H_i^\circ$ of Appendix~\ref{r:local}, with $C=X$. There is a function $L_i$ of $(X_t)_{i-b\le t<i+2b}$, the same function at each translate, for which
\begin{align}
 \E|H_i^\circ-L_i|&\le C r_b,\qquad
 r_b=\log(2b)H^{2-u}\le C h n^{-\delta},                           \label{r:rect-first}\\
 \|\Delta_s L_i\|_3&\le \frac C{\sqrt b}
          \sum_{|t-i|\le2b}g(t-s).                                  \label{r:rect-site}
\end{align}
Here $g$ is the summable sequence in~\eqref{r:partner-kernel}, and $\delta>0$ comes from the strict lower bound on $\theta$ in~\eqref{r:few-cut}. Put $v=\E L_i$ and $P_i^*=L_i-v$. Then $|v-q_b|\le Cr_b$ and, for every interval $J$,
\begin{equation}
 \|P_i^*\|_3\le C,\qquad
 \Big\|\sum_{i\in J}P_i^*\Big\|_3\le C\sqrt{|J|b},\qquad
 \Th_{1/2,3}(P^*)\le Cb.                                          \label{r:rect-partials}
\end{equation}
The conclusion~\eqref{r:block-cost} of Lemma~\ref{r:regroup} holds with $P^*$, including for prefixes of cells.
\end{lemma}
\begin{proof}
Let $B_0=[i,i+b-1]$, $B_-=B_0-b$, $B_+=B_0+b$, with integer endpoints. Give each block the local coordinates $1,\ldots,b$. In $bH_i^\circ$ the terms with both sites in $B_0$ sum to $S_{B_0}^2$. For a first site with coordinate $j\in B_0$ and a second with coordinate $l\in B_-$ the lag condition is $j\le l$. For $l\in B_+$ it is $l\le j$. Thus two triangles and the square account for every ordered pair.

To partition $j\le l$, split $[1,b]$ into consecutive halves $U,V$ with lengths differing by at most one. Keep the rectangle $U\times V$, and repeat inside $U\times U$ and $V\times V$. At a singleton keep its diagonal pair. For example, at $b=4$ the identity is
\[
 \sum_{j\le l}x_j y_l=(x_1+x_2)(y_3+y_4)+x_1y_2+x_3y_4
                          +\sum_{j=1}^4 x_j y_j .
\]
Reversing the coordinates handles the other triangle. Each rectangle on the two physical blocks contributes $S_A S_B$. At depth $d$ the parent intervals partition a subset of $[1,b]$ and have length at most $m_d=\lceil b/2^d\rceil$. Include leaves at their terminal depth. At that depth each site occurs in at most a fixed number of factor intervals and the sum of their lengths is at most $Cb$.

These facts hold for every integer $b$. We obtain $L_i$ by replacing every product $S_A S_B$, including the central square, by $[S_A]_H[S_B]_H$ and dividing by $b$.

For an interval $A$ of length $m\le b$, integrate~\eqref{r:FNinputeq} from $H$ to infinity. Including the endpoint $H^2\Prob(|S_A|>H)$ gives
\begin{equation}
 \E[S_A^2\mathbf1_{\{|S_A|>H\}}]\le C\{mH^{2-u}+(m+H^2)e^{-cH^2/m}\}.
                                                                    \label{r:rect-integrals}
\end{equation}
Here $H^2/b=b^{2\theta-1}$ grows as a positive power, so the exponential term is also bounded by $CmH^{2-u}$. When a product changes, its error is at most the sum of the two squared factors restricted to their respective tails. At one depth the lengths of all factor intervals sum to $O(b)$. Dividing by $b$ and summing the depths proves~\eqref{r:rect-first}. The strict inequality $\theta(u-2)>a$ pays for $\log(2b)$ and leaves a positive power of $n$.

For a single replacement, expand the difference of each clipped product and use Lemma~\ref{r:rectpartner} once for each changed factor. At depth $d$ its partner has length at most $m_d$. Bounded multiplicity permits the same sum of $g(t-s)$ over $[i-b,i+2b-1]$ at each depth. Since $\sum_d\sqrt{m_d}\le C\sqrt b$, the coefficient of this sum, before division by $b$, is at most
\[
 C\{\sqrt b+\log(2b)H^{1-u/q}\}\le C'\sqrt b .
\]
The upper bound on $\theta$ in~\eqref{r:few-cut} gives the last inequality. This proves~\eqref{r:rect-site}. Its right side is a convolution of $g\in\ell^1$ with $Cb^{-1/2}\mathbf1_{[-2b,2b]}$, with $\ell^2$ norm $O(1)$ and $\ell^1$ norm $O(\sqrt b)$. The martingale difference bound of Lemma~\ref{r:projection} yields $\|P_i^*\|_3\le C$ and $\|\sum_{i\in J}P_i^*\|_3\le C\sqrt{|J|b}$.

For the weighted dependence sum we also need the decay far from $i$. If $|s-i|>4b$, all factor sites are at distance at least $|s-i|/2$ from $s$. Here we can use ordinary H\"older with~\eqref{r:local-clip-moment} on the whole partner interval and the single-site majorant for the changed factor. At one depth the changed-factor lengths sum to $O(b)$. Summing the geometric powers $\sqrt{m_d}$ and $m_d^{1/q}$ over all depths gives
\[
 \|\Delta_s L_i\|_3
 \le C(\sqrt b+b^{1/q}H^{1-u/q})\eta_{\lfloor |s-i|/2\rfloor,u}
 \le C b^{1/2+1/q}\eta_{\lfloor |s-i|/2\rfloor,u}.
\]
Together with the global bound $C/\sqrt b$ from~\eqref{r:rect-site}, this gives $\Th_{1/2,3}(P^*)\le Cb$. The nearby sum costs $Cb^{-1/2}\sum_{l\le4b}\sqrt l$, and the far sum costs $Cb^{1/2+1/q}\Th_{1/2,u}\le Cb$. A paired replacement costs at most twice the single-site bound.

For cells of $k\le b$ sites use~\eqref{r:groupreplace}, sum the sites in the observed cell and divide by $\sqrt k$, as in Lemma~\ref{r:regroup}. The near cost is $Ck/\sqrt b$. At distance $l>8b/k+4$ the cost is $Ck b^{1/2+1/q}\eta_{\lfloor kl/4\rfloor,u}$. Weighting by $\sqrt l$ and using the disjoint-interval summation following~\eqref{r:wide-single} bounds the two contributions by $Cb/\sqrt k$ and $Cb^{1/2+1/q}/\sqrt k$, respectively. The cell moment is at most $C\sqrt k\le Cb/\sqrt k$. These estimates include prefixes, and the $\bar X$ estimate in Lemma~\ref{r:regroup} uses only $\Th_{1/2,3}(X)$.
\end{proof}

\begin{lemma}[A centered band below the fourth moment]\label{r:centredband}
Let $2<u\le4$, $r=u/2$, and $\Th_{1/2,u}<\infty$. For an interval $J$ of length $m\ge b\ge1$ and the original $H_i=X_i\sum_{|t-i|\le b}X_t$,
\begin{equation}
 \Big\|\sum_{i\in J}(H_i-q_b)\Big\|_r
 \le C\big(\sqrt{mb}+m^{1/r}\big).                                 \label{r:split-band}
\end{equation}
The same bound holds for $H_i^\circ-q_b$.
\end{lemma}
\begin{proof}
Expand each product $X_sX_t$ by increasing the dyadic window of its two factors successively. At scale $j$ the identity
\[
 X_{s,2j}X_{t,2j}-X_{s,j}X_{t,j}
 =D_{s,j}X_{t,2j}+X_{s,j}D_{t,j}
\]
uses the window projections of Lemma~\ref{r:windows}. At $j=1$ take the preceding projections to be zero. Put $\delta_j=\sup_t\|D_{t,j}\|_u$, so $\sum_j j\delta_j\le C$. Consider either term on the right, with $z$ the center of the increment and $w$ the center of the other projection. Both factors are centered and use innovations within $2j$ of their centers.

For $|z-w|>8j$ the two windows are disjoint. Thus each product has mean zero and $L^2$ norm at most $C\delta_j$. In its second moment against a second such pair, a center more than $4j$ from all other centers has an independent centered factor and gives zero.

For a fixed first pair, both centers of a contributing second pair must therefore be within $4j$ of a center of the first pair. There are at most $Cj^2$ possibilities. The band has at most $Cm b$ first pairs. Cauchy--Schwarz now gives the bound $C\sqrt{mb}\,j\delta_j$ in $L^2$ for the sum of the separated pairs, and hence in $L^r$.

For $|z-w|\le8j$, sum the partners $w$ first. For fixed $z$ they form an interval of length $O(\min(j,b))$, allowing also for $s\in J$. By~\eqref{r:linear}, the sum of their projections has $L^u$ norm at most $C\sqrt{\min(j,b)}$. Multiplication by $D_{z,j}$ and centering cost at most $C\sqrt{\min(j,b)}\,\delta_j$ in $L^r$.

The eligible centers $z$ are contained in an interval of length at most $m+2b$. If $j\le m$, divide it into blocks of length $j$. For one block the centered sum has $L^r$ norm $Cj^{3/2}\delta_j$. Blocks separated by more than $20j$ use disjoint innovations, so a fixed number of residue classes of blocks suffices for independence within each class.

For independent centered variables and $1<r\le2$, the $r$th power of the norm of their sum is bounded by $C_r$ times the sum of their $r$th moments, by the martingale inequality in Lemma~\ref{r:projection}. The total cost is therefore
\[
 C(m/j)^{1/r}j^{3/2}\delta_j
 \le C m^{1/r} j\delta_j .
\]
When $j>m$, summing the centers directly costs $Cm\sqrt b\,\delta_j\le Cm^{1/r}j\delta_j$. Both parts can now be summed over $j$. Finite window expansions converge in $L^r$ for each of the finitely many products. Lastly, averaging the $b$ translates proves the result for $H_i^\circ$.
\end{proof}

\begin{lemma}[The covariance lost by clipping]\label{r:rectcov}
Let $J$ be an interval of $m$ sites with $n/2\le m\le n$, and put
$D_J=n^{-1}\sum_{i\in J}(H_i^\circ-L_i)$. Then
\begin{equation}
 \E|D_J|\le C r_b,\qquad
 \|D_J\|_r\le C\sqrt h,\qquad
 \Bigl|\E\big[(S_J/\sqrt n)D_J\big]\Bigr|\le C h .              \label{r:rect-mixed}
\end{equation}
In particular $n^{-3/2}|\Cov(S_J,\sum_{i\in J}P_i^*)|\le C h$.
\end{lemma}
\begin{proof}
Sum~\eqref{r:rect-first} to obtain the first bound. For the second, apply Lemma~\ref{r:centredband} to the original centered sum and~\eqref{r:rect-partials} to the clipped centered sum, then add $|q_b-v|\le Cr_b$. After division by $n$ their total cost is
\[
 C\big(\sqrt h+n^{2/u-1}+r_b\big)\le C'\sqrt h .
\]
Indeed $1-2/u>1/3$ while $\rho/2\le1/4$.

The small \emph{mean absolute} error and the larger $L^r$ bound have different uses in the covariance. Put $Z=S_J/\sqrt n$, $r'=u/(u-2)$ and $T=K\sqrt{\log(en)}$. On $|Z|\le T$ the contribution is at most $C T r_b\le C h$. On $|Z|>T$ use H\"older. Since $r'<u$, integration of~\eqref{r:FNinputeq} gives, for large fixed $K$,
\[
 \|Z\1_{\{|Z|>T\}}\|_{r'}
 \le C n^{-(u-2)/(2r')}T^{1-u/r'}+C e^{-cT^2}
 \le C n^{-(u-2)^2/(2u)} .
\]
The contribution from this tail is $C\sqrt h\,n^{-(u-2)^2/(2u)}$. It is $O(h)$ provided $(u-2)^2\ge u\rho$. This follows already from the choice of $H$. Indeed~\eqref{r:few-cut} implies $a<a_u=3(u-2)/(2(6-u))$, and
\[
 (u-2)^2-\frac{u a_u}{1+a_u}
 =\frac{(u-2)(u-3)(u+4)}{u+6}>0 .
\]
Since $a/(1+a)$ is increasing, the required inequality holds. For the last assertion of the lemma the original mixed covariance divided by $n^{3/2}$ is $O(n^{-1/2})$ by Lemma~\ref{r:cov}. The difference is $\E[ZD_J]$ up to sign, since $\E Z=0$.
\end{proof}

\begin{lemma}[Resampling far from an error in the denominator]\label{r:rectremote}
Partition the sample into a fixed number of consecutive intervals of lengths comparable to $n$. There are three types of terms to consider. For a sample interval $J$ let $D_J=n^{-1}\sum_{i\in J}(H_i^\circ-L_i)$. Split $E_n=\widehat Q-n^{-1}\sum_{i=1}^nH_i^\circ$ into its two sample-end
terms $E_-,E_+$ and the terms $E_{JK}$ in \eqref{m:meancor}, using the
rectangular matrix $A$ from \eqref{defR}. Let $V$ be any one of these terms, and resample all innovations in an interval $\mathcal I$ of at most $n$ sites. Suppose $\mathcal I$ is at distance at least $cn$ from the original observations used by $V$, for fixed $c>0$. Denote the resulting variable by $V'$. For a clipping error,
\begin{equation}
 \E|D_J'|\le Cr_b,\qquad
 \|D_J-D_J^{(B)}\|_r\le C\sqrt{|B|b}\,\eta_{\lfloor cn\rfloor,u},
 \qquad B\subset\mathcal I .                                        \label{r:rect-copy}
\end{equation}
Here $D_J^{(B)}$ replaces just the sites in $B$, and $D_J'=D_J^{(\mathcal I)}$. For a sample-end or demeaning term,
\begin{equation}
 \|V'\|_r\le Ch,\qquad \Prob(|V-V'|>h)\le Ch n^{-\delta}
                                                                    \label{r:rect-edge-copy}
\end{equation}
for some $\delta>0$. Use auxiliary innovations independent of all the original ones. Then $V'$ is measurable outside the original $\mathcal I$, including this auxiliary randomness.
\end{lemma}
\begin{proof}
For each observation index $t$ involved in $V$, Lemma~\ref{r:projection} gives
\[
 \|X_t-X_t^{(B)}\|_u\le \lambda(B),\qquad
 \lambda(B)=C\sqrt{|B|}\,\eta_{\lfloor cn\rfloor,u}
 \le C_c\sqrt{|B|}\,n^{-3/2}.
\]
Only $\Th_{1/2,u}$ is used in the last step. In a rectangle of the lag sum, the $L^u$ change of $S_A$ or its clipped value is at most $|A|\lambda(B)$. Its partner, whose length is at most $m_d$ at depth $d$, has $L^u$ norm at most $C\sqrt{m_d}$ by~\eqref{r:linear}, with either set of innovations.

Expand the two differences in the product and apply H\"older in $L^r$, $r=u/2$. At each depth the changed-factor lengths sum to $O(b)$ and $\sum_d\sqrt{m_d}\le C\sqrt b$. After division by $b$ this bounds the change in each averaged score, clipped or original, by $C\sqrt b\,\lambda(B)$.

The same calculation includes the central square. Averaging over $i\in J$ with divisor $n$ gives~\eqref{r:rect-copy}. The new copy has the same mean absolute bound as the original.

For the sample ends, Lemma~\ref{r:edgelemma} expresses each error as a sum of lag products within $3b$ of its endpoint. The absolute coefficient weight is $O(b^2/n)$, and each end has $L^r$ norm $O(h)$ by~\eqref{r:band}. A changed product costs $C\lambda(\mathcal I)$ in $L^r$. Since $\lambda(\mathcal I)\le C/n$, we have $\|E_\pm-E_\pm'\|_r/h\le C b/n=Ch$.

For demeaning, $n\lambda(\mathcal I)\le C$ gives
$\|E_{JK}-E'_{JK}\|_r\le Ch/\sqrt n$ by \eqref{center:replace}.
Markov's inequality bounds the exceptions in~\eqref{r:rect-edge-copy} by $C(h^r+n^{-r/2})\le Chn^{-\delta}$ for some $\delta>0$, since $r>1$ and $\rho\le1/2$.
\end{proof}

\begin{lemma}[Distributional comparison with the clipped interval sums]\label{r:recttransfer}
Let $\Th_{1/2,p}<\infty$, $\sigma^2>0$, $p>p_*(a)$ and $b\asymp n^{1/(1+a)}$. For the floors of Theorem~\ref{r:fewmom}, the two bounds~\eqref{r:few-cdf} hold with $G_b(x)$ in place of $\Phi(x)$. For every fixed $K,s>0$, both statistics satisfy the stronger central estimate
\begin{equation}
 |F_{n,b}(x)-G_b(x)|\le C_{K,s} h(1+|x|)^{-s},
 \qquad |x|\le K\sqrt{\log(en)}.                                   \label{r:rect-central}
\end{equation}
\end{lemma}
\begin{proof}
\emph{The sum used for normal approximation.}
Fix $x$ in the indicated range, write $y=1+|x|$ and take $k=\lceil y^2 b^2/n\rceil$, $N=\lfloor n/k\rfloor$, $n_0=kN$, $e_x=\sqrt{k/n}$. As in~\eqref{r:cell-scale}, $yh\le e_x\le C y h$ and $e_x\asymp N^{-1/2}$. In the linearized row put
\[
 Y_i=X_i-\frac{xP_i^*}{2\sqrt{nv}},\quad
 Z_j=k^{-1/2}\sum_{i\in C_j}Y_i,\quad
 W_c=e_x\sum_{j=1}^N Z_j,\quad t_x=x\sqrt v .
\]
Here $v\to\sigma^2>0$. Lemma~\ref{r:rectscore} gives $\Th_{1/2,3}(Z)\le C$ and the same bound for prefixes. Its partial-sum bound~\eqref{r:rect-partials} gives $|\sigma_Z-\sigma|\le C|x|\sqrt h=o(1)$ as in Lemma~\ref{r:widecal}.

To apply Lemma~\ref{r:exitweight}, keep this row fixed for every shorter interval of $m\le N$ cells. Applying~\eqref{r:FNinputeq} to the original numerator and~\eqref{r:rect-partials} to the perturbation gives the three terms of~\eqref{r:wide-child}, with polynomial powers $p$ and $3$, respectively. On the interval $K_0\sqrt{\log(em)}\le z\le8K_0\sqrt{\log(em)}$ multiply by $\sqrt m\,z^t$ for fixed $t>\max(3,s+1)$.

The first term is at most $C m^{(3-p)/2}\log(em)^{(t-p)_+/2}$, bounded since $p>3$. The last is at most $C y^2\sqrt h\,\log(en)^{(t-3)/2}$ since $\sqrt m\le1/e_x\le1/(yh)$. Increasing $K_0$ controls the exponential and Gaussian tails. As in Step 2 of Lemma~\ref{r:widecal},~\eqref{r:exitband} now gives error $C e_x y^{-t}$ at $t_x$ with the finite-sample Gaussian scale $s_c^2=\Var W_c$.

Expanding $s_c^2$ by~\eqref{r:wide-variance} with $B_0=\sum_{i=1}^{n_0}P_i^*$, use Lemma~\ref{r:rectcov} for the mixed term,~\eqref{r:rect-partials} for the last variance, and~\eqref{r:varidentity} for the numerator. Uniformly here
\[
 |s_c^2-\sigma^2|\le C\{n^{-1/2}+|x|h+x^2h+k/n\}.
\]
Also $|v-q_b|\le C r_b$. Comparing the Gaussian cdfs costs at most $C|x|e^{-c x^2}(|s_c^2-\sigma^2|+r_b)$. This proves $|\Prob(W_c\le t_x)-G_b(x)|\le C h y^{-s}$.

\emph{Where the actual variance estimate differs.}
Keep $E_n$ as in Lemma~\ref{r:rectremote} and set $D=n^{-1}\sum_{i=1}^n(H_i^\circ-L_i)$. There is an exact identity
\begin{equation}
 \widehat Q-v=n^{-1}\sum_{i=1}^nP_i^*+E_n+D .                     \label{r:rect-exact}
\end{equation}
In particular, for fixed $0<c<\sigma$,
\begin{equation}
 \Prob(\widehat Q<c^2)\le C\{h^{3/2}+h^r+r_b\}
                       \le C h n^{-\delta}                          \label{r:rect-small}
\end{equation}
for $n$ large and some $\delta>0$. Indeed the first term in~\eqref{r:rect-exact} has $L^3$ norm $O(\sqrt h)$, $\|E_n\|_r\le Ch$, and $\E|D|\le C r_b$. Choose $c$ above the floor when one is used. On $\widehat Q\ge c^2$ the square-root identity~\eqref{r:sqrtexact} is valid for both statistics. A crossing of the decisions at $x$ and $t_x$ then requires
\[
 |W_c-t_x|\le e_x|V_*|+C y\{|E_n+D|+(\widehat Q-v)^2\},
 \quad V_*=k^{-1/2}\sum_{n_0<i\le n}Y_i .
\]
The prefix bound gives $\|V_*\|_3\le C$.

Divide the complete cells into eleven consecutive intervals of lengths differing by at most one. For each such interval $J$ let $U_J$ and $R_J$ be the projection of $\sum_{j\in J}Z_j$ on its own innovations and the difference from that projection, as in Lemma~\ref{r:widecal}. Put $W_0=e_x\sum_J U_J$. Project $\sum_{i\in J^*}P_i^*$ on the same innovations and denote this projection by $A_J$. By~\eqref{r:rect-partials} and Lemma~\ref{r:windows},
\[
 \|R_J\|_3\le C,\quad \|A_J\|_3\le C\sqrt{nb},\quad
 \Big\|\sum_{i=1}^nP_i^*-\sum_J A_J\Big\|_3\le Cb .
\]
For the last inequality each of the eleven boundaries costs $Cb$ and the remaining prefix costs $Ck\le Cb$. Discard the event that the last difference exceeds $n\sqrt{e_x/y}$, at cost $O(h^{3/2})$. Also discard $|E_n|>1$ or $|D|>1$ at cost $O(h^r+r_b)$. Now $(E_n+D)^2\le2(|E_n|+|D|)$, so squaring~\eqref{r:rect-exact} introduces only the existing linear widths and $C y A_J^2/n^2$ and $C e_x$.

In partitioning the linear widths, include the final incomplete cell in the last interval of original sites. Every crossing thus satisfies $|W_0-t_x|\le C d$ for at least one of the widths
\[
 e_x,\quad e_x|V_*|,\quad e_x|R_J|,\quad y A_J^2/n^2,\quad
 y|D_J|,\quad y|E_\pm|,\quad y|E_{JK}|.
\]
There are finitely many of them, uniformly in $n$. Here $D=\sum D_J$ and~\eqref{m:meancor} partitions $E_n$.

\emph{Concentration for the last three widths.}
If $|x|\ge1$, remove widths larger than a small fixed multiple of $|x|$. For $D_J$ use $\E|D_J|\le Cr_b$, for $E_\pm,E_{JK}$ use $\|V\|_r\le Ch$, and for the remaining widths use the three bounds in the preceding display of norms as in~\eqref{r:wide-widths}. Since $y/|x|\le2$, the total cost is $O(r_b+h^r+h^{3/2}+h^3)$. Each discarded probability absorbs any fixed power of $\log(en)$ relative to $h$.

For the remaining widths some interval $j$ must have $|U_j|\ge c_0 |x|/e_x$. Call this event $F_j$. The Fuk--Nagaev bound at order three and $\|R_j\|_3\le C$ give $y^t\Prob(F_j)^\eta\le C_{t,\eta,K}$ for every fixed $t,\eta>0$, as in Lemma~\ref{r:widecal}. For $|x|<1$ take $F_j=\Omega$. For the first four widths the estimates following~\eqref{r:wide-widths} apply. A block distinct from $j,J$ is available for the exterior squared width, and separated blocks are available for the two boundary widths.

For any one of the last three widths $y|V|$, reserve a complete interval $I$ different from $j$, separated by at least one full interval from each sample interval on which $V$ is based. For an endpoint error keep this separation from the corresponding end of the sample.

At most two sample intervals and their immediate neighbors need to be avoided in addition to $j$. Since $b=o(n)$, the innovations $\mathcal I=I^*$ are at distance at least $c_1n$ from all original observations in $V$ for large $n$. Use Lemma~\ref{r:rectremote} to make an exterior copy $V'$.

An end or demeaning term satisfies $y|V|\le y|V'|+e_x$ outside an event of probability $O(hn^{-\delta})$, since $yh\le e_x$. Conditional on the exterior, the center $t_x/e_x-\sum_{J\ne I}U_J$, the event $F_j$, and this upper bound divided by $e_x$ are all fixed. Equation~\eqref{r:concext}, with $|I|^{-1/2}\asymp e_x$, bounds the crossing probability by
\[
 Ch n^{-\delta}+C e_x\Prob(F_j)+C y\,\E[\mathbf1_{F_j}|V'|].
\]
The expectation is at most $Ch\Prob(F_j)^{1-1/r}$.

For $V=D_J$ the exterior width $y|D_J'|$ is handled by the same conditioning, with $\E|D_J'|\le Cr_b$. There is also the difference between the two copies. In the units of the test on $I$, put
\[
 W=\frac{y}{e_x}|D_J-D_J'|.
\]
The exterior copy is fixed when an original cell $C_l$ in $\mathcal I$ is replaced. Apply~\eqref{r:rect-copy} to $\mathcal I$ and to $C_l$ separately. From $|\mathcal I|\le n$, $|C_l|=k$, $e_x=\sqrt{k/n}\ge yh$ and $\eta_{\lfloor c_1n\rfloor,u}\le C n^{-3/2}$ we obtain
\begin{equation}
 \|W\|_r\le C b^{-1/2},\qquad
 \|\Delta_{C_l}W\|_r\le C y\sqrt b/n\le C e_x b^{-1/2}.
                                                                    \label{r:rect-smallchange}
\end{equation}
Apply Lemma~\ref{width:third} with $L=b$ and $M=O(1)$. Equation
\eqref{r:rect-smallchange} gives \eqref{width:input}, and $|I|\asymp e_x^{-2}\lesssim b^2$.
As in the proof for complete windows, the cost is
$C e_x\Prob(F_j)^{1/2}+C b^{-9/8}$. The exterior width costs
$C e_x\Prob(F_j)+Cyr_b$. Since $e_x\le Cyh$, $r_b=O(hn^{-\delta})$
and $b^{-9/8}/h=O(b^{-1/8})$, summing over the fixed number of intervals
proves \eqref{r:rect-central}.

For the floored statistic apply Lemma~\ref{journal:floor-tail} to
\eqref{r:rect-central} and the numerator estimate \eqref{r:numtail}.
For a logarithmic floor the exceptional probability in \eqref{r:rect-small}
is $O(hn^{-\delta})$ and $n^{1-p/2}d_n^{-p}=O(n^{-1/2})$ since $p>3$.
For a fixed floor the numerator estimate suffices on its own outside the
central interval. This gives the whole-line bound in both cases.

For the raw statistic take $0<c<\min(1,\sigma)$. Combining the numerator tail with~\eqref{r:rect-central} gives
\[
 |\Prob(T_{n,b}\le x)-G_b(x)|
 \le C h(1+|x|)^{-p}+\Prob\big(0<\widehat Q<c^2,\ |T_{n,b}|\ge |x|\big).
\]
By~\eqref{r:rect-exact} the exceptional probability is at most $C(h^{3/2}+h^r+r_b)\le C'(h^{3/2}+r_b)$. This proves the uniform bound. To retain the weight on $|x|\le n^\gamma$, it suffices to have $n^{\gamma p}(h^{1/2}+r_b/h)=O(1)$. Now $n\asymp b^{1+a}$ and $r_b/h\lesssim\log(2b)b^{a-\theta(u-2)}$. Given $\gamma$ in~\eqref{r:few-raw-range}, choose $\theta$ in~\eqref{r:few-cut} sufficiently close to its upper endpoint that $\theta(u-2)>a+\gamma p(1+a)$. This proves~\eqref{r:few-raw-range} after the change of Gaussian scale under the stated bias hypothesis.
\end{proof}

\section{The third moment at the dependence endpoint}\label{r:thirdapp}

The process $X$ is stationary, but its representation in the innovations may use a different function at each time, as allowed in \cite[Section~2, before (2.1)]{jirak}. For example, let $\pi$ be a permutation of $\Z$ fixing some sites and exchanging disjoint adjacent pairs at others.

For centered i.i.d.\ real innovations, $X_i=\varepsilon_{\pi(i)}$ is i.i.d., yet $\E(X_i\mid\varepsilon_i)$ equals $X_i$ at a fixed site and zero at an exchanged site. We therefore verify the Gaussian scale on each interval of the row constructed from the projections. Lemma~\ref{m:ordinary} applies as soon as the same $s$ satisfies
\eqref{r:intervalscale} on every subinterval, including the short ones.
The recursion in Lemma~\ref{r:exitweight} uses this same $s$ throughout.

\begin{lemma}[Normal approximation for the retained products]\label{r:thirdcentral}
Suppose $\Th_{1/2,3}(X)<\infty$, $\sigma^2>0$ and $b\asymp n^{2/3}$.
For either window take $F_i$ from Lemma~\ref{w:separated} and its $v_b$
from \eqref{m:bias}. Let $h=b/n$, $y=1+|x|$, and, for $|x|\le K\sqrt{\log(en)}$, set
\[
 k=\lceil y^4 b^2/n\rceil,\quad M=\lfloor n/k\rfloor,\quad
 n_0=kM,\quad e_x=\sqrt{k/n},\quad
 Y_i=X_i-\frac{xF_i}{2\sqrt{nv_b}} .
\]
Then for every fixed $s'>0$, with $W_c=n^{-1/2}\sum_{i=1}^{n_0}Y_i$ and $t_x=x\sqrt{v_b}$,
\begin{equation}
 |\Prob(W_c\le t_x)-G_b(x)|\le C_{K,s'} h\,y^{-s'}.              \label{r:third-sumcdf}
\end{equation}
\end{lemma}
\begin{proof}
We first choose the scale for the Gaussian approximation. Put $Z_j=k^{-1/2}\sum_{i\in C_j}Y_i$. Here $k\gtrsim n^{1/3}$, $k\le b$ eventually, $e_x\asymp y^2h\asymp M^{-1/2}$, and $\log(eM)\asymp\log(en)$. The numerator part of the proof of Lemma~\ref{r:regroup} only uses third moments. Together with Lemma~\ref{w:separated} it bounds the third-moment dependence sum of $Z$ and of its prefixes by $C(1+|x|b/\sqrt{nk})\le C'$.

Take any interval $I$ of $m\le M$ complete cells. Its $L=km$ original sites form an interval $J$. Set $S=S_J(X)$ and $P=\sum_{i\in J}F_i$. To use Lemma~\ref{m:ordinary} we need a common scale for all these lengths, including the short intervals in the induction. Expanding the variance gives
\begin{equation}
 \Var S_I(Z)-m\sigma^2
 =\frac{\Var S-L\sigma^2}{k}
  -\frac{x\,\Cov(S,P)}{k\sqrt{nv_b}}
  +\frac{x^2\Var P}{4nk v_b}.                                    \label{r:third-var}
\end{equation}
The first term is at most $C\sqrt L/k\le C\sqrt m$ by~\eqref{r:varidentity}. For the last term use~\eqref{r:third-far}. It is at most $C x^2hm\le C\sqrt m$, since $\sqrt m\le 1/e_x$ and $x^2h/e_x\le C$. This last inequality explains the fourth power of $y$ in the choice of $k$.

For $L\le 2b$, Cauchy--Schwarz gives $|\Cov(S,P)|\le CL\sqrt b$. The middle term of~\eqref{r:third-var}, divided by $\sqrt m$, is then at most $C|x|\sqrt{mb/n}\le C'|x|b/\sqrt{nk}$. For $L>2b$ write $P=\sum_{i\in J}(H_i-v_b)-\sum_{i\in J}N_i$ with the
untruncated row of Lemma~\ref{w:separated}. The raw mixed covariance is
$O(L)$ by \eqref{r:mixed} for the rectangle and by the last assertion of
Lemma~\ref{t:score} for two scales. From \eqref{r:third-near} and
$\|S\|_3\le C\sqrt L$ we obtain
\[
 |\Cov(S,P)|\le C(L+L^{7/6}).
\]
The middle term divided by $\sqrt m$ is now at most $C|x|L^{2/3}/\sqrt{nk}\le C$, because $L\le n$, $b\asymp n^{2/3}$ and $\sqrt{nk}\ge y^2 b$. This proves~\eqref{r:intervalscale} with $s=\sigma$, uniformly on all the required intervals.

To retain a weight at a moving threshold, keep the same $x$ and $k$ as $m$ varies. For any fixed $\epsilon>0$, apply the numerator estimate~\eqref{r:FNinputeq} at order three to $S$ and Markov's inequality at order three to $P$. By~\eqref{r:third-far},
\[
 \Prob(|S_I(Z)|\ge\epsilon\sqrt m\,z)
 \le C(km)^{-1/2}z^{-3}+Ce^{-c z^2}
                   +C|x|^3h^{3/2}z^{-3},\qquad z>0 .
\]
Fix $t>\max(3,s'+2)$. On $K_0\sqrt{\log(em)}\le z\le8K_0\sqrt{\log(em)}$, multiply by $\sqrt m\,z^t$. The two polynomial terms cost at most
\[
 C\big(k^{-1/2}+y\sqrt h\big)\{\log(en)\}^{(t-3)/2}\le C_{K,t}.
\]
We used $\sqrt m\le1/e_x$ in the second term. Both coefficients carry a factor $O(n^{-1/6})$ up to a power of $\log(en)$. Taking $K_0$ large handles the exponential and the Gaussian tail. Thus~\eqref{r:exitband} holds, also for negative thresholds. The exit estimate of Lemma~\ref{r:exitweight} at $m=M$ gives cdf error $Ce_x y^{-t}$ at $z=t_x/(\sigma e_x\sqrt M)$, since $|z|\asymp |x|$ and $K_0$ can cover the stated central range. Finally $e_x^2M=n_0/n=1+O(e_x^2)$. Changing this factor to one costs $Ce_x^2|x|e^{-c x^2}$. As $e_x\le C y^2h$, the two bounds prove~\eqref{r:third-sumcdf}.
\end{proof}

\begin{lemma}[Returning to the raw and floored statistics]\label{r:thirdtransfer}
Under Theorem~\ref{r:thirdpiv}, each of the two cdfs $F_{n,b}$ satisfies
\[
 |F_{n,b}(x)-G_b(x)|\le C_{K,s'} h(1+|x|)^{-s'},
 \qquad |x|\le K\sqrt{\log(en)},\quad s'>0.
\]
For a floor satisfying~\eqref{r:third-floor}, the bound $Ch(1+|x|)^{-3}$ holds on $\R$. For the raw denominator it holds on $|x|\le n^{1/18}$, and the uniform error is $O(h)$ on $\R$.
\end{lemma}
\begin{proof}
\emph{The cost of the overlapping windows.}
Keep the notation of Lemma~\ref{r:thirdcentral} and divide the $M$ cells into eleven consecutive intervals of nearly equal length. For partitioning a sum over all original sites append the incomplete last cell to the last interval. Denote these enlarged original-site intervals by $B$. The identity for the actual estimate is
\begin{equation}
 \widehat Q-q_b=n^{-1}\sum_{i=1}^n F_i+E_n+\sum_B D_B,\qquad
 D_B=n^{-1}\sum_{i\in B}N_i,\quad
 E_n=\widehat Q-n^{-1}\sum_{i=1}^nH_i^\circ .                     \label{r:third-exact}
\end{equation}
Write $E_n$ as the two sample-end errors $E_\pm$ and the demeaning terms $E_{BC}$ in~\eqref{m:meancor}. Lemmas~\ref{r:bandlemma}, \ref{r:edgelemma} and~\ref{w:separated} give
\[
 \Bigl\|n^{-1}\sum_{i=1}^nF_i\Bigr\|_3\le C\sqrt h,\qquad
 \sum_B\|D_B\|_{3/2}+\|E_-\|_{3/2}+\|E_+\|_{3/2}
                  +\sum_{B,C}\|E_{BC}\|_{3/2}\le Ch .
\]
Indeed each end is a linear combination of bands within $O(b)$ original sites, divided by $n$. Lemma~\ref{center:lemma} bounds each of the finitely many demeaning terms by $Ch$. It follows that for each fixed $0<c<\sigma$,
\begin{equation}
 \Prob(\widehat Q<c^2)\le Ch^{3/2}.                                \label{r:third-small}
\end{equation}
This probability is $O(n^{-1/2})$, whereas the desired cdf error is of order $n^{-1/3}$.

\emph{The crossing probability.}
Choose $c$ above the floor when one is used. On $\widehat Q\ge c^2$ both decisions compare $S_n/\sqrt n$ to $x\sqrt{\widehat Q}$. Insert~\eqref{r:third-exact} into the square-root identity~\eqref{r:sqrtexact}. A change from the decision $W_c\le t_x$ requires
\[
 |W_c-t_x|\le e_x|V_*|
       +Cy\bigg(\Big|E_n+\sum_B D_B\Big|+(\widehat Q-q_b)^2\bigg),
 \qquad V_*=k^{-1/2}\sum_{n_0<i\le n}Y_i .
\]
For each interval $J$ of complete cells let $J^*$ be its original sites, let $U_J$ be the projection of $S_J(Z)$ on $\F_{J^*}$, and put $R_J=S_J(Z)-U_J$. Project $\sum_{i\in J^*}F_i$ on the same innovations and call the result $A_J$. By the prefix estimate, the boundary bound and~\eqref{r:third-far},
\[
 \|V_*\|_3+\max_J\|R_J\|_3\le C,\quad
 \max_J\|A_J\|_3\le C\sqrt{nb},\quad
 \Bigl\|\sum_{i=1}^n F_i-\sum_J A_J\Bigr\|_3\le Cb .
\]
For the last inequality each of the eleven boundaries costs $Cb$ in original-site units, and the incomplete cell costs $Ck\le Cb$. Remove the event that the last difference exceeds $n\sqrt{e_x/y}$. Markov's inequality and $e_x\ge yh$ bound its probability by $Ch^3(y/e_x)^{3/2}\le Ch^{3/2}$. Removing $|E_n|+\sum_B|D_B|>1$ has the same cost. On the complement, squaring~\eqref{r:third-exact} leaves a crossing for $W_0=e_x\sum_J U_J$ with at least one of the following widths, up to a fixed factor:
\[
 e_x,\quad e_x|V_*|,\quad e_x|R_J|,\quad y A_J^2/n^2,\quad
 y|D_B|,\quad y|E_\pm|,\quad y|E_{BC}|.
\]
For $|x|\ge1$, the probability that any such width exceeds a sufficiently small multiple of $|x|$ is $O(h^{3/2})$. For the prefix and boundary widths the bound is $C(e_x/|x|)^3\le C y^3h^3$. For the squared projection use $\|A_J^2/n^2\|_{3/2}\le Ch$. On the remaining event, a crossing forces $\mathcal A_j=\{|U_j|\ge c'|x|/e_x\}$ for one of the eleven intervals. By the order-three tail bound of Lemma~\ref{m:ordinary} and the bound on $R_j$,
\[
 \Prob(\mathcal A_j)\le C\{M^{-1/2}|x|^{-3}+e^{-c_2 x^2}
                                  +M^{-3/2}|x|^{-3}\}.
\]
Thus $y^t\Prob(\mathcal A_j)^\eta\le C_{K,t,\eta}$ for every fixed $t,\eta>0$. For $|x|<1$ use $\mathcal A_j=\Omega$.

Fix $\mathcal A=\mathcal A_j$. To test a width, use the projection on another interval $I$. Its independent exterior includes $\mathcal A$ and the center $t_x/e_x-\sum_{J\ne I}U_J$. The constant width costs $Ce_x\Prob(\mathcal A)$ by~\eqref{r:concext}. For $A_J^2$ choose $I$ distinct from $j,J$. Exterior conditioning and H\"older give $Ce_x\Prob(\mathcal A)+Cyh\Prob(\mathcal A)^{1/3}$.

For $R_J$ choose $I$ separated from $J$ by a full interval. Formula~\eqref{r:remote} gives $\|\Delta_{C_l}R_J\|_2\le C M^{-1/2}$ for $l\in I$. For $V_*$ choose $I$ separated from the last cell, and use the bounded prefix dependence sum to get $\|\Delta_{C_l}V_*\|_2\le C M^{-3/2}$. In both cases~\eqref{m:randomtest} costs $Ce_x\Prob(\mathcal A)^{1/2}$.

For $V=D_B,E_\pm$ or $E_{BC}$ choose $I$ separated by at least one full interval from all the original intervals involved in $V$, as in Lemma~\ref{r:rectremote}. Eleven intervals leave room for this choice and for avoiding $j$. Their separation is at least $c_* n$ after enlarging the original-site supports by $3b$.

Resample the innovations in $I^*$ to obtain $V'$ independent of the original innovations in $I^*$ and with $\|V'\|_{3/2}\le Ch$. For $D_B$ the $F_i$ in~\eqref{r:third-decomp} stay fixed on this replacement. For the remaining $H_i^\circ$ the original-score part of the proof of~\eqref{r:rect-copy}, at $u=3$, gives
\[
 \|D_B-D_B'\|_{3/2}
 \le C\sqrt{nb}\,\eta_{\lfloor c_*n\rfloor,3}\le C\sqrt b/n .
\]
In detail, in the rectangle expansion of $b H_i^\circ$ a changed observation costs $C\sqrt n\,\eta_{\lfloor c_*n\rfloor,3}$ in $L^3$, by~\eqref{r:groupreplace}. At each depth the changed-factor lengths sum to $O(b)$, and the sum over depths of the partner bounds is $O(\sqrt b)$. Division by $b$ gives the display after averaging.

Hence $\Prob(|D_B-D_B'|>h)\le C b^{-3/4}=O(h^{3/2})$. For the ends and the demeaning products the respective bounds for $\|V-V'\|_{3/2}/h$ are $Ch$ and $Cn^{-1/2}$, by the last two estimates in the proof of Lemma~\ref{r:rectremote}. Their exceptions have probability $O(h^{3/2})$ as well.

Off the exception, $y|V|\le y|V'|+e_x$. Apply~\eqref{r:concext} on $I$ with this exterior upper bound and multiply by $\1_{\mathcal A}$. Each of the last three widths contributes at most
\[
 Ch^{3/2}+Ce_x\Prob(\mathcal A)+Cyh\Prob(\mathcal A)^{1/3}.
\]
Every displayed crossing bound is $O_{K,s'}(hy^{-s'})$ because $e_x\le C y^2h$, $y$ grows at most logarithmically, and $\Prob(\mathcal A)$ has the decay just proved. Sum over the fixed number of widths and intervals and apply~\eqref{r:third-sumcdf}. This gives the central conclusion.

\emph{Large thresholds.}
Put $z=|x|$, $L=K\sqrt{\log(en)}$. For the raw statistic choose $c<\min(1,\sigma)$. On $\{\widehat Q\ge c^2\}\cup\{\widehat Q\le0\}$ a tail beyond $z$ implies $|S_n|/\sqrt n\ge c z$. For $z>L$, comparison of the appropriate tails,~\eqref{r:FNinputeq} at $r=3$ and~\eqref{r:third-small} therefore give
\[
 |\Prob(T_{n,b}\le x)-G_b(x)|
 \le Cn^{-1/2}z^{-3}+Ce^{-c' z^2}+Ch^{3/2}.
\]
Taking $K$ large proves the uniform bound. For $z\le n^{1/18}$ we have $z^3h^{3/2}\le Ch$. This proves the claimed range, including its endpoint.

For the floored statistic apply \eqref{floor:weighted} with $s=r=p=3$,
$R_n=h\asymp n^{-1/3}$ and $\pi_n=O(h^{3/2})$. At the smallest floor in
\eqref{r:third-floor} the two coefficients satisfy
\[
 \pi_n d_*^{-3}\ell_n^{3/2}=O(n^{-1/2}n^{1/6})=O(h),\qquad
 n^{-1/2}d_*^{-3}=O(h).
\]
Larger floors only decrease these bounds. This proves the whole-line assertion.
\end{proof}

\section{Estimates for complete Bartlett windows}\label{appTwo}

\begin{lemma}[Completing the Bartlett windows]\label{w:ends}
For a centered stationary input with $\Th_{1/2,p}<\infty$, $p\ge2$,
write $Z_i=X_i-\bar X$. Set
\[
 R_L=\frac1{nL}\sum_{j=1}^{L-1}
 \biggl\{\Bigl(\sum_{i=1}^{j}Z_i\Bigr)^2
            +\Bigl(\sum_{i=n-j+1}^{n}Z_i\Bigr)^2\biggr\}.
\]
For $2b\le n$ the observed estimators satisfy
\begin{equation}
 \widehat V_{\rm T}
 =b^{-1}\sum_{l=b}^{2b-1}\widehat V_{{\rm R},l}-2R_{2b}+R_b ,
 \qquad \|R_L\|_{p/2}\le CL/n .                                    \label{w:completeidentity}
\end{equation}
If $p\ge4$ and innovation $i$ is at distance at least $cn$ from both
end windows of length $L$, then $\|\Delta_i R_L\|_2\le C_c L^{3/2}/n^2$.
\end{lemma}
\begin{proof}
Extend $Z$ by zero. The incomplete windows lost at the ends give exactly
$R_L$. Once they are added, each pair $(s,t)$ occurs $(L-|s-t|)_+$ times. Equation
\eqref{flat} then gives the identity. By \eqref{r:linear} each centered
partial sum of length $j$ has $L^p$ norm at most
$C(\sqrt j+j/\sqrt n)\le 2C\sqrt j$, giving the norm bound.
For the final assertion its change in $L^4$ is at most
$C_cj(n^{-3/2}+n^{-1})$. The two terms come from the distant sites
and from the sample mean, respectively, by Lemma~\ref{r:projection}
and the decreasing envelope in \eqref{normdef}. Factor each difference
of squares and sum $C_c j^{3/2}/n$ over $j<L$ with divisor $nL$.
\end{proof}

\begin{lemma}[Observed windows, demeaning and distant replacements]\label{t:edge}
Let $u\ge3$ with $\Th_{1/2,u}<\infty$, $r=u/2$, and $h=b/n$.
For the complete-window matrix $A=2A_{2b}-A_b$ from \eqref{w:matrix} and
any partition into a fixed number of consecutive intervals,
\[
 E_n=E_-+\sum_{B,C}E_{BC},\qquad
 E_-=-\frac2n\sum_{i=1}^{2b-1}Q_{i,2b}+\frac1n\sum_{i=1}^{b-1}Q_{i,b} .
\]
Here $E_{BC}$ is given by \eqref{m:meancor}. Each term has $L^r$ norm $O(h)$. If $V$ is one end or demeaning term and $V'$ replaces the innovations in a block at distance at least $c_* n$ from all its observation sites, with at most $n$ replaced sites, then
\[
 \|V'\|_r\le Ch,\qquad
 \Prob(|V-V'|>h)\le C(h^r+n^{-r/2}).
\]
For any subset $\mathcal I$ of that distant block and a raw square $Q_{i,L}$, $L=b,2b$, or its counterpart with $[S_{i,L}]_H^2/L$,
\begin{equation}
 \|\Delta_{\mathcal I}Q_{i,L}\|_{u/2}
 \le C\sqrt{b|\mathcal I|}\,\eta_{\lfloor c_*n\rfloor,u}.
                                                               \label{t:remotecost}
\end{equation}
Here the distance in the last assertion is measured to $[i-L+1,i]$. The same estimate, up to a constant, holds for $D_B$ in~\eqref{t:clip} when all its observation windows meet the distance requirement.
\end{lemma}
\begin{proof}
Omitting the initial unobserved windows gives $E_-$. Each $A_L$ is
symmetric with nonnegative entries and row sums at most $L$, so
$\|A\|_{\rm op}\le5b$ and $|d_t|\le5b$. The weighted-sum bound
\eqref{r:linear} gives $\|Q_{i,L}\|_r\le C$. Thus the end term costs
$O(b/n)$ in $L^r$, as does each demeaning term by Lemma~\ref{center:lemma}.

For $t$ far from $\mathcal I$, replacing the set changes $X_t$ in $L^u$ by at most $\lambda=C\sqrt{|\mathcal I|}\eta_{\lfloor c_*n\rfloor,u}$ by~Lemma~\ref{r:projection}. Monotonicity of $\eta$ and the bounded half-power sum give $\eta_j\lesssim j^{-3/2}$ at the indicated moment order. For $|\mathcal I|\le n$, $\lambda\le C/n$.

For the end term the absolute sum of quadratic coefficients is $O(b^2/n)$, so its replacement costs $Ch^2$. For demeaning \eqref{center:replace} with total change $n\lambda\le C$
gives $Ch/\sqrt n$. Markov's inequality proves the probability statement. Finally a window sum, clipped or raw, changes by at most $L\lambda$ and has norm $C\sqrt L$ before or after replacement. Factor the difference of the squares and divide by $L$ to obtain~\eqref{t:remotecost}.
\end{proof}

\begin{lemma}[Moments, dependence and mixed covariance of the two squares]\label{t:score}
For $p\ge6$ use raw $U_i$ with $\Lambda=1$. In the clipped case use the choices in~\eqref{t:clip}, or any $H\ge H_0$ and $\Lambda=1+H^\alpha/\sqrt b$. Then~\eqref{t:normcov} holds for every interval $J$. In the clipped case
\[
 |v-v_b|+\sup_{B\subset[1,n]}\E|D_B|\le C H^{2-u}.
\]
The centered quadratic summand $P_i$ has $\|P_i\|_3\le C\Lambda$, $\Th_{1/2,3}(P)\le C\Lambda b$. For any $1\le k\le b$ the normalized sum over a cell of $k$ sites has half-power dependence sum on innovation cells at most $C\Lambda b/\sqrt k$. The same bound holds for every equal-length prefix within the cells, with divisor $\sqrt k$ throughout. For the grouped $X_i$ the corresponding bound is $C$. The raw mixed covariance estimate alone holds already with $\Th_{1/2,3}<\infty$.
\end{lemma}

\begin{proof}
\emph{Clipping loss.} Integrate the ordinary tail from Lemma~\ref{r:fninput}. For $L\le C_0 b$ and $m=2$, or $m=3<u$,
\begin{equation}
 \E\{|S_{i,L}|^m\1_{\{|S_{i,L}|>H\}}\}
 \le C b H^{m-u}+C(b^{m/2}+H^m)e^{-cH^2/b}.                       \label{t:tailintegral}
\end{equation}
Here $H_0^2/b=b^{(u-3)/(6-u)}$ is a positive power. For $H\ge H_0$ the exponential and any fixed power of $H$ it multiplies are smaller than the polynomial term after adjusting the constant. With $m=2$ divide by $b$ and sum the two losses. This proves the claimed bound on both the means and the lost squares.

\emph{Response to one innovation.} In the raw case, expanding the change of a square and using the $L^6$ bound for its partner gives
\[
 \|\Delta_l P_i\|_3\le C b^{-1/2}\sum_{i-2b<t\le i}d^{(6)}_{t-l}.
\]
For $|l-i|>4b$ this is also bounded by $C\sqrt b\,\eta_{\lfloor|l-i|/2\rfloor,6}$. In the clipped case put $q=3u/(u-3)$, so $1/3=1/u+1/q$, $1-u/q=\alpha$. The partner estimate in~Lemma~\ref{r:rectpartner} states that for two intervals $A,B$ of length at most $2b$,
\[
 \|(\Delta_l[S_A]_H)[S_B^\diamond]_H\|_3
 \le C(\sqrt b+H^\alpha)\sum_{t\in A}g(t-l),\qquad g\in\ell^1(\Z),
\]
where the partner can use the original or the replaced innovations. The kernel $g$ is independent of $b,H$ and the intervals. At $p=p_*(a)>3$ we still have $3<u\le4$, as required by that lemma.
Apply the estimate to each square with $A=B$. It yields a majorant $C\Lambda b^{-1/2}\sum_{i-2b<t\le i}g(t-l)$. For distant $l$ use ordinary H\"older instead. Integration of the ordinary tail up to $H$ gives $\|[S_{i,L}]_H\|_q\le C(\sqrt b+b^{1/q}H^\alpha)$. The change of $S_{i,L}$ in $L^u$ is at most $Cb\,\eta_{\lfloor|l-i|/2\rfloor,u}$. Consequently a distant site costs at most $C\Lambda b^{1/2+1/q}\eta_{\lfloor|l-i|/2\rfloor,u}$.

In both cases the one-site majorant has $\ell^2$ norm $C\Lambda$ and $\ell^1$ norm $C\Lambda\sqrt b$. Resolving the summand into time-ordered martingale differences and applying Young's inequality gives $\|P_i\|_3\le C\Lambda$ and $\|\sum_{i\in J}P_i\|_3\le C\Lambda\sqrt{|J|b}$. For a cell $j$ cells away, use square summation over its $k$ replacements, sum the observed sites, and divide by $\sqrt k$.

The cost is $C\Lambda k/\sqrt b$ for all $j$, and $C\Lambda k b^{1/2+1/q}\eta_{\lfloor kj/4\rfloor,u}$ when $j>8b/k+4$ (put $1/q=0$, $u=6$ in the raw case). Summing the decreasing envelope with weight $\sqrt j$ gives
\[
 C\Lambda(k/\sqrt b)(b/k)^{3/2}
 + C\Lambda k b^{1/2+1/q} k^{-3/2}\Th_{1/2,u}
 \le C\Lambda b/\sqrt k.
\]
For the second sum compare $\sqrt j\,\eta_{\lfloor kj/4\rfloor,u}$ with the sum of $\sqrt s\eta_{s,u}$ over the preceding $k/8$ indices, treating $k<8$ by bounded multiplicity. Paired replacements cost at most twice the one-cell bound. The cell moment is at most $C\Lambda\sqrt k$. Taking $k=1$ gives the site dependence sum. Restricting to a prefix decreases the same upper bounds. The calculation for $X$ uses cell moment $O(1)$ and far cost $C k\eta_{\lfloor kj/4\rfloor,u}$, as in~Lemma~\ref{r:regroup}.

\emph{Mixed covariance.} We give this step separately because it removes the loss of a power at the endpoint $p=p_*(a)$. Fix $i$ and $L\in\{b,2b\}$, let $C_i=[i-L+1,i]$ and $J_0=J\cap[i-3b,i+3b]$. First
\begin{equation}
 |\E S_{J_0} S_{C_i}^2|\le Cb.                                  \label{t:thirdmixed}
\end{equation}
To see this, expand the product of three observations by telescoping their centered dyadic window projections. At scale $j=1,2,4,\ldots$ expand one factor at a time. This leaves an increment at one center $z$, of third norm at most $\delta_j$, and two centered projections with window radii at most $2j$.

Here $\sum_j j\delta_j\le C$ by~Lemma~\ref{r:windows}. If either of the other centers is more than $8j$ from $z$ the three windows split into independent groups, with at least one centered singleton. We may therefore restrict each partner interval independently to $[z-8j,z+8j]$. Each projected sum has third norm $O(\sqrt j)$ by the weighted-sum bound, since projection at each observation preserves its single-site majorant.

Thus $z$ contributes $Cj\delta_j$ at this scale. There are $O(b)$ possible centers in $J_0\cup C_i$, which gives~\eqref{t:thirdmixed}. Finite telescopes converge in $L^1$ for each triple. This proof uses only third moments.

In the clipped case the change to this near contribution, before division by $b$, is bounded by the expectation of $|S_{J_0}|S_{C_i}^2\1_{\{|S_{C_i}|>H\}}$. If $|S_{J_0}|\le |S_{C_i}|$, bound by the truncated third power of $S_{C_i}$. In the other case use the truncated third power of $S_{J_0}$. Formula~\eqref{t:tailintegral} with $m=3$ shows their sum is $O(b)$ uniformly in $H$. This is where $u>3$ is used.

For the remaining sites $h\in J\setminus J_0$, take the single-site majorant
$d_0=2\|X_0\|_u$, $d_{\pm j}=2\eta_{j,u}$, $j\ge1$, of Lemma~\ref{r:projection}.
Take $u=3$ in the raw case. For $V=b^{-1}[S_{C_i}]_H^2$ or $b^{-1}S_{C_i}^2$, Hölder's inequality and the contraction of clipping give
\[
 \|\Delta_l V\|_{u/2}\le Cb^{-1/2}\sum_{t\in C_i}d_{t-l}.
\]
Write $c_j=\sum_l d_l d_{l+j}$. It satisfies $\sum_j(1+|j|)^{1/2}c_j<\infty$ by weighted convolution. Resolving both factors into martingale differences, using $1/u+2/u\le1$, shows that the total absolute covariance with these distant sites is at most
\[
 C b^{-1/2}\sum_{t\in C_i}\sum_{h\in J\setminus J_0}c_{h-t}
 \le C b^{-1/2}(2b)\sum_{|j|\ge b} c_j\le C .
\]
The near contribution after division by $b$ also costs $C$ by~\eqref{t:thirdmixed} and the clipping estimate. Sum these two bounds over $i\in J$ and the two squares. This proves~\eqref{t:normcov}.
\end{proof}

\begin{lemma}[Probability of a small variance estimate]\label{t:denprob}
Fix $0<c<\sigma$ and put $h=b/n$. Under Theorem~\ref{t:high} or~\ref{t:balanced}, $\Prob(\widehat V<c^2)\le C_c Q_n$, with $Q_n$ as in~\eqref{t:defQ}.
\end{lemma}
\begin{proof}
First suppose $3\le p<6$. Take $u=\min(p,4)$ and $r=u/2$. Apply Lemma~\ref{w:separated} on $[1,n]$ at order $u$. Its separated and overlapping terms give two different moment estimates,
\[
 \Bigl\|\frac1n\sum_{i=1}^n F_i\Bigr\|_u\le C\sqrt h,\qquad
 \Bigl\|\frac1n\sum_{i=1}^n N_i\Bigr\|_r\le C n^{1/r-1}.
\]
The end and demeaning error in~\eqref{t:row} has $L^r$ norm at most $Ch$ by Lemma~\ref{t:edge}. Since $v_b\to\sigma^2$, Markov's inequality at the indicated orders bounds the probability by $C_c(h^{u/2}+n^{1-r}+h^r)$. This gives the second line of~\eqref{t:defQ}, including $u=3$ and $u=4$.

For $p\ge6$ write $r=p/2$. Group the centered untruncated summands into consecutive blocks of $b$ original sites,
\[
 H_j=b^{-1}\sum_{(j-1)b<i\le jb}(U_i-v_b),\qquad M=\lfloor n/b\rfloor .
\]
Each $H_j$ has bounded $L^r$ norm. Regard the $b$ innovations in each block as a single innovation. For two blocks at distance $l\ge8$, the change of a window sum after replacing the innovation block, in $L^p$, is at most $C b\sqrt b\,\eta_{\lfloor bl/4\rfloor,p}$.

This follows by the square-sum block replacement bound on each observation in that window. Its original and resampled sums have $L^p$ norm at most $C\sqrt b$. Factoring the difference of the squares and dividing by $b$ shows that the $L^r$ change of $H_j$ is at most $C b\eta_{\lfloor bl/4\rfloor,p}$. A nearer block costs $O(1)$. The weighted sum of the decreasing envelope is bounded, because
\[
 b\sum_{l\ge8}\sqrt l\,\eta_{\lfloor bl/4\rfloor,p}
 \le C b^{-1/2}\Th_{1/2,p}.
\]
This is the interval-summing estimate in the proof of Lemma~\ref{t:score} with cell length $b$. Thus the stationary block row has a uniformly bounded $\Th_{1/2,r}$. The ordinary Fuk--Nagaev bound of Lemma~\ref{r:fninput}, now applied at a threshold proportional to $M$, yields
\[
 \Prob\Bigl(\Bigl|\sum_{j=1}^M H_j\Bigr|>\delta M\Bigr)
 \le C_\delta\{M^{1-r}+e^{-c_\delta M}\}.
\]
The incomplete block divided by $n$ and the corrections in Lemma~\ref{t:edge} each have $L^r$ norm $O(h)$. Choose the fixed $\delta>0$ small compared with $\sigma^2-c^2$. The last bound and Markov's inequality on these corrections give $C_c h^{r-1}$.
\end{proof}

\subsection{Gaussian and alternating examples}
\begin{lemma}[Independent Gaussian observations]\label{t:iidcheck}
Let the observations be independent standard normals, $b\to\infty$, $b=o(n)$.
In each row, $Q=\widehat V_A$, $h=b/n$ and $\mu,\nu$ are defined by
$\E Q=1-\mu h+o(h)$, $\Var Q=\nu h+o(h)$. For any floor
$0<d_n\le c_1<1$ eventually, the last column gives the coefficient of
$\phi(x)h$ in $F_n(x)-\Phi(x)$ at each fixed $x$, with remainder $o(h)$.
\begin{center}
\begin{tabular}{@{}lccc@{}}
\toprule
Window & $\mu$ & $\nu$ & Coefficient\\ \midrule
Rectangle                 & $2$ & $4$    & $-x(x^2+3)/2$\\
Two complete scales       & $6$ & $16/3$ & $-x(11+2x^2)/3$\\
Single complete Bartlett  & $2$ & $4/3$  & $-x(7+x^2)/6$\\
Single all-pairs Bartlett & $1$ & $4/3$  & $-x(4+x^2)/6$\\
\bottomrule
\end{tabular}
\end{center}
\end{lemma}
\begin{proof}
Put $v=\mathbf1/\sqrt n$. The numerator is independent of the demeaned
observations. Lemma~\ref{r:gaussianform} gives the coefficient
$-x\{\mu+(1+x^2)\nu/4\}/2$ once the two traces are known.
For every matrix in the table,
\[
 \E Q=n^{-1}(\tr A-v^\mathsf TAv),\qquad
 \frac{n^2}2\Var Q=\tr(A^2)-2\|Av\|_2^2+(v^\mathsf TAv)^2.
\]
In the second formula demeaning costs $O(b^2)$ since $\|A\|_{\rm op}\le Cb$.
If $w_j$ are the interior lag weights, missing pairs and endpoint
weights cost another $O(b^2)$ in $\tr(A^2)=n\sum_j w_j^2+O(b^2)$.
For rectangular, two-scale and Bartlett weights, respectively,
\[
 \sum_j w_j^2=2b+1,\qquad
 2b+1+2b^{-2}\sum_{j=1}^{b-1}j^2=\frac{8b}{3}+\frac1{3b},\qquad
 1+2\sum_{j=1}^{b-1}(1-j/b)^2=\frac{2b}{3}+\frac1{3b}.
\]
This proves the variance column. For the rectangle $\tr A=n$ and
$v^\mathsf TAv=2b+1-b(b+1)/n$. For the all-pairs Bartlett window
$\tr A=n$ and $v^\mathsf TAv=b-(b^2-1)/(3n)$.
For a complete length-$L$ window the variance of its demeaned sum is
$L(1-L/n)$, so $\E\widehat B_L=(1-(L-1)/n)(1-L/n)$.
Taking $L=b$ and then $2\E\widehat B_{2b}-\E\widehat B_b$ gives the
other two means.
\end{proof}

\begin{lemma}[Population biases for alternating coefficients]\label{t:alternating}
For $U^{(s)}$ in \eqref{m:altmodel}, $s>1$, put $c_s=\sum_{j\ge1}j^{-s}$.
There is a constant $\kappa_s>0$ such that, as $r,b\to\infty$,
\begin{align*}
 B_r&=(-1)^{r+1}c_s r^{-s}(1+o(1)),\\
 \Delta_{{\rm T},b}&=\frac{(-1)^{b+1}c_s}{2b^{s+1}}
       \bigl(1-(-1)^b2^{-s}+o(1)\bigr),\\
 \Delta_{{\rm B},b}&=-\kappa_s/b+O(b^{-s-1}).
\end{align*}
The smallest eigenvalue of each sample covariance matrix is at least $1/4$.
\end{lemma}
\begin{proof}
Let $\rho_s$ be the probability measure on $(0,1)$ with density
$(-\log t)^{s-1}/\Gamma(s)$. Integration gives
$\int t^j\,d\rho_s(t)=(j+1)^{-s}$. Hence the transfer function on $|z|=1$ is
\[
 A_s(z)=\sum_{j\ge0}\frac{(-z)^j}{(j+1)^s}
       =\int_0^1\frac{d\rho_s(t)}{1+tz}.
\]
The series is absolutely summable. Since $\Re\bigl(1/(1+tz)\bigr)\ge1/2$ on the
unit circle, $|A_s(z)|\ge1/2$. Parseval's identity applied to a finite
linear combination of the $U_t^{(s)}$ gives the eigenvalue bound.

The covariance is $(-1)^h g_h$ at nonnegative lag $h$, where
$g_h=\sum_{j\ge0}(1+j)^{-s}(1+j+h)^{-s}\sim c_s h^{-s}$ by dominated convergence. The identity
\[
 g_h=\int_0^1 t^h\,d\nu(t),\qquad
 d\nu(t)=\sum_{j\ge0}\frac{t^j}{(1+j)^s}\,d\rho_s(t)
\]
follows by integrating each monomial. Sum the alternating tail and then the $b$ successive tails. Absolute summability of $g_h$ justifies the exchanges, and gives
\[
 B_r=2(-1)^{r+1}\int_0^1\frac{t^{r+1}}{1+t}\,d\nu(t),\qquad
 \Delta_{{\rm T},b}=\frac{2(-1)^{b+1}}{b}
          \int_0^1\frac{t^{b+1}(1-(-t)^b)}{(1+t)^2}\,d\nu(t).
\]
For continuous $f$ on $[0,1]$, $\int t^h f(t)\,d\nu(t)/g_h\to f(1)$ because the mass on $t\le1-\delta$ is exponentially small relative to $g_h$, and $f$ varies arbitrarily little sufficiently close to one. Apply this to $(1+t)^{-1}$ and $(1+t)^{-2}$ to obtain the two constants. The factor $1-(-1)^b2^{-s}$ is bounded away from zero for both parities of $b$.

For a single Bartlett window sum $B_0,\ldots,B_{b-1}$ instead. This gives
\[
 b\Delta_{{\rm B},b}
 =-2\int_0^1\frac{t\{1-(-t)^b\}}{(1+t)^2}\,d\nu(t)
 =-\kappa_s+O(g_{b+1}),\qquad
 \kappa_s=2\int_0^1\frac{t}{(1+t)^2}\,d\nu(t)>0.
\]
Since $g_{b+1}=O(b^{-s})$, division by $b$ proves the Bartlett expansion.
\end{proof}

\begin{lemma}[A Gaussian comparison for lag windows]\label{t:singlebartlett}
Let $(X_t)$ be centered stationary Gaussian with $\sum_h|\gamma_h|<\infty$,
$\sigma^2>0$ and $\inf_n\lambda_{\min}(\Gamma_n)>0$, where
$\Gamma_n=(\gamma_{i-j})_{1\le i,j\le n}$. Let $Q$ be the rectangular or
two-scale estimate, the complete Bartlett window $\widehat B_b$, or the
Bartlett sum over all pairs. Write $v$ for the population lag-window
variance, $\tau_n^2=n^{-1}\Var S_n$ and $F$ for the cdf of
$S_n/\sqrt{n(Q\vee d^2)}$, with $0<d<\sigma$ fixed.
If $b\to\infty$ and $b=o(n)$, then for every fixed $0\le p<\infty$,
\begin{equation}
 \sup_x(1+|x|)^p
 \biggl|F(x)-\Phi\biggl(\frac{x\sqrt v}{\tau_n}\biggr)\biggr|
 \le C_{p,d}\,\frac bn .                                            \label{t:windowgaussian}
\end{equation}
At $x=1$ the first correction from the variance of $Q$ has a definite sign,
\begin{equation}
 F(1)=\Phi\biggl(\frac{\sqrt{\E Q}}{\tau_n}\biggr)
       -\frac{\phi(1)}{4\sigma^4}\Var Q+o(b/n).                     \label{t:windowatone}
\end{equation}
The remainder in \eqref{t:windowatone} is for each fixed covariance law.
Replacing $\tau_n$ by $\sigma$ in \eqref{t:windowgaussian} adds at most
$C_{p,d}|\Delta_{{\rm B},n}|$. Both assertions at $p=0$ also hold with
denominator $\sqrt Q$ on $Q>0$ and any positive denominator otherwise.
\end{lemma}
\begin{proof}
Put $e=n^{-1/2}\boldsymbol1$ and $W=C_n X$, so $C_n=I_n-ee^{\mathsf T}$.
The denominator depends only on $W$. Write the Gaussian regression of the
numerator on $W$ as $e^{\mathsf T}X=m+sZ$, where $m=\E(e^{\mathsf T}X\mid W)$
and $Z$ is standard normal independent of $W$. The conditional variance
$s^2=\min_{u\perp e}(e-u)^{\mathsf T}\Gamma_n(e-u)$ is bounded away from
zero, and $s^2+\E m^2=\tau_n^2\le\sum_h|\gamma_h|$.

Write $\mu_Q=\E Q$, $h=b/n$ and $U=Q\vee d^2$. Lemma~\ref{r:gaussone}
gives $|\mu_Q-v|=O(h)$, $\E(Q-\mu_Q)^4=O(h^2)$ and a representation
$Q=G^{\mathsf T}KG$ with $G$ standard Gaussian and $\|K\|_{\rm op}\le Ch$.
We expand the conditional cdf in the variance argument,
\[
 f_x(u,m)=\Phi\biggl(\frac{x\sqrt u-m}{s}\biggr),\qquad
 F(x)=\E f_x(U,m),\qquad
 \E f_x(\mu_Q,m)=\Phi\biggl(\frac{x\sqrt{\mu_Q}}{\tau_n}\biggr).
\]
The last equality keeps the exact variance of the numerator. The linear
term in the expansion needs some care since $m$ and $Q$ use the same
observations. If $\E m^2>0$, write $Y=m/(\E m^2)^{1/2}=a^{\mathsf T}G$
with $\|a\|_2=1$. Conditioning the quadratic form on this one coordinate gives
\begin{equation}
 \E[Q-\mu_Q\mid Y]=(a^{\mathsf T}Ka)(Y^2-1),\qquad
 |a^{\mathsf T}Ka|\le Ch .                                         \label{t:windowcoordinate}
\end{equation}
Indeed $G-aY$ is independent of $Y$. When $m=0$ the centered linear
term has expectation zero.

For $u\ge d^2$, the first two $u$-derivatives of $f_x$ satisfy
\[
 (1+|x|)^p\,|\partial_u^j f_x(u,m)|
       \le C_{p,d}(1+|m|)^{p+2},\qquad j=1,2.
\]
To see this, put $y=(x\sqrt u-m)/s$ and use $d|x|\le s|y|+|m|$ in
the derivatives of the normal density. Since $\mu_Q\to\sigma^2>d^2$,
$|U-\mu_Q|\le|Q-\mu_Q|$ and $0\le U-Q\le C(Q-\mu_Q)^2$ for all large
$n$. In the Taylor expansion at $\mu_Q$, \eqref{t:windowcoordinate}
bounds the centered linear term by $Ch(1+|x|)^{-p}$. The change due
to the floor and the quadratic remainder satisfy the same bound by
Cauchy--Schwarz and the fourth-moment estimate. Changing $\mu_Q$ to $v$
in the normal cdf costs another $Ch(1+|x|)^{-p}$. This proves
\eqref{t:windowgaussian}.

For the expansion at one we also use $m\to0$ in $L^2$. The covariance
row sums give
\[
 (\Gamma_n e-\sigma^2e)_i=-\frac{B_{i-1}+B_{n-i}}{2\sqrt n},\qquad
 \sigma^2-\tau_n^2=\frac1n\sum_{r=0}^{n-1}B_r=\Delta_{{\rm B},n}.
\]
Since $B_r\to0$, its squared Ces\`aro mean tends to zero. Hence
$\|\Gamma_n e-\sigma^2e\|_2=o(1)$ and
$\E m^2\le C\|C_n\Gamma_n e\|_2^2=o(1)$, by the lower eigenvalue bound on
$e^\perp$. In particular $s\to\sigma$. The second identity gives the
stated cost of replacing $\tau_n$ by $\sigma$.

At $x=1$ the first three $u$-derivatives are bounded on $u\ge d^2$,
uniformly in $m$. In \eqref{t:windowcoordinate} we may subtract the
constant $\partial_u f_1(\mu_Q,0)$ from $\partial_u f_1(\mu_Q,m)$
since $\E(Y^2-1)=0$. Their difference tends to zero in $L^2$, so the
centered linear term is $o(h)$. In the first two Taylor terms the floor
now costs $O(h^2)$, since on $Q<d^2$ we have $|Q-\mu_Q|\ge c>0$.
The cubic remainder is $O(\E|Q-\mu_Q|^3)=O(h^{3/2})$. Finally
\[
 \partial_u^2f_1(\mu_Q,m)\ \longrightarrow\
 -\frac{\phi(1)}{2\sigma^4}\quad\text{in }L^2 .
\]
Multiplying by $(Q-\mu_Q)^2/2$ and using its $L^2$ bound $O(h)$ gives
\eqref{t:windowatone}. Removing the floor changes either cdf in the
uniform norm by at most $\Prob(Q<d^2)=O(h^2)$.
\end{proof}

\begin{lemma}[A lower bound at one for Gaussian lag windows]\label{t:harmoniclower}
Under the assumptions of Lemma~\ref{t:singlebartlett}, suppose the
population lag-window variance satisfies $(v-\tau_n^2)_+=o(b/n)$.
For each of its four windows and every fixed finite $p\ge0$,
\begin{equation}
 \Phi(1)-F(1)\ \asymp\ D_p(F,\Phi)\
        \asymp\ (\tau_n^2-v)_++b/n.                                \label{t:positivewindow}
\end{equation}
The conclusion also holds along any subsequence satisfying the hypothesis.
In particular, if $\Delta_b=\sigma^2-v\ge0$ and
$|\Delta_{{\rm B},n}|=o(\Delta_b+b/n)$, the last expression has order
$\Delta_b+b/n$.
The uniform orders hold without the floor as in Lemma~\ref{t:singlebartlett}.
\end{lemma}
\begin{proof}
The upper bound follows from \eqref{t:windowgaussian} by comparing the
two Gaussian scales. For the lower bound we keep the sign of the change
in $\E Q$ on subtracting the sample mean. With the window matrix $A_b$
of Lemma~\ref{r:gaussone}, expansion of $C_n=I_n-ee^{\mathsf T}$ gives
\[
 \E Q-\frac{\tr(A_b\Gamma_n)}n
 =\frac{-2e^{\mathsf T}A_b\Gamma_n e+(e^{\mathsf T}A_b e)\tau_n^2}{n}
 =-\frac{\sigma^2}{n}e^{\mathsf T}A_b e+o(b/n).
\]
Here $\|\Gamma_n e-\sigma^2e\|_2=o(1)$, $\|A_b\|_{\rm op}=O(b)$ and
$\tau_n^2\to\sigma^2$. For a complete Bartlett window,
$e^{\mathsf T}A_be=b(n-b+1)/n\sim b$, and the expectation before
demeaning is $(n-b+1)v/n$. For the Bartlett sum over all pairs,
$e^{\mathsf T}A_be=b+O(b^2/n)$, and for the rectangle it is
$2b+1+O(b^2/n)$. In these last two cases the expectation before demeaning
differs from $v$ by at most $n^{-1}\sum_{|j|\le b}|j|\,|\gamma_j|
=o(b/n)$ by absolute summability. Thus
\[
 \E Q=v-(c\sigma^2+o(1))\,b/n.
\]
Here $c=2$ for the complete Bartlett window, $c=1$ for the all-pairs
Bartlett window and $c=2$ for the rectangle. Taking twice the complete-window
expansion at $2b$ and subtracting the one at $b$ gives $c=6$ for two scales.
Since $(v-\tau_n^2)_+=o(b/n)$ and $\phi(1)>0$, we obtain
$\Phi(1)-\Phi(\sqrt{\E Q}/\tau_n)\gtrsim(\tau_n^2-v)_++b/n$.
The variance term in \eqref{t:windowatone} has the same sign as this
deficit. This proves \eqref{t:positivewindow}. For the particular case,
use $\tau_n^2-v=\Delta_b-\Delta_{{\rm B},n}$. Whenever this is negative,
$0\le\Delta_b\le|\Delta_{{\rm B},n}|=o(\Delta_b+b/n)$, whence
$|\Delta_{{\rm B},n}|=o(b/n)$ on those indices.
\end{proof}

\begin{lemma}[A common-bandwidth lower bound]\label{c:lower}
Let $F_n$ denote the two-scale cdf with $d_n^2=n^{-1}$. Fix $1/2\le\nu<1$ and finite $p\ge3$. There is a class $\mathcal G_\nu$ of stationary causal Gaussian processes with uniformly bounded $\Th_{\nu,p}$ and $1\le\sigma\le2$ such that, for every common deterministic $b=b_n\to\infty$, $b=o(n)$, and all large $n$,
\[
 \sup_{X\in\mathcal G_\nu}|F_n(1)-\Phi(1)|\ge c_\nu\big(b/n+b^{-\nu}\big).
\]
\end{lemma}
\begin{proof}
Use the independent Gaussian law and the first family of moving
averages in the proof of Lemma~\ref{r:midlower}, taking $a=\nu$ there.
The dependence norms are uniformly bounded, $1\le\sigma\le2$, and all
covariances are nonnegative. For each law $\tau_n^2=\Var S_n/n$
and the two-scale population variance $v_b$ lie in $[1,4]$, since
the lag weights lie in $[0,1]$ and $\gamma_0\ge1$. Thus
Lemma~\ref{r:gaussone} applies to the floor $d_n^2=n^{-1}$ and gives
\begin{equation}
 F_n(1)=\Phi(\sqrt{v_b}/\tau_n)+O(b/n)                              \label{c:compare}
\end{equation}
uniformly over this class.

At the bandwidth under test choose $m=b$ in that family. Its covariance
is $\gamma_h=\lambda+(2b-h)\lambda^2$ for $1\le h\le2b$ and zero beyond,
where $\lambda=\tfrac14 b^{-1-\nu}$. Identity \eqref{m:bias} gives
\[
 \Delta_b=\frac2b\sum_{j=1}^b j\,\gamma_{b+j}
       =(b+1)\lambda+\frac{b^2-1}{3}\lambda^2\asymp b^{-\nu}.
\]
By \eqref{r:wide-ma-bias}, $|\tau_n^2-\sigma^2|=O(b^{1-\nu}/n)$. Expanding \eqref{c:compare} at $\sigma^2$ gives $F_n(1)-\Phi(1)=-\phi(1)\Delta_b/(2\sigma^2)+O(b^{-2\nu}+b/n)$. If $b/n\le\delta b^{-\nu}$, a sufficiently small fixed $\delta$ gives the required lower bound. Otherwise use the independent member and Lemma~\ref{t:iidcheck}. The supremum over this fixed class permits the choice $m=b_n$ at each $n$.
\end{proof}

\begin{lemma}[Prescribing the Bartlett bias]\label{t:prescribebias}
Let $H(0)=0$ and $H(j+1)-H(j)\to0$. Suppose a positive decreasing
summable sequence $(w_j)_{j\ge1}$ satisfies
\[
 |H(j+1)-2H(j)+H(j-1)|\le Cw_j,\qquad j\ge1 .
\]
For each sufficiently small $\lambda>0$ there is a centered stationary
causal Gaussian linear process with $\inf_n\lambda_{\min}(\Gamma_n)>0$,
$\eta_{j,r}\le C_r w_j$ at every finite moment order $r\ge1$, and
\[
 B_j=\lambda\{H(j+1)-H(j)\},\qquad
 \sigma^2-\frac1m\Var S_m=\frac{\lambda H(m)}m,\qquad m\ge1 .
\]
\end{lemma}
\begin{proof}
Prescribe the covariances at positive lags by
$g_j=\lambda\{2H(j)-H(j-1)-H(j+1)\}/2$. Their tails telescope to the
desired $B_j$. It remains to realize these covariances while controlling
the effect of replacing an innovation. For
$X_t=\varepsilon_t+\sum_{j\ge1}c_j\varepsilon_{t-j}$, with independent
standard Gaussian innovations, the required equations are
\[
 c_h=g_h-\sum_{j\ge1}c_jc_{j+h},\qquad h\ge1.
\]
Write $\|c\|_w=\sup_{j\ge1}|c_j|/w_j$ and $W=\sum_j w_j$. Since
$w_{j+h}\le w_h$, the sequence with entries $\sum_{j\ge1}u_jv_{j+h}$
has norm at most $W\|u\|_w\|v\|_w$. On the ball of radius
$2\|g\|_w$, the right side of the equations is therefore a contraction
with Lipschitz constant at most $4W\|g\|_w$, and maps the ball into
itself when $\lambda$ is small. Its fixed point satisfies
$\sum_{j\ge1}|c_j|\le 2W\|g\|_w<1/2$. Consequently the transfer function
$1+\sum_{j\ge1}c_j e^{ij\theta}$ has modulus at least $1/2$.
Parseval's identity gives $\lambda_{\min}(\Gamma_n)\ge1/4$ and
$\sigma^2\ge1/4$. Replacing the innovation $j$ lags back costs
$|c_j|\|\varepsilon_0-\varepsilon'_0\|_r$ in $L^r$, which gives the
claimed envelope. Finally $m\sigma^2-\Var S_m=\sum_{j=0}^{m-1}B_j
=\lambda H(m)$ by counting pairs of observations.
\end{proof}

Two simple choices illustrate the construction. Set
$H(m)=\sum_{r=0}^{m-1}u_r$. With $u_r=(1+r)^{-1}$ the two Bartlett
biases are asymptotic to $\lambda(\log b)/b$ and $\lambda(\log2)/b$.
With $u_r=(-1)^r f_r$, $f_r=(1+r)^{-3}$, let
$T_m=\sum_{j\ge0}(-1)^jf_{m+j}$. The decreasing differences give
$|2T_m-f_m|\le f_m-f_{m+1}$. Thus $H(2b)-H(b)=(-1)^bT_b-T_{2b}$
has magnitude of order $b^{-3}$ for either parity and $H(b)\to T_0>0$.
Lemmas~\ref{t:singlebartlett} and~\ref{t:harmoniclower} therefore give
the same three bandwidth orders as in Section~\ref{m:twowindows}.

\begin{lemma}[Comparison of biases on dyadic intervals]\label{t:dyadiccomparison}
Let $B_r$, $\Delta_{{\rm B},b}$ and $\Delta_{{\rm T},b}$ be the covariance
tail and the two Bartlett biases in \eqref{m:bias} and
\eqref{m:twobiassums}. If, for all large $b$,
\[
 \frac1b\sum_{r=b}^{2b-1}|B_r|\le K|B_b|,
\]
then $|\Delta_{{\rm T},b}|\le K|B_b|$. In particular,
\eqref{m:dyadictails} suffices. If \eqref{m:dyadictails} holds and the
$B_r$ eventually have one sign, then also
$|\Delta_{{\rm T},b}|\le C|\Delta_{{\rm B},b}|$ for all large $b$.
For arbitrary signs the latter comparison is equivalent, up to a change
of constant, to $|\Delta_{{\rm B},2b}|\le C'|\Delta_{{\rm B},b}|$ for
all large $b$.
\end{lemma}
\begin{proof}
The first assertion follows by taking absolute values in \eqref{m:bias}.
For the second, reverse signs if necessary so that $B_j\ge0$ for
$j\ge j_0$. Then $A_b=\sum_{r=0}^{b-1}B_r$ is eventually nondecreasing.
If $A_b\le0$ for all large $b$, then
$0\le A_{2b}-A_b\le|A_b|$, which gives the claim after division by $b$.

In the other case $A_b\ge c>0$ eventually. For
$\lceil b/2\rceil\le j<b$, condition~\eqref{m:dyadictails} at $j$
gives $B_b\le K B_j$. The same condition at $b$ gives
\[
 0\le A_{2b}-A_b\le K bB_b
 \le 3K^2\sum_{j=\lceil b/2\rceil}^{b-1}B_j
 \le 3K^2(A_b-A_{j_0})\le C A_b
\]
for all sufficiently large $b$. This proves the comparison even if the
first few tails have the opposite sign. Finally, \eqref{m:bartlettdoubling}
gives
\[
 |\Delta_{{\rm T},b}|\le2|\Delta_{{\rm B},2b}|+|\Delta_{{\rm B},b}|,
 \qquad 2|\Delta_{{\rm B},2b}|\le|\Delta_{{\rm T},b}|+|\Delta_{{\rm B},b}|.
\]
These two inequalities prove the equivalence.
\end{proof}

\section{A maximal inequality with deterministic weights}\label{causapp}

We prove the maximal estimate of Section~\ref{res:maximal}, its
consequence for polynomial lag tails and the corresponding lower bound.
We keep the scales $A_q(u)$ and $B_2(u)$ defined there.

\begin{proof}[Proof of Lemma~\ref{causmax}]
We first record how to add bounds of this type. If
\(\Prob(|V|>z)\le C(A/z)^q+C e^{-cz^2/B^2}\), integration over an event
\(E\) of probability \(s>0\) gives
\begin{equation}
 \E(|V|\mathbf1_E)\le C_q s
       \bigl(A s^{-1/q}+B\sqrt{\log(e/s)}\bigr).                  \label{eventint}
\end{equation}
Indeed, integrate the smaller of \(s\) and each of the two tail bounds.
The splitting points are of orders \(A s^{-1/q}\) and
\(B\sqrt{\log(e/s)}\). Conversely, apply \eqref{eventint} to
\(E=\{|V|\ge z\}\). One of its two terms must be at least \(zs/2\),
which gives the original tail bound with changed constants.
Consequently the scales of a sum can be added even for dependent variables.

Let \(H_{i,k}\) be the increment of \(\E(X_i\mid
\varepsilon_{i-k},\ldots,\varepsilon_i)\) over the preceding, shorter
window, starting with the centered projection at \(k=0\). Then
\(\|H_{i,k}\|_r\le\delta_{k,r}\), \(r=2,q\). For fixed \(k\) these
are martingale differences when the indices are read backwards. The sum
\(Z_J=\sum_{i\in J}u_iH_{i,k}\) has variance at most
\(\delta_{k,2}^2\|u_J\|_2^2\) by orthogonality and \(q\)-norm at most
\(C_q\delta_{k,q}\|u_J\|_2\) by the martingale moment inequality.
On alternate \(J\)'s the innovations are disjoint. The inequality for
independent sums of Fuk and Nagaev~\cite{fuknagaev}, in the form of~\cite[(A.6)]{jirak},
therefore bounds the terminal sum over \(i\) with scales
\[
 \delta_{k,q}\biggl(\sum_{J\in\mathcal I_k}\|u_J\|_2^q\biggr)^{1/q},
 \qquad \delta_{k,2}\|u\|_2 .
\]
For the maximum of the reverse partial sums, let \(E\) be the event of
first crossing level \(z\) in absolute value by the terminal time. Optional
sampling for the absolute value of the martingale gives
\(z\Prob(E)\le\E(|\sum_i u_i H_{i,k}|\mathbf1_E)\).
Equation \eqref{eventint} gives the same two scales for the reverse maximum.
Each forward partial sum is a difference of two reverse partial sums. Summing
over \(k\) by \eqref{eventint} proves the assertion. The series converges
in \(L^1\) since the sum of its scales is finite, and the window projections
converge in \(L^q\). Finally
\(\sum_{J}\|u_J\|_2^q\le\|u\|_2^q\) and
\(\sum_J\|u_J\|_2^q\le(k+1)^{q/2-1}\|u\|_q^q\).
\end{proof}

\begin{proof}[Proof of Corollary~\ref{lagtail}]
Put \(w_k=\min\{(k+1)^{\beta_q},m^{\beta_q}\}\). Summation by parts
gives \(\sum_k w_k\delta_{k,q}=\Delta_{0,q}+
\sum_{k\ge1}(w_k-w_{k-1})\Delta_{k,q}\). Only \(k<m\) contribute to
the second sum. Its bound is \(C D_{q,\alpha}\sum_{1\le k<m}
k^{\beta_q-\alpha-1}\), which gives the three cases.
\end{proof}

\begin{proof}[Proof of Proposition~\ref{caus:sharpmax}]
Fix \(u\ge1\). With independent standard normals form
\(G_i=N^{-1/2}\sum_{j=0}^{N-1}\varepsilon_{i-j}\) and set
\(X_i=(G_i-u)_+-\E(G_i-u)_+\). Write \(\pi_u=\Prob(Z>u)\) for
\(Z\sim N(0,1)\). Rotate one innovation to an independent copy through
angle \(\pi/2\).
The derivative along the rotation is a standard normal independent of the
rotated \(G_i\), multiplied by \(N^{-1/2}\mathbf1_{\{G_i>u\}}\).
Integration gives \(\delta_{j,r}\le C_r N^{-1/2}\pi_u^{1/r}\) for
\(0\le j<N\), and zero otherwise. Hence \(D_{q,\alpha}\le
C N^{1/2+\alpha}\pi_u^{1/q}\), \(\Delta_{0,2}\le C\sqrt{N\pi_u}\).
The average \(\bar G\) is normal with variance \(2/3+1/(3N^2)\).
Since \(\E(Z-u)_+\le\pi_u/u\), convexity gives
\[
 \Prob\bigl(S_N\ge N/(2u)\bigr)
   \ge\Prob(\bar G\ge u+1/u)
   \ge \Prob\bigl(Z\ge\sqrt{3/2}\,(u+1/u)\bigr)=b(u)>0 .
\]
The Gaussian term of the hypothesized bound is at most
\(C\exp(-c'/(u^2\pi_u))\), smaller than \(b(u)/2\) for some sufficiently
large fixed \(u\). The polynomial term must then be bounded below by
\(b(u)/2\). Substitution of \(D_{q,\alpha}\) yields the assertion.
\end{proof}

For the moving-square argument one may keep the actual coefficients of
the block sequence in Lemma~\ref{causconc}. With \(\delta'_{k,q}\) as
there, \(N=\lfloor n/b\rfloor\), put
\[
 A_b=\sum_{k\ge0}\delta'_{k,q}\min\{N,k+1\}^{1/2-1/q},
 \qquad B_b'=\sum_{k\ge0}\delta'_{k,2}.
\]
For complete blocks the right side of \eqref{causyoung} is then
\(C b^{q-1}n^{1-3q/4} A_b^q+C\exp(-c\sqrt n/(b(B_b')^2))\).
The end-window and demeaning errors still satisfy Lemma~\ref{causconc}.
The estimate \eqref{causold} can be used whenever it gives a smaller bound.

Even for Gaussian white noise, replacing the most recent innovation block
in \(G_1\) has an \(L^2\) effect bounded below. In fact, write
\(A_i=\sum_{h=i-2b+1}^{i-b}X_h\) for \(1\le i\le b\). Replacing
\(X_1,\ldots,X_b\) by independent copies changes \(G_1\) by
\[
  \frac{2}{b^2}\sum_{i=1}^b A_i\sum_{j=1}^i(X_j-X_j')
     =\sum_{h\le0,\,j\ge1}c_{hj}X_h(X_j-X_j').
\]
For \(-\lfloor b/2\rfloor\le h\le-\lceil b/4\rceil\) and
\(1\le j\le\lfloor b/4\rfloor\), at least \(b/4\) indices \(i\)
contribute, for \(b\ge16\). The corresponding products are orthogonal,
so their squared norm is \(2\sum c_{hj}^2\ge c>0\).
Thus the first coefficient alone can contribute order \(N^{1/q}\)
to the polynomial scale for \(N\) blocks. The improvement in
\eqref{causold} comes from bounding the individual linear sums inside a
square before applying a deviation inequality to the blocks.

\section{An exact calculation for the Gini kernel}\label{u:rankcheck}

Even for independent observations, estimating the projection can change the variance estimate by order $n^{-1/2}$. The following example permits both the numerator and the denominator to be calculated from two counts.

\begin{lemma}[Exact Gini numerator and score error]\label{u:ginisharp}
Let $X_i$ be independent, uniform on $\{-1,0,1\}$, and $h(x,y)=|x-y|$. With $H_n$ from \eqref{u:ident},
\[
 \E H_n=0,\qquad \E H_n^2=\frac{20n}{81(n-1)} .
\]
For either window, if $b\to\infty$ and $b=o(n)$, then
\[
 \sqrt n\,\{\widehat V_A(\widehat g)-\widehat V_A(g)\}
       \ \Longrightarrow\ N(0,32/6561).
\]
\end{lemma}
\begin{proof}
Put $B_i=(\mathbf1_{\{X_i\ge0\}}-2/3,\,\mathbf1_{\{X_i=1\}}-1/3)^\top$,
$\beta=(-1/3,1/3)^\top$ and $S=\sum_i B_i$. The distance $|x-y|$ counts the two thresholds crossed between $x$ and $y$. For an indicator $u$, the distance between its two values is $u(x)+u(y)-2u(x)u(y)$. Centering the contributions of the two thresholds gives
\[
 \theta=8/9,\qquad g_i=\beta^\top B_i,\qquad
 r_{ij}=-2 B_i^\top B_j,\qquad
 \Sigma=\E B_iB_i^\top=\frac19\begin{pmatrix}2&1\\1&2\end{pmatrix}.
\]
Since $\Sigma$ is positive definite, the canonical kernel has rank two on the support. Distinct unordered pairs give uncorrelated canonical terms, including pairs sharing one index, by conditioning on the shared observation. Hence $\E r_{12}^2=4\operatorname{tr}(\Sigma^2)=40/81$ and the stated formula for $\E H_n^2$ follows.

For the denominator, the identity $\|B_i\|^2=4/9+g_i$ gives
\[
 z_i=-\frac{2}{n-2}(B_i^\top S-\|B_i\|^2),\qquad
 \widehat g_i=(B_i-\bar B)^\top\beta_n,\qquad
 \beta_n=\frac{n\beta-2S}{n-2}.
\]
Let $B$ be the matrix with rows $B_i^\top$ and $M_n=n^{-1}B^\top C_n A C_n B$. Then exactly
\[
 \widehat V_A(\widehat g)=\beta_n^\top M_n\beta_n,\qquad
 \widehat V_A(g)=\beta^\top M_n\beta.
\]
We verify $M_n\to\Sigma$ in probability. Before demeaning, the expected matrix is $(\operatorname{tr}A/n)\Sigma$. Here $\operatorname{tr} A=n$ for the rectangle and $\operatorname{tr} A=n-3b+1$ for two scales when $2b\le n$. The variance of each entry is $O(n^{-2}\sum_{ij}A_{ij}^2)=O(b/n)$ by independence and bounded fourth moments. Demeaning costs $O_{L^1}(b/n)$, since $\|\bar B\|_{L^2}=O(n^{-1/2})$ and the row sums of $A$ are $O(b)$.

Finally $S/\sqrt n\Rightarrow Z\sim N(0,\Sigma)$, so $\sqrt n(\beta_n-\beta)\Rightarrow-2Z$. Expanding the preceding quadratic forms gives the limit $-4\beta^\top\Sigma Z$, whose variance is $16\beta^\top\Sigma^3\beta=32/6561$. The canonical term has the simultaneous limit
\[
 H_n=-\frac{\|S\|^2-\sum_i\|B_i\|^2}{n-1}
       \ \Longrightarrow\ \operatorname{tr}\Sigma-\|Z\|^2 .
\]
Thus the $n^{-1/2}$ errors in the normalized numerator and in the estimated variance can both occur for a nonproduct kernel.
\end{proof}

\section{Averaging the lag terms}\label{lag:proof}
We prove Theorems~\ref{m:main} and~\ref{mainweighted} and Corollary~\ref{lag:third}
under the two alternatives of \eqref{m:conditions}. The first averages
both the numerator and the local products. For the second, the half-power
envelope already controls the numerator. In Section~\ref{m:split} a product at radius $j$
was assigned to a single site. Its $L^{3/2}$ norm then contained the
factor $\sqrt{\min(j,b)}$. Here we distribute the same products over
an interval of length $j$, using the block averaging in Jirak's
Fuk--Nagaev argument~\cite[proof following (4.30)]{jems}.
Their sum is unchanged, and the sums of both factors can be estimated
before applying H\"older's inequality.

\subsection{Two estimates for averages}
Use $D_{i,j},V^+_{i,j},V^-_{i,j}$ from Section~\ref{m:split}.
All sums over $j$ in this section are dyadic. At order $v$ write
$\delta_r=\delta_{r,v}$ and put
\[
 c_1=\|X_0\|_v+\delta_1,\qquad c_j=\sum_{j\le r<2j}\delta_r\quad(j\ge2).
\]
On a dyadic shell $j^a\le r^a\le 2^a j^a$. Hence, for $a\ge0$,
\[
 \sum_j j^a c_j\le\Theta_{a,v}\le 2^a\sum_j j^a c_j .
\]
Every coefficient keeps the supremum over observation sites. The paired
replacement at radius $r$ also controls a change at just one endpoint.
Indeed, condition on all innovations outside the pair. Conditional
Jensen bounds the norm of the difference from this conditional mean
by the cost of resampling the pair. The two versions differing at one
endpoint have the same conditional mean, so their difference costs at
most $2\delta_r$. Conversely the paired change costs at most the sum
of the two single changes, by the triangle inequality. Take $v=3$ for
now.
For any finite deterministic weights $w$,
\begin{equation}
 \Big\|\sum_i w_iD_{i,j}\Big\|_3\le C c_j\|w\|_2,\qquad
 \Big\|\sum_i w_iV^\pm_{i,j}\Big\|_3\le C\Theta_{0,3}\|w\|_2 .              \label{lag:endpoint}
\end{equation}
The first estimate is \eqref{ordinary:shell}, obtained by revealing the two
endpoints of each window. Summing the shells retained in $V^\pm_{i,j}$
gives the second estimate, also for $X$ itself. Both bounds hold in
every finite $L^v$, $v\ge3$, with $c_j$ and $\Theta_{0,v}$ at that order.
We first give the proof at
$v=3$ and then specify the estimates for the weighted assertion.

Write $I=\{1,\ldots,n\}$ and $j_*=n/10^6$, as in Section~\ref{m:trunc}.
For each $j\le j_*$ partition $I$ into consecutive blocks of lengths
between $j$ and $2j$ by adjoining the final short block to its predecessor.
Let $B_j(i)$ be the block of $i$. For a row $H$ put
\[
 (\mathcal M_jH)_i=|B_j(i)|^{-1}\sum_{s\in B_j(i)}H_s .
\]
In particular $\sum_{i\in I}(\mathcal M_jH)_i=\sum_{i\in I}H_i$.
The rows below are set equal to zero outside $I$.

\begin{lemma}[Averaging the numerator]\label{lag:num}
Suppose $\Theta_{1,3}<\infty$ and put
$X_i^*=\sum_{j\le j_*}(\mathcal M_jD_{\cdot,j})_i$.
The row $X^*$ has bounded half-power dependence norm as in
Lemma~\ref{m:ordinary}. For every interval $J\subset I$,
\[
 \|S_J(X)-S_J(X^*)\|_3\le C,\qquad
 \|S_I(X)-S_I(X^*)\|_3\le C n^{-1/2}.
\]
If $\Theta_{1,v}<\infty$ for $v\ge3$, the assertions hold at order $v$.
\end{lemma}
\begin{proof}
A block average at level $j$ has third norm at most $C c_j/\sqrt j$
by \eqref{lag:endpoint}. It depends only on innovations within $4j$
of its index. Its contribution to the half-power norm, including the
paired replacement and the supremum over larger lags, is at most
$C(c_j/\sqrt j)(1+\sum_{l\le4j}\sqrt l)\le Cjc_j$.
For a partial interval only its two end blocks can change the sum at
level $j$. The difference has deterministic coefficients bounded by one
on at most $4j$ sites, so its third norm is at most $C\sqrt j\,c_j$.
For the full sample the difference vanishes at every retained level.
The omitted levels cost $C\sqrt{|J|}\sum_{j>j_*}c_j\le C\sqrt{|J|}/n$
by \eqref{lag:endpoint}. These estimates prove both assertions.
\end{proof}

For the rectangle, the two complete scales, or Bartlett over all pairs,
let $A$ be the matrix before demeaning, and let $Z_{s,j}$ be the local
product in \eqref{m:exact}. Thus the coefficient of $D_{s,j}V^\pm_{t,j}$
is $A_{st}\mathbf1_{\{|s-t|\le8j\}}$. The following estimate is the
reason to average before truncating.
\begin{lemma}[Averaging the local products]\label{lag:local}
Let $B\subset I$ be an interval with $j\le |B|\le2j$. Assume
$\Theta_{0,v}<\infty$ at $v\ge3$ and take $c_j$ at the same order. Then
\begin{equation}
 \Big\|\frac1{|B|}\sum_{s\in B}Z_{s,j}\Big\|_{v/2}
       \le C_v\Theta_{0,v}\,c_j,\qquad
 \sum_j j^{3/4}c_j\le C\Theta_{3/4,v}.                             \label{lag:quad}
\end{equation}
For $j_*=n/10^6$ the omitted, centered terms satisfy
\begin{equation}
 \Big\|\frac1n\sum_{j>j_*}\sum_{s\in I}(Z_{s,j}-\E Z_{s,j})\Big\|_{v/2}
 \le C_v\Theta_{0,v}\sum_{j>j_*}c_j
 \le C_v\Theta_{0,v}\Theta_{1,v}/n .                               \label{lag:omit}
\end{equation}
\end{lemma}
\begin{proof}
First consider two sequences of martingale differences for the same
filtration. Suppose $U_s$ is revealed at time $s+h$ and $V_t$ at
time $t+m$, with $h,m$ fixed integers. Write $d=\sup_s\|U_s\|_v$ and
$f=\sup_t\|V_t\|_v$. For finite sets $S,T$ and any $R\ge0$ we claim
\begin{equation}
 \Big\|\sum_{\substack{s\in S,\ t\in T\\ |s-t|\le R}}U_sV_t\Big\|_{v/2}
       \le C_v df\sqrt{|S||T|}.                                     \label{lag:martband}
\end{equation}
To see this, group pairs according to which factor is revealed last.
For $t+m<s+h$ the partner sum
\[
 A_s=\sum_{\substack{t\in T,\ |s-t|\le R\\t+m<s+h}}V_t
\]
is known before time $s+h$. The eligible indices form the intersection
of $T$ with an interval. Hence $|A_s|$ is at most twice the maximum
absolute partial sum of $(\mathbf1_{\{t\in T\}}V_t)_t$. Doob's maximal
inequality and the martingale square-function inequality give
$\|\max_s|A_s|\|_v\le C_v f\sqrt{|T|}$. Applying the square-function
inequality to the martingale with differences $U_s A_s$, and then
H\"older's inequality, gives
\[
 \Big\|\sum_{s\in S}U_s A_s\Big\|_{v/2}
 \le C_v\big\|\max_s|A_s|\big\|_v
          \Big\|\Big(\sum_{s\in S}U_s^2\Big)^{1/2}\Big\|_v
 \le C_v df\sqrt{|S||T|}.
\]
Exchange $s,t$ for the opposite time order. When $s+h=t+m$ each index
has at most one partner, so Cauchy--Schwarz gives the same bound.
Reversing time proves \eqref{lag:martband} for a reverse filtration.
Deterministic weights of absolute value at most one in either index
can be absorbed into the corresponding differences.

Now expand $D_{s,j}$ into the endpoint differences used in
\eqref{lag:endpoint}. Their $L^v$ bounds, each taken uniformly in $s$, sum
to at most $C_v c_j$. For each endpoint use its own filtration
to expand the partner $H_t=V^+_{t,j}$ or $V^-_{t,j}$. In the forward
case, with $\mathcal F_l=\sigma(\varepsilon_i:i\le l)$, this is
\[
 H_t=\sum_{m\in\Z}P_{t+m}H_t,\qquad
 P_lH=\E(H\mid\mathcal F_l)-\E(H\mid\mathcal F_{l-1}).
\]
Only the sites in the window of $H_t$ contribute. Conditional Jensen
and replacement of the innovation at $t+m$ give
$\sup_t\|P_{t+m}H_t\|_v\le 2\delta_{|m|,v}$. The same bound holds
in reverse time. At $j=1$ expand the centered $D_{s,1}$ in its three
forward differences. Thus summing \eqref{lag:martband} over both
offsets costs $C_v c_j\Theta_{0,v}\sqrt{|S||T|}$.

For $S=B$ take $T=I\cap[\min B-8j,\max B+8j]$, so $|T|\le18j$.
The rectangle has $R=\min(b,8j)$. The all-pairs Bartlett weight is
the average of the rectangles of radii $0,\ldots,b-1$. For a complete
window of length $L$, apply the same bound to $S\cap W,T\cap W$ and
average over the windows $W$. Every site occurs in at most $L$ of them,
so
\[
 \frac1L\sum_W\sqrt{|S\cap W|\,|T\cap W|}
        \le\sqrt{|S||T|}.
\]
This proves the first bound of \eqref{lag:quad} also for the difference
of the two complete scales. Dyadic summation gives the second. Taking
$S=T=I$ instead gives $C_v n c_j\Theta_{0,v}$ at each level.
Centering, division by $n$ and summation over $j>j_*$ prove
\eqref{lag:omit}.
\end{proof}
At three moments the clipping estimates below require
$\sum_j j^{3/4}c_j<\infty$. Thus $\Theta_{3/4,3}<\infty$ suffices for
this step, with the time supremum in every $\delta_{r,3}$ and no
logarithmic factor. When the numerator is averaged as well,
Lemma~\ref{lag:num} and the last estimate in \eqref{lag:omit} use
$\sum_j jc_j<\infty$. With a half-power envelope we can instead use
the following refinement.
At radii larger than the bandwidth, a row of the quadratic form has
only $O(b)$ partners. We use this first on intervals of length $b$,
then sum the resulting martingale differences over a longer interval.

\begin{lemma}[A band of products on a long interval]\label{lag:narrow}
Let $B\subset I$ have $N\ge b$ consecutive sites and let
$\Theta_{0,v}<\infty$ at $v\ge3$. Put
$\lambda_v=\min\{1/2,1-2/v\}$. If $j>4b$, each of the three windows satisfies
\begin{equation}
 \frac1N\Big\|\sum_{s\in B}Z_{s,j}\Big\|_{v/2}
 \le C_v c_j\bigg\{\Theta_{0,v}(b/N)^{\lambda_v}
                   +\sum_{k\ge j/2}\delta_{k,v}\bigg\}.             \label{lag:narrowband}
\end{equation}
\end{lemma}
\begin{proof}
Fix offsets $h,m$ and use the forward filtration of \eqref{lag:martband}.
First sum over partners with $t+m<s+h$. If their weighted sum is $A_s$,
then $U_s A_s$ is a martingale difference at $s+h$. Cut $B$ into
consecutive intervals $E$ of at most $b$ sites, all but the last of
length $b$, and put $H_E=\sum_{s\in E}U_s A_s$. As $E$ runs in time
order, the $H_E$ are again martingale differences. Indeed $H_E$ is
measurable at the last reveal time in $E$ and has conditional mean zero
given the past at the preceding block end.

All partner indices for $s\in E$ lie within $2b$ of $E$, in an interval
of length at most $5b$. For the rectangle the reveal-time cut leaves
one subinterval of partners. The all-pairs Bartlett row averages such
subintervals. A complete window row of length $L$ has weights
$L^{-1}\sum_{W\ni s}\mathbf1_{\{t\in W\}}$ over at most $L$ complete
windows $W$. These statements include the sample ends, and the absolute
multipliers of the two-scale difference sum to three. Doob's inequality
on the enlarged interval therefore gives
$\|\max_{s\in E}|A_s|\|_v\le C_v f\sqrt b$, with $d,f$ as in
\eqref{lag:martband}. The square-function estimate in that proof now
gives $\|H_E\|_{v/2}\le C_v b d f$.

Set $t=\min(v/2,2)$. The martingale square-function inequality gives
\[
 \Big\|\sum_E H_E\Big\|_{v/2}
 \le C_v\bigg(\sum_E\|H_E\|_{v/2}^{t}\bigg)^{1/t}
 \le C_v b d f (N/b)^{1/t}.
\]
For $v/2\le2$ use $(\sum H_E^2)^{v/4}\le\sum |H_E|^{v/2}$;
for $v/2\ge2$ use the triangle inequality in $L^{v/4}$. Dividing by
$N$ gives $(b/N)^{1-1/t}$. For $s+h<t+m$ exchange the factors and cut
the transposed row also by $B$. The enlarged interval for the later
factor has at most $N+4b$ sites. Reversing time proves the same estimates
in the reverse filtration.

When $s+h=t+m$, each $s$ has at most one partner. Before division by
$N$ this costs $C Ndf$. The increment has $j\le |h|<2j$, while the
bandwidth requires $|m-h|=|s-t|\le2b$. Hence $|m|\ge j/2$.
The norms $d$ sum to $C_v c_j$ over the increment offsets. The partner
norms $f$ sum to $C_v\Theta_{0,v}$ without restriction and to at most
$C_v\sum_{k\ge j/2}\delta_{k,v}$ at equal reveal times. This proves
\eqref{lag:narrowband}.
\end{proof}

The local products may now be clipped. The next lemma applies to the
original product at a site and to its block average. It gives the same
truncation rule in the two proofs that follow.

\begin{lemma}[Truncation of the local products]\label{lag:clipbalance}
Let $3\le u\le4$, $r=u/2$. Suppose $Z_{i,j}$ depends only on the
innovations in $[i-12j,i+12j]$ and $\sup_i\|Z_{i,j}\|_r\le a_j$ for
dyadic $j\le j_*$. Let $3\le q\le u$ and $0<w\le1$ with $nw\ge1$.
Write $\theta=r/q$ and clip
$Z_{i,j}$ at height $a_j T_j$, where
\begin{equation}
 T_j=(nw j^{-3/2})^\beta,\qquad
 \beta=\frac1{r-\theta},\qquad A=\frac{r-1}{r-\theta}.             \label{lag:height}
\end{equation}
Write $K_{i,j}$ and $L_{i,j}$ for the centered clipped and discarded
parts, $K_i=\sum_jK_{i,j}$, and $D_B=n^{-1}\sum_{i\in B,j}L_{i,j}$.
Put $L_*=n^{-1}\sum_{i\in I,j}\E|L_{i,j}|$, so $\E|D_B|\le L_*$.
Using the supremum of the one-site norms for this row, we have
\begin{equation}
 (nw)^{-1/2}\Th_{1/2,q}(K)+(nw)^{1/2}L_*
 \le C(nw)^{1/2-A}\sum_{j\le j_*}j^{3A/2}a_j.                    \label{lag:balance}
\end{equation}
If $\sum_j\sqrt j\,a_j\le C$, the interval bounds
\eqref{m:smallraw} and \eqref{m:clipvar} hold for these variables.
\end{lemma}
\begin{proof}
At relative height $T$ the clipped $L^q$ norm costs at most
$2a_j T^{1-\theta}$ and the discarded mean at most $2a_j T^{1-r}$.
The innovation window costs $Cj^{3/2}$ in the half-power dependence
sum. A higher threshold therefore increases the first cost and reduces
the second. Equating their normalized upper bounds gives
\[
 (nw)^{-1/2}j^{3/2}T^{1-\theta}=(nw)^{1/2}T^{1-r}.
\]
Solving gives \eqref{lag:height}. Substitution and summation give
\eqref{lag:balance}. In particular $\beta=1$ and $A=1/2$ at three
moments. Then the only sum in \eqref{lag:balance} is $\sum_j j^{3/4}a_j$.

Split the sites into $24j+1$ residue classes at each radius. The
$L^r$ estimate for their sums costs $C|B|^{1/r} j^{1-1/r}a_j$ for
each centered part. For $2\le s\le3$, use
$\|K_{i,j}\|_s\le 2a_jT_j^{1-r/s}$ in Rosenthal's inequality as in
Lemma~\ref{m:clip}. The powers of $j$ in its two terms are
\[
 \tfrac12-\tfrac{3\beta}{2}(1-r/2),\qquad
 1-1/s-\tfrac{3\beta}{2}(1-r/s).
\]
These powers and $1-1/r$ are at most $1/2$, since $r\le2$ and
$1/2\le\beta\le1$. Also $(nw)^{\beta(1-r/s)}\le(nw)^{1-r/s}$.
This proves the two interval estimates. Whenever the conditional
projection of the centered numerator $S_B$ onto the window has
$L^{r/(r-1)}$ norm $C\sqrt j$, conditioning also gives
$|\Cov(S_B,\sum_{i\in B}K_i)|\le C|B|\sum_j\sqrt j\,a_j$.
\end{proof}

\subsection{Using the individual lag coefficients}
\begin{proof}[Proof under $\Theta_{1,3}<\infty$]
We record the changes to Section~\ref{pr:main}, including the
comparisons for which a bound on a block average alone is insufficient.
Here $M=\Theta_{1,3}$. Constants may depend on $M$, $\sigma$, $C_0$ and the upper bound
on the floor. Put $h=n^{-1/2}$ and $y=1+|x|$.

\emph{The separated products.}
Keep $F_i$ exactly as in Section~\ref{m:split}. Changing innovation $l$
in $V^\pm_{s,j}$ costs at most $C\delta_{|s-l|}$. In $D_{s,j}$ it costs
at most $C\min(c_j,\delta_{|s-l|})$, and costs zero outside its window.
For $R\ge1$ the sum over offsets of this minimum is at most
$(2R+1)c_j+M/R$. Taking $R\asymp 1+\sqrt{M/c_j}$ gives a bound
$C(c_j+\sqrt{Mc_j})$, summable over dyadic $j$ since $c_j\le CM/j$.
Levels with $c_j=0$ contribute zero. For a changed increment, the
independent sum of partners has norm $C\sqrt b$ by \eqref{lag:endpoint}.
For a changed $V^\pm$ its increment partners have norm $C\sqrt b\,c_j$.
Summing the changed factors over a block of at least $b$ sites therefore
costs $Cb^{-1/2}$ per innovation. The change vanishes outside distance
$Cb$. The martingale and cell estimates in Lemma~\ref{m:far} now give
\[
 \|F_i\|_3\le C,\qquad \|S_J(F)\|_3\le C\sqrt{|J|b}
\]
and its stated half-power bound on cells. This part uses the disjoint
innovation windows of the two factors, before the averaging in
Lemma~\ref{lag:local}.

For the mixed covariance we need a band of products of two projected
$X$'s on an interval of length $N$. Expand both factors in forward
martingale differences as in Lemma~\ref{lag:local}. Summing
\eqref{lag:martband} over their offsets bounds this band in $L^{3/2}$
by $C N\Theta_{0,3}^2$, also with the deterministic row weights
and the complete-window averages used there.
In the three-factor expansion in Lemma~\ref{m:far}, the increment has
norm at most $C c_j$ and the other two factors together cost $Cj$.
The sum over levels is finite. Subtracting the local products there costs
at most $C|J|\sum_j\sqrt j\sqrt{\min(j,b)}\,c_j\le C|J|$.
Thus $|\Cov(S_J(X),S_J(F))|\le C|J|$, including partially covered blocks.
Replacing $X$ by $X^*$ preserves the bound by Lemma~\ref{lag:num} and
$\|S_J(F)\|_2\le C|J|$.

\emph{Truncation after averaging.}
For $j\le j_*$ replace $Z_{i,j}$ in the quadratic form by
$Z^*_{i,j}=(\mathcal M_jZ_{\cdot,j})_i$. Its sum over $I$ is identical,
and its innovation window lies within $12j$ of $i$. Clip $Z^*_{i,j}$ at
$H_j=n y^{-2}c_j j^{-3/2}$. Denote the centered clipped and discarded
parts by $K_{i,j}$ and $L_{i,j}$ as in Section~\ref{m:trunc}.
At $u=3$, Lemmas~\ref{lag:local} and~\ref{lag:clipbalance} give
$\Th_{1/2,3}(K)\le C\sqrt n/y$ and $\E|D_B|\le Chy$. Both costs use
only $\sum_j j^{3/4}c_j$ at this step. The same truncation lemma gives
the centered interval estimates. For the
covariance with $S_J(X^*)$, projection onto a window of $O(j)$ innovations
costs $C\sqrt j$ by Lemma~\ref{lag:num} and Lemma~\ref{m:ordinary}.
Lemma~\ref{m:local} consequently applies with this same numerator. Indeed, the projection from which that window is erased is independent of
$L_{i,j}$, and the erased part has third norm $C\sqrt j$.
In particular its estimate $y\E[\mathbf1_{\mathcal A}|D_B|]\le Ch$
is uniform in $x$ on the central range. This step keeps the single
power of $y$ in the discarded-product estimate from entering the cdf bound.

\emph{Partial variances and sample ends.}
Martingale projections give
$|\gamma_h|\le C\sum_k\delta_{|k|}\delta_{|k+h|}$. Hence
$\sum_h(1+|h|)|\gamma_h|\le C M^2$, and
$|\Var S_J(X)-|J|\sigma^2|\le C$. Lemma~\ref{lag:num} and
\eqref{lag:endpoint} give
\[
 \big|\Var S_J(X^*)-|J|\sigma^2\big|\le C\sqrt{|J|}.
\]
Together with the mixed covariance bounds just proved, this is the
partial variance estimate used in Lemma~\ref{m:cell}. Use that lemma
with $Y_i=X_i^*-x(F_i+K_i)/(2\sqrt{n\mu})$, where
$\mu=\E(n^{-1}X^{\mathsf T}AX)$. The half-power bounds needed for
regrouping are those of $X^*$, $F$ and $K$. For the three windows
$|\mu-v_b|\le Cb/n$. For the all-pairs window this follows by counting
the $n-|h|$ pairs at lag $h$. The calculation for the other windows
is in Section~\ref{m:split}.

Demeaning still uses the original observations. In \eqref{m:meancor}
the row sums satisfy $|d_i|\le Cb$, so \eqref{lag:endpoint} gives
$\|E_{BC}\|_{3/2}\le Cb/n$. If the innovation block $D$ is at distance
at least $c n$ from the sites of a weighted sum $S=\sum_i w_i X_i$,
square summation over its replaced coordinates gives
\[
 \|\Delta_D S\|_3
 \le C\sqrt{|D|}\,\|w\|_\infty\sum_{r\ge cn}\delta_r
 \le C_c\sqrt{|D|}\,\|w\|_\infty/n .
\]
For $|D|\le n$ this gives $\lambda=O(n^{-1/2})$ in \eqref{center:replace},
hence $\|\Delta_D E_{BC}\|_{3/2}\le C b/n^2$.
Thus the exterior-copy estimate in Section~\ref{returnratio} applies
also to the original demeaning terms.

\emph{Returning to the statistic.}
For $|x|\le K\sqrt{\log(en)}$, Lemma~\ref{lag:num} gives
$\Prob(|S_I(X)-S_I(X^*)|/\sqrt n>h)\le Cn^{-3/2}$.
By \eqref{lag:omit}, the probability that the omitted quadratic term
exceeds $h/y$ is at most $C n^{-3/4}y^{3/2}=O(h)$.
These two replacements add a deterministic width $Ch$ and an exceptional
probability $O(h)$. The width is covered by the first entry of
\eqref{m:widths}, since $e=\sqrt{\lceil y^4\rceil/n}\ge h$.
The small-variance bound \eqref{m:low} also holds with right side $O(h)$:
use the separated third moment, the $3/2$ interval bound for the
averaged local terms, \eqref{lag:omit} and the demeaning estimate.
All widths in Section~\ref{returnratio} now have their stated
three-moment bounds. The projected numerator used to obtain
\eqref{m:largeevent} is that of $X^*$; its tail and boundary estimates
follow from Lemmas~\ref{lag:num} and~\ref{m:ordinary}. This gives
\eqref{m:uniform} on the central range. Beyond it, on
$\{\widehat V\ge c^2\}$ the numerator must cross $c\sqrt n\,|x|$
in the corresponding tail. The same numerator tail bound and the
whole-sample estimate of Lemma~\ref{lag:num} give $O(h)$ there.
For a fixed floor $d$, the numerator threshold is at least $d|x|$
in normalized units. Applying the tail estimate \eqref{lag:tail} below
at order three gives $Ch y^{-3}$ when $K$ is sufficiently large.
The event $\{\widehat V<c^2\}$ costs $O(h)$ for any fixed $c<\sigma$
above the eventual upper bound on the floor, which also proves the
assertion about the raw convention.

\emph{The weight at $p>3$.}
Take $u=\min(p,18/5)>3$ and $r=u/2$. The proofs of
Lemmas~\ref{lag:num} and~\ref{lag:local} apply at order $u$, and the
one-coordinate estimate for $F_i$ gives Lemma~\ref{m:far} at this
order as well. In Lemma~\ref{lag:clipbalance}, take $a_j=Cc_j$, $w=1$
and $q>3$ sufficiently close to three. As $q\downarrow3$,
$A\to3/2-3/u\in(1/2,2/3]$, so we may take $1/2<A\le2/3$.
Since $\sum_j jc_j<\infty$, \eqref{lag:balance} gives a fixed negative
power of $n$ for both normalized costs. Its interval estimates apply
as well, and the partial variances still use only third moments.
Removing the linear and quadratic tails costs
$O(n^{-u/2}+n^{-r/2}y^r)$ at widths $h$ and $h/y$,
respectively. This and the other exceptions in \eqref{m:exceptions}
are $O(hn^{-\delta})$ for some $\delta>0$ on the central range.
The estimates for the retained widths in Section~\ref{returnratio}
therefore give $C_{s,K}h y^{-s}$ there for each fixed $s$.

For the outer tails the original numerator already satisfies
$\Theta_{1/2,p}(X)\le\Theta_{1,p}(X)$. Apply \eqref{m:FN} on the full
sample at the given order $p$, including $p=3$. For $t>0$,
\begin{equation}
 \Prob(|S_I(X)|>\sqrt n\,t)\le C\bigl(e^{-c t^2}+n^{1-p/2}t^{-p}\bigr).
                                                                    \label{lag:tail}
\end{equation}
With $u>3$ the small-variance probability in \eqref{m:low},
including \eqref{lag:omit}, is $O(hn^{-\delta})$. For a logarithmic
floor $n^{1-p/2}d_n^{-p}=O(h)$, while for a fixed floor the numerator
estimate alone suffices. Lemma~\ref{journal:floor-tail} now gives
\eqref{m:weightedG} on the whole line.

Finally, Lemma~\ref{check:scalebias} gives the equivalence for $\Phi$.
For each population window its weight $w_b(h)$ satisfies
$|1-w_b(h)|\le C|h|/b$. Thus at $b\asymp\sqrt n$,
$|\sigma^2-v_b|\le Cb^{-1}\sum_h |h||\gamma_h|=O(n^{-1/2})$.
\end{proof}

\subsection{Using the half-power envelope}\label{lag:mixed}
We prove the second alternative of \eqref{m:conditions}. The numerator
already satisfies the ordinary-sum estimates, so keep $X_i$ itself.
We average only its local products. For the uniform bound take $u=3$.
For $p>3$, take $u=v_0$ from \eqref{lag:momentpower}.
In both cases $3\le u\le4$. Write $r=u/2$ and $h=n^{-1/2}$, and use
$c_j$ at order $u$.

\emph{The numerator and the separated products.}
The change of a projected observation at distance $l$ costs at most
$C(1+|l|)^{-3/2}$ by the half-power envelope. For the increments in
Section~\ref{m:split}, revealing the added coordinates gives
\[
 d_j\le C\sqrt j\,\eta_{j,u}\quad(j\ge2),\qquad
 \sum_j j d_j\le C\Th_{1/2,u}.
\]
Indeed $j^{3/2}\eta_{j,u}$ is bounded by a constant times the sum of
$\sqrt l\,\eta_{l,u}$ over $j/2\le l<j$. In particular $d_j\le C/j$.
These are exactly the estimates on the increments in the proof of
Lemma~\ref{m:far}. Its mixed covariance costs
$C|J|\sum_j j d_j$ before subtracting the overlapping products and at
most $C|J|\sum_j\sqrt{j\min(j,b)}\,d_j$ for that subtraction.
For the all-pairs Bartlett window, average the rectangular bands in
\eqref{lag:martband}, using the bounded row weights in that covariance.
Hence all conclusions of Lemma~\ref{m:far} hold. The original numerator
has $|\Var S_J-|J|\sigma^2|\le C\sqrt{|J|}$ by the half-power condition.
The pair counts above give $|\mu-v_b|\le Cb/n$ for all three windows.

\emph{The local products.}
For $j\le j_*=n/10^6$, average $Z_{i,j}$ on its block of length between
$j$ and $2j$. The sum over $I$ is preserved. Lemmas~\ref{lag:local}
and~\ref{lag:narrow} bound the $L^r$ norm of the average by a constant
times
\[
 a_{j,b}=c_j\min\{1,(b/j)^{\lambda_u}\},\qquad \lambda_u=1-2/u .
\]
For $j>4b$ the equal reveal times in \eqref{lag:narrowband} cost at
most $C c_j j^{-\alpha}$, since $\Theta_{\alpha,u}<\infty$.
Here $\alpha\ge1/2\ge\lambda_u$. Splitting the sum at $b$ and using
$\sum_j j^\alpha c_j<\infty$ gives
\begin{equation}
 \sum_{j\le j_*} j^s a_{j,b}\le C b^{(s-\alpha)_+},
 \qquad 0\le s\le\alpha+\lambda_u .                              \label{lag:mixedscales}
\end{equation}
We can take $q=3$ throughout. In \eqref{lag:height} this gives
$\beta=3/u$ and $A=3/2-3/u$. Put $\alpha_0=1-A/2=1/4+3/(2u)$.
The range of the scale estimate is sufficient even at $u=4$, since
\[
 \alpha_0+\lambda_u-3A/2=4/u-1\ge0 .
\]
As $\alpha\ge\alpha_0$ and $b\le C\sqrt n$, \eqref{lag:mixedscales}
therefore gives
\[
 n^{1/2-A}\sum_j j^{3A/2}a_{j,b}
 \le C n^{1/2-A+(3A/2-\alpha)_+/2}\le C.
\]
At equality this bound can be of constant order. The coefficient of the
clipped sum in the linearization is $O(y/\sqrt n)$, so take
$w=y^{-1/(1-A)}$ with $y=1+|x|$. Then $yw^{1-A}=1$ and
\eqref{lag:balance} gives the two estimates we use below,
\begin{equation}
 \frac{y}{\sqrt n}\Th_{1/2,3}(K)\le C,\qquad
 L_*\le C h\,y^{A/(1-A)} .                                       \label{lag:weightedcost}
\end{equation}
On the central range $nw\ge1$ for large $n$. At $u=3$ this is exactly
$w=y^{-2}$ and $L_*\le Chy$. The interval estimates and covariance of
Lemma~\ref{lag:clipbalance} apply at all these orders, since
$\sum_j\sqrt j\,a_{j,b}\le C$. For the squared width at $u>3$ take
$s=u-1\in(2,3]$ in \eqref{m:clipvar}, so $(r-1)/s\ge1/4$.
The remaining discarded width at $u=3$ is treated by
Lemma~\ref{m:local}, erasing $24j+1$ coordinates for an averaged
product. Their contribution to the numerator has third norm $C\sqrt j$.

\emph{The omitted radii.}
For large $n$, $j_*>4b$. Take $B=I$, $N=n$ in \eqref{lag:narrowband}.
Center the products and sum over $j>j_*$, using
$\sum_{j>j_*}c_j\le Cn^{-\alpha}$. The omitted part of the normalized
quadratic form satisfies
\begin{equation}
 \|D_>\|_r\le C n^{-\alpha}\{(b/n)^{\lambda_u}+n^{-\alpha}\}
              \le C n^{-\alpha-1/2+1/u}.                           \label{lag:mixedomit}
\end{equation}
The cdf comparison multiplies $|D_>|$ by $Cy$. At threshold $hy$
the remaining width is covered by $e=\sqrt{\lceil y^4\rceil/n}$, and
\begin{equation}
 \Prob(|D_>|>h y)\le C n^{-(u\alpha-1)/2}y^{-u/2}.                \label{lag:mixedexcept}
\end{equation}
For $u=3$, $\alpha=3/4$, these bounds are $C n^{-11/12}$ and
$C n^{-5/8}y^{-3/2}$, respectively. For $3<u\le4$, the exponent
$(u\alpha-1)/2$ is at least $u/8+1/4>1/2$. At any fixed positive
threshold the bound is still smaller, so the omitted terms preserve
the small-variance probability $O(h)$ at three moments and
$O(hn^{-\epsilon})$ above three. The retained terms use
\eqref{m:smallraw}, as in the proof of \eqref{m:low}.

\emph{The weight above three moments.}
When $u=3$, Lemmas~\ref{m:cell} and~\ref{m:local} give the uniform
comparison as before. Suppose $u>3$. We give the two details needed to
keep the full weight when the clipped row is controlled at order three.

First fix $n,x$ and form cells of $k=\lceil y^4\rceil$ sites, with
$M=\lfloor n/k\rfloor$. Consider any $m\le M$ consecutive complete
cells, containing $N=mk$ sites. The half-power norm of the cell row
at order three and its partial variance bound follow from
\eqref{lag:weightedcost} and Lemma~\ref{m:cell}. To apply
Lemma~\ref{r:exitweight}, take $K_0\sqrt{\log(em)}\le |z|\le
8K_0\sqrt{\log(em)}$. Bound a tail of the cell sum by the tails of its
three terms $S_N(X)$, $x S_N(F)/(2\sqrt{n\mu})$ and
$x S_N(K)/(2\sqrt{n\mu})$, each at a fixed multiple of $\sqrt N|z|$.
Here $S_N$ refers to the interval in question. The numerator costs
$C\{e^{-c z^2}+N^{1-u/2}|z|^{-u}\}$ by \eqref{m:FN}. After multiplication
by $\sqrt m\,|z|^t$ this is bounded for every fixed $t>3$ and sufficiently
large $K_0$, since $\sqrt m\,N^{1-u/2}\le m^{(3-u)/2}$.
The Gaussian target is covered by the same exponential estimate.
For the separated term use $\|S_N(F)\|_u\le C\sqrt{Nb}$, and for the
clipped term use \eqref{m:clipvar} at order three with $nw\le n$.
After multiplication by $\sqrt m$, the respective probabilities are at most
\begin{equation}
 C (y/|z|)^u n^{1/2-u/4},\qquad
 C (y/|z|)^3\bigl(n^{2-3r/2}+k^{-1/2}n^{3/2-r}\bigr).             \label{lag:child}
\end{equation}
For the last term the factor $N^{1/3}$ in \eqref{m:clipvar} gives
$\sqrt m\,N^{-1/2}=k^{-1/2}$ after cubing. All three powers of $n$ are
strictly negative. Since $|z|$ and $y$ are $O_K(\sqrt{\log(en)})$,
\eqref{r:exitband} follows. Lemma~\ref{r:exitweight} gives error
$C_{t,K}M^{-1/2}(1+|z|)^{-t}$ for the full cell sum on its central
interval. Choose $K_0$ to include the threshold of Lemma~\ref{m:cell}.
Since $M^{-1/2}\asymp h y^2$, choosing $t>s+2$ gives $C_{s,K}h y^{-s}$
for each fixed $s>0$ (take $t>3$ as well). The change of Gaussian scale
is the one in that lemma.

Second, consider the discarded width $y|D_B|$ on the event
$\mathcal A=\{|U_C^X|\ge c_0|x|\sqrt n\}$ of Lemma~\ref{m:local}.
Fix $(i,j)$, put $D=[i-12j,i+12j]$, and write
$Q=\E(U_C^X\mid\mathcal F_{D^c})$. This is independent of $L_{i,j}$.
For $|x|\ge1$ its tail at $c|x|\sqrt n$ is $O_{s,K}(y^{-s})$ for
every fixed $s$. Indeed, conditional Jensen applied twice to
$(|z|-t/2)_+$ gives
\[
 \Prob(|Q|>t)\le\frac2t\int_{t/2}^\infty\Prob(|S_C(X)|>v)\,dv .
\]
Apply \eqref{m:FN} at order $u$ on the central range. The conditional
projection removed from $U_C^X$ has $L^u$ norm $C\sqrt j$ by the
group replacement inequality \eqref{r:groupreplace}. H\"older's and
Markov's inequalities therefore give
\[
 y\,\E\big[|L_{i,j}|\mathbf1_{\{|U_C^X-Q|\ge c|x|\sqrt n\}}\big]
 \le C a_j (j/n)^{(u-2)/2} y^{3-u} .
\]
Here $a_j$ denotes the bound for the product at radius $j$.
Choose $0<\varepsilon<\min\{1/8,(u-3)/2\}$. If
$\sum_j j^{1/2+\varepsilon}a_j\le C b^\varepsilon$, the sum of the
last bounds over radii is at most $C h (b/n)^\varepsilon y^{3-u}$,
since $j\le n$. Equation~\eqref{lag:mixedscales} gives this condition.
On the other part of $\mathcal A$, use independence of $Q$ and the
absolute first-moment bound in \eqref{lag:weightedcost}. Its fixed
power of $y$ is absorbed by the tail of $Q$. For $|x|<1$ that
first-moment bound suffices directly. Thus for every fixed $s$,
\begin{equation}
 y\,\E\big[\mathbf1_{\mathcal A}|D_B|\big]\le C_{s,K}h y^{-s},
 \qquad |x|\le K\sqrt{\log(en)}.                                  \label{lag:edgeloss}
\end{equation}

The half-power envelope of $X$ gives the cell boundary and distant
demeaning estimates of Section~\ref{returnratio}. All its remaining
widths now have the required estimates. In particular at $u>3$ the
exception $n^{1-r}$ for a large retained part gains a power of $n$,
and \eqref{lag:mixedexcept} gives the gain for the omitted terms.
Thus the signed comparison costs $Ch$ at $u=3$ and $C_{s,K}h y^{-s}$
for each fixed $s$ at $u>3$ on $|x|\le K\sqrt{\log(en)}$.
For the outer range apply
Lemma~\ref{m:ordinary} to $X$ at the original order $p$ (or at three
for the uniform assertion). The numerator tail is bounded by
$C\{e^{-ct^2}+n^{1-p/2}t^{-p}\}$ at threshold $\sqrt n\,t$.
Lemma~\ref{journal:floor-tail} now gives the claimed bounds for the
stated floors, exactly as above. Finally, the change to $\Phi$ uses only
the signed bias. At $b\asymp\sqrt n$, \eqref{r:gammasum} at $a=1$
gives the required bound under $\Theta_{1,2}<\infty$.

\emph{Short bandwidths under the half-power envelope alone.}
For \eqref{r:halfshort} take $u=\min(p,18/5)$, $r=u/2$.
Use the original local products of \eqref{m:exact}. Their $L^r$
norms are bounded by $a_j=C\sqrt{\min(j,b)}\,d_j$ and the half-power
envelope gives $\sum_j j d_j\le C$. Therefore
\[
 \sum_{j\le j_*}j^s a_j\le C b^{(s-1/2)_+},\qquad 0\le s\le1 .
\]
To check this, factor out $j d_j$ and split at $b$. Now use the same
height \eqref{lag:height} at $q=3$ with $a_j$ in place of $a_{j,b}$.
We have $A=3/2-3/u$ and $3A/2\le1$. The exponent of $n$ in the
unweighted scale sum $n^{1/2-A}\sum_j j^{3A/2}a_j$ is at most
$1/2-A+\kappa(3A/2-1/2)$. It is nonpositive when
\[
 \kappa\le\frac{A-1/2}{3A/2-1/2}=\frac{4(u-3)}{7u-18}.
\]
The same $w$ therefore gives \eqref{lag:weightedcost}. The scale sum
at $s=1/2+\varepsilon$ is $O(b^\varepsilon)$ for $\varepsilon\le1/2$,
as needed in \eqref{lag:edgeloss}. The other interval bounds above use weights at most $1/2$ and therefore
still apply. For the omitted radii the unaveraged product estimate gives
$\|D_>\|_r\le C\sqrt b\sum_{j>j_*}d_j\le C\sqrt b/n$.
At threshold $hy$ the probability is at most
$C n^{-u(1-\kappa)/4}y^{-r}$. Here $\kappa\le1/3$ and $u>3$, so this
also gains a fixed power of $n$ over $h$. The same cells, signed
comparison and outer-tail argument now prove \eqref{r:floorp} in
this additional bandwidth range.

\subsection{Estimated projections}\label{lag:scores}
\begin{proof}[Proof of Corollary~\ref{u:lagthird}]
Take $b\le C_0\sqrt n$, so $R_{n,b}\asymp n^{-1/2}$. The Lipschitz bound holds at every site and gives
$\delta_{r,v}(g)\le L\delta_{r,v}(X)$ upon taking the supremum over time. Thus \eqref{u:conditions} supplies \eqref{m:conditions} for
the true scores and \eqref{u:observationlags} for the empirical corrections.
These are the two inputs to Section~\ref{u:distribution}.

First use a fixed floor $0<d<\sigma_g$. In the preceding signed comparison
for $g_i$ take 21 test intervals and $k=\lceil y^4\rceil$, where
$y=1+|x|$. Then $e=\sqrt{k/n}\asymp n^{-1/2}y^2$. Under the
individual-lag condition, the numerator averaging error is included in
Section~\ref{lag:proof}. Under the envelope condition \eqref{lag:mixedomit}
controls the omitted products. In both cases \eqref{m:splitroot} gives
\eqref{u:signed}. At order three the original crossings and exceptions
cost $O(n^{-1/2})$ on the central range. For $p>3$ they cost
$O_{s,K}(n^{-1/2}y^{-s})$ for every fixed $s,K>0$ there. At equality in
\eqref{lag:momentpower} these are the bounds \eqref{lag:child}
and~\eqref{lag:edgeloss} on the discarded products.

For the three additional widths, \eqref{u:widthcost} and the exterior
event \eqref{u:event} give $O_{s,K}(n^{-1/2}y^{-s})$, including at three
moments. Thus the central comparison for the true scores gives the stated
uniform bound for the empirical scores, and every fixed central power
when $p>3$. At three moments the cubic bound for the original widths on
the numerator event \eqref{cubic3:numer} is proved in
Appendix~\ref{cubic3:appendix}. Its last subsection treats the empirical numerator.

Take the central estimate with weight $p$, using Appendix~\ref{cubic3:appendix}
at $p=3$. For a fixed floor, \eqref{u:feasibletail} and
Lemma~\ref{journal:floor-tail} give the same weight on the whole line.

For other floors, choose $0<c<\sigma_g$ and compare the true-score
estimate first to $(c^2+\sigma_g^2)/2$. Its probability of falling below
this level is $O(n^{-1/2})$ at $p=3$ and $O(n^{-1/2-\delta})$ for some
$\delta>0$ at $p>3$. By \eqref{u:v-error} at order $3/2$, changing to
empirical scores costs another $O(n^{-3/4})$ in this probability bound.
If $d_n\le c$ eventually, the floors $c$ and $d_n$ give the same
decision on $\{\widehat V_A(\widehat g)\ge c^2\}$. This proves the uniform
assertion for $0<d_n\le c_1<\sigma_g$ by taking $c>c_1$. For $p>3$ the
strict gain in the exceptional probability and $n^{1-p/2}d_n^{-p}=O(n^{-1/2})$
for $d_n=(\log(en))^{-A_0}$ give the weighted assertion by
Lemma~\ref{journal:floor-tail}.

The equivalence for $\Phi$ follows from Lemma~\ref{check:scalebias}.
If $\Theta_{1,2}(g)<\infty$, \eqref{r:gammasum} gives a bias
$O(b^{-1})$ for either window. Under the first alternative in
\eqref{u:conditions} this second-moment condition follows by Lipschitz continuity.
\end{proof}

\section{The cubic bound at the square-root bandwidth}\label{cubic3:appendix}
Section~\ref{returnratio} gives the cubic weight in the outer tails at three moments. The difficulty is a threshold $x$ which grows, possibly very slowly, below $K\sqrt{\log(en)}$. A local quadratic product has only a $3/2$ moment. Estimating its expectation on a large numerator event by H\"older's inequality uses all three moments and leaves no power of $x$. We remove an interval of innovations from the numerator first. The cost of this removal is a probability, and this supplies the missing cubic factor.

\subsection{The estimate to prove}
We prove the $p=3$ assertion of Theorem~\ref{mainweighted} and its extension
to the all-pairs Bartlett window in Corollary~\ref{lag:third}. Throughout,
$b\to\infty$, $b\le C_0\sqrt n$, and the floor $d\in(0,\sigma)$ is fixed.
Write $\delta_r=\delta_{r,3}$. The two alternatives in \eqref{m:conditions}
at this order are
\begin{align}
 &\Theta_{1,3}<\infty,                                                   \tag{A}\label{cubic3:A}\\
 &\Th_{1/2,3}<\infty\quad\text{and}\quad\Theta_{3/4,3}<\infty .           \tag{B}\label{cubic3:B}
\end{align}
For each window we must show that
\begin{equation}
 \sup_{x\in\R}(1+|x|)^3\,\big|\Prob(T_{n,b}\le x)-G_b(x)\big|
 \le C n^{-1/2}.                                                         \label{cubic3:goal}
\end{equation}
Under \eqref{cubic3:A} the proof averages both the numerator and the local
lag products. Under \eqref{cubic3:B} the half-power envelope already controls
the numerator, and the $3/4$ weight enters only for the local products.
In particular $\Th_{3/4,3}<\infty$ suffices; for eventually decreasing
$\delta_r$, so does $\Theta_{3/4,3}<\infty$.

\subsection{The probability cost of removing an interval}
For a centered row $H$ we use $S_C(H)$ for its sum on $C$.
The Fuk--Nagaev estimate \eqref{m:FN} at order three applies on every
interval, including one meeting a sample end.

\begin{lemma}[Removing an interval from a projected sum]\label{cubic3:erase}
Suppose $\Theta_{1/2,3}(H)\le T$. Fix $\kappa\in(0,1)$, put $m=\lfloor n^\kappa\rfloor$, and partition $[1,n]$ into intervals $J$ of length between $m$ and $2m$ for large $n$. Enlarge each $J$ on both sides by $m$ sites to form $J^+$. For a fixed finite collection of intervals $C\subset[1,n]$ let
\[
 U_C=\E(S_C(H)\mid\F_C),\qquad Q_{C,J}=\E(U_C\mid\F_{(J^+)^c}).
\]
For each $c_0>0$ and $z\ge1$,
\begin{equation}
 \Prob\big(\max_{C,J}|U_C-Q_{C,J}|>c_0\sqrt n\,z\big)
       \le C n^{-1/2}z^{-3}.                                             \label{cubic3:eraseprob}
\end{equation}
The variable $Q_{C,J}$ is measurable on $C\setminus J^+$ and is independent of every variable measurable on $J^+$.
\end{lemma}
\begin{proof}
Set $t=c_0\sqrt n\,z$. Split $C$ into sites within distance $m$ of $J^+$ and the remaining sites. The first set is an interval of at most $6m$ sites. For any integrable $S$ and any $\sigma$-field $\mathcal G$, conditional Jensen applied to $(|S|-u/2)_+$ gives
\[
 \Prob(|\E(S\mid\mathcal G)|>u)\le \frac2u\int_{u/2}^{\infty}\Prob(|S|>v)\,dv .
\]
Applying this to both projections of the near sum and using \eqref{m:FN} costs $C\{mt^{-3}+e^{-c t^2/m}\}$.

For the other sites, each innovation in $J^+$ is at distance at least
$m$. At a fixed distance there are at most two sites, so changing this
innovation changes their sum in third norm by at most
$C\sum_{r\ge m}\delta_{r,3}(H)\le CT m^{-1/2}$. Conditional projection preserves this bound. The square-sum inequality for resampling $O(m)$ independent coordinates (Lemma~\ref{r:projection}) bounds the third norm of the erased part by $C$. Markov's inequality adds $Ct^{-3}$. There are $O(n/m)$ intervals $J$. Their polynomial contributions sum to $Cnt^{-3}$, and $(n/m)e^{-c n z^2/m}\le C n^{-1/2}z^{-3}$ since $m=\lfloor n^\kappa\rfloor$. Conditional projections onto sets of independent coordinates commute, which gives the final assertion.
\end{proof}

\subsection{The sum used to approximate the statistic}
Below $h=n^{-1/2}$, $y=1+|x|$, and $|x|\le K\sqrt{\log(en)}$, with fixed $K$. We use the decomposition of Section~\ref{pr:main} and Appendix~\ref{lag:proof}. We record the input estimates to make the changes at three moments explicit.

Let $A$ be the window matrix before demeaning, $V^0=n^{-1}X^{\mathsf T}AX$ and $\mu=\E V^0$. Counting pairs gives $|\mu-v_b|\le Cb/n$, so $\mu\to\sigma^2$. Under \eqref{cubic3:A} use the row $H=X^*$ of Lemma~\ref{lag:num}, obtained by distributing each dyadic increment of the numerator over its interval. Under \eqref{cubic3:B} use $H=X$. In either case $\Th_{1/2,3}(H)\le C$. In the first case $\|S_J(H)-S_J(X)\|_3\le C$ on intervals and $\|S_{[1,n]}(H)-S_{[1,n]}(X)\|_3\le Ch$. In particular the full-sample replacement in the normalized statistic costs $O(n^{-3/2})$ in probability at width $h$.

Write $F_i$ for the separated lag products in Lemma~\ref{m:far}. On every interval $J$,
\begin{equation}
 \|S_J(F)\|_3\le C\sqrt{|J|b},\qquad
 |\Cov(S_J(H),S_J(F))|\le C|J|.                                       \label{cubic3:F}
\end{equation}
The other centered products are local. At dyadic radius $j$ distribute each product over its block of length between $j$ and $2j$ as in Lemma~\ref{lag:local}. Let $Z_{i,j}$ denote the resulting product before centering. Its innovation window is contained in $[i-12j,i+12j]$ and $\|Z_{i,j}\|_{3/2}\le Cc_j$, where $c_j$ is the sum of the $\delta_r$ on $j\le r<2j$, with the marginal norm included at $j=1$. Both assumptions give
\begin{equation}
 \sum_{j\ {\rm dyadic}} j^{3/4}c_j\le C.                               \label{cubic3:shell}
\end{equation}

Take $m=\lfloor n^{15/16}\rfloor$ in Lemma~\ref{cubic3:erase}. Retain radii $j\le m/32$ and let $D_>$ denote the normalized centered sum of the omitted radii. All omitted radii exceed $4b$ for large $n$. Apply Lemma~\ref{lag:narrow} to the original products on the full sample, where summing the redistributed products restores their original sum. With its exponent $1/3$ this gives
\begin{equation}
 \|D_>\|_{3/2}
 \le C m^{-3/4}\big\{(b/n)^{1/3}+m^{-3/4}\big\}
 \le C n^{-167/192}.                                                    \label{cubic3:largej}
\end{equation}
Thus $\Prob(|D_>|>h/y)\le C n^{-71/128}y^{3/2}$. The strict inequality $71/128>1/2$ will absorb all the logarithmic powers used below.

For the retained radii choose $w=y^{-8}$. Clip $Z_{i,j}$ at height $nw c_jj^{-3/2}$ in absolute value, skipping zero $c_j$. Denote the centered clipped and discarded parts by $K_{i,j}$ and $L_{i,j}$, and write $K_i=\sum_j K_{i,j}$. Lemmas~\ref{m:clip} and~\ref{lag:clipbalance} give
\begin{align}
 &\Th_{1/2,3}(K)\le C(nw)^{1/2},\qquad
   \E|L_{i,j}|\le C(nw)^{-1/2}j^{3/4}c_j,                            \label{cubic3:clip}\\
 &\|S_J(K)\|_s\le C\big\{\sqrt{|J|}(nw)^{1/4}
                       + |J|^{1/s}(nw)^{1-3/(2s)}\big\},
                         \qquad 2\le s\le3.                           \label{cubic3:clip2}
\end{align}
Indeed $\|K_{i,j}\|_s\le Cc_j(nw j^{-3/2})^{1-3/(2s)}$. Within each of the $O(j)$ residue classes the variables are independent. Rosenthal's inequality within each class, followed by summation and \eqref{cubic3:shell}, gives \eqref{cubic3:clip2}. In this argument and below, $nw\ge1$ for large $n$ on the range considered. The covariance of $S_J(K)$ with $S_J(H)$ is $O(|J|)$ by conditioning on each product window, whose projection of the numerator has third norm $O(\sqrt j)$. In particular, if $P=n^{-1}S_{[1,n]}(F+K)$, then for every fixed $c_1>0$,
\begin{align}
 \Prob(|P|>c_1)&\le C_{c_1}(n^{-3/4}+h w^{3/2}),                    \label{cubic3:largeP}\\
 y\,\E\big(n^{-1}S_J(K)\big)^2 &\le C h y w^{1/2}=C h y^{-3}.       \label{cubic3:Ksquare}
\end{align}
Equation \eqref{cubic3:largeP} uses \eqref{cubic3:F} and the cubes of the two terms in \eqref{cubic3:clip2} at $s=3$. The choice of $w$ in \eqref{cubic3:Ksquare} is the reason for clipping at the lower height. The expected discarded part grows only by a power of $y$.

Put $k=\lceil y^4\rceil$, $M=\lfloor n/k\rfloor$, $e=\sqrt{k/n}$, and form the row
\[
 Y_i=H_i-\frac{x(F_i+K_i)}{2\sqrt{n\mu}} .
\]
Sum over each cell of $k$ sites with divisor $\sqrt k$. Lemma~\ref{m:cell} gives a uniformly bounded half-power norm at order three for the cell row and its prefixes, and $\big|\Var S_D-s_0^2 |D|\big|\le C\sqrt{|D|}$ on cell intervals, with $s_0=\sigma$. To check its use after the change of height, the clipped row contributes at most $Cy\sqrt w$ to its dependence bound, the separated row contributes $Cyb/\sqrt{nk}$ for $k\le b$, and \eqref{cubic3:clip2} gives $\Var S_J(F+K)\le C|J|\sqrt n$. The proof and the $k>b$ estimate in Lemma~\ref{m:cell} therefore apply.

The ordinary cubic bound on $M$ cells alone would lose the factor $\sqrt k$ on returning to the scale of the observations. The following refinement keeps track of the number of original observations in the polynomial part of the tail.

\begin{lemma}[Cubic tails for sums of cells]\label{cubic3:twoterm}
Fix an integer $k\ge1$. Suppose the cell row satisfies
Lemma~\ref{m:ordinary} at order three with a common scale $s_0$ in
\eqref{r:intervalscale}. Suppose also that on each interval of $l$ cells
its sum $S_l$ satisfies, with constants uniform in $l,k$ and position,
\[
 \Prob(|S_l|>s_0\sqrt l\,z)\le C\big\{e^{-c z^2}+(kl)^{-1/2}z^{-3}\big\},
 \qquad z\ge1 .
\]
For every fixed $t>3$, on $|z|\le K_0\sqrt{\log(el)}$ the error against $\Phi(z)$ is at most
\begin{equation}
 C_{K_0,t}l^{-1/2}\big\{(1+|z|)^{-t}+k^{-1/2}(1+|z|)^{-3}\big\}.       \label{cubic3:two}
\end{equation}
\end{lemma}
\begin{proof}
Take $\lambda=k^{-1/2}$ in Lemma~\ref{r:exitweight}. On
$L_l\le |z|\le8L_l$, apply the assumed tail at $|z|/2$ to include
possible atoms at the threshold. Together with the Gaussian tail this gives
\[
 \sqrt l\,|\Delta_I(z)|\le C\sqrt l\,e^{-c' z^2}+C k^{-1/2}|z|^{-3}.
\]
Choose the constant in $L_l$ large enough to cover the prescribed
$K_0$ and to make the first term at most $C_t|z|^{-t}$. This is
\eqref{r:exitband}, uniformly in $k$ and in the position of $I$.
The lemma now gives \eqref{cubic3:two}.
\end{proof}

Apply the lemma on $l$ cells with $N=kl$ original sites. Equation \eqref{m:FN} applies to $H$. For the other two parts, Markov's inequality and \eqref{cubic3:F}--\eqref{cubic3:clip2} give in addition to the numerator tail at fixed multiples of $z$ at most
\[
 C z^{-3}y^3\big\{(b/n)^{3/2}+n^{-3/4}w^{3/4}
                                   +N^{-1/2}w^{3/2}\big\}
 \le C N^{-1/2}z^{-3}.
\]
Here $N\le n$, $y=O_K(\sqrt{\log(en)})$, and $y^3 w^{3/2}\le1$. This verifies the hypothesis even for short subintervals. Let $W_c$ be the sum of the complete-cell variables multiplied by $e$. Its threshold $x\sqrt\mu$ corresponds to $z=x\sqrt{\mu n/(kM\sigma^2)}$, comparable in magnitude to $x$ and inside a fixed logarithmic cutoff at $M$. Take $t=5$ in \eqref{cubic3:two}. Since $M^{-1/2}\asymp h y^2$ and
$(kM)^{-1/2}\asymp h$, the error on the scale of the observations is
\[
 M^{-1/2}y^{-5}+(kM)^{-1/2}y^{-3}\le C h y^{-3}.
\]
Changing the normal scale from $\mu n/(kM)$ to $v_b$ costs $C(b/n+k/n)|x|e^{-c x^2}$. We obtain
\begin{equation}
 |\Prob(W_c\le x\sqrt\mu)-G_b(x)|\le C_K h y^{-3}.                    \label{cubic3:linear}
\end{equation}

\subsection{Returning to the Studentized sum}
Use the fixed floor $d$ in \eqref{m:splitroot}. Since $\mu\to\sigma^2>d^2$,
the inequality applies on every sample. As in Section~\ref{u:distribution},
divide the complete cells into 21 consecutive intervals. Their sets $B$ of
original sites have length of order $n$. Include the last incomplete cell
as a further $B$ for sums over original sites. Then
\[
 \widehat V=\mu+P+D_>+\sum_B D_B+\sum_{B,C}E_{BC},\qquad
 D_B=\frac1n\sum_{i\in B}\sum_{j\le m/32}L_{i,j} .
\]
The demeaning terms satisfy $\|E_{BC}\|_{3/2}\le Cb/n$ by \eqref{m:meancor}.

Use the block projections and the sum $W_0$ from Section~\ref{returnratio}.
Write $R_B$ for the boundary residual in cell units. On a disagreement
between $T_{n,b}\le x$ and $W_c\le x\sqrt\mu$, the distance
$|W_0-x\sqrt\mu|$ is bounded by a constant times one of the seven widths
in \eqref{m:widths}, outside an event of probability $O_K(hy^{-3})$.
Here are the changes in that reduction. Equation~\eqref{cubic3:largej}
removes $|D_>|>h/y$; the full numerator replacement is removed at width $h$.
The half-power norms of $F$ and $K$ on the original sites are $O(b)$ and
$O(\sqrt{nw})$. Thus after division by $n$ their block projection error
in $P$ has third norm $Ch$ by Lemma~\ref{m:ordinary}. Its square exceeds
$e/y$ with probability at most $Ch^3(y/e)^{3/2}=O(n^{-3/4})$.
The prefix $V_*$ and the residuals $R_B$ have bounded third norms by
Lemmas~\ref{m:cell} and~\ref{m:ordinary}.

\paragraph{Which numerator event is available?}
For $|x|\ge1$, outside a further event of probability $O_K(hy^{-3})$, a disagreement implies
\begin{equation}
 \mathcal A_C=\big\{|U_C|\ge c_0 y\sqrt n\big\}
               \quad\text{for some }C,\qquad U_C=\E(S_C(H)\mid\F_C).      \label{cubic3:numer}
\end{equation}
For $x>0$ one of the two statistics exceeds its positive threshold. For $x<0$ one is at or below its negative threshold. On the Studentized side the floor forces $|S_n(X)|/\sqrt n\ge d|x|$. On the linearized side use
\[
 W_c=S_n(H)/\sqrt n-xP/(2\sqrt\mu)-eV_*.
\]
Exclude $|P|>c_1$ with $c_1>0$ sufficiently small depending on $\sigma$, using \eqref{cubic3:largeP}. The event $e|V_*|>c_2|x|$ costs at most $C e^3 y^{-3}$, which is $O_K(hy^{-3})$. In either case $|S_n(H)|\ge c_3\sqrt n\,y$ outside the indicated exceptions. Its boundary error on the fixed partition into original-site intervals has third norm $O(1)$ by Lemma~\ref{m:ordinary}. Markov's inequality at level $c_3\sqrt n\,y/2$ proves \eqref{cubic3:numer}. It is essential here that \eqref{cubic3:numer} holds regardless of the size of the discarded width $y|D_B|$.

Taking $\mathcal A_C$ to be the whole space for $|x|<1$, we have for any fixed $t,\beta>0$ on the central range
\begin{equation}
 y^t\Prob(\mathcal A_C)^\beta\le C_{t,\beta,K}.                            \label{cubic3:Aprob}
\end{equation}
This follows from \eqref{m:FN} by the conditional Jensen estimate in Lemma~\ref{cubic3:erase}. It also applies to an interval containing the final prefix.

\paragraph{Testing the discarded width.}
Fix $B,C$. Partition the sample into the intervals $J$ of length comparable to $m$ in Lemma~\ref{cubic3:erase}. For $i\in J$, all retained $L_{i,j}$ use only innovations in $J^+$. Put
\[
 M_{B,J}=n^{-1}\sum_{i\in B\cap J}\sum_{j\le m/32}|L_{i,j}|,
 \qquad \sum_J\E M_{B,J}\le Ch w^{-1/2}
\]
by \eqref{cubic3:clip} and \eqref{cubic3:shell}. Use \eqref{cubic3:eraseprob} at $c_0/2$ to remove one exceptional event for all $C,J$ at total cost $Chy^{-3}$. On what remains, \eqref{cubic3:numer} implies $|Q_{C,J}|\ge c_0 y\sqrt n/2$ for every $J$. On this event the width $|D_B|$ is bounded by
\begin{equation}
 \widetilde D_{B,C}=\sum_{J:\,J\cap B\ne\varnothing}
  M_{B,J}\,\1_{\{|Q_{C,J}|\ge c_0 y\sqrt n/2\}}.                        \label{cubic3:width}
\end{equation}
For $|x|<1$ omit the indicators. The two factors of each term are independent. Using conditional Jensen and \eqref{m:FN} again, the probability of the event in each indicator is $O_{t,K}(y^{-t})$ for every fixed $t$ on the central range. It follows that
\[
 y\E\widetilde D_{B,C}\le C_{t,K}h y^{1-t}w^{-1/2}
                       =C_{t,K}h y^{5-t}.
\]
Take $t=8$.

To apply concentration, reserve a complete test block $I$ separated by at least one full block from $B,C$. For large $n$, $m=o(n)$, so every $J^+$ occurring in \eqref{cubic3:width} avoids $I$. Each $Q_{C,J}$ depends only on the innovations of $C\setminus J^+$. Thus the \emph{entire} width \eqref{cubic3:width} is exterior to $I$, as is $\mathcal A_C$. The exterior concentration bound \eqref{m:exttest} gives
\[
 \Prob\big(\mathcal A_C,\ |W_0-x\sqrt\mu|\le C_*y\widetilde D_{B,C}\big)
  \le C\big\{e\Prob(\mathcal A_C)+y\E\widetilde D_{B,C}\big\}
  \le C_K h y^{-3}.
\]
The exceptional event in \eqref{cubic3:eraseprob} was removed before this conditioning. Testing the whole sum in \eqref{cubic3:width} pays for the concentration error $e$ once for each pair $B,C$, independently of the number of intervals $J$.

\paragraph{The other widths.}
For each of the finitely many block labels choose a test block exterior to $C$ and separated from the source blocks of the width, as in Section~\ref{returnratio}. The deterministic width $e$ costs $Ce\Prob(\mathcal A_C)$. For the projected squares, \eqref{cubic3:F}, conditional contraction and H\"older give
\[
 y\E\big[\1_{\mathcal A_C}(A_B^F/n)^2\big]\le C y(b/n)\Prob(\mathcal A_C)^{1/3}.
\]
For $K$ use \eqref{cubic3:Ksquare} and conditional contraction directly. For $E_{BC}$ the remote-copy estimate in Section~\ref{returnratio} and Appendix~\ref{lag:proof} gives an exterior copy with $\|E_{BC}-E'_{BC}\|_{3/2}\le C(b/n)n^{-1/2}$. Removing the difference at width $h$ costs $O(n^{-3/4})$. The exterior terms cost at most $C\{e\Prob(\mathcal A_C)+yh\Prob(\mathcal A_C)^{1/3}\}$.

For $e|V_*|$ and $e|R_B|$, the random-interval estimate \eqref{m:randomtest} applies in cell units. The widths have bounded second norms, and each replacement in the distant test block costs at most $C M^{-1/2}$ in second norm (the prefix has the stronger bound $CM^{-3/2}$). Their probability cost is $Ce\Prob(\mathcal A_C)^{1/2}$. Equation \eqref{cubic3:Aprob}, $e\le Chy^2$ and the strict power gains in the exceptions show that all costs are $O_K(hy^{-3})$.

Together with \eqref{cubic3:linear}, this proves \eqref{cubic3:goal} on
the central range. For the whole line apply Lemma~\ref{journal:floor-tail}
with $s=r=p=3$, $R_n=h$, and the fixed floor $d$. Under either hypothesis,
$\Theta_{1/2,3}(X)<\infty$ supplies the numerator bound \eqref{m:FN}.
Lemma~\ref{check:scalebias} gives the standard normal criterion. Under
\eqref{cubic3:A}, \eqref{r:gammasum} and $|1-w_b(h)|\le C|h|/b$ give
$|\Delta_b|=O(b^{-1})$ for all three windows.

\subsection{Feasible projections and the dependence exponent}
\begin{proof}[Proof of the cubic bound in Corollary~\ref{u:lagthird}]
For $|x|\ge1$ we first recover the numerator event \eqref{cubic3:numer}
for the true scores $g_i$. If the linearized sum is on the tail side of
the threshold, the preceding argument applies without change. If the
feasible statistic is on that side, its floor forces
\[
 |S_g+H_n|\ge d\sqrt n\,|x|,\qquad
 \Prob\bigl(|H_n|>d\sqrt n\,|x|/2\bigr)\le C n^{-3/2}y^{-3} .
\]
The second inequality uses $\|H_n\|_3\le C$ from Lemma~\ref{u:pair}. Away from this
exception $|S_g|\ge d\sqrt n\,|x|/2$, and the projection argument for
\eqref{cubic3:numer} again applies. The original seven widths can therefore
be tested on the same exterior event as for the true scores.

Apply Lemma~\ref{u:widthlemma} with $R_{n,b}\asymp h=n^{-1/2}$ and
$\mathcal A=\mathcal A_C$ from \eqref{cubic3:numer}. For each extra width
choose the test block away from $C$ and its source intervals. By
\eqref{cubic3:Aprob}, the first two terms in \eqref{u:widthcost} are
$O_K(hy^{-3})$ since $e\le Chy^2$. The last is of the same order because
$y^{9/2}n^{-1/16}$ is bounded on $|x|\le K\sqrt{\log(en)}$.
This proves the cubic central bound. The fixed floor and
\eqref{u:feasibletail} extend it to the whole line by
Lemma~\ref{journal:floor-tail}.
\end{proof}

\paragraph{The dependence condition at $b\asymp\sqrt n$.}
The power $1$ in \eqref{cubic3:A} enters through $\sum_j j c_j$ when
we average the numerator (Lemma~\ref{lag:num}). Under \eqref{cubic3:B},
only the products are averaged, and \eqref{cubic3:shell} uses $\sum_j j^{3/4}c_j$.
For unbounded scores the half-power envelope alone remains open. The lower
bound of Cai, Lu and Zhang concerns the standard normal target~\cite{clz}.

The distinction between the two dependence sums persists even at zero bias. Fix $1/2\le a<1$. Let the $\xi_i$ be independent centered unbounded variables of the same law, with unit variance and a finite third moment. Let the $\zeta_i$ be independent Rademacher variables, independent of all $\xi_i$. For
\[
 X_i=\xi_i\bigg(1+\sum_{l\ge1}\frac{2^{-al}}{l^2}\zeta_{i-2^l}\bigg)
\]
the covariances vanish at every nonzero lag, so $v_b=\sigma^2$ for all three population windows. With innovations $(\xi_i,\zeta_i)$ the only positive-lag replacement coefficients are $\delta_{2^l}=C2^{-al}/l^2$. Thus $\Theta_{a,3}<\infty$, while $\Theta_{1,3}=\infty$ and $\Th_{1/2,3}=\infty$. Indeed the dyadic block ending at $2^l$ contributes at least $c2^{(3/2-a)l}/l^2$ to the envelope sum. Thus even zero covariance bias leaves processes outside both
\eqref{cubic3:A} and \eqref{cubic3:B}. Whether \eqref{cubic3:goal} holds
on the full individual-lag class for $a<1$ remains open.

\bookmarksetup{startatroot}
\phantomsection

\end{document}